\documentclass[11pt,reqno]{amsart}
\usepackage[T1]{fontenc}
\usepackage{lmodern}
\usepackage{amsmath,amssymb,amsthm}
\usepackage[letterpaper,margin=1.19in,headheight=14pt,headsep=16pt,footskip=22pt]{geometry}
\usepackage{xcolor,mathtools,mathrsfs,enumitem}
\definecolor{ink}{RGB}{20,66,96}
\setlist{topsep=.5\baselineskip,itemsep=.22\baselineskip,parsep=0pt}
\allowdisplaybreaks[1]
\usepackage{microtype}
\usepackage[colorlinks=true,linkcolor=ink,citecolor=ink,urlcolor=ink,bookmarksnumbered,bookmarksdepth=2,hypertexnames=false]{hyperref}
\hypersetup{pdfauthor={Huibin Chen, Zhiqi Chen, Fuhai Zhu},pdftitle={Homogeneous generalized Ricci flow via the relative Dorfman bracket flow}}
\numberwithin{equation}{section}
\newtheorem{maintheorem}{Theorem}

\newtheorem{maincorollary}[maintheorem]{Corollary}
\newtheorem{theorem}{Theorem}[section]
\newtheorem{proposition}[theorem]{Proposition}
\newtheorem{lemma}[theorem]{Lemma}
\newtheorem{corollary}[theorem]{Corollary}
\theoremstyle{definition}
\newtheorem{example}[theorem]{Example}
\newtheorem{definition}[theorem]{Definition}
\theoremstyle{remark}
\newtheorem{remark}[theorem]{Remark}
\DeclareMathOperator{\Ric}{Ric}
\DeclareMathOperator{\Rm}{Rm}
\DeclareMathOperator{\ad}{ad}
\DeclareMathOperator{\Aut}{Aut}
\DeclareMathOperator{\tr}{tr}
\DeclareMathOperator{\Id}{Id}
\DeclareMathOperator{\Sym}{Sym}

\DeclareMathOperator{\Isom}{Isom}
\DeclareMathOperator{\GL}{GL}
\DeclareMathOperator{\pr}{pr}
\newcommand{\fr}{\mathfrak}
\newcommand{\ip}[2]{\langle #1,#2\rangle}

\DeclareMathOperator{\Ad}{Ad}

\DeclareMathOperator{\scal}{scal}
\DeclareMathOperator{\Der}{Der}
\DeclareMathOperator{\End}{End}
\DeclareMathOperator{\im}{Im}
\DeclareMathOperator{\dist}{dist}
\DeclareMathOperator{\Jac}{Jac}
\DeclareMathOperator{\Span}{span}
\DeclareMathOperator{\diag}{diag}

\newcommand{\g}{\mathfrak g}
\renewcommand{\k}{\mathfrak k}
\newcommand{\m}{\mathfrak m}
\newcommand{\n}{\mathfrak n}
\newcommand{\R}{\mathbb R}
\newcommand{\C}{\mathbb C}
\newcommand{\Z}{\mathbb Z}
\newcommand{\eps}{\varepsilon}
\newcommand{\OO}{\mathrm O}
\newcommand{\skw}{\operatorname{skew}}

\newcommand{\rhom}{\mathcal R}

\title[Homogeneous generalized Ricci flow]{Homogeneous generalized Ricci flow via~the~relative~Dorfman~bracket~flow}
\author{Huibin Chen}
\address{School of Mathematical Sciences, Nanjing Normal University, Nanjing 210023, China}
\email{chenhuibin@njnu.edu.cn}
\author{Zhiqi Chen}
\address{School of Mathematics and Statistics, Guangdong University of Technology, Guangzhou 510520, China}
\email{chenzhiqi@gdut.edu.cn}
\author{Fuhai Zhu}
\address{School of Mathematics, Nanjing University, Nanjing 210023, China}
\email{zhufuhai@nju.edu.cn}

\date{}

\newcommand{\division}[2]{%
 \clearpage\phantomsection
 \addcontentsline{toc}{part}{Part #1. #2}%
 \begin{center}\large\bfseries Part #1.\quad #2\end{center}\medskip}
\begin{document}

\begin{abstract}
We study singularities and long-time behavior of homogeneous generalized Ricci flows. We prove that every finite-time singularity is of Type I and that a solution is of Type III if and only if the universal cover is diffeomorphic to Euclidean space. To prove these results, we introduce the relative Dorfman bracket flow. We show that it is equivalent to the homogeneous generalized Ricci flow and derive a moment map formula which retains the isotropy term. For Type III solutions we prove convergence of the blow-downs on the universal cover and describe the three-form under collapse on the quotient. We prove algebraicity of homogeneous expanders for the full connected symmetry group and a splitting theorem for gradient shrinkers. On flag manifolds we construct, by a computer-assisted argument, compact gradient shrinkers with nonzero torsion and shrinking breathers which are not self-similar. The tangent flows at a single singularity can form a torus of any positive dimension.
\end{abstract}
\maketitle
\setcounter{tocdepth}{1}
\vspace{-18pt}
{\small\setlength{\baselineskip}{10pt}
\makeatletter
\def\l@part{\@tocline{-1}{6pt}{0pt}{}{\bfseries}}
\makeatother
\tableofcontents}
\clearpage

\section{Introduction}\label{sec1}

In this paper, we study the generalized Ricci flow on a connected homogeneous space $M^n$. How does the initial three-form affect the existence time of the flow? What are the possible limits of its parabolic rescalings?

We consider generalized Riemannian metrics on an exact Courant algebroid with the divergence induced by the Riemannian volume. In the splitting determined by the generalized metric we obtain a Riemannian metric $g$ and a closed three-form $H$. The evolution of this pair was studied by Streets~\cite{St2008}. Following Garcia-Fernandez and Streets~\cite[Section~4.1]{GaSt2021}, we write the generalized Ricci flow as
\begin{equation}\label{formula1}
 \frac{\partial g}{\partial t}=-2\Ric_g+\frac12 H^2,\qquad
 \frac{\partial H}{\partial t}=-d\delta_g H .
\end{equation}
Here $\delta_g$ is the codifferential and $(H^2)_{ij}=\sum_{p,q}H_{ipq}H_{jpq}$ in an orthonormal basis. For the flow on general Courant algebroids see Streets, Strickland-Constable and Valach~\cite{StStVa2026}.

We call the pair homogeneous if a Lie group acts transitively and preserves both $g$ and $H$. We always consider the maximal invariant solution starting at such a pair. A finite right endpoint of its maximal interval is called a finite-time singularity. Set
\begin{equation*}
 h=|H|_\wedge^2=\tfrac16\sum_{i,j,k}H_{ijk}^2,\qquad
 S=\scal_g-\tfrac12 h,\qquad Q=|\Rm_g|+|\nabla H|+h .
\end{equation*}
In $|\nabla H|$ we use the exterior norm on the three alternating slots. The quantities $S$ and $Q$ are functions of time. Under the change $(g,H)\mapsto (r g,rH)$ they are both divided by $r$. A singularity at $T<\infty$ is of Type I if $(T-t)Q(t)$ stays bounded as $t\uparrow T$. An immortal solution is of Type III if $\sup_{t\ge1}tQ(t)<\infty$. We call a pair Bismut--Ricci flat if $\Ric_g=H^2/4$ and $\delta_gH=0$.

The initial three-form can change the lifetime of the solution even when the initial metric is fixed. Let $g$ be a bi-invariant metric on a compact simple Lie group. For $H=0$, the solution starting at $g$ becomes singular in finite time. For the Cartan three-form $H(X,Y,Z)=g([X,Y],Z)$, we have $\Ric_g=H^2/4$ and $\nabla H=0$. Thus $(g,H)$ is stationary. In particular, an immortal homogeneous generalized Ricci flow need not be of Type III.

\subsection*{The relative Dorfman bracket flow}
To study these questions, we introduce the \emph{relative Dorfman bracket flow}. Write $M=G/K$. For the Ricci flow, Lauret~\cite{La2013} fixed the inner product at the origin and varied the Lie bracket of $G$. For the generalized Ricci flow on a Lie group, one can put the Lie bracket and the closed three-form together in the Dorfman bracket. This point of view was used by Paradiso~\cite{Pa2021} and developed by Fusi, Lafuente and Stanfield~\cite{FuLaSt2024,FuLaSt2026}.

When the isotropy is nontrivial, the projection of the Lie bracket to the tangent space need not satisfy the Jacobi identity. Even when it does, we may lose all the curvature information. For instance, in the symmetric presentations of the round sphere and Euclidean space the projected brackets both vanish. How can we recover the component of the bracket in the isotropy algebra?

Take $G$ connected and acting effectively with $K$ compact. Write $\g=\k\oplus\m$ with $\m=\k^{\perp_{B_\g}}$ for the Killing form $B_\g$. In a $K$-equivariant orthonormal frame put
\begin{equation*}
 [X,Y]=\kappa(X,Y)+c(X,Y)\in\k\oplus\m,\quad
 \ip{AX}Y=B_\g(X,Y),\quad C_XY=c(X,Y),\quad \eta=H_o .
\end{equation*}
The projected Dorfman tensor on $E=\m\oplus\m^*$ is
\begin{equation*}
 b(X+\xi,Y+\zeta)=c(X,Y)-\zeta C_X+\xi C_Y+\eta(X,Y,\cdot).
\end{equation*}
By invariance of the Killing form, $B_\g(\kappa(X,Y),Z)=-\ip{AX}{[Z,Y]}$ for $Z\in\k$. Since $B_\g|_{\k}$ is negative definite, $A$ determines $\kappa$ once the isotropy data are fixed. We call $(b,A)$ the relative Dorfman bracket. For comparison, de Oliveira and Brito~\cite{DeBr2026} use the full reductive bracket together with a three-form and study both prescribed flux and the heat equation on $\mathrm{SU}(3)/T^2$. Here we are interested in a moment map formula which also accounts for the evolution of the three-form in its invariant class.

Use the Euclidean identification of $\m$ and $\m^*$ and let $J$ interchange them. Denote by $\Theta$ the infinitesimal change of basis on bracket tensors. Let $U$ be the metric dual of $X\mapsto\tr C_X$ and put $P=\Ric_g-H^2/4$. On invariant forms let $d_c^\dagger$ be the adjoint of the exterior differential in the exterior inner products. Define
\begin{equation*}
 P_0=P_o^\sharp+\Sym C_U,\qquad
 L=\begin{pmatrix}P_0&0\\-K_{d_c^\dagger\eta}&-P_0^t\end{pmatrix},
 \qquad\mathcal R=\Sym L,
\end{equation*}
where $\ip{K_\beta X}Y=\beta(X,Y)$. The tensor norm of $b$ uses all ordered pairs of inputs. All transposes and contractions on $E$ use the positive direct sum inner product.

\begin{maintheorem}\label{thm11}
There is an equivariant orthonormal frame in which \eqref{formula1} is equivalent to the relative Dorfman bracket flow
\begin{equation*}
 b'=-\Theta(L)b,\qquad A'=P_0A+AP_0.
\end{equation*}
The two flows have the same maximal interval. With $\mathcal B=\diag(A,0)$ we have
\begin{equation*}
 6\ip{\mathcal R}Z=\ip{\Theta(Z)b}b-6\ip{\mathcal B}Z
 \qquad\text{for all }Z^tJ+JZ=0 .
\end{equation*}
In particular, for $r=|b|^2/12+\tr A/2$,
\begin{equation*}
 r=-S-|U|^2,\qquad r'=-|\mathcal R|^2 .
\end{equation*}
\end{maintheorem}

Propositions~\ref{prop22} and~\ref{prop23} prove the theorem. There are two different corrections in these formulas. The term $C_U$ permits us to replace the geometric codifferential by the adjoint on invariant forms, even for a nonunimodular group. The term $\mathcal B$ retains the contribution of the full Killing form. When $A\ge0$ it can be included in a positive definite moment map formula. For indefinite $A$ we have to estimate the rotations separately.

By Theorem~\ref{thm11}, we can study the existence time of \eqref{formula1} on the space of relative brackets. By Theorem~\ref{thm33}, if we take the full connected symmetry group of a homogeneous generalized Ricci soliton, its normalized bracket evolves by orthogonal changes of frame. To study global limits one must also keep the discrete data of the quotient. For instance, all flat tori of the same dimension with their translation groups and $H=0$ have $(b,A)=(0,0)$.

\subsection*{Existence time and limits}
When does a homogeneous Ricci flow exist for all positive time? Lafuente~\cite[Theorem~1.1]{La2015} proved that the scalar curvature tends to infinity at a finite singular time. Since the scalar curvature $R$ satisfies $R'=2|\Ric|^2\ge 2R^2/n$, the solution is immortal if and only if $R\le0$ along the flow. Moreover, by B\"ohm, Lafuente and Simon~\cite[Corollary~2]{BoLaSi2019}, every finite-time singularity is of Type I and every immortal solution is of Type III.

For the generalized Ricci flow, which spaces admit a solution of Type III? On the remaining spaces, for which three-form classes can a solution become singular in finite time?

The quantity $S$ is the generalized scalar curvature with constant dilaton in the notation of Streets~\cite{St2023}. In the homogeneous case, by Lemma~\ref{lem21}, we have
\begin{equation*}
 S'=2|\Ric_g-H^2/4|^2+|\delta_gH|_\wedge^2\ge\frac2n(S-h)^2 .
\end{equation*}
In particular, if $S$ becomes positive, the right hand side can still vanish. For the stationary pair on the compact simple group we have $S=h>0$. The next result describes the three possibilities for the limit of $S$.

\begin{maintheorem}\label{thm12}
Let $(g(t),H(t))$, $0\le t<T$, be a homogeneous generalized Ricci flow on $M^n$. Then $\ell=\lim_{t\uparrow T}S(t)$ exists and belongs to $[0,\infty]$. Precisely one of the following holds.
\begin{enumerate}[label=\textup{(\roman*)}]
\item $T<\infty$. Then $\ell=+\infty$ and for $t$ sufficiently close to $T$,
\begin{equation*}
 \frac{c_n}{T-t}\le S(t)\le C_n Q(t)\le \frac{C'_n}{T-t}.
\end{equation*}
In particular, the singularity is of Type I.
\item $T=\infty$ and $\ell=0$. Then the solution is of Type III. On the universal cover the pointed flows
\begin{equation*}
 \left(\widetilde M,r^{-1}\widetilde g(rs),r^{-1}\widetilde H(rs),\widetilde o\right)
\end{equation*}
converge smoothly as $r\to\infty$ on compact subintervals of $0<s<\infty$ to a homogeneous expanding self-similar solution, possibly flat with zero torsion.
\item $T=\infty$ and $0<\ell<\infty$. Then $h(t)\to\ell$ and $\scal_{g(t)}\to3\ell/2$. For every sequence $t_j\to\infty$ a subsequence of the time translates converges locally smoothly to a stationary Bismut--Ricci flat pair. For a fixed transitive action and a fixed de Rham class of $H(0)$, there are only finitely many possible values of $\ell$.
\end{enumerate}
Moreover, \textup{(ii)} holds if and only if $\widetilde M$ is diffeomorphic to $\R^n$, or equivalently, if and only if $S(t)\le0$ for all $t\in[0,T)$.
\end{maintheorem}

When $\widetilde M$ is diffeomorphic to $\R^n$, every homogeneous metric on $M$ has nonpositive scalar curvature by B\'erard-Bergery~\cite[Theorem~2]{Be1978}. Hence the ordinary Ricci flow is immortal by~\cite{La2015}. B\"ohm and Lafuente~\cite[Problem following Corollary~2]{BoLa2018} asked whether the converse holds. Araujo~\cite{Ar2024} proved that an almost effective transitive group of an immortal homogeneous Ricci flow has no nontrivial connected compact semisimple normal subgroup. By Theorem~\ref{thm12} the answer to the above question is affirmative. Indeed, if $H=0$, then $h=0$ and \textup{(iii)} cannot occur.

For the generalized Ricci flow, Theorem~\ref{thm12} shows that if one homogeneous solution on $M$ is of Type III, then so is every homogeneous solution on $M$, even when the transitive groups are different.

For left-invariant solutions on simply connected Lie groups, Fusi, Lafuente and Stanfield~\cite[Theorem~6.2]{FuLaSt2024} proved that $S$ tends to infinity at a finite singular time. In \textup{(i)} we obtain the rate of blow-up for both $S$ and $Q$ in the presence of isotropy. The three-form need not vanish in a singularity model, as illustrated by the shrinking cylinder of Li and Ye~\cite[Example~4.2]{LiYe2026}.

We next explain the convergence in \textup{(ii)}. For the Ricci flow, B\"ohm and Lafuente~\cite[Theorem~1 and Corollary~2]{BoLa2018} obtained expanding homogeneous Ricci solitons as subsequential limits of parabolic blow-downs. For the generalized Ricci flow, Fusi, Lafuente and Stanfield~\cite[Theorems~A and~C]{FuLaSt2024} proved immortality on solvmanifolds and convergence of the rescaled pairs on the universal cover of a nilmanifold when the initial three-form is harmonic. They asked whether the harmonicity assumption could be removed. Later, for nonflat invariant solutions on simply connected Lie groups with positive semidefinite Killing form, they proved subsequential convergence of the rescaled pairs to generalized Ricci solitons~\cite[Theorem~A]{FuLaSt2026}. For invariant solutions on four-dimensional principal bundles with nilpotent structure group and compact one-dimensional base, Gindi and Streets~\cite[Theorem~1.1]{GiSt2023} obtained Type III estimates. In Theorem~\ref{thm12}\textup{(ii)} the whole family converges on the universal cover without any harmonicity assumption on $H(0)$. For each $r$ the same pointed diffeomorphism is used for all $s$. The original quotient may collapse.

The limit in \textup{(iii)} is taken on a fixed ball of dimension $n$ by local diffeomorphisms which need not be injective. Podest\`a and Raffero~\cite{PoRa2024} constructed compact homogeneous examples whose Bismut connection is Ricci flat and has nonzero curvature. For invariant Bismut--Ricci flat pairs on quotients of a product of two compact simple groups see Lauret and Will~\cite{LaWi2023b}.

Even on a compact manifold, an immortal solution in \textup{(iii)} can have unbounded diameter. Indeed, take the product of $\mathrm{SU}(2)$ with the stationary pair described above and a flat three-torus with metric $x(t)g_0$ and three-form $q\,dV_{g_0}$, $q\ne0$. By \eqref{formula1}, $x'=q^2/x^2$. Hence $x^3=x(0)^3+3q^2t$, whereas the contribution of the torus to $S$ tends to zero.

On the original quotient the topology of the limit can be different. In Theorem~\ref{thm171} we prove that in case \textup{(ii)} the manifold is diffeomorphic to $\R^{n-d}\times\mathbb T^d$. The pointed Gromov--Hausdorff limit is a quotient of the expanding model by a $d$-dimensional central subgroup. Which equation does this quotient satisfy? Keeping the central subspace in the relative bracket gives the reduced equation of Theorem~\ref{thm176}. The horizontal three-form alone does not determine the metric equation. Proposition~\ref{prop177} gives the additional nonnegative terms explicitly.

If a local limit in \textup{(iii)} has no Euclidean factor, the semisimple part of its transitive algebra can be lifted to the original presentation. We show in Proposition~\ref{prop84} that in this case $M$ is compact and the solution converges smoothly without pullback. Without this assumption we obtain $g(t)\ge c(1+t)^{-1}Q_0$ on a compact homogeneous space for a fixed normal homogeneous metric $Q_0$ by Proposition~\ref{prop85}.

We next consider the role of the cohomology class of $H$. Since $\partial_tH$ is exact, we may ask whether all invariant initial pairs in a given class are immortal. Fix $M=G/K$ with $G$ connected and acting effectively and $K$ compact, possibly disconnected. Let $\pi:G\to M$ be the quotient map and fix an invariant closed three-form $H_0$. We vary the invariant metric and the three-form in
\begin{equation*}
 \mathcal A=H_0+d\big(\Omega^2(M)^G\big).
\end{equation*}
We may also take for $\mathcal A$ all invariant representatives of $[H_0]_{\mathrm{dR}}$. These two sets can differ on a noncompact homogeneous space. If $G$ is compact and $H-H_0=d\omega$, then $H-H_0=d\int_G a^*\omega\,da$, where $da$ is the Haar probability measure. Hence the two sets coincide in this case.

\begin{maintheorem}\label{thm13}
For either choice of $\mathcal A$, the following conditions are equivalent.
\begin{enumerate}[label=\textup{(\roman*)}]
\item Some invariant initial pair with $H\in\mathcal A$ develops a finite-time singularity.
\item The generalized scalar curvature is unbounded above on the set of invariant pairs with $H\in\mathcal A$.
\item There is a compact subgroup $B\supset K$ such that $B/K$ is connected, admits a normal homogeneous metric of positive scalar curvature and $[H_0|_{B/K}]_{\mathrm{dR}}=0$.
\item There is an $\Ad(K)$-invariant compact semisimple subalgebra $\mathfrak l$ of $\g$ such that $[\k,\k]\subsetneq\mathfrak l$ and the restriction of $[\pi^*H_0]$ to $H^3(\mathfrak l)$ vanishes.
\end{enumerate}
If these conditions hold, the set of initial pairs in \textup{(i)} contains a nonempty relatively open subset.
\end{maintheorem}

Consider a compact connected semisimple Lie group with the left translation action. By Theorem~\ref{thm13}\textup{(iv)}, all solutions in the given class are immortal if and only if the class restricts nontrivially to every subalgebra isomorphic to $\mathfrak{su}(2)$. For the Cartan class of a bi-invariant metric we obtain more. Fusi, Lafuente and Stanfield~\cite[Theorem~D]{FuLaSt2026} proved exponential convergence for invariant generalized metrics sufficiently close to a standard Bismut-flat metric on a compact simply connected semisimple group. For arbitrary left-invariant initial pairs in the Cartan class, we give a direct proof of smooth convergence on the original group to a Bismut--Ricci flat pair in Proposition~\ref{prop193}. The point is to bound the metric and its inverse by the same decreasing function. For this purpose we lift each right-invariant Killing field $X$ to an infinitesimal symmetry $X+\xi_X$ of the generalized metric as in~\cite[(37)]{RuTi2020} and minimize the sum of the squared norms of the lifts over the choice of a primitive. We use the equality case to count the limits up to inner automorphisms. For instance on a product of $m$ copies of $\mathrm{SU}(2)$ there are exactly $(m+1)^{m-1}$ possibilities in each such Cartan class by Theorem~\ref{thm194}.

On a Ledger--Obata space $F^N/\Delta F$, where $F$ is compact and connected with simple Lie algebra, a three-form class is described by $N$ Cartan coefficients $c_i$ with $\sum_i c_i=0$, cf.~\cite[Section~4]{LaWi2023a}. Which of these classes admit singular initial pairs? By Corollary~\ref{cor192}, this happens if and only if a nonempty proper subsum vanishes. Indeed, restricting to a diagonal copy of $F$ on a set of factors amounts to adding the corresponding coefficients.

Theorem~\ref{thm13} concerns the existence of singular initial pairs in a prescribed class. Can one decide the lifetime of an individual solution from its initial three-form and generalized scalar curvature? On $\mathrm{SU}(2)\times\mathrm{SU}(2)$ take the difference of the two standard Cartan forms. Its restriction to the diagonal subgroup vanishes. In Example~\ref{ex191} we fix this three-form and the initial value of $S$. Product metrics give immortal solutions, whereas by making the diagonal directions short we obtain solutions of arbitrarily short lifetime.

The proofs of these two theorems use compact subgroups in different ways. By Lemma~\ref{lem21}, $S'$ is a sum of the squared norms of the two tensors in the Bismut--Ricci flat equations. If $S>0$ and $S'/S^2$ is small, we find an orbit map from $\mathrm{SU}(2)$ on which the three-form has a nonzero period comparable to $S^{-1}$. For a fixed action and class there are only finitely many such periods. Hence $S'\ge c_n S^2$ once $S$ is sufficiently large. On the other hand, the compact directions which contract at a finite singular time have vanishing restricted class. These two uses of compact subgroups account for the different roles of the periods in Theorems~\ref{thm12} and~\ref{thm13}.

\subsection*{Algebraicity and the choice of a transitive group}
We now turn to the limits in Theorem~\ref{thm12}\textup{(ii)}. For ordinary homogeneous expanding Ricci solitons, Lafuente and Lauret~\cite{LaLa2014} described the role of the nilradical in the structure of the transitive group. Jablonski~\cite{Ja2014} proved algebraicity, and B\"ohm and Lafuente~\cite[Corollary~B]{BoLa2023} proved that every homogeneous expanding Ricci soliton is isometric to a solvsoliton. In our case a transitive group of isometries of $g$ need not preserve $H$. Even when it preserves $H$, one has to determine whether the same derivation gives the soliton equations for both tensors.

We use the geometric soliton equation of Fusi, Lafuente and Stanfield~\cite[Proposition~3.4]{FuLaSt2024}. For an expanding generalized Ricci soliton there are a vector field $X$ and a constant $a>0$ such that
\begin{equation}\label{formula2}
 P=-ag+\tfrac12\mathcal L_X g,\qquad d\delta_gH=-2aH+\mathcal L_X H .
\end{equation}
We use $\theta(A)$ for the action on covariant tensors by insertion of $-A$ in each slot and summation. For a transitive group $L$ with stabilizer $J$, a derivation of $\mathfrak l$ preserving $\mathfrak j$ induces an endomorphism of $\mathfrak l/\mathfrak j$. We say that the soliton is semi-algebraic relative to $L$ if the vector field in \eqref{formula2} can be chosen to be induced by a one-parameter group of automorphisms preserving $J$. It is algebraic if, in addition, the induced endomorphism of $\mathfrak l/\mathfrak j$ is self-adjoint. A solvable Lie algebra is of real type if every adjoint endomorphism with purely imaginary spectrum is nilpotent. We include the abelian case.

For left-invariant pairs on simply connected nilpotent Lie groups, Cort\'es, Dwivedi and Jetter~\cite[Theorem~A]{CoDwJe2026} proved the equivalence of the geometric, semi-algebraic and algebraic conditions and the harmonicity of the torsion. Fusi, Lafuente and Stanfield~\cite[Corollary~B]{FuLaSt2026} proved harmonicity for algebraic generalized Ricci solitons on simply connected unimodular Lie groups with positive semidefinite Killing form. Mucciante~\cite[Theorem~A]{Mu2026} proved that a solvable algebraic generalized Ricci soliton with nonzero torsion is expanding. We ask which transitive groups realize a given homogeneous expanding generalized Ricci soliton algebraically.

\begin{maintheorem}\label{thm14}
Let $(M,g,H)$ be a connected homogeneous expanding generalized Ricci soliton satisfying \eqref{formula2}. Set $I=\Isom(M,g,H)^0$. Then $\delta_gH=0$ and $M$ is diffeomorphic to $\R^n$. The soliton is algebraic relative to $I$ and admits a simply transitive completely solvable group relative to which it is algebraic.

Let $L\subset I$ be a connected transitive Lie subgroup. The following conditions are equivalent.
\begin{enumerate}[label=\textup{(\roman*)}]
\item The soliton is semi-algebraic relative to $L$.
\item The soliton is algebraic relative to $L$.
\item $\mathfrak l$ contains the nilradical of $\mathfrak i$.
\item $L$ contains a simply transitive solvable subgroup of real type.
\end{enumerate}
\end{maintheorem}

Here $L$ need not be closed. If $L$ is solvable and acts simply transitively, any transitive subgroup of $L$ is $L$ itself. Hence the soliton is algebraic relative to $L$ if and only if $L$ is of real type.

For the Ricci flow on a simply connected nonabelian solvable Lie group, B\"ohm and Lafuente~\cite[Theorem~E]{BoLa2019} characterized algebraic noncollapse by real type. Condition \textup{(iv)} also has a dynamical interpretation. By Corollary~\ref{cor156}, for a closed subgroup $L$ it is equivalent to boundedness of the normalized relative brackets of the self-similar solution. In Example~\ref{ex127} the translation group and a group of screw motions act simply transitively on the same soliton. For the translation group the Lie bracket vanishes. For the group of screw motions the norm of the rescaled Lie bracket grows like $t^{1/3}$, although the normalized three-form has the same limit in both cases. See the computation after Corollary~\ref{cor156}.

\begin{maincorollary}\label{cor15}
Up to isometries preserving the three-form, the time-one limits in Theorem~\ref{thm12}\textup{(ii)}, as the initial homogeneous pair varies, are precisely the homogeneous expanding generalized Ricci solitons with $a=1/2$.
\end{maincorollary}

By Corollary~\ref{cor15}, the possible limiting values of the two scalar quantities $t h(t)$ and $-tS(t)$ can be computed on the completely solvable models of Theorem~\ref{thm14}. In the construction of a solvsoliton from a nilsoliton, Lauret~\cite{La2011} used commuting symmetric derivations. For a generalized nilsoliton we show that one can take any such family preserving the three-form. In each dimension the limit of $t h(t)$ takes only finitely many rational values. Even if this limit is fixed and positive, the limit of $-tS(t)$ can vary in an interval. We give the general description in Theorem~\ref{thm163} and a five-dimensional example in Example~\ref{ex164}.

To prove Theorem~\ref{thm14}, we pass to a nilpotent quotient of the twisted cotangent Lie algebra. Lauret~\cite{La2010} used the weight of a nilpotent bracket to prove the standardness of Einstein solvmanifolds. We apply the real stratification theorem of B\"ohm and Lafuente~\cite{BoLa2020} to the quotient bracket for the group preserving the neutral pairing. The same weight enters the trace identity in Section~\ref{sec7} and the monotonicity formula in Section~\ref{sec9}.

When the horizontal Killing form is indefinite, even a curvature bound at the parabolic scale need not bound the relative bracket of a prescribed action. To detect unbounded rotations we compare the volume density on the quotient by the nilradical $\n$ with a quantity determined by the lowest weight component of the twisted cotangent bracket on $\n\oplus\n^*$. We then construct a fixed transitive group and compare the solution with an invariant solution for this group. Even for bounded brackets, removing an orthogonal term in the equation can move the kernel of the anchor. A length estimate for the transported subspaces allows us to return to the original frame.

There is a further question concerning uniqueness. On a fixed Lie group, if the initial three-form is fixed, is the blow-down independent of the initial metric? In Section~\ref{secreference} we give a distance estimate for the normalized flow in a fixed invariant class when the group is unimodular, the horizontal Killing form is nonnegative and there is a reference algebraic expander with harmonic torsion. We then compute all the limits in a family of two-step nilpotent groups. In dimension nine the space of limits up to isometry has dimension two, one or zero according to the isotropy imposed on the initial metrics. The initial three-form can be the same in all three cases.

\subsection*{Shrinking solitons and tangent flows}
For the Ricci flow, Perelman's entropy~\cite{Pe2002} rules out nontrivial shrinking breathers on closed manifolds. Chan, Ma and Zhang~\cite{ChMaZh2021} proved uniqueness of the tangent flow under the existence of a closed smooth singularity model. For the generalized Ricci flow, the Type I estimate still holds. On a compact homogeneous space we have in addition $g(t)\ge c(T-t)Q_0$ for any fixed normal homogeneous metric $Q_0$ and $t$ close to $T$. By Theorem~\ref{thm61}, the tangent flows form a compact connected set of complete ancient solutions. Must this set consist of a single shrinker?

For a homogeneous gradient shrinker, Theorem~\ref{thm91} separates the Euclidean directions on which the three-form is nonzero from the Gaussian factor. On a compact manifold the potential is constant. At scale $\lambda=1/2$ the equations reduce to
\begin{equation*}
 2\Ric_g-\tfrac12 H^2=g,\qquad d\delta_gH=H .
\end{equation*}
In particular, the issue is whether one can solve the metric equation at a metric for which the exact three-form has eigenvalue one. The same eigenvalue occurs in the linearization at a torsion-free Einstein metric and in the integral identity for a shrinking breather in Section~\ref{secancient}.

\begin{maintheorem}\label{thm16}
There is a compact simply connected homogeneous gradient shrinking generalized Ricci soliton with non-Einstein metric and nonzero exact three-form. There is also a compact simply connected homogeneous shrinking breather which is not self-similar and whose tangent flows form a circle. More generally, for every $k\ge1$ there is a compact homogeneous solution in a nonzero three-form class for which the set of tangent flows is a $k$-torus. None of these tangent flows is a soliton.
\end{maintheorem}

Here we identify tangent flows by pointed isometries preserving the time parameter. The first assertion differs from the conclusion of Li and Ye~\cite{LiYe2026}. We give a separate verification on a flag manifold of $\mathrm{SU}(53)$ and discuss the contraction conventions in Remark~\ref{rem213}.

For the flag manifolds in Section~\ref{secflag}, the isotropy representation splits into inequivalent irreducible summands. In the corresponding orthonormal frames the relative bracket is determined by the metric coefficients and the coefficients of the three-form. A stationary point of the normalized equation gives a shrinker. To obtain a breather we vary the ratios of the block sizes and prove that a branch of periodic orbits bifurcates from a stationary point. Only rational ratios give flag manifolds. We use integer interval estimates to show that the ratios along the branch fill an interval and that the metrics at distinct phases are not homothetic even up to diffeomorphism. To obtain a torus of tangent flows, we need to vary the frequency continuously after fixing the block sizes. A mixed component of the three-form provides such a parameter. See Theorems~\ref{thm211} and~\ref{thm215}.

The paper is organized as follows. In Part~I we derive the relative Dorfman bracket flow and its moment map formula. We obtain curvature estimates and explain how to take local limits when the brackets are unbounded. In Part~II we study the existence time and singularities of homogeneous generalized Ricci flows. We describe homogeneous solitons and study ancient solutions and breathers. We then determine the blow-down limits of Type~III solutions on the universal cover and examine the effect of collapse on the three-form on the quotient. In Part~III we study how the initial pair affects the limit in examples on compact and nilpotent Lie groups. We characterize the classes admitting finite-time singularities on Ledger--Obata spaces and construct shrinking solitons, breathers and ancient solutions on flag manifolds. The appendix contains the subspace transport argument used in the convergence proofs.

\division{I}{The relative Dorfman bracket flow}

\section{The relative bracket and the generalized Ricci tensor}\label{sec2}

In this section, we prove Theorem~\ref{thm11}. We first compute the evolution of $S$ along the homogeneous generalized Ricci flow. We then write the flow in a moving orthonormal frame and compare $S$ with the function in the moment map formula.

Let $\mathbb E$ be an exact Courant algebroid with anchor $\mathfrak a$. We use the pairing $\langle X+\xi,Y+\zeta\rangle=\xi(Y)+\zeta(X)$. The anchor restricts to an isomorphism from the positive subbundle of a generalized metric to $TM$. Subtracting $\mathfrak a^*g^\flat$ from its inverse, we obtain an isotropic splitting. In this splitting the positive subbundle is the graph of $g$ and the bracket is twisted by a closed three-form $H$. An automorphism preserving the generalized metric preserves the splitting. Hence we can work with the transitive action on the pair $(g,H)$. In the splitting at time zero, the two-form $b_{\rm geo}$ of the evolving generalized metric satisfies
\begin{equation*}
 H(t)=H(0)+db_{\rm geo}(t),\qquad b_{\rm geo}'=-\delta_gH,\qquad b_{\rm geo}(0)=0 .
\end{equation*}
Thus the invariant affine class is preserved. More explicitly, let $\mathcal V=\Omega^2(M)^G$ and $\mathcal Z=\ker(d|_{\mathcal V})$. The map $[b]\mapsto H(0)+db$ identifies $\mathcal V/\mathcal Z$ with the affine space of invariant three-forms under consideration. On a complement of $\mathcal Z$ in $\mathcal V$ the equation for the representative is $b'=-\pr(\delta_gH)$, where $\pr$ is projection along $\mathcal Z$. Applying $d$ gives exactly the second equation in \eqref{formula1}. Thus different choices of complement give the same solution $(g,H)$.

\subsection*{The scalar evolution}
For the left-invariant case see~\cite[(44)]{FuLaSt2024}. We give the calculation on the manifold since the divergence of an invariant vector field may be nonzero.

\begin{lemma}\label{lem21}
Along a homogeneous solution of \eqref{formula1} we have
\begin{equation}\label{formula3}
 S'=\mathcal D,\qquad \mathcal D=2|P|^2+|\delta_gH|_\wedge^2
 \ge \frac{2}{n}(S-h)^2 .
\end{equation}
\end{lemma}
\begin{proof}
Set $\alpha(X)=\ip{\delta_gH}{\iota_X H}_\wedge$ and take the positive trace of the covariant derivative for the divergence. In a normal frame, by $dH=0$,
\begin{equation*}
 H^{iab}\nabla_iH_{jab}=\tfrac13 H^{iab}\nabla_jH_{iab}=\partial_jh.
\end{equation*}
Differentiating the contractions, we obtain
\begin{equation*}
 \nabla^i(H^2)_{ij}=-2\alpha_j+\partial_j h,\qquad
 \ip{d\delta_gH}H_\wedge=|\delta_gH|_\wedge^2+\operatorname{div}\alpha .
\end{equation*}
By homogeneity and the contracted Bianchi identity, $\operatorname{div}P=\alpha/2$. Since $\tr_g P=S-h$ is constant in space, the scalar variation and the variation of $h$ are
\begin{align*}
 (\scal_g)'&=2\ip{P}{\Ric_g}-2\operatorname{div}\operatorname{div}P,\\
 h'&=\ip P{H^2}-2\ip{d\delta_gH}H_\wedge .
\end{align*}
Subtracting half the second equality from the first, the divergence terms cancel. Taking the trace of $P$ proves the inequality.
\end{proof}

\subsection*{The isotropy component and the adjoint of the differential}
We now fix a presentation $G/K$. In the absence of a prescribed group we take the identity component of the group of isometries preserving the pair. Its isotropy is compact. When we vary the invariant pair for a prescribed action, we first pass to the effective image of the identity component. We may then take its closure in $\operatorname{Diff}(M)$ with the smooth compact-open topology. The closure is the same for all these pairs and is contained in the isometry group of each pair. In particular, it has compact isotropy. This observation will be used for the finiteness assertion in Theorem~\ref{thm12}\textup{(iii)}. Denote by $B_\g$ the Killing form of $\g$. Since the isotropy representation is faithful and $\Ad(K)$ is compact, $B_\g$ is negative definite on $\k$. Take $\m=\k^{\perp_{B_\g}}$. In a $K$-equivariant orthonormal frame at $o=eK$, write
\begin{align*}
 [X,Y]&=\kappa(X,Y)+c(X,Y)\in\k\oplus\m,\qquad [Z,X]=\rho(Z)X,\\
 C_XY&=c(X,Y),\qquad \ip{AX}Y=B_\g(X,Y),\qquad \eta=H_o ,
\end{align*}
where $X,Y\in\m$ and $Z\in\k$. We use $\rho$ both for the isotropy representation and for its differential. By invariance of $B_\g$,
\begin{equation}\label{formula4}
 B_\g(\kappa(X,Y),Z)=-\ip{AX}{\rho(Z)Y}.
\end{equation}
Here $B_\g|_{\k}=B_{\k}+\tr(\rho(\cdot)\rho(\cdot))$ is independent of the metric. Thus $A$ determines $\kappa$. On the other hand, by the Jacobi identity,
\begin{equation*}
 \sum_{\rm cyc}c(c(X,Y),W)=-\sum_{\rm cyc}\rho(\kappa(X,Y))W .
\end{equation*}
In particular, $c$ need not be a Lie bracket. On $(\Lambda^\bullet\m^*)^K$ the usual alternating formula using $c$ defines a differential $d_c$. Indeed, extension by zero on $\k$ identifies this complex with a subcomplex of the Chevalley--Eilenberg complex of $\g$. If $K$ is disconnected, we take invariants under all its components.

Let $U\in\m$ be determined by $\ip UX=\tr\ad_X=\tr C_X$, and put $V=C_U$. The vector $U$ is fixed by $K$. Hence $\kappa(U,\cdot)=0$ by \eqref{formula4}, and $0\oplus V=\ad_U$ on $\g$. Write $d_c^\dagger$ for the adjoint of $d_c$ on the invariant complex with the exterior inner products. For invariant forms $\alpha,\gamma$ of consecutive degrees define the invariant field $Y$ by $\ip YX=\ip\alpha{\iota_X\gamma}_\wedge$. By the product rule and the Koszul formula,
\begin{equation*}
 \ip{d_c\alpha}\gamma_\wedge-\ip\alpha{\delta_g\gamma}_\wedge
 =\operatorname{div}Y=-\tr C_Y=-\ip\alpha{\iota_U\gamma}_\wedge .
\end{equation*}
It follows that $\delta_g=d_c^\dagger+\iota_U$. We shall use $\beta_\eta=d_c^\dagger\eta$ and $\zeta=\beta_\eta+\iota_U\eta$.

Identify covectors with vectors by the fixed Euclidean inner product. Write $\Sym T=(T+T^t)/2$ and $\skw T=(T-T^t)/2$. Use the full contraction norm for brackets and the Hilbert--Schmidt norm for endomorphisms. Thus $|\eta|^2=6h$ when all three indices are contracted. For an orthonormal basis $\{e_i\}$ of $\m$, define
\begin{equation*}
 M_c=-\tfrac12\sum_i C_{e_i}^t C_{e_i}
       +\tfrac14\sum_{i,j} c(e_i,e_j)c(e_i,e_j)^t,\qquad
 P_0=M_c-\tfrac12 A-\tfrac14(\eta^2)^\sharp .
\end{equation*}
By the homogeneous Ricci formula (see~\cite[Section~2.3, (15)]{La2013}),
$R=P_o^\sharp=P_0-\Sym V$. In particular
$S=-|c|^2/4-\tr A/2-|U|^2-h/2$. In computing $A$, the trace on the full Lie algebra is essential.

\subsection*{The double and the projected tensor}
We now describe the tensor on $\m\oplus\m^*$ which occurs in the bracket equation. To see where the Jacobi identity is available, we first work on $\g\oplus\g^*$. Denote by $\widehat\eta$ the extension to $\g$ and by $\mu$ the full Lie bracket. On $\g\oplus\g^*$ put
\begin{equation*}
 \nu(X+\xi,Y+\zeta)=\mu(X,Y)-\zeta\ad_X+\xi\ad_Y+\widehat\eta(X,Y,\cdot).
\end{equation*}
The natural pairing is invariant. The covector component of the Jacobi identity on three vectors is precisely the closedness of $\widehat\eta$. The remaining identities follow from the coadjoint representation. Thus $\nu$ is a quadratic Lie bracket. On $G$ it is the restriction of the twisted Dorfman bracket to left-invariant sections. For projectable vector fields and basic one-forms the formula
$[X,Y]+\mathcal L_X\zeta-\iota_Yd\xi+\iota_Y\iota_X\widehat\eta$ projects to the Dorfman bracket on $M$. The constant left-invariant sections need not be projectable. What we use at $o$ is the algebraic projection of $\nu$ obtained by restricting the inputs to $\m\oplus\operatorname{ann}(\k)$, projecting the vector output to $\m$ and restricting the covector output to $\m$. This gives the tensor
\begin{equation*}
 b(X+\xi,Y+\zeta)=c(X,Y)-\zeta C_X+\xi C_Y+\eta(X,Y,\cdot)
 \quad\text{on } E=\m\oplus\m^* .
\end{equation*}
In the proof we use the Jacobi identity on the full double or on a Lie algebra quotient of it. A tensor identity for $b$ alone will be proved by contraction.

Let $\pi(F)\mu=F\mu-\mu(F\cdot,\cdot)-\mu(\cdot,F\cdot)$, and use $\Theta$ for the same action on the double. For a two-form $\omega$ write $\ip{K_\omega X}Y=\omega(X,Y)$. The map $n_\omega(X+\xi)=X+\xi+\iota_X\omega$ acts on a twisted bracket by replacing the three-form by $\eta-d_c\omega$. Indeed the change in its value on $X,Y,W$ is
\begin{equation*}
 \omega(c(X,Y),W)+\omega(Y,c(X,W))-\omega(X,c(Y,W))
       =-d_c\omega(X,Y,W).
\end{equation*} The following change of frame combines the ordinary homogeneous bracket flow~\cite[Theorem~3.3]{La2013} and the Dorfman bracket flow on Lie groups~\cite[Theorem~5.5]{FuLaSt2024}.

\begin{proposition}\label{prop22}
There is an equivariant orthonormal frame in which \eqref{formula1} is equivalent to
\begin{equation}\label{formula5}
 \mu'=-\pi(0\oplus P_0)\mu,\qquad
 \eta'=-\theta(P_0)\eta-d_c\beta_\eta,\qquad A'=P_0 A+A P_0 .
\end{equation}
The isotropy bracket and $\rho$ remain fixed. The invariant solution and the bracket solution have the same maximal interval.
\end{proposition}
\begin{proof}
Let $e$ map the reference space to the geometric tangent space. Starting with the identity, take $e'=eR$, where $R$ is written in the moving frame. Then $e^*g$ is constant. Differentiating $(\Id_\k\oplus e)^{-1}\cdot\mu(0)$ and $e^*H$ gives the first two equations with $R,\zeta$ in place of $P_0,\beta_\eta$. Equivalently the full double evolves by $-\Theta(\mathcal L)\nu$ with diagonal blocks $0\oplus R,-(0\oplus R)^t$ and lower left block $-K_{\widehat\zeta}$, using any fixed metric on $\k$.

Now choose $e'=e(P_0-V)$. Its symmetric speed is still $R$. The term $0\oplus V$ is an inner derivation, and $\theta(V)\eta=d_c\iota_U\eta$ by the Cartan formula. This cancels the additional term in $\zeta$. Differentiating the trace form gives the last equation in \eqref{formula5}. 
Conversely, given a solution of \eqref{formula5}, solve the linear equation $e'=e(P_0-V)$ with $e(0)=\Id$. By uniqueness $e$ commutes with the entire isotropy action. Since $0\oplus V$ is a derivation, the first equation is also the transport equation with $P_0-V$ in place of $P_0$. Hence $\mu=(\Id_\k\oplus e)^{-1}\cdot\mu(0)$. On the original quotient define the invariant pair by $e^*g=\ip{\cdot}{\cdot}$ and $e^*H=\eta$. Then
\begin{equation*}
 e^*g'=-2P_0+V+V^t,\qquad
 e^*H'=-d_c\beta_\eta-\theta(V)\eta=-d_c\zeta ,
\end{equation*}
where in the first equality we identify a symmetric form with its operator. These are \eqref{formula1}. Integrating $b_{\rm geo}'=-(e^{-1})^*\zeta$ also recovers the two-form in a fixed splitting.

If the bracket solution extends across a finite endpoint, the linear equations for $e$ and $e^{-1}$ extend there. Conversely, on a compact time interval on which the geometric pair is smooth, orthonormality bounds both $e$ and $e^{-1}$ in the original coordinates. The frame equation can therefore be continued to the endpoint. This proves equality of the maximal intervals and keeps the original quotient, including its discrete data.
\end{proof}

\subsection*{The relative moment map}
Let $J$ interchange the two summands of $E$ after the Euclidean identification. Put $\mathfrak{so}(J)=\{Z:Z^tJ+JZ=0\}$ and take the positive direct sum inner product for transposes. We shall need the following identity even when $A$ has both signs.

\begin{proposition}\label{prop23}
Set $\mathcal B=\diag(A,0)$ and
\begin{equation*}
 \mathcal R=\begin{pmatrix}P_0&K_{\beta_\eta}/2\\-K_{\beta_\eta}/2&-P_0^t\end{pmatrix},
 \qquad L=\begin{pmatrix}P_0&0\\-K_{\beta_\eta}&-P_0^t\end{pmatrix}.
\end{equation*}
Then $\Sym L=\mathcal R$, $b'=-\Theta(L)b$ and
\begin{equation}\label{formula6}
 6\ip{\mathcal R}Z=\ip{\Theta(Z)b}b-6\ip{\mathcal B}Z,\qquad Z\in\mathfrak{so}(J).
\end{equation}
Moreover, if $r=|b|^2/12+\tr A/2$, then $r=-S-|U|^2$ and $r'=-|\mathcal R|^2$.
\end{proposition}
\begin{proof}
For $Z=\diag(T,-T^t)$ the three occurrences of $c$ in $b$ contribute $12\ip{M_c}T$. Indeed, the output contraction in $\ip{\pi(T)c}c$ is $\sum_{i,j}\ip{Tc(e_i,e_j)}{c(e_i,e_j)}$ and the two input contractions sum to $-2\sum_i\ip{C_{e_i}^t C_{e_i}}T$. The covector-valued term contributes $-3\ip{(\eta^2)^\sharp}T$. For $Z$ with only the lower left block $K_\omega$, we get $-6\ip{d_c\omega}\eta_\wedge=-3\ip{K_\omega}{K_{\beta_\eta}}$. Here one may first average $\omega$ over $K$. Since $\omega\mapsto d_c\omega$ is equivariant and $\eta$ is invariant, averaging leaves this contraction unchanged. The upper right block follows by $\Theta(Z^t)=\Theta(Z)^t$. This proves \eqref{formula6}. The equation for $b$ follows from \eqref{formula5}. Since $|b|^2=3|c|^2+6h$, the scalar formula gives $r=-S-|U|^2$. By \eqref{formula5} and \eqref{formula6},
\begin{equation*}
 r'=-\tfrac16\ip{\Theta(L)b}b+\tr(P_0 A)=-\ip{\mathcal R}L=-|\mathcal R|^2 .
\end{equation*}
\end{proof}

One can write \eqref{formula6} as a moment map identity. Choose $C_\pm$ vanishing on $\m^*$ with $C_+^tC_+-C_-^tC_-=6\mathcal B$ and put $C_\pm'=C_\pm L$. The constraint is preserved by \eqref{formula5}. For $v=(b,C_+,C_-)$ let $\Pi(Z)v=(\Theta(Z)b,-C_+Z,-C_-Z)$. With the signs $+,+,-$ on the three summands, we have $6\ip{\mathcal R}Z=[\Pi(Z)v,v]$ and $[v,v]=12r$. If $A$ is positive semidefinite we may take $C_-=0$ as in the augmentation in~\cite{FuLaSt2026}. In general a bound on $r$ does not bound $v$ in the Euclidean norm. We return to this point in Section~\ref{sec11}.

\section{The parameter space and the normalized flow}\label{secnormal}

We give a description of the space on which \eqref{formula5} is defined. There are two reasons for doing so. A change of the three-form by an exact invariant form has to be made with the differential of the current bracket. Also, two solutions with the same bracket may have different injectivity radii.

\subsection*{The algebraic data}
Fix the compact group $K$, its Lie algebra with its adjoint action, and an orthogonal $K$-module $\m$ with faithful infinitesimal action $\rho$. Set
\begin{equation*}
 B_0(Z,W)=B_\k(Z,W)+\tr(\rho(Z)\rho(W)).
\end{equation*}
Take $K$-invariant tensors $c\in\Lambda^2\m^*\otimes\m$, $\eta\in\Lambda^3\m^*$ and $A=A^t\in\End(\m)$. Define $\kappa$ by \eqref{formula4}, using $B_0$ on the left, and complete $\mu$ by the given brackets on $\k$ and on $\k\times\m$.

\begin{definition}\label{def31}
A \emph{relative Dorfman bracket} for these data is the pair $(b,A)$ of Section~\ref{sec2} satisfying
\begin{equation}\label{formula7}
 \Jac(\mu)=0,\quad B_\mu(\k,\m)=0,\quad
 B_\mu|_{\m\times\m}=\ip{A\,\cdot}{\cdot},\quad d_c\eta=0 .
\end{equation}
Here $B_\mu(X,Y)=\tr(\ad_\mu X\ad_\mu Y)$. We identify the pair with $(\mu,\eta)$ whenever the isotropy data are understood.
\end{definition}

These are polynomial conditions. In the Jacobi identity it suffices to check three arguments in $\m$, since $c$ and $\kappa$ are equivariant. In particular both components of this identity have to be checked. All the operations in \eqref{formula5} extend polynomially to the ambient vector space. For the codifferential one can use the transpose of the alternating formula, followed by orthogonal projection onto the fixed invariant subspace.

The equations \eqref{formula7} describe local data. Given an integration of $\g$, one has to specify a closed stabilizer with the prescribed action in order to obtain a global presentation. For example all flat tori of a given dimension, with their translation groups and $H=0$, have $(b,A)=(0,0)$. On the other hand, on a round sphere of dimension $n\ge2$ and curvature one in its symmetric presentation, $b=0$ for $H=0$ and $A=-2(n-1)\Id$. The Euclidean space with isotropy $\mathrm{SO}(n)$ has the same projected tensor and the same isotropy action as the sphere, but $A=0$.

For $F\in\GL(\m)^K$ denote the action on covariant tensors by $F\cdot\gamma=(F^{-1})^*\gamma$. The changes of frame and of splitting act by
\begin{equation}\label{formula8}
 (\mu,\eta)\longmapsto
 \left((\Id_\k\oplus F)\cdot\mu,\ F\cdot\eta-d_{F\cdot c}\omega\right),
 \qquad \omega\in(\Lambda^2\m^*)^K .
\end{equation}
Indeed, the new Killing operator is $F^{-t}AF^{-1}$, and $d_{F\cdot c}(F\cdot\gamma)=F\cdot d_c\gamma$. Consequently the product of two changes is $(F_2F_1,\omega_2+F_2\cdot\omega_1)$, in order of application. The orbit consists exactly of the data obtained by writing the invariant metrics and the forms in the invariant affine class in equivariant orthonormal frames. To see the converse, use the positive square root of the metric operator for $F$ and take $\omega=-F\cdot b_{\rm geo}$. For a given pair two such frames differ by $\OO(\m)^K$. The map to the orthogonal orbit space can still identify distinct marked pairs, as happens for tori.

\subsection*{Normalization}
Let $\lambda$ be a real number. Put $a(t)=1-2\lambda t>0$, $ds=dt/a(t)$ and $s(0)=0$. The pair $(g,H)/a$ satisfies, with a dot denoting differentiation in $s$ and the bars omitted,
\begin{equation}\label{formula9}
 \dot g=2\lambda g-2P,\qquad \dot H=2\lambda H-d\delta_g H .
\end{equation}
We may replace $1$ in $a(t)$ by any positive constant. A time translation will be understood when a singularity is placed at zero.

\begin{proposition}\label{prop32}
In the frame of Proposition~\ref{prop22}, multiplied by $\sqrt a$, the equations are
\begin{align}
 \dot\mu&=-\pi(0\oplus(P_0-\lambda\Id))\mu,\qquad
 \dot\eta=-\theta(P_0)\eta-d_c\beta_\eta-\lambda\eta,\label{formula10}\\
 \dot b&=-\Theta(L)b-\lambda b,\qquad
 \dot A=P_0A+AP_0-2\lambda A. \label{formula11}
\end{align}
In particular,
\begin{equation}\label{formula12}
 \dot S=\mathcal D-2\lambda S,\qquad
 \dot r=-|\rhom|^2-2\lambda r .
\end{equation}
The algebraic set \eqref{formula7} is invariant, including at points for which no quotient has been specified.
\end{proposition}

\begin{proof}
The changes of $c,\kappa,\eta$ are multiplication by $\sqrt a,a,\sqrt a$, respectively. In the last case the three input vectors give $a^{3/2}$ and the form contributes $a^{-1}$. Both $P_0$ and $K_{\beta_\eta}$ have weight two in $\sqrt a$. This gives \eqref{formula10} and \eqref{formula11} from \eqref{formula5}. The scalars $r,S$ are multiplied by $a$, giving \eqref{formula12}. For the last assertion first take $\lambda=0$. With $P_0,\beta_\eta$ evaluated along a solution, solve $F'=-P_0 F$ and $\omega'=-\theta(P_0)\omega+\beta_\eta$, starting at $\Id,0$. Differentiating \eqref{formula8} gives the same linear inhomogeneous transport equations for the bracket and the form (the bracket equation is solved first). This proves preservation without using a manifold. The dilations just computed also preserve \eqref{formula7}.
\end{proof}

\subsection*{Solitons and changes of orthonormal frame}
We use the convention
\begin{equation}\label{formula13}
 P=\lambda g+\tfrac12\mathcal L_Xg,\qquad
 d\delta_gH=2\lambda H+\mathcal L_XH .
\end{equation}
A solution is called shrinking, steady or expanding according as $\lambda>0$, $\lambda=0$ or $\lambda<0$. For a gradient soliton we take $X=-\nabla f$.

\begin{theorem}\label{thm33}
The vector field in \eqref{formula10} is tangent to the $\OO(\m)^K$-orbit at $(\mu,\eta)$ if and only if there is a $K$-equivariant derivation $0\oplus D$ of $\g$ such that
\begin{equation}\label{formula14}
 P_o^\sharp=\lambda\Id+\Sym D,\qquad
 d_c\zeta=2\lambda\eta-\theta(D)\eta .
\end{equation}
If the derivation integrates on the given group fixing the stabilizer pointwise, it gives a solution of \eqref{formula13}. Conversely every homogeneous solution of \eqref{formula13} has this description for $G=\Isom(M,g,H)^0$.
\end{theorem}

\begin{proof}
Write the orbit velocity as $(\pi(0\oplus W)\mu,\theta(W)\eta)$, where $W^t=-W$ and $W$ commutes with $K$. By the first equation, $0\oplus D_0$ is a derivation for $D_0=P_0-\lambda\Id+W$. Since $\theta(\Id)\eta=-3\eta$, the second equation becomes
\begin{equation*}
 d_c\beta_\eta=2\lambda\eta-\theta(D_0)\eta .
\end{equation*}
Subtracting $\ad U$ gives \eqref{formula14} with $D=D_0-V$. Conversely take $W=D+V-P_0+\lambda\Id$. The orbit through the initial point is then followed by the one-parameter subgroup generated by $W$, by equivariance and uniqueness. The infinitesimal generator of the induced automorphisms on $G/K$ has Lie derivatives $2\Sym D$ and $-\theta(D)\eta$ at the origin. Equivariance gives the equations everywhere.

For the last assertion put $I=\Isom(M,g,H)^0$, $G=I$ and $K=I_o$. Let $X$ be the vector field in \eqref{formula13}. If $Y$ is a Killing field preserving $H$, taking the Lie derivative with respect to $Y$ in \eqref{formula13}, we obtain $\mathcal L_{[Y,X]}g=0$ and $\mathcal L_{[Y,X]}H=0$. Subtracting from $X$ such a Killing field with value $X_o$ at $o$, and then averaging over $K$, we obtain a solution $X_0$ of the same equations vanishing at $o$ and invariant under all of $K$.

Since $|\mathcal L_{X_0}g|$ is constant, along any integral curve of $X_0$ we have
\begin{equation*}
 \left|\frac{d}{dt}|X_0|^2\right|
 =|(\mathcal L_{X_0}g)(X_0,X_0)|\le C|X_0|^2 .
\end{equation*}
The length on each bounded time interval is bounded. By completeness of $g$, $X_0$ is complete. The same argument applies to $X$. By the bracket relation proved above, pushing forward a Killing field preserving $H$ by the flow of $X_0$ amounts to solving a linear system on this finite dimensional Lie algebra. Hence it normalizes the connected group $I$. Conjugation induces a one-parameter group of automorphisms fixing $K$ pointwise. Its infinitesimal generator $D$ preserves $\m$ by invariance of $B_\g$. Applying the conjugation to the orbit curve $\exp(sY)o$, $Y\in\m$, and differentiating at $s=0$, we see that the differential at $o$ of the flow of $X_0$ is $e^{tD}|_{\m}$. Differentiating the pullbacks of $g$ and $H$ at $o$, we obtain \eqref{formula14}.
\end{proof}

The skew term in this theorem depends on the choice of frame. Algebraicity in the indicated presentation asks for a symmetric $D$ in \eqref{formula14} with the required global action. The condition $W=0$ in our frame would impose symmetry on $D+V$.

\subsection*{Limits of brackets}
We record two distinctions concerning convergence. If a sequence of globally realized brackets $(\mu_j,\eta_j)$ converges in \eqref{formula7}, pull back the pairs by $x\mapsto\exp_{G_j}(x)K_j$. In moving frames the coframe of this map is
\begin{equation}\label{formula15}
 \sigma_j(x)=\pr_\m\int_0^1\exp(-u\ad_{\mu_j}x)\,du\big|_\m .
\end{equation}
This follows by differentiating the group exponential and translating to the identity. Hence the pullbacks $\sigma_j^*\ip{\cdot}{\cdot}$ and $\sigma_j^*\eta_j$ converge smoothly on a fixed small ball. The same charts at a reference time work on compact subintervals of existence of the limiting bracket solution. Indeed the frame and the geometric tensors in this fixed frame depend smoothly on the initial bracket by the linear reconstruction in Proposition~\ref{prop22}. These maps need only be local diffeomorphisms. In Section~\ref{sectan} we shall obtain embeddings.

If a forward orbit of \eqref{formula11} is bounded, it exists for all positive time and its limit set is a nonempty compact connected invariant set. This also holds in the quotient by $\OO(\m)^K$. In fact the set is the intersection of the nested compact closures of the tails. Translating by a sequence of times tending to infinity and using the differential equation on bounded sets gives a complete orbit through each limit point. Moreover, for each $\epsilon>0$ and $T>0$ any two limit points can be joined in the limit set by finitely many orbit segments of lengths at least $T$, allowing jumps of size less than $\epsilon$. To see this, take successive visits near the two points far out on the original orbit, divide the intervening interval into intervals of lengths in $[T,2T]$, and replace their endpoints by nearby limit points. The assertion follows by uniform continuity on this time interval. For $\lambda=0$, \eqref{formula12} shows that every such limit point satisfies $\rhom=0$ and is stationary for \eqref{formula11}. For $\lambda>0$ the last argument does not apply. Section~\ref{secflag} gives periodic orbits even after passing to isometry classes.

\subsection*{Linearization and the choice of variables}
For later use we describe the linearization in two sets of coordinates. At a relative bracket let $(u,\xi,D_1)$ be a variation of $(c,\eta,A)$. Write $U_i=C_{e_i}$ and $V_i=u(e_i,\cdot)$. Differentiate the formulas of Section~\ref{sec2} to obtain
\begin{align*}
 \dot M&=-\tfrac12\sum_i(V_i^tU_i+U_i^t V_i)
               +\tfrac14\sum_i(V_iU_i^t+U_iV_i^t),\\
 P_1&=\dot M-D_1/2-\tfrac14\frac{d}{dv}\bigg|_{v=0}((\eta+v\xi)^2)^\sharp,\qquad
 \beta_1=d_u^\dagger\eta+d_c^\dagger\xi .
\end{align*}
Here $d_u$ denotes the alternating formula with $u$ in place of $c$. The derivative in the second line has $ij$ entry $\sum_{p,q}(\xi_{ipq}\eta_{jpq}+\eta_{ipq}\xi_{jpq})$. Let $b_1$ be the tensor formed with $u,\xi$ and let $L_1$ be obtained from $L$ by using $P_1,\beta_1$. The differential of the right side of \eqref{formula11} is
\begin{equation}\label{formula16}
 \begin{aligned}
 &-\Theta(L)b_1-\Theta(L_1)b-\lambda b_1,\\
 &P_0D_1+D_1P_0+P_1A+AP_1-2\lambda D_1 .
 \end{aligned}
\end{equation}
For perturbations on a fixed presentation in a fixed invariant affine class, one restricts to velocities of \eqref{formula8}. Explicitly these are
\begin{equation*}
 u=\pi(T)c,\qquad
 \xi=\theta(T)\eta-d_c\omega,\qquad D_1=-T^tA-AT ,
\end{equation*}
with $T$ and $\omega$ invariant. The formula for $u$ uses the ordinary action on tensors with two inputs and one output. Skew $T$ with $\omega=0$ give changes of orthonormal frame.

There is a reason to retain also the equation in the geometric variables. A symmetric change of frame may stabilize the bracket. In that case its derivative is invisible in \eqref{formula16}. In the fixed marking, for a metric variation $v$ put $T=g^{-1}v$. If $\delta_p$ denotes the invariant adjoint from degree $p$ to degree $p-1$ on a compact quotient, differentiation of the two exterior inner products gives
\begin{equation*}
 (D_g\delta_p)[v]=\delta_p\theta_p(T)-\theta_{p-1}(T)\delta_p .
\end{equation*}
Indeed the variation of the inner product of fixed $p$-forms is obtained by applying $\theta_p(T)$ to the first entry. Thus the derivative of the second component of \eqref{formula9} in the direction $(v,\xi)$ is
\begin{equation*}
 (2\lambda-d\delta_g)\xi
 -d\big(\delta_g\theta_3(T)H-\theta_2(T)\delta_g H\big).
\end{equation*}
At $H=0$ the two equations decouple to first order. We use this observation in Section~\ref{secancient}, and compare the two blocks on flag manifolds in Section~\ref{secancflag}.

\section{Curvature estimates and rotations}\label{sec3}

In this section, we bound the curvature and the covariant derivatives of the torsion in terms of the generalized scalar curvature at a single time. We then show how to take local limits when the brackets in the given presentations are unbounded.

\begin{proposition}\label{prop41}
Let $(g(t),H(t))$ be a homogeneous solution of \eqref{formula1}. For $a<t$ in its interval of definition, set $L=((t-a)^{-1}+S_+(t))^{-1}$, where $S_+=\max\{S,0\}$. Then
\begin{align*}
 S(t)&\ge -\frac{n}{2(t-a)},\qquad Q(t)\le C_nL^{-1},\\
 |\nabla^m\Rm|(t)+|\nabla^{m+1}H|(t)&\le C_{n,m} L^{-1-m/2},\qquad m\ge 0 .
\end{align*}
\end{proposition}

\begin{proof}
By $\tr_g P=S-h$ and \eqref{formula3}, we have
\begin{equation*}
 S'=\mathcal D\ge \frac2n(S-h)^2,\qquad
 h\le S_++\sqrt n\,|P|,\qquad |\Ric|\le |P|+\tfrac32 h.
\end{equation*}
If $S(t)<0$, then $S'\ge 2S^2/n$ on $[a,t]$. Integrating this inequality, we obtain the lower bound for $S(t)$.

By the gap theorem of B\"ohm, Lafuente and Simon \cite[Theorem~4]{BoLaSi2019}, we have $|\Rm|\le C_n|\Ric|$. To estimate $\nabla H$, we recall that $U^\flat$ is closed and $\delta U^\flat=|U|^2$ is constant. In fact, the trace character vanishes on all commutators and the divergence of an invariant vector field $Y$ is $-g(U,Y)$. Applying the Bochner formula to $U^\flat$, we obtain
\begin{equation*}
 |U|^4/n\le |\nabla U|^2=-\Ric(U,U),\qquad |U|^2\le n|\Ric|.
\end{equation*}
Since $h$ is constant in space and $H$ is closed, the Weitzenb\"ock formula and the formula for the codifferential on invariant forms imply
\begin{align*}
 |\nabla H|^2
 &\le \langle d\delta H,H\rangle_\wedge+C_n|\Rm|h\\
 &=|\delta H|_\wedge^2-\langle\delta H,\iota_UH\rangle_\wedge+C_n|\Rm|h .
\end{align*}
All norms on alternating slots in this calculation are exterior norms. Consequently $Q^2\le C_n(\mathcal D+S_+^2)$. Since $L\le t-a$, we have
\begin{equation*}
 \int_{t-L/2}^t Q^2\,ds
 \le C_n\left(S(t)+\frac{n}{t-a}+LS_+(t)^2\right)\le \frac{C_n'}L .
\end{equation*}

To pass from the integral estimate to the estimate at $t$, put $q^2=|\Rm|^2+|\nabla H|^2+h^2$. Up to constants depending only on the dimension, $q$ agrees with $Q$. With $\Delta=\tr_g\nabla^2$ and $*$ denoting contractions with the metric, the local evolution equations take the form
\begin{align*}
 (\partial_t-\Delta)\Rm
 &=\Rm*\Rm+\Rm*H*H+H*\nabla^2H+\nabla H*\nabla H,\\
 (\partial_t-\Delta)H&=\Rm*H,\\
 (\partial_t-\Delta)\nabla H
 &=\Rm*\nabla H+\nabla\Rm*H+H*H*\nabla H .
\end{align*}
See \cite[Corollary~3.2, Proposition~4.3 and Corollaries~4.2 and 4.4]{Li2012}. Only the local tensor identities are used here. By homogeneity, the Laplacian of each squared norm vanishes. Absorbing the terms containing $H*\nabla^2H$ and $\nabla\Rm*H$ by the negative gradient terms, we obtain
\begin{equation*}
 (q^2)'\le-|\nabla\Rm|^2-|\nabla^2H|^2+C_nq^3 .
\end{equation*}
In particular, $q'\le C_n q^2$ wherever $q>0$. If $q(t)>0$, integrating backwards and then using the integral estimate, we have
\begin{equation*}
 q(s)\ge\frac{q(t)}{1+C_n(t-s)q(t)},\qquad
 \frac{(L/2)q(t)^2}{1+C_n(L/2)q(t)}\le\frac{C_n'}L
\end{equation*}
for $t-L/2\le s\le t$. This proves the estimate for $Q(t)$.

Applying the same estimate on $[a,s]$ for $s\in[t-L/2,t]$, we get $Q(s)\le C_n/L$. Rescale by $L^{-1}$ and translate time so that the last interval becomes $[-1/2,0]$. Put $Y_i=|\nabla^i\Rm|^2+|\nabla^{i+1}H|^2$. If $Y_j$ is bounded for $j<i$, commuting the covariant derivatives in the above equations gives
\begin{equation*}
 Y_i'\le-Y_{i+1}+C_{n,i}(1+Y_i).
\end{equation*}
Indeed, the two highest order products contain $H*\nabla^{i+2}H$ and $H*\nabla^{i+1}\Rm$, respectively. After absorbing them, each remaining term in the differentiated tensor equations has at most one factor of order higher than those controlled at the preceding steps. Integrating the inequality for $Y_{i-1}$ over the left half of the remaining interval, we find a time there at which $Y_i$ is bounded. Integrating the inequality for $Y_i$ from this time, we get a bound on the right half. The estimate for $(q^2)'$ starts the induction. Scaling back proves the assertion.
\end{proof}

\subsection*{Flat limits of large brackets}
The preceding estimates do not control the brackets. For example, in a flat Lie group an element may act by a nonzero skew-symmetric derivation. Under blow-down this part of the bracket may tend to infinity even when the solution is stationary. We give a local construction which retains the action of all components of the isotropy group.

Consider a Lie algebra $\g$ with a subalgebra $\k$ such that $\Ad(\k)$, by which we mean the group generated by $\exp(\ad\k)$, has compact closure. We work on the local quotient, with an invariant metric and a closed invariant three-form. The analytic subgroup corresponding to $\k$ need not be closed. We divide out the largest ideal contained in $\k$. The isotropy representation $\rho$ is then faithful. Indeed its kernel is an ideal since $[\k,\m]\subset\m$ for an invariant complement $\m$. In this local calculation write $V$ for the isotropy space and $E$ for the Killing orthogonal complement. We use the inner product $-\tr(\rho(Z)\rho(Z'))$ on $V$ and the quotient metric on $E$. Write
\begin{equation*}
 w=(\mu_V,\rho,\kappa,c),\qquad [E,E]_w\subset V\oplus E,\qquad
 b(w)=(|\kappa|^2+|c|^4)^{1/4}.
\end{equation*}
Here $\mu_V$ denotes the bracket on $V$. The tensors $\rho$ and $\mu_V$ are bounded, since $\rho$ is an isometry onto its image and $\rho([Z,Z'])=[\rho(Z),\rho(Z')]$. The Killing form on $V$ is $B_V-\langle\cdot,\cdot\rangle$ and remains negative definite in a limit.

We allow a compact group $J_j\subset\OO(V)\times\OO(E)$ of automorphisms at each term of a sequence. It contains $\Ad(\k_j)$ and preserves the tensors under consideration. Initially we can take the full isotropy action. Passing to a subsequence, we may fix $\dim V\le n(n-1)/2$ and assume $J_j$ converges to a compact subgroup $J$ in the Hausdorff topology. By orthogonal changes of basis tending to the identity we may arrange that $J_j\subset J$. To see this, consider the $J_j$-orbit of the identity coset in $(\OO(V)\times\OO(E))/J$ with an invariant metric. This orbit lies in an arbitrarily small ball. The integral of the squared distance to the points of the orbit has a unique minimum near the identity coset, by strict convexity in a small normal ball and comparison with its value at the identity coset outside this ball. The minimum is fixed by $J_j$. A local section gives the required changes of basis.

For each fixed tensor space the $J_j$-fixed subspace now equals the $J$-fixed subspace for all large $j$. In fact the Haar probability measures converge weakly to Haar measure on $J$, since any limit is invariant under every limit of elements of $J_j$. Hence the averaging projections converge and eventually have the same rank. We apply this observation to finitely many tensor spaces, including the space of full brackets.

Suppose that $|\Rm_j|\le C$ and $b(w_j)\to\infty$. Set $r_j=1/b(w_j)$. For the moment let $w_j$ denote the rescaled bracket $(\mu_{V,j},\rho_j,r_j^2\kappa_j,r_j c_j)$ in an orthonormal frame for $r_j^{-2}g_j$. After passing to a subsequence, $w_j\to w_*$, where $b(w_*)=1$ and the local metric is flat.

\begin{lemma}\label{lem42}
For the flat bracket $w_*$, we have $\kappa_*=0$ and an orthogonal decomposition $E=\fr a\oplus W$ into two abelian subalgebras, where $0\ne\fr a\subset E^V$. The brackets on $E$ are determined by $[X,Y]=A_XY$ for $X\in\fr a$, $Y\in W$, with $X\mapsto A_X$ an injective map into commuting skew-symmetric endomorphisms of $W$. The torus
\begin{equation*}
 \mathbb T=\overline{\exp(\ad_{w_*}\fr a)}
\end{equation*}
is normalized by $J$. Moreover, for all large $j$, $[V,\fr a]_{w_j}=0$ and $\ad_{w_j} V$ commutes with $\mathbb T$.
\end{lemma}

\begin{proof}
Denote the Nomizu operators by $A_X$ for $X\in E$ and put $A_Z=\rho_*(Z)$ for $Z\in V$. By the torsion and curvature formulas, $Y\mapsto(A_Y,Y_E)$ embeds the Lie algebra in $\mathfrak{so}(E)\ltimes E$. The orbit of $0$ is open and complete with the Euclidean metric by homogeneity. Hence it is all of $E$.

Let $W$ be the space of pure translations in this algebra and $\fr r$ the image under $Y\mapsto A_Y$. The action on $E/W$ factors infinitesimally through the compact Lie algebra $\fr r$. Its semisimple part integrates to a compact normal subgroup. This subgroup has a fixed point and therefore acts trivially by transitivity. The remaining connected abelian group acts transitively. Every element has constant displacement and hence is a translation. Thus $A_Y$ vanishes on $W^\perp$. Taking traces on the translation ideal and on its quotient, we have
\begin{equation*}
 B_*(Y,Z)=\tr_W(A_YA_Z)+B_{\fr r}(A_Y,A_Z).
\end{equation*}
The right hand side is negative definite on the rotation algebra. The translation ideal is the kernel of $B_*$, so it lies in $E$. The map $A_Y\mapsto\pr_{W^\perp}Y_E$ kills commutators and has kernel $A_V$. By Killing orthogonality, $A_E$ lies in the center of $\fr r$. The bracket of two elements of $E$ is therefore a translation. Taking $\fr a=W^\perp$ proves the asserted description. If $\fr a=0$, then $b(w_*)=0$.

The spaces $W,\fr a$ are $J$-invariant. Hence $J$ normalizes $\mathbb T$. Its identity component acts trivially on $\mathbb T$ since the automorphism group of a torus is discrete. By injectivity it fixes $\fr a$ pointwise. Now $\exp(\ad_{w_j}V)\subset J^0$, which proves the last assertion.
\end{proof}

Choose $X\in\fr a$ such that $\exp(\R\ad_{w_*}X)$ is dense in $\mathbb T$. It suffices to avoid the kernels of the nontrivial characters at the Lie algebra level. Let $\Pi$ denote averaging over $\mathbb T$ on each tensor space. Since $J$ normalizes $\mathbb T$, $\Pi$ commutes with $J$.

\begin{lemma}\label{lem43}
After further orthogonal changes of basis on $E$ commuting with $J$ and tending to the identity, for each $m\ge0$ and all sufficiently large $j$ we have
\begin{equation}\label{formula17}
 |(1-\Pi)w_j|\le C_m |(1-\Pi)F_m(w_j)|
 \le C_m r_j^{m+2}|\nabla^m\Ric|_{g_j},
 \qquad F_m(w)=\nabla^m\Ric_w .
\end{equation}
The constants can depend on the limiting bracket.
\end{lemma}

\begin{proof}
Write $u=(\kappa,c)$. In $(\Lambda^2E^*\otimes(V\oplus E))^J$ take the normal space $N$ at $u_*$ to the orbit of the orthogonal centralizer $\OO(E)^J$. By a tubular neighborhood of this orbit and a local section of the orbit map, we may assume $u_j-u_*\in N$. This change preserves $\mu_{V,j},\rho_j$. Write $\pi(D)$ for the infinitesimal change of basis by $D$, extended by zero on $V$ when $D$ is defined on $E$. For $D\in\mathfrak{so}(E)^J$, we have $\Pi\pi(D)u_*=\pi(\Pi D)u_*$ with $\Pi D\in\mathfrak{so}(E)^J$. Hence $\Pi$ preserves $N$. By Lemma~\ref{lem42}, $v_j=(1-\Pi)w_j$ has only the two horizontal input components and belongs to $N$.

Let $\Psi$ consist of the Jacobi tensor and the mixed Killing block $B_w(V,E)$. We extend $F_m$ to tensors near $w_*$ by the Koszul formula for $A_Y$, contraction of
\begin{equation*}
 [A_Y,A_Z]-A_{c(Y,Z)}-\rho(\kappa(Y,Z)),\qquad Y,Z\in E,
\end{equation*}
and the recursion $F_{m+1}(Y,\cdot)=\theta(A_Y)F_m$, with the action on all covariant indices. These extensions are orthogonally equivariant. We claim that
\begin{equation}\label{formula18}
 \zeta\in N\cap\ker\Pi,\quad D\Psi_*\zeta=0,\quad DF_{m,*}\zeta=0
 \quad\Longrightarrow\quad \zeta=0 .
\end{equation}

By the linearized Jacobi identity, $\zeta$ is an adjoint two-cocycle. The Lie derivative $\mathcal L_X$ on cochains commutes with the differential and is invertible on $\ker\Pi$. Cartan's formula yields
\begin{equation*}
 \zeta=d\iota_X\mathcal L_X^{-1}\zeta=\pi(B)w_*,
 \qquad B=-\iota_X\mathcal L_X^{-1}\zeta .
\end{equation*}
Since $B$ kills $V$, differentiating the mixed Killing block along this change of basis gives $B_*(BE,V)=0$, whence $BE\subset E$. We may average $B$ over $J$ without changing $\zeta$ or leaving $\ker\Pi$. The skew-symmetric part of $B$ contributes a tangent vector to the orthogonal orbit on which $DF_{m,*}$ vanishes by flatness. Write $D=\Sym B$. It remains to prove that $\pi(D)w_*$ is also tangent to this orbit.

The change of basis $\exp(sD)$ gives the metric variation $p=2D$ on the fixed flat model. By flatness, the first variation of $\nabla^m\Ric$ is $\nabla^m(D\Ric\,p)$. In the Euclidean coordinates on the complementary subgroup the multiplication is
\begin{equation*}
 (z,v)(z',v')=(z+z',v+\exp(A_z)v'),\qquad z,z'\in\fr a,\quad v,v'\in W .
\end{equation*}
Thus $p(z)=\sum_{\lambda} e^{i\lambda(z)}p_\lambda$ is a finite sum, where each $\lambda$ vanishes on $W$ and $\lambda\ne0$ since $\Pi D=0$. The flat linearization gives
\begin{align*}
 2(D\Ric\,p)_\lambda={}&|\lambda|^2p_\lambda+
 (\tr p_\lambda)\lambda\otimes\lambda\\
 &-\lambda\otimes p_\lambda(\lambda^\sharp,\cdot)
 -p_\lambda(\lambda^\sharp,\cdot)\otimes\lambda .
\end{align*}
The $m$-th derivative multiplies each coefficient by $(i\lambda)^{\otimes m}$. The variation vanishes on the whole chart by left invariance. Restricting the displayed identity to $\ker\lambda$ gives $p_\lambda|_{\ker\lambda\times\ker\lambda}=0$. Thus $p_\lambda=i(\lambda\otimes a_\lambda+a_\lambda\otimes\lambda)$ for a unique covector $a_\lambda$. Since $\lambda$ is fixed by the rotations, $a_\lambda$ has the same weight as $p_\lambda$. Consequently $\sum_\lambda e^{i\lambda(z)}a_\lambda$ is a real left-invariant one-form. Its dual $Y$ satisfies $p=\mathcal L_Yg$. Averaging $Y$ over $J$ preserves this equality. We now have $[Y,V]=0$ and $D=-\Sym(\ad Y|_E)$. The inner derivation $\ad Y$ acts trivially on $w_*$, so $\pi(D)w_*$ is tangent to the orbit. This proves \eqref{formula18}.

Put $\mathcal F_m=(\Psi,F_m)$. Integrate the differential of $\mathcal F_m$ along the segment from $\Pi w_j$ to $w_j$. Since $\Pi w_j$ is fixed and $D\mathcal F_{m,*}$ commutes with $\Pi$, we have
\begin{equation*}
 (1-\Pi)\mathcal F_m(w_j)=D\mathcal F_{m,*}v_j+o(1)|v_j|.
\end{equation*}
The error is relative to $|v_j|$, even if this quantity is much smaller than $|w_j-w_*|$. By \eqref{formula18} and $\Psi(w_j)=0$, we obtain \eqref{formula17}.
\end{proof}

The torus in Lemma~\ref{lem42} preserves the limit bracket. To average on each member of our sequence, we need a torus preserving the bracket of that member. We also have to retain all the components of $J_j$.

\begin{lemma}\label{lem44}
Set $\epsilon_j=|(1-\Pi)w_j|$. There exist tori $\mathbb T_j$ of automorphisms of $w_j$, normalized by $J$, preserving $E$ and fixing $V$ pointwise, such that
\begin{equation*}
 \mathbb T_j=D_j\mathbb T D_j^{-1},\qquad D_j=I+O(\epsilon_j).
\end{equation*}
For all large $j$, $\operatorname{Lie}\mathbb T_j$ is not contained in $\ad_{w_j}V$.
\end{lemma}

\begin{proof}
The operator $\ad_{w_j} X$ kills $V$ by Lemma~\ref{lem42} and preserves $E$ by Killing orthogonality. Take disjoint small discs centered at the distinct eigenvalues $i\omega_a$ of $\ad_{w_*}X$. Denote the corresponding spectral projections of $\ad_{w_j}X$ by $P_{j,a}$ and the characters of $\mathbb T$ on the limit eigenspaces by $\chi_a$. Put
\begin{equation*}
 f_j(t)=\sum_a\chi_a(t)P_{j,a},\qquad t\in\mathbb T.
\end{equation*}
By conjugate symmetry this representation is real. The bracket of two generalized eigenspaces of a derivation lies in the generalized eigenspace for the sum of the eigenvalues, or is zero. Shrinking the discs, we may assume that the sum of two discs meets a third only if their centers satisfy $i\omega_a+i\omega_b=i\omega_c$. By density this gives $\chi_a\chi_b=\chi_c$. Hence $f_j(t)$ preserves $w_j$. For $(\Pi w_j)(X,\cdot)$ the projections are the original projections $P_{*,a}$, since the operator commutes with $\mathbb T$ and is close to $\ad_{w_*} X$. By smooth dependence of the projections,
\begin{equation*}
 \sup_{t\in\mathbb T}|f_j(t)-t|\le C\epsilon_j .
\end{equation*}

We next impose equivariance under $J$. On the compact group $\mathbb T\rtimes J$ consider $F(t,u)=f_j(t)u$. This map takes values in the automorphism group of $w_j$ preserving $V,E$ and agrees on $V$ with the representation $(t,u)\mapsto tu$. The map and its inverse matrices are uniformly bounded. Put
\begin{equation*}
 c(x,y)=\log(F(x)F(y)F(xy)^{-1}),\qquad \delta=\sup_{x,y}|c(x,y)|=O(\epsilon_j).
\end{equation*}
For a bracket automorphism $M$ sufficiently close to $I$, its logarithm is a derivation. Indeed $\exp(\pi(\log M))w_j=w_j$ and $\int_0^1\exp(s\pi(\log M))\,ds$ is invertible. Thus all $c(x,y)$ are derivations preserving the splitting and vanishing on $V$. Associativity and the first order expansion of the logarithm give
\begin{equation*}
 c(x,y)+c(xy,z)=\Ad_{F(x)}c(y,z)+c(x,yz)+O(\delta^2).
\end{equation*}
Integrating in $z$ with normalized Haar measure and setting $b(x)=\int c(x,z)\,dz$, we see that $\exp(-b(x))F(x)$ has multiplicative error $O(\delta^2)$. The constants are uniform on a fixed bounded neighborhood with bounded inverses. Iteration gives a representation $\widehat F$ at distance $O(\delta)$ from $F$, since $\delta_{k+1}\le C\delta_k^2$ and the corrections are summable.

To recover the original action on $J$, put $p(u)=\log(\widehat F(1,u)u^{-1})$ and $\bar p=\int_Jp(u)\,du$. By integrating $p(uv)=p(u)+\Ad_u p(v)+O(\|p\|_\infty^2)$ we obtain $p(u)=\bar p-\Ad_u\bar p+O(\|p\|_\infty^2)$. Conjugation by $\exp(-\bar p)$ therefore reduces the error on $J$ to its square up to a bounded factor. Iterating, we obtain a representation $\widetilde F$ equal to the given action on $J$, still with $\widetilde F(t,u)=tu+O(\epsilon_j)$. Take
\begin{equation*}
 D_j=\int_{\mathbb T}\widetilde F(t,1)t^{-1}\,dt,\qquad
 \mathbb T_j=\widetilde F(\mathbb T,1).
\end{equation*}
The integral intertwines the two torus actions and is $I+O(\epsilon_j)$. Finally, $\ad_{w_*}X$ belongs to $\operatorname{Lie}\mathbb T$ and lies outside $\ad_{w_*}V$ by the trace formula in Lemma~\ref{lem42} and Killing orthogonality. Since $\rho_j$ is isometric, the subspaces $\ad_{w_j} V$ converge to $\ad_{w_*}V$. The last assertion follows.
\end{proof}

\subsection*{Local smooth compactness}
\begin{proposition}\label{prop45}
Consider homogeneous solutions of dimension $n$ on intervals exhausting an open interval $I$, with $|\nabla^m\Rm_j|$ and $|\nabla^mH_j|$ bounded uniformly on compact time intervals for each $m\ge0$. Fix $s_0\in I$. After passing to a subsequence there are pointed local diffeomorphisms from a ball of fixed radius in $\R^n$, independent of time, on which the solutions converge smoothly on compact time intervals to an invariant solution on a local homogeneous space.

The limiting presentation has faithful isotropy. Each homomorphism from a compact semisimple Lie algebra into the limiting algebra is the limit, in the frames constructed below, of homomorphisms into the original algebras. The corresponding pullbacks of the metrics and three-forms converge. Throughout the construction one can retain any given compact isotropy actions, including their disconnected components.
\end{proposition}

\begin{proof}
We first work at $s_0$. If the brackets are bounded, we pass to a convergent subsequence. Otherwise apply the preceding lemmas. By \eqref{formula17}, $\epsilon_j=O_N(r_j^N)$ for every $N$. We show that averaging over $\mathbb T_j$ changes the tensors by an error with the same property.

Let $D$ be an invariant covariant tensor whose covariant derivatives of all orders are bounded uniformly in the original metric. Keep its components in the orthonormal frame unchanged on passing to the rescaled bracket. Then the $m$-th covariant derivative has components multiplied by $r_j^m$. Write $\mathcal A_m(w)D$ for the $m$-th derivative with all derivative arguments equal to the fixed vector $X$ of Lemma~\ref{lem43}. At $w_*$, $A_XX=0$, so $\mathcal A_m(w_*)D=\theta(A_X)^mD$. This map is injective on $\ker\Pi$ by the choice of $X$. Moreover $\mathcal A_m(\Pi w_j)$ commutes with $\Pi$ and converges to $\mathcal A_m(w_*)$. Thus
\begin{equation*}
 |(1-\Pi)D|\le C_m\big(|\mathcal A_m(w_j)D|+\epsilon_j|D|\big)
 \le C'_m r_j^m .
\end{equation*}
By Lemma~\ref{lem44} the same estimate holds for the difference from the $\mathbb T_j$-average. Returning to the original scale, each covariant derivative of this difference costs at most a factor $C/r_j$, by the bounded connection coefficients at the rescaled bracket. Taking $m$ arbitrarily large proves smooth smallness in the original metric.

Average $g_j,H_j$ over $\mathbb T_j$. The new tensors are still $J$-invariant, the metric is positive definite and the three-form is closed. Put $\fr t_j=\operatorname{Lie}\mathbb T_j$. On the original scale take the effective presentation
\begin{align*}
 \g_j^+&=(\g_j\rtimes\fr t_j)/\fr u_j,\qquad
 \k_j^+=(\k_j\oplus\fr t_j)/\fr u_j,\\
 \fr u_j&=\{(Z,D)\in\k_j\oplus\fr t_j:\rho_j(Z)+D|_E=0\}.
\end{align*}
Here $\fr u_j$ is central. Indeed $D$ kills $\k_j$ and commutes with $\ad\k_j$, so $Z$ is central in $\k_j$ by faithfulness of $\rho_j$, and $D=-\ad Z$ on $\g_j$. The old algebra embeds as an ideal with abelian quotient. The derived algebra of the isotropy is unchanged, and the isotropy dimension strictly increases by Lemma~\ref{lem44}. The group generated by $J$ and $\mathbb T_j$ is compact and acts on the extension, with $J$ acting by conjugation on $\fr t_j$. The quotient tangent spaces are naturally identified and the averaged tensors define the same local geometry in these two presentations. In particular they still define global tensors on the original space. This does not require the additional torus to act globally there.

We repeat the construction using the new Killing orthogonal complement. The difference of the two Levi-Civita connections is a contraction of the inverse of the new metric with the old covariant derivative of the metric difference. Hence all derivative bounds persist. Since $\dim\k_j\le n(n-1)/2$, after finitely many steps we obtain bounded brackets. Every semisimple subalgebra of the last algebra lies in the original algebra, by the abelian quotient at each step.

We explain why the same choices work for the entire curves. On compact time intervals the metrics are uniformly equivalent to those at $s_0$, by the bound for $P$. The formula
\begin{equation*}
 2g((\partial_s\nabla)_Y Z,W)
 =(\nabla_Y\dot g)(Z,W)+(\nabla_Z\dot g)(Y,W)-(\nabla_W\dot g)(Y,Z)
\end{equation*}
bounds the difference from the connection at $s_0$ by integration. Taking successive derivatives with this fixed connection bounds its derivatives as well, since the estimate at order $m$ uses derivatives of the connection difference of order at most $m-1$. By the equations all mixed space and time derivatives of the two tensors are bounded with respect to the reference metric. Thus one can average the entire curves at each step using the torus chosen at $s_0$. The error in the equations tends to zero with all derivatives since each change tends smoothly to zero. Only these bounds are needed in the next step.

Choose converging frames for the final brackets, in the sense of convergence of all components, at $s_0$. By compactness on bounded time intervals and a diagonal argument we obtain a limiting curve satisfying the exact equations on the limiting local quotient. In exponential coordinates on the complementary space $E$, the coframe of the local quotient is
\begin{equation*}
 \omega_j(Y)=\pr_E\int_0^1 e^{-u\ad_{w_j} Y}\,du\big|_E ,
\end{equation*}
where now $w_j$ are the final bounded brackets. These coframes converge smoothly and are nonsingular on a common small ball. Passing to Riemannian normal coordinates at $s_0$ preserves this conclusion after shrinking the ball. On the original complete space use the Riemannian exponential of the final averaged metric at $s_0$. In these coordinates its pullbacks of the averaged tensors agree near zero with those just constructed, and hence on the ball by real analyticity of invariant tensors and geodesic coordinates. Nondegeneracy implies that the comparison map is a local diffeomorphism there. The smooth estimates for the differences now give the same convergence for the original tensors. No injectivity on the whole ball is required.

Finally let $f:\fr l\to(\g_\infty,w_\infty)$ be a homomorphism with compact semisimple source. We give the argument for lifting $f$ since we will need its equivariant version. For stability without equivariance see \cite[Theorem~5.12]{CrScSt2013}. For $F(p,w)(x,y)=w(px,py)-p[x,y]$ the differential in $p$ at $(f,w_\infty)$ is the coboundary $d_1$ with coefficients in the adjoint module via $f$. Project $F$ to $\im d_1$ and solve the projected equation on $f+(\ker d_1)^\perp$ by the implicit function theorem. For the resulting $p_j$ the defect lies in $(\im d_1)^\perp$. The two Jacobi identities imply
\begin{equation*}
 \sum_{\rm cyc}\big(w_j(p_jx,F(p_j,w_j)(y,z))-F(p_j,w_j)([x,y],z)\big)=0 .
\end{equation*}
The operator on two-cochains on the left tends to $d_2$, which is injective on $(\im d_1)^\perp$ by the second Whitehead lemma. Hence $p_j$ is a homomorphism. If $f$ is $J$-equivariant for a common action of $J$ by automorphisms on source and targets, take $J$-invariant inner products. Uniqueness in the implicit function theorem implies equivariance of $p_j$. Convergence of the pullbacks follows from the bounded evaluations in the final frames and the estimates for the tensor differences. This completes the proof.
\end{proof}

\division{II}{Homogeneous generalized Ricci flows and solitons}

\section{Finite-time singularities}\label{sec4}

In this section, we prove that a finite forward singularity is of Type I. The main point is to detect a nonzero three-dimensional period when $S$ is positive and $\mathcal D/S^2$ is small.

Let $\widehat H$ be the pullback of $H$ to $\g$. Put $\fr u=\mathfrak{su}(2)$ and $q_0=-B_{\fr u}$. For each homomorphism $\sigma:\fr u\to\g$, set
\begin{equation*}
 e_\sigma:\fr u\xrightarrow{\sigma}\g\longrightarrow\g/\k,\qquad
 p_\sigma=|e_\sigma^*H|_{q_0,\wedge},\qquad
 \mathcal P=\{p_\sigma:p_\sigma>0\}.
\end{equation*}
Since $\fr u$ is three-dimensional and unimodular, $d:\Lambda^2\fr u^*\to\Lambda^3\fr u^*$ vanishes. Hence $p_\sigma$ is unchanged by adding an exact Lie algebra cochain to $\widehat H$. On a homogeneous space, the orbit map $f_\sigma:\mathrm{SU}(2)\to M$ gives
\begin{equation*}
 p_\sigma=\frac{\big|\int_{\mathrm{SU}(2)}f_\sigma^*H\big|}
 {\operatorname{Vol}(\mathrm{SU}(2),q_0)} .
\end{equation*}
Thus the set $\mathcal P$ is fixed along the flow and even for fixed action and de Rham class. It is finite. In fact the homomorphisms form a real algebraic set. By the first Whitehead lemma and \cite[Theorem~5.9]{CrScSt2013}, each inner conjugacy orbit is relatively open. There are finitely many connected components, and inner automorphisms act trivially on Lie algebra cohomology by Cartan's formula. This argument applies to any fixed semisimple source.

We recall also that the class of a closed three-cochain on a compact semisimple algebra $\fr l$ is determined by its restrictions to one root $\mathfrak{su}(2)$ in each simple ideal. Indeed, averaging over inner automorphisms gives an invariant representative $\Omega$. Then $\iota_X\Omega$ is closed for each $X\in\fr l$. By the Whitehead lemmas there is a unique $\xi_X\in\fr l^*$ with $d\xi_X=\iota_X\Omega$. The map $X\mapsto \xi_X$ is equivariant. Identifying $\fr l$ with $\fr l^*$ by the Killing form, we obtain a scalar endomorphism on each simple ideal, since its complexified adjoint representation is irreducible. Hence $\Omega(X,Y,Z)=C(X,[Y,Z])$ for an invariant symmetric bilinear form $C$. Each scalar is determined by the indicated restriction. The restriction of an exact three-cochain to $\fr u$ vanishes, proving the assertion and uniqueness of $C$.

\begin{lemma}\label{lem51}
Suppose a local homogeneous pair satisfies $dH=\delta H=0$ and $\Ric=H^2/4$. It is locally the product of a Euclidean factor with zero torsion and a local homogeneous pair on which a compact semisimple subalgebra of $\g$ acts transitively. If $H\ne0$, then $p_\sigma>0$ for some $\sigma$.
\end{lemma}

\begin{proof}
Let $A$ be the simply connected group with Lie algebra $\g$, $K_*$ the connected analytic subgroup with algebra $\k$, and $C=\overline{K_*}$. We use a complete homogeneous metric only on the base $A/C$. The group $\Ad(C)$ is relatively compact and preserves $\k$ and the tensors on $\g/\k$. Write $\fr c=\operatorname{Lie} C$. Since $\k$ is an ideal in $\fr c$, $K_*$ acts trivially on $\fr c/\k$. By density so does $C$, whence $[\fr c,\fr c]\subset\k$. Choose a $C$-invariant lift $\fr p\subset\g$ of the orthogonal complement of $\fr c/\k$ by averaging over the closure of $\Ad(C)$. Then $\g=\fr c\oplus\fr p$ and $[\fr c,\fr p]\subset\fr p$.

Locally the quotient by $K_*$ admits a Riemannian submersion onto $A/C$, with vertical space $\fr c/\k$. The fibers are flat and totally geodesic by the Koszul formula with two vertical and one horizontal arguments. By the submersion equations, for a horizontal $X$ and a horizontal orthonormal basis $(E_i)$,
\begin{equation}\label{formula19}
 \Ric_{A/C}(d\pi X,d\pi X)=\Ric(X,X)+2\sum_i|\mathcal A_X E_i|^2 ,
\end{equation}
where $\mathcal A_XY=(\nabla_XY)^{\rm vert}$ for horizontal $X,Y$. Indeed the horizontal sectional curvatures lose $3\sum_i|\mathcal A_X E_i|^2$ on lifting and the mixed ones contribute $\sum_i|\mathcal A_X E_i|^2$. Thus $A/C$ is complete, simply connected and has nonnegative Ricci curvature. By the splitting theorem \cite{ChGr1971}, $A/C=N\times\R^b$ with $N$ compact. To see compactness, split off the maximal Euclidean factor. Isometries preserve the parallel distribution and its orthogonal complement, so the remaining factor is homogeneous. If noncompact, it would contain a line, obtained by moving midpoints of arbitrarily long minimizing segments to a fixed point and taking a limit.

Let $X$ be the horizontal lift of a constant vector field on $\R^b$. By \eqref{formula19}, $\iota_X H=0$ and $\mathcal A_X=0$. The horizontal derivatives of $X$ vanish since the field on the base is parallel and $\mathcal A_YX=-\mathcal A_XY$. For a vertical field $V$, the vertical part of $\nabla_VX$ is zero by total geodesicity. Its horizontal part equals that of $\nabla_XV$, since $X$ is basic, and vanishes by $\mathcal A_X=0$. Hence $X$ is parallel. Since $dH=0$, we have $\mathcal L_XH=0$. This proves the local product decomposition with $H$ supported on the remaining factor.

Let $A_0$ be the stabilizer of $0$ for the induced action of $A$ on $\R^b$. Then $C\subset A_0$, $A/A_0=\R^b$ and $A_0/C=N$. In particular $A_0$ is connected and simply connected. The Lie algebra $\fr c$ is of compact type, but $C$ need not be compact. Its derived subgroup is compact semisimple. The inverse image $C_c$ of the maximal compact torus in its abelianization is the unique maximal compact subgroup of $C$ and $C/C_c$ is a vector group. The image of $K_*$ in this vector group is a dense vector subspace. Thus $\fr c=\k+\operatorname{Lie}C_c$.

Take a maximal compact subgroup $L\subset A_0$ containing $C_c$. By the maximal compact subgroup theorem, $L\to A_0$ is a homotopy equivalence. In particular $L$ is connected, simply connected and compact semisimple. Also $L\cap C=C_c$. Since $C_c\to C$ is a homotopy equivalence, the fibrations over $L/C_c$ and $A_0/C$ show that $L/C_c\to A_0/C$ is a homotopy equivalence. These compact manifolds have the same dimension by mod two homology. The orbit of $L$ is therefore open and closed in $N$, hence all of $N$. It follows that $\operatorname{Lie}A_0=\fr l+\fr c=\fr l+\k$. Thus $\fr l=\operatorname{Lie}L$ acts locally transitively on the remaining factor with isotropy $\fr j=\fr l\cap\k$.

If $\widehat H|_{\fr l}=d\beta$, average $\beta$ over the compact closure of the adjoint action of $\fr j$. For $Z\in\fr j$ we have $d\iota_Z\beta=0$ by Cartan's formula and horizontality of $d\beta$. Since $\fr l$ is perfect, $\iota_Z\beta=0$. Hence $\beta$ is relative. In the relative complex of the unimodular algebra $\fr l$, $\delta$ is the adjoint of $d$. Pairing $d\beta$ with $H$ gives $|H|_\wedge^2=0$. Consequently, for $H\ne0$ a root subalgebra as above has nonzero period.
\end{proof}

\begin{proposition}\label{prop52}
There are constants $\eps_n>0$ and $C_n>1$ such that if $S>0$ and $\mathcal D<\eps_n S^2$ on a homogeneous pair with an effective transitive presentation and compact isotropy, then for some $\sigma:\fr u\to\g$,
\begin{equation}\label{formula20}
 C_n^{-1}\le S p_\sigma\le C_n,\qquad
 C_n^{-1}q_0\le S e_\sigma^*g\le C_n q_0 .
\end{equation}
\end{proposition}

\begin{proof}
Suppose otherwise and take a sequence of counterexamples with $\eps_n=1/j$ and $C_n=j$. Replace $(g_j,H_j)$ by $(S_jg_j,S_jH_j)$. In this scale $S_j=1$, $\mathcal D_j\to0$, so $h_j\to1$ by the trace identity. The Ricci tensors are bounded and the curvature tensors are bounded by \cite[Theorem~4]{BoLaSi2019}.

We explain why the reduction to bounded brackets still works without the derivative bounds of Proposition~\ref{prop45}. If the brackets are unbounded, apply Lemmas~\ref{lem42}--\ref{lem44} along a subsequence. Use the unit bracket scale there and denote the components of the rescaled form by $\eta_j=r_jH_j$ in the corresponding frames. Thus $|\eta_j|=O(r_j)$ and
\begin{equation*}
 d_{w_j}\eta_j=0,\qquad
 |\delta_{w_j}\eta_j|+|\Ric_{w_j}-\eta_j^2/4|=o(r_j^2).
\end{equation*}
Any limit of $\eta_j/r_j$ is closed and coclosed on the flat model, hence parallel by the constant norm Bochner formula. It is fixed by $\mathbb T$ since the connection operators include $A_X$ for $X\in\fr a$. Thus $(1-\Pi)\eta_j=o(r_j)$ and $(1-\Pi)\Ric_{w_j}=o(r_j^2)$. By \eqref{formula17} with $m=0$, $\epsilon_j=o(r_j^2)$.

To recover the extra order for the form, let $D_w=(d_w,\delta_w)$ on three-forms, extended by the algebraic connection formulas. By the same flat Bochner argument, $D_{w_*}$ is injective on the $J$-invariant subspace of $\ker\Pi$. The operator $D_{\Pi w_j}$ commutes with $\Pi$, so
\begin{equation*}
 |(1-\Pi)\eta_j|
 \le C\big(|(1-\Pi)D_{w_j}\eta_j|+\epsilon_j|\eta_j|\big)=o(r_j^2).
\end{equation*}
By Lemma~\ref{lem44}, averaging the metric and the form over $\mathbb T_j$ changes both tensors by $o(r_j^2)$ at unit bracket scale. Since the tensors defining $P$ and $\delta H$ are smooth functions of these data at bounded brackets, they change by $o(r_j^2)$ as well. Returning to the scale $S_j=1$, the changes of $P,\delta H$ and $\Rm$ are $o(1)$ in orthonormal frames. The relative metric change tends to zero and the three-form change has norm $o(r_j)$. In particular the new sequence still satisfies $S_j\to1$ and $\mathcal D_j\to0$.

We may now enlarge the isotropy and repeat as in Proposition~\ref{prop45}. A bounded bracket sequence is obtained in finitely many steps. Its limit is a local Bismut--Ricci flat pair with $S=1$. Lemma~\ref{lem51} gives a homomorphism with nonzero pullback of the three-form. Its evaluation has rank three, so the pulled-back metric is positive definite. The lifting argument of Proposition~\ref{prop45} yields homomorphisms into the original algebras, and the metric and form comparisons just proved give convergence of their pullbacks. Both bounds in \eqref{formula20} therefore hold with a fixed constant along this subsequence, a contradiction.
\end{proof}

\begin{proposition}\label{prop53}
For a fixed transitive action and a fixed de Rham class of the three-form, put $s_*=C_n/\min\mathcal P$ if $\mathcal P\ne\varnothing$, with $C_n$ as in Proposition~\ref{prop52}, and put $s_*=0$ otherwise. Then $S(t)>s_*$ implies
\begin{equation*}
 T-t\le \frac1{\eps_n S(t)} .
\end{equation*}
The finite-time assertion of Theorem~\ref{thm12} holds. For an immortal flow, $S$ has a finite nonnegative limit. This limit is zero if and only if the solution is of Type III, equivalently, $S\le0$ along the flow.
\end{proposition}

\begin{proof}
If $S(t)>s_*$, then \eqref{formula20} is impossible at any later time. Hence $S'\ge\eps_n S^2$ and integration gives the first assertion.

If $T<\infty$ and $S$ is bounded above, then $\int_0^T|P|^2\,dt<\infty$ by \eqref{formula3}. The inequality $|\partial_t\log g(v,v)|\le2|P|$ implies uniform equivalence of $g(t)$ to $g(0)$. By Proposition~\ref{prop41}, $H(t)$ is bounded near $T$. The solution therefore stays in a compact subset of the domain of the finite-dimensional invariant equations and extends past $T$. This contradiction shows that $S(t)\to\infty$. The first assertion now implies $S(t)\le 1/(\eps_n(T-t))$ near $T$. For the reverse estimate, $q\to\infty$ and $q'\le C_n q^2$ in the proof of Proposition~\ref{prop41} imply $q(t)\ge c_n/(T-t)$. Applying Proposition~\ref{prop41} with $a=0$ and taking $t$ sufficiently close to $T$, we obtain
\begin{equation*}
 \frac{c_n'}{T-t}\le S(t)\le C_n Q(t)\le \frac{C_n'}{T-t}.
\end{equation*}

If $T=\infty$, then $S\le s_*$ and the limit is nonnegative by Proposition~\ref{prop41}. A zero limit is equivalent to $S\le0$ by monotonicity. In this case Proposition~\ref{prop41} gives $tQ(t)\le C_n$. Conversely, if the solution is of Type III, then $|S(t)|\le C_n Q(t)\to0$. In particular when $\mathcal P=\varnothing$ every immortal solution is of Type III.
\end{proof}

\begin{corollary}\label{cor54}
If $T<\infty$ and $\lambda_j\to\infty$, then the flows
$\lambda_j (g(T+s/\lambda_j),H(T+s/\lambda_j))$ subconverge locally smoothly on $-\infty<s<0$ to a homogeneous ancient solution on a local quotient. There $c_n\le(-s)S(s)\le C_n$ and $(-s)Q(s)\le C_n$. The pullback class of the limiting three-form under every compact semisimple homomorphism into the limiting presentation is zero.
\end{corollary}

\begin{proof}
The estimates of Propositions~\ref{prop41} and~\ref{prop53} at the rescaled times give the bounds required by Proposition~\ref{prop45}. Every root homomorphism into the limit lifts to the original algebras. Its period is the limit of a bounded sequence in $\lambda_j(\mathcal P\cup\{0\})$. Since $\mathcal P$ is finite, this limit is zero. The assertion follows by restriction to the root subalgebras.
\end{proof}

Vanishing of these pullback classes alone does not imply vanishing of the limiting three-form. For instance, consider the shrinking cylinder of Li and Ye~\cite[Example~4.2 and Proposition~4.3]{LiYe2026}. In our normalization let $g_2$ be the unit round metric on $S^2$ and $\omega_2$ its area form. On $S^2\times\R$ put
\begin{equation*}
 g(s)=(-s)g_2+(-s)^{-1}dz^2,\qquad H(s)=\omega_2\wedge dz,\qquad s<0.
\end{equation*}
Then $h=(-s)^{-1}$, $H^2=2h g$ and $\Ric=g_2$ on the spherical factor, with zero Ricci curvature on the line. These tensors solve \eqref{formula1}. After parabolic rescaling by $\lambda$ about $s=0$, the change $z\mapsto z/\lambda$ recovers the same solution. Here $H$ is exact and nonzero.

\section{Noncollapse at a finite singular time}\label{sectan}

The estimates of Sections~\ref{sec3} and~\ref{sec4} give local limits, possibly after changing the transitive algebra. We show that on a compact homogeneous space the original presentation by a compact group suffices. In particular the limit can be taken on the original quotient in the pointed sense.

\begin{theorem}\label{thm61}
Let $G$ be compact, connected and effective and let $Q_0$ be a normal homogeneous metric on $G/K$. Suppose the invariant solution on $[0,T)$ has finite singular time $T$. For $\tau=T-t$ put $(\bar g,\bar H)=\tau^{-1}(g,H)$. There are constants $d,C>0$ such that
\begin{equation}\label{formula21}
 \bar g\ge d Q_0,\qquad \operatorname{inj}(M,\bar g)\ge d,\qquad
 |\bar b|+|\bar A|+|\bar\kappa|\le C .
\end{equation}
For every sequence $\tau_j\downarrow0$ the flows
\begin{equation*}
 \big(M,\tau_j^{-1} g(T+\tau_j u),\tau_j^{-1} H(T+\tau_j u),o\big),\qquad u<0 ,
\end{equation*}
defined on increasing intervals, subconverge smoothly in the pointed sense to a complete homogeneous ancient solution. Its injectivity radius at time $u$ is at least $d\sqrt{-u}$. Up to pointed isometry of flows the set of all these limits is compact, connected and invariant under parabolic rescaling.
\end{theorem}

We first prove a statement for a single invariant metric. Use the same notation $Q_0$ for an $\Ad(G)$-invariant inner product on $\g$ and take $\m_0=\k^{\perp_{Q_0}}$. The eigenvalues of the metric with respect to $Q_0$ are taken with multiplicity.

\begin{lemma}\label{lem62}
Let $X_j,Y_j,Z_j$ be bounded sequences in a compact Lie algebra with invariant inner product $Q_0$. If the three pairwise brackets are $O(\epsilon_j)$, $\epsilon_j\to0^+$, then $Q_0([X_j,Y_j],Z_j)=o(\epsilon_j)$.
\end{lemma}
\begin{proof}
Pass to a subsequence with limits $X,Y,Z$. These commute. A linear combination $L$ of the limits has centralizer $\fr c$ equal to their common centralizer. Indeed their adjoint maps can be simultaneously diagonalized over $\C$ and one avoids finitely many hyperplanes. Form $L_j$ using the same coefficients. The differential at $(0,L)$ of
\begin{equation*}
 \fr c^\perp\times\fr c\longrightarrow\g,\qquad
 (D,W)\longmapsto\Ad(\exp D)W
\end{equation*}
is $(D,W')\mapsto[D,L]+W'$, an isomorphism. By a common conjugation tending to the identity we can assume $L_j\in\fr c$. On $\fr c^\perp$, $\ad L_j$ has uniformly bounded inverse. The $\fr c^\perp$ components of $X_j,Y_j$ are therefore $O(\epsilon_j)$. Since $Z$ centralizes $\fr c$, invariance gives $Q_0([X_j,Y_j],Z)=O(\epsilon_j^2)$. Replacing $Z$ by $Z_j$ adds $o(\epsilon_j)$. This proves the assertion on every convergent subsequence.
\end{proof}

\begin{lemma}\label{lem63}
Suppose $\Ric_{g_j}\le Dg_j$ and the least eigenvalue of $g_j$ tends to zero. On the least eigenspace the maximum of $\Ric_{g_j}(v,v)/g_j(v,v)$ has nonpositive upper limit.
\end{lemma}
\begin{proof}
For one metric let $E_i$ be a $Q_0$-orthonormal eigenbasis with $x_1\le\cdots\le x_n$. Let $Z_\alpha$ be a $Q_0$-orthonormal basis of $\k$. Write
\begin{equation*}
 a_{ijk}=Q_0([E_i,E_j],E_k),\qquad
 u_i=\sum_\alpha |[Z_\alpha,E_i]|_{Q_0}^2,\qquad
 r_i=x_i^{-1}\Ric(E_i,E_i).
\end{equation*}
The $a_{ijk}$ are alternating. The two terms of $M_c$ in this complement give
$-\sum_{j,k}a_{ijk}^2x_k/(2x_ix_j)$ and $\sum_{j,k}a_{ijk}^2 x_i/(4x_jx_k)$. Moreover $-B_\g(E_i,E_i)=\sum_{j,k}a_{ijk}^2+2u_i$. Thus the homogeneous Ricci formula yields
\begin{equation}\label{formula22}
 r_i=\frac{u_i}{x_i}+\sum_{j<k,\ j,k\ne i}
 \frac{a_{ijk}^2}{2x_ix_jx_k}\big(x_i^2-(x_j-x_k)^2\big).
\end{equation}
Fix a triple $i<j<k$, write $a=x_i$, $b=x_j$, $c=x_k$, and denote its contributions by $R_i,R_j,R_k$. We have
\begin{equation*}
 R_k=\frac{a_{ijk}^2(c-b+a)(c+b-a)}{2abc}\ge\frac{a_{ijk}^2}{2b},
 \qquad R_i+R_k\ge0,\qquad R_j+R_k\ge0 .
\end{equation*}
For instance the numerators in the last two sums, after removing $a_{ijk}^2$, are $2b(a+c-b)$ and $2a(b+c-a)$. Multiplying \eqref{formula22} by $3^i$ and summing gives
\begin{equation*}
 D\sum_i3^i\ge\sum_i3^i u_i/x_i+
             \sum_{i<j<k}(3^k-3^j-3^i)R_k .
\end{equation*}
Consequently $u_i\le Cx_i$, $a_{ijk}^2\le Cx_j$ for $i<j<k$, and
\begin{equation}\label{formula23}
 |[E_i,E_j]|_{Q_0}^2\le C'x_j\qquad(i<j).
\end{equation}
For the last estimate the middle eigenvalue in each triple is at most $x_j$, and the vertical squared norm is at most $u_i$.

Take as $E_1$ any maximizing direction in the least eigenspace. The bound on $u_1$ holds for every choice of first vector there. The fixed nonnegative operator $-\sum_\alpha(\ad Z_\alpha)^2$ preserves this eigenspace by invariance. As $x_1\to0$, its restriction is eventually zero, by the gap between zero and its positive spectrum. Hence $u_1/x_1=0$. For each triple through $1$, pass to a subsequence on which $c/a$ has a limit. If it is infinite, $R_1\le a_{1jk}^2 a/(2bc)\le Ca/(2c)\to0$. Otherwise \eqref{formula23} and Lemma~\ref{lem62} give $a_{1jk}=o(\sqrt a)$ and $R_1\le a_{1jk}^2/(2a)=o(1)$. There are only finitely many triples.
\end{proof}

\begin{proof}[Proof of Theorem~\ref{thm61}]
In $s=-\log\tau$ the barred pair satisfies \eqref{formula9} with $\lambda=1/2$. By Proposition~\ref{prop53} the normalized Ricci tensor is bounded. Thus, by Lemma~\ref{lem63}, when the least eigenvalue $m(s)$ is below a fixed $\delta>0$, the normalized Ricci tensor is at most $\bar g/4$ on its eigenspace. The term $\bar H^2/2$ is nonnegative. The locally Lipschitz function $m$ satisfies $m'\ge m/2$ almost everywhere on this open set, by differentiating the Rayleigh quotient at a minimizing vector. Integrating on its components gives $m(s)\ge\min\{m(s_0),\delta\}$ for $s\ge s_0$.

Now use the fixed complement $\m$ of Section~\ref{sec2}. The projection to $\g/\k$ identifies the two fixed complements by a fixed linear isomorphism. The frame from a Euclidean space into $\m$ has bounded norm in any fixed background metric by the first bound. Hence $\bar A$ and $\bar\kappa$ are bounded since only the input vectors vary. The scalar formula of Section~\ref{sec2} and the Type I estimate then bound $\bar c$ and $\bar\eta$.

The maps of \eqref{formula15} are embeddings on a fixed ball, since $X\mapsto\exp_G(X)K$ embeds a fixed neighborhood in $\m$ and the frame maps are bounded. The coframes and their inverses are uniformly bounded there, with all derivatives, after decreasing the radius. In these coordinates the differential of the Riemannian exponential differs from the identity by less than $1/2$ on a smaller fixed ball, by the geodesic equation with uniformly bounded coefficients and first derivatives. The exponential is injective there. This proves \eqref{formula21}.

Use pointed smooth compactness at $u=-1$ and Proposition~\ref{prop41}. On each compact negative time interval containing $-1$ the metrics are uniformly equivalent, and all covariant derivatives of curvature and torsion are bounded. The variation formula
$2g((\partial_u\nabla)_X Y,Z)=(\nabla_X\dot g)(Y,Z)+(\nabla_Y\dot g)(X,Z)-(\nabla_Z\dot g)(X,Y)$
bounds the connection difference from time $-1$ by integration. Successive differentiation gives all bounds in the same charts, and the evolution equations give the time derivatives. Diagonal extraction yields the asserted complete flow. For any two points of the limit take approximating points and group elements carrying one to the other. These isometries and their inverses subconverge on compact sets by the exponential coordinate formula for an isometry, and they preserve the whole limiting pair. This proves homogeneity. The injectivity bound passes to the limit at each time by smooth convergence, with the stated change of scale.

Finally, for each integer $k\ge2$ restrict the rescaled flows to $[-k,-1/k]$. For sufficiently small scales these restrictions form a continuous precompact family in pointed smooth topology, modulo pointed isometry. The intersection of the closures of its tails is compact and connected. Restriction maps from the next interval onto this set are surjective by extraction. The inverse limit of these nested restrictions gives precisely the set of complete limits by a diagonal argument. Compatible isometries can be chosen by compactness of the orthogonal frames at the base point. This proves connectedness and compactness. Multiplication of the scale sequence by a positive constant proves invariance.
\end{proof}

We call these limits \emph{tangent flows}. Two are identified by a single pointed diffeomorphism preserving both tensors at all times. We do not identify a flow with all its parabolic rescalings. The distinction will be used in Section~\ref{secflag}.

\section{Initial data in a fixed cohomology class}\label{sec5}

In this section, we prove Theorem~\ref{thm13}. We first find a compact semisimple subalgebra in the local limit at a finite singular time. To transfer it to the original action we retain the full isotropy group.

\begin{lemma}\label{lem71}
Let $(\g,\k)$ be a local presentation as in Section~\ref{sec3}, with invariant metric of positive scalar curvature. Suppose a compact group $J$ of automorphisms preserves $\k$ and the metric and contains $\exp(\ad\k)$. Then there is a $J$-invariant compact semisimple subalgebra $\fr l$ such that
\begin{equation*}
 [\k,\k]\subsetneq\fr l,\qquad
 \dim\fr l/(\fr l\cap\k)\ge2.
\end{equation*}
\end{lemma}

\begin{proof}
Use $A,K_*,C,C_c$ as in the proof of Lemma~\ref{lem51}. Tracing the submersion formulas, we have
\begin{equation*}
 \scal_{A/C}=\scal+\sum_{a,b}|\mathcal A_{E_a}E_b|^2>0.
\end{equation*}
Here the fibers are flat and totally geodesic. By the scalar curvature criterion of B\'erard-Bergery \cite{Be1978}, see also \cite[p.~545]{Bo2015}, the simply connected homogeneous space $A/C$ is not diffeomorphic to a Euclidean space.

Since $A$ is simply connected, $J$ acts on $A$ by automorphisms preserving $C$ and $C_c$. In $A\rtimes J$ take a maximal compact subgroup $D$ containing $C_c\rtimes J$. Set $L=D\cap A$. Then $L$ is $J$-invariant and $A/L=(A\rtimes J)/D$ is contractible by the maximal compact subgroup theorem for almost connected groups, see \cite[Theorem~1.2]{An2011}. Thus $L$ is connected, simply connected and compact semisimple. Also $L\cap C=C_c$. If $L=C_c$, then $A/C$ would be contractible, using the fibration with fiber $C/C_c$. To see the resulting contradiction, take the closure of the image of $A$ in the isometry group of $A/C$. This connected Lie group acts transitively with compact stabilizer. By contractibility the stabilizer is maximal compact, so the quotient is diffeomorphic to a Euclidean space by the Cartan--Iwasawa theorem. Hence $C_c\subsetneq L$. Since $[\k,\k]\subset\operatorname{Lie}C_c$, we obtain the strict inclusion in the statement. A proper subalgebra of a compact semisimple Lie algebra has codimension at least two. Otherwise its one-dimensional orthogonal complement for the negative Killing form commutes with the subalgebra and is central. This proves the dimension estimate.
\end{proof}

\begin{proposition}\label{prop72}
Let $T<\infty$ for a solution on $G/K$ as in Theorem~\ref{thm13}. At every time sufficiently close to $T$, there is a subalgebra $\fr l_t$ as in \textup{(iv)} of that theorem. For the two largest eigenvalues $\lambda_1\ge\lambda_2$ of the pullback of $g(t)$ to $\fr l_t$, with respect to $-B_{\fr l_t}$, one can arrange
\begin{equation*}
 c_n(T-t)\le\lambda_2\le\lambda_1\le C_n(T-t).
\end{equation*}
\end{proposition}

\begin{proof}
First fix a solution and take $t_j\uparrow T$. Apply Corollary~\ref{cor54} with $\lambda_j=(T-t_j)^{-1}$, retaining $\Ad(K)$ and taking $s_0=-1$. The limiting local metric at $-1$ has positive scalar curvature since $S>0$. By Lemma~\ref{lem71} take a compact semisimple $\fr l$ in the limiting algebra invariant under the common compact group $J$ of Section~\ref{sec3}. The equivariant lifting in Proposition~\ref{prop45} gives embeddings $f_j$ of $\fr l$ approaching the inclusion. Their images $\fr l_j$ lie in the original algebras and are invariant under the full original isotropy. In particular, the two largest eigenvalues of the evaluation metric on $\fr l$, in the rescaled metrics, have positive lower and finite upper bounds along this subsequence.

We verify that the inclusion of the derived isotropy persists under the lifting. In the final bounded presentations write $\fr s_j=[V,V]_{w_j}$, where $V$ is the common isotropy space. Then $\fr s_j\to\fr s_\infty=[V,V]_{w_\infty}$ with the same dimension for all large $j$. Indeed, after taking a subsequence we may choose a fixed compact semisimple source for the $\fr s_j$, since the dimension is bounded. Its faithful orthogonal representations on $E$ have finitely many conjugacy types by the rigidity and finiteness argument of Section~\ref{sec4}. We can therefore use a fixed inner product induced by the negative trace pairing on this source. Passing to a limit of isometric embeddings into $V$, we get a perfect subalgebra of the same dimension in $\fr s_\infty$. The reverse dimension inequality follows by taking the limit of the bracket maps. This argument also shows that every unit vector of $\fr s_j$ is a sum of a bounded number of commutators of uniformly bounded vectors in $\fr s_j$, by fixing a linear right inverse of the bracket on the source.

By equivariance, $V$ normalizes $\fr l_j$. For $x\in\fr s_j$, let $p_jx\in\fr l_j$ induce the inner derivation $\ad x|_{\fr l_j}$. The map $p_j$ is a homomorphism and $q_jx=x-p_jx$ commutes with $\fr l_j$. Thus $q_j$ is also a homomorphism. Since $\fr s_\infty\subset\fr l$ and the inverse of the adjoint map on its image is uniformly bounded after transport by $f_j$, we have $\|q_j\|\to0$. Applying $q_j$ to the above commutators gives $\|q_j\|\le C\|q_j\|^2$ by boundedness of the target brackets. It follows that $q_j=0$ for large $j$. Hence $\fr s_j\subsetneq\fr l_j$, and $\fr s_j$ is exactly the original derived isotropy under the embeddings of Proposition~\ref{prop45}.

For each simple summand of $\fr l$, restrict to a fixed root subalgebra. The rescaled periods are bounded and belong to $\lambda_j(\mathcal P\cup\{0\})$, so they are zero for all sufficiently large $j$. Hence the entire restriction class vanishes, including for the original initial form.

For uniformity of the constants, suppose no dimensional bounds suffice. For each $j$ choose a solution for which the bounds with $1/j$ and $j$ fail arbitrarily late. Choose such a time $t_j$ so late that the estimates of Proposition~\ref{prop53} hold on the rescaled interval $[-j,-1/j]$, the left endpoint of the rescaled solution is less than $-2j$, and every nonzero rescaled period is greater than $j$. Proposition~\ref{prop41} gives uniform bounds of all orders on compact subintervals of $(-\infty,0)$. The preceding argument applies to this sequence too, giving fixed positive lower and upper bounds along a subsequence and zero restrictions for all sufficiently large indices. This contradicts the choice of $t_j$.
\end{proof}

\begin{proof}[\textbf{Proof of Theorem~\ref{thm13}}]
The implication (i) $\Rightarrow$ (iv) follows from Proposition~\ref{prop72}. When using the de Rham class, the pullbacks of any two representatives to a compact simply connected group integrating $\fr l$ differ by an exact form. Averaging a primitive by left translations shows that their absolute Lie algebra classes agree.

Suppose (iv) holds. The connected subgroup $L$ integrating $\fr l$ is compact and normalized by $K$. Put $B=LK$. Then $B/K=L/(L\cap K)$ is connected. Use an $\Ad(B)$-invariant inner product on $\fr b$ and write $\fr b=\k\oplus\fr m_b$ orthogonally. If the normal homogeneous metric has zero scalar curvature, then $[\fr m_b,\fr m_b]=0$ by the sectional curvature formula
\begin{equation*}
 \langle\Rm(X,Y)Y,X\rangle=|[X,Y]_{\k}|^2+\tfrac14|[X,Y]_{\fr m_b}|^2 .
\end{equation*}
Thus $\fr m_b$ is an abelian ideal of the compact Lie algebra $\fr b$ and hence central. This implies $[\fr b,\fr b]=[\k,\k]$, contradicting $\fr l=[\fr l,\fr l]\subset[\fr b,\fr b]$. Take a primitive of $\widehat H_0|_{\fr l}$ on $\fr l$ and average it over $\Ad(L\cap K)$. As in Lemma~\ref{lem51} this primitive is horizontal and descends to $B/K$. We have proved (iii).

Suppose (iii) holds. Average a primitive of $H_0|_{B/K}$ over $B$. Choose an $\Ad(B)$-invariant splitting $\g=\fr b\oplus\fr p$. At the origin extend the primitive to $\g/\k$ by zero on arguments in $\fr p$. The extension is $K$-invariant and defines a $G$-invariant two-form $\gamma$. Put $H=H_0-d\gamma$. It vanishes on three vertical arguments of $G/K\to G/B$. Let $g_F$ be the normal homogeneous metric of positive scalar curvature on $B/K$ and $g_B$ any invariant metric on $G/B$. For $0<x<1$ put
\begin{equation*}
 g_x=xg_F\oplus x^{-2}g_B.
\end{equation*}
The fibers are totally geodesic since $[\fr b,\fr p]\subset\fr p$. Each horizontal unit vector has a factor $x$ in a fixed basis, so the squared norm of the vertical component of the bracket of two such vectors is $O(x^5)$. By the scalar curvature formula of a Riemannian submersion,
\begin{equation*}
 \scal_{g_x}=x^{-1}\scal_{g_F}+x^2\scal_{g_B}+O(x^5).
\end{equation*}
The squared norm of the component of $H$ with two vertical arguments is $O(x^{-2}x^2)=O(1)$. The other components are smaller. Thus $S(g_x,H)\to+\infty$ with the same representative $H$, which proves (ii).

By Proposition~\ref{prop53}, every pair with $S>s_*$ has finite forward lifetime. The threshold $s_*$ is fixed for either choice of $\mathcal A$. Thus (ii) implies (i) and the lifetimes can be arbitrarily short. Every singular solution crosses the threshold, so continuous dependence on the initial pair up to a time after the crossing proves relative openness.
\end{proof}

\section{Positive limits of the generalized scalar curvature}\label{sec6}

In this section, we prove the finiteness assertion in Theorem~\ref{thm12}. A difficulty is that even for a fixed compact semisimple transitive algebra the isotropy in a local limit can vary. We compute the contribution of this variation to the derivative of $S$.

\begin{proposition}\label{prop81}
Fix a compact semisimple Lie algebra $\fr l$ and an absolute class in $H^3(\fr l,\R)$. On the local quotients $\fr l/\fr j$, where $\fr j$ ranges over all subalgebras, the invariant Bismut--Ricci flat pairs with this pullback class have only finitely many values of $S$.
\end{proposition}

\begin{proof}
Write $\fr j=\fr k_0\oplus\fr z$ with $\fr k_0$ semisimple and $\fr z$ the center. Choose a closed torus in the simply connected compact group of $\fr l$ whose Lie algebra $\fr t$ contains $\fr z$, centralizes $\fr k_0$ and leaves the tensors invariant. We can take the closure of the connected subgroup generated by $\fr z$. Put $\m=\fr j^{\perp_{-B_{\fr l}}}$. For $X\in\fr t$ let $x$ be the invariant vector field with value $X\bmod\fr j$. It is Killing and preserves $H$, since its local flow is induced by right translations by $\exp(sX)$.

By Section~\ref{sec4}, there are a fixed invariant symmetric form $C$ and a two-cochain $\beta$ such that
\begin{equation*}
 \widehat H=\rho_C+d_{\fr l}\beta,\qquad
 \rho_C(X,Y,Z)=C(X,[Y,Z]).
\end{equation*}
Average $\beta$ to be invariant under $\fr k_0+\fr t$. For $X\in\fr k_0+\fr t$ we have
\begin{equation*}
 \iota_X\widehat H=d_{\fr l}\widetilde\alpha_X,\qquad
 \widetilde\alpha_X=-C(X,\cdot)-\iota_X\beta .
\end{equation*}
If $Z\in\fr j$, then $\widetilde\alpha_Z=0$ since it is a closed one-cochain on a perfect algebra. By skew-symmetry of $\beta$, it follows that $C(\fr j,\fr j)=0$ and $\widetilde\alpha_X(Z)=-2C(X,Z)$. Moreover $C(\fr t,\fr k_0)=0$ because $\fr k_0=[\fr k_0,\fr k_0]$.

For a basis $(Z_a)$ of $\fr z$, write
\begin{equation*}
 [u,v]=c(u,v)+\kappa_0(u,v)+\sum_a\kappa^a(u,v)Z_a,\qquad u,v\in\m,
\end{equation*}
where $c$ and $\kappa_0$ take values in $\m$ and $\fr k_0$, respectively. For $X\in\fr t$, set $\alpha_X=\widetilde\alpha_X|_\m$ and $Y_X=\alpha_X^\sharp$. On the local quotient consider the two-forms
\begin{equation*}
 F_X=\iota_xH,\qquad K_X=dx^\flat,\qquad E_X=d\alpha_X,\qquad G_X=\iota_{Y_X}H .
\end{equation*}
Restricting $d_{\fr l}\widetilde\alpha_X$ to $\m$, we obtain
\begin{equation}\label{formula24}
 L_X:=F_X-E_X=2\sum_a C(X,Z_a)\kappa^a,\qquad M_X:=K_X-G_X .
\end{equation}

We first prove the identities
\begin{equation}\label{formula25}
 \begin{aligned}
 |L_X|^2-|M_X|^2&=2|\Sym\nabla\alpha_X|^2,\\
 \langle L_X,M_Y\rangle&=\langle L_Y,M_X\rangle .
 \end{aligned}
\end{equation}
Here the norms on forms are exterior norms. Since $\fr l$ is unimodular, every invariant vector field has zero divergence. The adjoint identities for invariant tensors thus hold pointwise on the local quotient. For an invariant one-form $\omega$, $\delta\omega=0$, and the Bochner identity yields
\begin{align*}
 |d\omega|^2&=|\nabla\omega|^2+\Ric(\omega^\sharp,\omega^\sharp)\\
 &=|\Sym\nabla\omega|^2+\tfrac12|d\omega|^2+
 \tfrac12|\iota_{\omega^\sharp}H|^2 .
\end{align*}
Taking $\omega=x^\flat$ and $\omega=\alpha_X$, we get $|K_X|^2=|F_X|^2$ and $|E_X|^2-|G_X|^2=2|\Sym\nabla\alpha_X|^2$. Since $H$ is coclosed,
\begin{equation*}
 0=\langle H,d(x^\flat\wedge\alpha_X)\rangle
 =\langle K_X,G_X\rangle-\langle F_X,E_X\rangle .
\end{equation*}
Expanding the squares proves the first identity in \eqref{formula25}. Pairing $H$ with $d(x^\flat\wedge y^\flat)$ and $d(\alpha_X\wedge\alpha_Y)$ shows that $\langle F_X,K_Y\rangle$ and $\langle E_X,G_Y\rangle$ are symmetric in $X,Y$. By the Killing identity $\delta d y^\flat=2\Ric(y,\cdot)$,
\begin{equation*}
 \langle E_X,K_Y\rangle=2\Ric(Y_X,y)=\langle G_X,F_Y\rangle .
\end{equation*}
This proves the second identity. In particular $\ker L\subseteq\ker M$.

Now consider a smooth path of such data with $\fr k_0,\fr t,C$ fixed. At the time under consideration, say $s=0$, take the above $\m$ as a common complement. It is invariant under $\fr k_0+\fr t$, hence is reductive for all nearby isotropy algebras. Write a basis of the varying center as a graph
\begin{equation*}
 Z_a(s)=Z_a+s w_a+o(s),\qquad w_a\in\fr t\cap\m .
\end{equation*}
The cochains $\beta(s)$ can be chosen smoothly by a fixed right inverse on the image of $d_{\fr l}$ and averaging. Differentiating the projection onto $\m$ and the identity $\widetilde\alpha_{Z_a(s)}(s)=0$, we obtain
\begin{align*}
 \dot c&=-\sum_a\kappa^a\otimes w_a,\qquad
 \iota_{Z_a}\dot\beta=\widetilde\alpha_{w_a},\\
 \dot H&=d_c(\dot\beta|_\m)-\sum_a\kappa^a\wedge\alpha_{w_a}.
\end{align*}
For the last equality, expand $d_{\fr l}\dot\beta$ on three arguments in $\m$, using $\iota_Z\dot\beta=0$ for $Z\in\fr k_0$.

At fixed isotropy the metric contribution to $\dot S$ is $-\langle P,\dot g\rangle=0$ by the scalar curvature variation and unimodularity. The relative exact term has zero pairing with $H$. To compute the remaining terms, use the scalar curvature formula on the common reductive complement
\begin{equation*}
 \scal=-\tfrac14\sum_{i,j}|c(e_i,e_j)|^2-\tfrac12\tr_g B_{\fr l}|_\m .
\end{equation*}
The Killing term has no variation at fixed $g$. Since $K_{w_a}(u,v)=-g(w_a,c(u,v))$, the change of $c$ contributes $-\sum_a\langle\kappa^a,K_{w_a}\rangle$. The remaining term from the three-form contributes $\sum_a\langle\kappa^a,G_{w_a}\rangle$. Hence
\begin{equation}\label{formula26}
 \dot S=-\sum_a\langle\kappa^a,M_{w_a}\rangle .
\end{equation}

Restrict to a path along which the rank $r$ of the pairing $C:\fr t\times\fr z\to\R$ is constant. At $s=0$ choose the last basis vectors $Z_a$, $a>r$, to span $\fr z\cap\operatorname{rad}(C|_{\fr t})$. For such an $a$, there is a smooth curve in the varying kernel through $Z_a$ with derivative differing from $w_a$ by an element of $\fr z$. Since $C(\fr z,\fr z)=0$, we get $C(w_a,\fr z)=0$, whence $L_{w_a}=M_{w_a}=0$. For $a\le r$ choose $X^a\in\fr t$ such that $2C(X^a,Z_b)=\delta_{ab}$. By \eqref{formula24} and $\ker L\subseteq\ker M$,
\begin{equation*}
 L_{X^a}=\kappa^a,\qquad M_{w_a}=\sum_{b\le r}2C(w_a,Z_b)M_{X^b}.
\end{equation*}
Differentiating $C(Z_a(s),Z_b(s))=0$ shows that $(C(w_a,Z_b))$ is skew-symmetric. By \eqref{formula25}, $(\langle\kappa^a,M_{X^b}\rangle)_{a,b\le r}$ is symmetric. Substitution in \eqref{formula26} gives $\dot S=0$, also when $r=0$.

For fixed $\fr k_0,\fr t,\dim\fr z$ and $r$, these data form a semialgebraic set. Indeed one may use orthonormal frames for $\fr z$ and its complement with respect to $-B_{\fr l}$, introduce the inverse metric as an additional variable, and write the rank conditions by minors. The invariance, closedness, curvature and pullback class equations are polynomial in these variables and the coefficients of the tensors and of $\beta$. There are finitely many connected components, each joined by piecewise smooth semialgebraic paths. Hence there are finitely many values for these fixed choices.

There are only finitely many possibilities for $\fr k_0$ up to inner conjugacy by semisimple rigidity and the dimension bound. In its centralizer there are countably many closed tori up to conjugacy, since every such torus is conjugate into a fixed maximal torus and is determined there by a rational subspace of the integral lattice tensored with $\R$. Thus the full set of values of $S$ is countable. It is also semialgebraic. Indeed we can simply allow an arbitrary subalgebra $\fr j$ represented by an orthonormal frame and impose the original equations, without choosing $\fr t$. The projection theorem for semialgebraic sets applies to the resulting polynomial system, see \cite{BoCoRo1998}. A countable semialgebraic subset of $\R$ is finite.
\end{proof}

\begin{proof}[\textbf{Proof of Theorem~\ref{thm12} (iii)}]
Suppose $0<\ell<\infty$. By Proposition~\ref{prop53}, $T=\infty$. By \eqref{formula3}, $\mathcal D$ is integrable. Proposition~\ref{prop41} and the evolution equations bound $\mathcal D'$ uniformly for $t\ge1$, so $\mathcal D\to0$. Since $\tr_gP=S-h$, we obtain $h\to\ell$ and $\scal\to3\ell/2$. For any $t_j\to\infty$, apply Proposition~\ref{prop45} to the time translates. The limit satisfies $P=0$ and $\delta H=0$ at each time and is therefore stationary.

By Lemma~\ref{lem51} we can discard a Euclidean factor carrying zero torsion and use a compact semisimple transitive algebra $\fr l$ on the remaining local factor. Its dimension is at most $n(n+1)/2$, so it has only finitely many possible isomorphism types. Under the lifting in Proposition~\ref{prop45} the period on each fixed root subalgebra has norm in $\mathcal P\cup\{0\}$. The signed values on one root subalgebra in each simple ideal determine the absolute class. Thus only finitely many classes occur, and Proposition~\ref{prop81} proves the assertion.
\end{proof}

\begin{remark}\label{rem82}
The action in the finiteness assertion matters. On the two three-spheres of Example~\ref{ex191}, let $k$ be a positive integer and take the stationary pair
\begin{equation*}
 g_k=Q_1+k Q_2,\qquad H_k=\operatorname{vol}_{Q_1}-k\operatorname{vol}_{Q_2}.
\end{equation*}
Then $S_k=1+1/k$. Pull back by the diffeomorphism $F_k(a,b)=(ab^k,b)$ and conjugate the action accordingly. If $u_i$ are the two volume classes, then $F_k^*u_1=u_1+ku_2$ and $F_k^*u_2=u_2$. Indeed multiplication pulls the volume class back to the sum of the two classes by restriction to the two factors and the K\"unneth formula. Iterating and restricting to the diagonal proves the formula for the power map. Thus all the new pairs have the same de Rham class $u_1$, with infinitely many distinct positive stationary values.
\end{remark}

\subsection*{Convergence in a fixed invariant frame}
For case \textup{(iii)} of Theorem~\ref{thm12} one would like to know when local subsequential convergence can be replaced by convergence of the original solution. We first give two estimates. One controls infinitesimal symmetries by their lifts to the exact Courant algebroid. The other uses the change of presentation in Proposition~\ref{prop45}.

\begin{lemma}\label{lem83}
Let $G$ be compact and connected, acting transitively on $M$. Let $(g(t),H(t))$ be a $G$-invariant solution. Suppose $X$ is a fundamental vector field such that $\iota_XH(0)$ is exact. Then $|X|_{g(t)}$ is uniformly bounded on $M$ throughout the forward interval. This applies to every $X$ coming from $[\g,\g]$.
\end{lemma}

\begin{proof}
Since $\iota_XH'=d\iota_X\delta H$, exactness persists. Let $\xi$ be the primitive of $\iota_XH$ of least $L^2$ norm. It is orthogonal to closed forms and $\delta\xi=0$. It depends smoothly on time. Indeed one can start with a primitive at time zero and add $\int_0^t\iota_X\delta H\,dt$. Orthogonal projection onto coexact one-forms is smooth in the metric by Hodge theory, since the harmonic dimensions are constant. Alternatively one can restrict to the $G$-types of the fundamental fields. Their multiplicities are finite, since any equivariant map from a representation to one-forms is determined by its evaluation at $o$. Use the invariant probability measure $d\mu$, independent of $t$. Since $\xi'-\iota_X\delta H$ is closed, in the derivative of $\int_M(|X|^2+|\xi|^2)\,d\mu$ we may use $\xi'=\iota_X\delta H$. Put $\alpha=X^\flat$ and $W=\xi^\sharp$. By the Weitzenb\"ock formula,
\begin{align*}
 \int_M\Ric_g(X,X)\,d\mu&=\tfrac12\|d\alpha\|^2,\\
 \int_M\Ric_g(W,W)\,d\mu&=\tfrac12\|\iota_XH\|^2-\|\Sym\nabla\xi\|^2 .
\end{align*}
Here $|\nabla\xi|^2=|\Sym\nabla\xi|^2+|d\xi|_\wedge^2/2$. Integrating by parts, we obtain
\begin{equation*}
 \ip{\iota_X\delta_gH}{\xi}_{L^2}
 =\ip{H}{d(\alpha\wedge\xi)}_{L^2}
 =\ip{\iota_WH}{d\alpha}_{L^2}-\|\iota_XH\|^2 .
\end{equation*}
Consequently
\begin{equation}\label{formula27}
 \frac{d}{dt}\int_M(|X|^2+|\xi|^2)\,d\mu
 =-\|d\alpha-\iota_WH\|_{L^2}^2-2\|\Sym\nabla\xi\|_{L^2}^2 .
\end{equation}
Here we used $g'=-2P$ and $H^2(X,X)=2|\iota_XH|_\wedge^2$.

All translates of $X$ have the same exactness property. Take an orthonormal basis of their span for a fixed $G$-invariant inner product. The sum of the squared lengths of the fields in this basis is constant in space and bounded by the sum of the initial energies. This proves the first assertion. For fundamental fields $Y,Z$, $d\iota_Y\iota_Z H=\iota_{[Y,Z]}H$ by invariance and closedness. This proves the last assertion.
\end{proof}

\begin{proposition}\label{prop84}
Suppose an immortal homogeneous solution has an accumulation point in the space of invariant pairs on a compact homogeneous space, with the action fixed and the limiting metric positive definite. Then the solution converges smoothly in the original marking to a Bismut--Ricci flat pair. More generally, if one local limit in Theorem~\ref{thm12}\textup{(iii)} has no Euclidean factor, then $M$ is compact and this conclusion holds.
\end{proposition}
\begin{proof}
In the first assertion we can use the compact closure of the connected transitive action and work in the invariant affine class. On this finite dimensional space $S$ is analytic, and integration of the scalar variation against normalized volume gives
\begin{equation*}
 dS(u,dv)=-\ip Pu-\ip{\delta H}v_\wedge .
\end{equation*}
By a fixed right inverse to $d$ on its image and \eqref{formula3}, near the accumulation point we have $|dS|+|(g',H')|\le C\sqrt{S'}$ in fixed Euclidean coordinates. Write $\ell$ for the limiting value. The trajectory through the accumulation point has constant $S$ by continuous dependence. Thus the point is critical. By the gradient inequality~\cite{Lo1965}, $(\ell-S)^{1-\theta}\le C|dS|$ in a neighborhood, for some $0<\theta\le1/2$. Hence, unless the flow is stationary,
\begin{equation*}
 -((\ell-S)^\theta)'\ge c|(g',H')| .
\end{equation*}
Choose a return so close to this point that the available length is smaller than the distance to the boundary of the neighborhood. The solution remains there and has finite length. Equation~\eqref{formula3} proves the assertion about its limit.

For the second assertion take the bounded local presentations of Proposition~\ref{prop45} along the given sequence $t_j$. The germ at the base point is independent of the presentation up to isometry, by passing to normal coordinates and taking a subsequence of orthogonal changes of frame. By Lemma~\ref{lem51} a compact semisimple algebra $\fr l$ acts transitively on the limiting germ. Lift its inclusion by Proposition~\ref{prop45} to homomorphisms into the original algebra. Write $q_j:\fr l\to T_oM$ for their evaluations. The forms $q_j^*g(t_j)$ converge to one of rank $n$, so $q_j$ is onto for large $j$. The integrated simply connected compact group has a compact open orbit, hence is transitive and $M$ is compact.

Fix one such action. By Lemma~\ref{lem83}, $g(t)\le Cg(0)$ since the fields span the tangent space. The homomorphisms above take values in the Lie algebra of the compact isometry group of $g(0)$. They are bounded in this fixed algebra by the finite conjugacy argument of Section~\ref{sec4}. Thus $\|q_j\|_{g(0)}\le C$. On $(\ker q_j)^\perp$ in a fixed background metric we have $q_j^*g(t_j)\ge c\Id$ by the rank assertion. It follows that $g(t_j)\ge c' g(0)$. The upper metric bound and the bound on $h$ bound $H(t_j)$ in the original frame. We have obtained an interior accumulation point, so the first assertion applies.
\end{proof}

\begin{proposition}\label{prop85}
For any immortal invariant solution on a compact homogeneous space with fixed normal homogeneous metric $Q_0$, there is a constant $c>0$ such that
\begin{equation*}
                        g(t)\ge \frac{c}{1+t}Q_0\qquad(t\ge0).
\end{equation*}
\end{proposition}
\begin{proof}
By uniform equivalence on the compact manifold we may replace $Q_0$ by a normal homogeneous metric for an effective compact connected transitive group preserving the solution. Put $\fr s=[\g,\g]$ and $\fr z=\fr z(\g)$. If $\fr s=0$ the metric is nondecreasing. Otherwise we prove that the Ricci quotient in any least eigendirection is at most $Cx_1$ in the notation of \eqref{formula22}. By Propositions~\ref{prop41} and~\ref{prop53} it suffices to consider sequences $t_j\to\infty$ with $x_1\to0$.

Apply the proof of Proposition~\ref{prop45} to the translates at these times. Write $(\fr a_j,\fr v_j)$ for the final bounded presentations, $i_j$ for the inclusions of $\g$ and $g_j^*$ for the modified metrics at the reference time. The metrics are uniformly equivalent to $g(t_j)$ with ratio tending to one. At every step the added torus acts by derivations on the preceding algebra. A semisimple ideal is preserved by derivations, since it equals its commutator and the derivation identity maps that commutator into the ideal. It follows that $i_j\fr s$ is an ideal of $\fr a_j$ and
\begin{equation*}
 [\fr v_j,\fr v_j]=i_j[\k,\k],\qquad
 B_{\fr a_j}(i_jX,i_jY)=B_{\fr s}(X,Y)\quad(X,Y\in\fr s).
\end{equation*}
For the second equality $i_j\fr s$ acts trivially on the quotient by this ideal.

We claim $\|i_j|_{\fr s}\|\le C$ in the final frames. By Lemma~\ref{lem83} the corresponding fundamental fields are bounded on $M$ in $g_j^*$. They are Killing fields for these metrics. Along a unit geodesic each such field $Y$ satisfies $|Y''|\le C|Y|$ in a parallel frame by the curvature bound. Integration on a unit interval bounds $|Y'(0)|$. In the final presentation the tangent component is $Y_o$, and the covariant derivative at $o$ is the sum, up to the sign convention on fundamental fields, of the isotropy action and the Nomizu operator of this tangent component. The latter is bounded by the bracket bound. The isotropy is measured by its faithful skew action, proving the claim.

Every element of $\fr a_j$ acts by an inner derivation on $i_j\fr s$. Project along its centralizer onto this ideal and identify it with $\fr s$, obtaining a homomorphism $p_j$. Then
\begin{equation*}
 B_{\fr s}(p_jU,X)=B_{\fr a_j}(U,i_j X),\qquad
 p_j i_j E=E_{\fr s}.
\end{equation*}
Hence $\|p_j\|\le C$. The compact algebra $p_j\fr v_j$ has derived algebra $[\k,\k]$ and center $\fr t_j$ orthogonal to it. For $E\in\m_0$ its component $E_{\fr s}$ is orthogonal to $[\k,\k]$. Decomposing $i_jE$ into its isotropy and tangent components and projecting, we get
\begin{equation*}
 \dist_{Q_0}(E,\fr z+\fr t_j)\le C |E|_{g_j^*}\le C'|E|_{g(t_j)}.
\end{equation*}
The subspace $\fr z+\fr t_j$ is abelian. Project each $E_i$ of \eqref{formula22} orthogonally onto it. The remainder has norm at most $\min\{1,C'\sqrt{x_i}\}$. In the expansion of $Q_0([E_i,E_k],E_l)$ all terms with two projected vectors vanish by alternation. Thus $|a_{ikl}|\le C\sqrt{x_kx_l}$ for $i<k<l$. As in Lemma~\ref{lem63}, $u_1=0$ for $x_1$ small. Discarding the negative summands in \eqref{formula22} gives $r_1\le C x_1$. This holds with a uniform constant along the solution, since otherwise we could start with a sequence with $r_1/x_1\to\infty$. Now $x_1'\ge-2Cx_1^2$ almost everywhere. Integration proves the assertion.
\end{proof}

\section{Steady solitons and gradient shrinkers}\label{secshrink}

For a homogeneous soliton \eqref{formula13}, evaluation of \eqref{formula12} along its normalized orbit gives
\begin{equation*}
 2|P|^2+|\delta H|_\wedge^2=2\lambda S .
\end{equation*}
Indeed the orbit is obtained by pulling back the pair by the flow of $-X$. Thus every homogeneous steady soliton is Bismut--Ricci flat. The converse follows by taking $X=0$. For a shrinker even the vanishing of $X$ leaves the equation $d\delta H=2\lambda H$. We shall see that the corresponding eigenspace plays a role in both the structure of solitons and the existence of ancient solutions.

Consider first the gradient case. For the role of invariant Hessians in homogeneous soliton equations see Petersen and Wylie~\cite{PeWy2022}. The second equation of \eqref{formula13} determines the possible eigenvalues of the Hessian on the flat factor.

\begin{theorem}\label{thm91}
Let $(M,g,H)$ be a connected homogeneous gradient shrinking generalized Ricci soliton with $X=-\nabla f$ for a globally defined function $f$. Then $M$ is the Riemannian product
\begin{equation*}
 N\times\R^r_w\times\R^\ell_u,\qquad
 f=\lambda|w|^2+\tfrac{\lambda}{2}|u|^2,\qquad
 H=\alpha+\sum_{i=1}^r\omega_i\wedge dw^i ,
\end{equation*}
after a translation and addition of a constant to $f$. Here $N$ is compact homogeneous and a compact connected transitive group of isometries of $N$ preserves $\alpha,\omega_i$. On $N$ the equations are
\begin{align}
 d\alpha=0,\quad d\delta_N\alpha&=2\lambda\alpha,\quad
 d\omega_i=\delta_N\omega_i=0,\label{formula28}\\
 \ip{\omega_i}{\omega_j}_\wedge&=2\lambda\delta_{ij},\qquad
 \ip{\iota_Y\alpha}{\omega_i}_\wedge=0,\label{formula29}\\
 \Ric_N(Y,Z)&=\lambda g_N(Y,Z)+\tfrac12\ip{\iota_Y\alpha}{\iota_Z\alpha}_\wedge
 +\tfrac12\sum_i\ip{\iota_Y\omega_i}{\iota_Z\omega_i}_\wedge .\label{formula30}
\end{align}
Conversely every such set of data gives a homogeneous gradient shrinker. In particular
\begin{equation*}
 h=|\alpha|_\wedge^2+2\lambda r,\qquad
 S=\lambda(\dim N+r)+|\alpha|_\wedge^2 .
\end{equation*}
\end{theorem}
\begin{proof}
Use the de Rham decomposition of the universal cover $N_0\times\R^d$, with the entire Euclidean factor displayed. The connected lift of a transitive group is transitive. For every element $\phi$ of this group, $f\circ\phi-f$ has parallel gradient since the Hessian is invariant. This gradient is tangent to $\R^d$. Thus $v=\nabla_{N_0}f$ is invariant and both $|v|$ and $\tr_{N_0}\nabla^2 f$ are constant. The Bochner formula on each slice gives
\begin{equation*}
 0=|\nabla^2_{N_0}f|^2+\Ric_{N_0}(v,v).
\end{equation*}
Since $\nabla^2 f(v,v)=0$, the soliton equation gives $\Ric_{N_0}(v,v)\ge\lambda|v|^2$. It follows that $v=0$. Hence $\Ric_{N_0}\ge\lambda g_{N_0}$ and $N_0$ is compact by the Bonnet--Myers theorem.

The Euclidean Hessian has constant trace and constant norm. Each coefficient is a bounded harmonic function, hence constant. In orthogonal coordinates $z_i$, after translation, we have
\begin{equation*}
 f=\tfrac12\sum_i a_i z_i^2,\qquad
 a_i=\lambda+\tfrac12|\iota_{\partial_i}H|_\wedge^2\ge\lambda .
\end{equation*}
Write $H=\sum_I H_I(y,z)\wedge dz^I$. A component containing an index with $a_i=\lambda$ vanishes. The positive Hodge Laplacian splits on a product. Since $H$ is closed, its equation becomes
\begin{equation}\label{formula31}
 \left(\Delta_{d,N_0}-\sum_j\partial_j^2+\sum_j a_j z_j\partial_j\right)H_I
       =\left(2\lambda-\sum_{i\in I}a_i\right)H_I .
\end{equation}
The zeroth order terms on the right come from $\mathcal L_{\nabla f}dz^i=a_i dz^i$.

The operator on the left is nonnegative in $L^2(dV_{N_0}e^{-f}dz)$. More precisely, for a square integrable eigensection $u$ of eigenvalue $\gamma$, testing against $\chi^2 u$ gives
\begin{equation*}
 \|d_N(\chi u)\|_2^2+\|\delta_N(\chi u)\|_2^2+
 \|\partial_z(\chi u)\|_2^2
 =\gamma\|\chi u\|_2^2+\||d\chi|u\|_2^2
\end{equation*}
for a compactly supported Euclidean cutoff. Taking $\chi=1$ on balls of increasing radius $R$ with $|d\chi|\le C/R$ proves the assertion and gives square integrability of the first derivatives in $z$. Each $H_I$ is bounded and hence square integrable. If $|I|\ge2$ and the component is nonzero, its eigenvalue is strictly negative, a contradiction. For $I=\{i\}$ with $a_i>\lambda$, differentiation in $z_j$ gives an eigensection $\partial_j H_i$ of eigenvalue $2\lambda-a_i-a_j<0$. Hence $H_i=\omega_i(y)$. Now $dH=0$ gives $\partial_i H_\varnothing=\pm d_N\omega_i$, independent of $z$. Boundedness implies that both sides vanish. Thus $H_\varnothing=\alpha(y)$.

For $a_i>\lambda$ the closed nonzero two-form $\omega_i$ has eigenvalue $2\lambda-a_i<\lambda$. If it were positive, $\delta_N\omega_i$ would be a nonzero one-form of the same eigenvalue. This contradicts the Weitzenb\"ock formula for one-forms and $\Ric_{N_0}\ge\lambda g_{N_0}$. Consequently $a_i=2\lambda$ and $\omega_i$ is harmonic. Substitution in the three blocks of the metric equation gives \eqref{formula29} and \eqref{formula30}, and \eqref{formula31} gives \eqref{formula28}.

It remains to descend the splitting. The connected lifted group acts on $N_0$ by isometries homotopic to the identity. It fixes each harmonic form by uniqueness of the harmonic representative. Thus the rotation on the $w$-space is trivial by \eqref{formula29}, and the group preserves $\alpha$. Every deck transformation preserves $f$ and fixes the origin in its Euclidean action. It also commutes with the connected lifted group, since conjugation acts continuously on the discrete deck group. The projections of the translates of any point $(y,0)$ exhaust $\R^d$. Commutation shows that the deck transformation fixes all these projections. Hence the deck group acts only on $N_0$, where it is finite. The tensors descend, and the closure of the projected connected transitive group on $N$ is compact. This proves the global assertion. Conversely the displayed product satisfies \eqref{formula13} by direct substitution. Finally tracing \eqref{formula30} gives $\scal_N=\lambda\dim N+3|\alpha|_\wedge^2/2+2\lambda r$, proving the formulas.
\end{proof}

\begin{corollary}\label{cor92}
We have $r\le b_2(N)\le\lfloor\dim N/2\rfloor$. If $\dim N=2r$, the soliton is a product of $r$ copies of the cylinder of Li and Ye~\cite[Example~4.2]{LiYe2026} at the same scale and a Gaussian factor.
\end{corollary}
\begin{proof}
The forms $\omega_i$ are independent and harmonic. The derived subgroup of a compact connected transitive group acts transitively on $N$. Indeed the space of its orbits is a torus, and the fibration induces a surjection on fundamental groups, whereas $\pi_1(N)$ is finite. Write $N=L/J$ for the effective semisimple action. Average any closed two-form over $L$ without changing its class. Its pullback to $\fr l$ equals $d\xi$ for a unique $\xi\in\fr l^*$ by the Whitehead lemmas. This covector is $\Ad(J)$-invariant by uniqueness. Its restriction to $\fr j$ annihilates $[\fr j,\fr j]$ and is independent of the invariant representative, by averaging a primitive. If the restriction vanishes, $\xi$ descends to a primitive on $N$. Thus $H^2(N,\R)$ injects into $\fr z(\fr j)^*$. Faithfulness of the isotropy gives the bound by the rank of $\mathfrak{so}(\dim N)$.

In the equality case with $\dim N=2r>0$, the center of $\fr j$ maps onto a maximal toral algebra of $\mathfrak{so}(2r)$ and hence $\fr j$ is itself abelian. Now $\dim\fr l=3r$ and $\operatorname{rank}\fr l\ge r$. A compact semisimple algebra has dimension at least three times its rank, with equality only for products of $\mathfrak{su}(2)$, by counting the positive roots. Therefore $J^0$ is a maximal torus and $L/J^0=(S^2)^r$. The group $J/J^0$ acts by a subgroup of the Weyl group, changing signs on the degree two generators. Since $b_2(N)=r$ it is trivial. The independent rotations on the tangent two-planes force the metric to be a product and $\alpha=0$. After an orthogonal change of the $w$ coordinates the $\omega_i$ are $\sqrt{2\lambda}$ times the factor area forms. Equation~\eqref{formula30} gives curvature $2\lambda$ on each sphere.
\end{proof}

If $M$ is compact, Theorem~\ref{thm91} gives $r=\ell=0$. In this case $f$ is constant and the question is whether \eqref{formula28} and \eqref{formula30} admit $\alpha\ne0$. On a compact homogeneous space of dimension at most four the answer is negative. In dimension three an invariant top form is parallel on the oriented cover. In dimension four a nonzero invariant three-form would give a nowhere zero one-form by duality on the simply connected compact cover. Its Euler characteristic is $2+b_2>0$, a contradiction. We return to higher dimensions in Section~\ref{secflag}.

\section{Ancient solutions, breathers and the invariant heat operator}\label{secancient}

We return to the normalized equation \eqref{formula9} with $\lambda=1/2$. Throughout this section $M=G/K$ and $G$ is compact and connected. We keep the marking of $M$ fixed, so precompactness means precompactness in the open cone of invariant metrics times the space of invariant closed three-forms. We write $s=-\log(-t)$ when the final time is zero.

A breather is a solution for which $(g(t_2),H(t_2))=a\phi^*(g(t_1),H(t_1))$ for $t_2>t_1$, a diffeomorphism $\phi$ and $a>0$. It is shrinking if $a<1$. In this case put the time origin at $(t_2-at_1)/(1-a)$. The normalized endpoints then differ by pullback alone. If $a=1$ we call the breather steady. For a steady breather, monotonicity of $S$ implies stationarity. Also, on any homogeneous ancient solution of the unnormalized equation, $S\ge0$ by Proposition~\ref{prop41} with the initial time tending to $-\infty$. If equality holds at one time, the solution is stationary by \eqref{formula3} and uniqueness.

\subsection*{An integral identity}
Put $\mathcal E^3=d\Omega^2(M)^G$. For an invariant metric define
\begin{equation*}
 \nu(g)=\min_{0\ne B\in\mathcal E^3}
       \frac{|\delta_g B|_\wedge^2}{|B|_\wedge^2},
\end{equation*}
taking the value $+\infty$ if $\mathcal E^3=0$. This is the first eigenvalue of $d\delta_g$ on $\mathcal E^3$. It is positive, since an exact harmonic form vanishes. Brackets give a convenient way of computing it. In orthonormal frames it is the square of the smallest positive singular value of $d_c$ on the invariant two-forms.

\begin{proposition}\label{prop101}
Along \eqref{formula9} with $\lambda=1/2$ one has
\begin{equation}\label{formula32}
 \frac{d}{ds}\big(S+\log\operatorname{Vol}(g)\big)
 =\tfrac12|\dot g|^2+|\delta H|_\wedge^2-h .
\end{equation}
If the forward orbit is precompact then $H$ is exact. If $\nu(g)\ge1$ throughout such an orbit, every limit point is stationary for the normalized equation. If the forward orbit is precompact and $\liminf_{s\to\infty}\nu(g(s))>1$, the pair converges in the fixed marking to $(g_\infty,0)$ with $2\Ric_{g_\infty}=g_\infty$.

For a shrinking breather with exact torsion, if $\nu(g)\ge1$ on the normalized period, the normalized pair is stationary. In particular every other such breather has $\nu(g)<1$ somewhere on the period.
\end{proposition}

\begin{proof}
Since $\tr P=S-h$, the derivative of $\log\operatorname{Vol}$ equals $n/2-S+h$. Adding $\dot S=2|P|^2+|\delta H|_\wedge^2-S$ gives \eqref{formula32}. The class satisfies $[H(s)]=e^{s-s_0}[H(s_0)]$, proving the exactness assertion. Under the weak spectral inequality the left hand side is nonnegative. At a limit point the function is constant along the forward trajectory through that point. Thus $\dot g=0$, and equality in the Rayleigh quotient gives $d\delta H=H$, including the case $H=0$. Integration between the two normalized breather times gives the same conclusion, since volume and $S$ agree at the endpoints.

Suppose now $\nu\ge1+\epsilon$ on a tail. Integration gives $\int^\infty(|\dot g|^2+h)\,ds<\infty$. Variation of the three inverse metrics and the equation for $H$ imply
\begin{equation*}
 \dot h\le(-2\epsilon+C|\dot g|)h .
\end{equation*}
Cauchy--Schwarz gives exponential decay of $h$. To show convergence of $g$ let $F(g)=\scal_g+\log\operatorname{Vol}(g)$. With the pointwise metric on invariant symmetric tensors, $\operatorname{grad}F=g/2-\Ric_g$, since the integral of the divergence terms vanishes. Hence
\begin{equation*}
 \dot g=2\operatorname{grad}F+E,\qquad |E|\le C e^{-\sigma s}
\end{equation*}
for some $\sigma>0$. For $b>0$ large put $J(s)=F(g(s))-b e^{-2\sigma s}$. Then $J'\ge|\operatorname{grad}F|^2+e^{-2\sigma s}$. It has a finite limit $L$ and $F=L$ on the compact limit set of critical points. Applying the analytic gradient inequality~\cite{Lo1965} at a finite cover of this set gives, for some $0<\theta\le1/2$,
\begin{equation*}
 (L-J)^{1-\theta}\le C\big(|\operatorname{grad}F|+e^{-\sigma s}\big).
\end{equation*}
Thus $-((L-J)^\theta)'\ge c|\dot g|$. Finite length and precompactness prove convergence.
\end{proof}

For a periodic normalized solution, \eqref{formula32} also gives
\begin{equation*}
 \int_0^p\big(h-|\delta H|_\wedge^2\big)\,ds
       =\tfrac12\int_0^p|\dot g|^2\,ds
\end{equation*}
over any period $p$. In the absence of torsion the right hand side must vanish. For the examples in Section~\ref{secflag} it is strictly positive.

\subsection*{The soliton vector field on a compact quotient}
It is useful to distinguish two obstructions to a compact homogeneous shrinker having constant potential. One is determined by the invariant heat operator. The other involves the action of the invariant vector fields. We normalize $\lambda=1/2$.

\begin{proposition}\label{prop102}
Let $(g,H)$ be a homogeneous shrinking soliton on $G/K$. Average its vector field over $G$ and call the resulting field $Z$. Set $U_1=\mathcal L_Zg$ and let $B$ be the invariant primitive of $H$ perpendicular to closed invariant two-forms. If $H_\mu$ are the spectral components of $H$ for $d\delta$ on $\mathcal E^3$, then
\begin{align}
 \tfrac12|U_1|^2
 &=h-|\delta H|_\wedge^2
 =\sum_\mu(1-\mu)|H_\mu|_\wedge^2 ,\label{formula33}\\
 -\tfrac12\ip{B^2}{U_1}
 &=\tfrac12|U_1|^2+\sum_\mu\frac{(1-\mu)^2}{\mu}|H_\mu|_\wedge^2 ,\label{formula34}
\end{align}
where $B^2(Y,W)=\ip{\iota_YB}{\iota_WB}$. The field in the soliton equation can be taken to be zero if $\nu(g)\ge1$, if $H$ belongs to a single eigenspace, or if $B^2$ is divergence free.
\end{proposition}
\begin{proof}
The averaged equations are $2P=g+U_1$ and $d\delta H=H+\mathcal L_ZH$, so $H=d(\delta H-\iota_ZH)$. Homogeneity and compactness imply $\operatorname{div}Z=0$. The normalized orbit is a pullback by the flow of $-Z$, and \eqref{formula32} gives \eqref{formula33}. Let $\Pi$ denote the orthogonal projection onto the complement of closed invariant two-forms. Then
\begin{equation*}
 B=\sum_\mu\mu^{-1}\delta H_\mu,\qquad
 T=\delta H-B=\Pi\mathcal L_ZB,\qquad
 \ip{B}{\delta H}_\wedge=h.
\end{equation*}
The second equality follows by applying $d$ and using $[d,\mathcal L_Z]=0$. Differentiation of the constant function $|B|_\wedge^2$ along $Z$ gives
\begin{equation*}
 \tfrac12\ip{B^2}{U_1}=\ip{B}{\mathcal L_ZB}_\wedge
 =h-|B|_\wedge^2 .
\end{equation*}
Since $|T|_\wedge^2=|\delta H|_\wedge^2-2h+|B|_\wedge^2$, expansion in eigenspaces gives \eqref{formula34}.

If $U_1=0$, \eqref{formula34} gives $d\delta H=H$, so zero is an admissible vector field. This proves the assertions concerning $\nu$ and the divergence of $B^2$, in the latter case by integration by parts. If $H=H_\mu\ne0$, then $\mathcal L_Z H=(\mu-1)H$. The flow of $Z$ belongs to the compact group of equivariant diffeomorphisms $N_G(K)/K$, as is seen by evaluation at $o$. Its action on the invariant forms is bounded for all positive and negative times. Hence $\mu=1$ and \eqref{formula33} gives $U_1=0$.
\end{proof}

In particular, a compact homogeneous shrinker admitting no constant potential would involve at least two distinct eigenvalues, one strictly less than one. The solutions with nonzero torsion in Theorem~\ref{thm16} have constant potential.

\subsection*{The backward limit at an Einstein metric}
There is a complementary use of the same eigenvalues. The normalized equation is analytic on the fixed space of invariant pairs. At $(g_E,0)$ with $2\Ric_{g_E}=g_E$, its linearization on the invariant metric variations and $\mathcal E^3$ is
\begin{equation}\label{formula35}
 (\Id-2D\Ric_{g_E})\ \oplus\ (\Id-d\delta_{g_E}).
\end{equation}
The terms coupling the variables vanish since the metric equation is quadratic in $H$ and the form equation is homogeneous in $H$. Both blocks are self-adjoint by the preceding gradient formula and invariant adjunction.

\begin{proposition}\label{prop103}
Suppose \eqref{formula35} is invertible. Let $i_E$ be the number of positive eigenvalues of its metric block and $k_E$ the number of eigenvalues of $d\delta_{g_E}$ on $\mathcal E^3$ less than one, counted with multiplicities. Then the local unstable manifold has dimension $i_E+k_E$. Its copies at sufficiently negative times give local charts for the germs at $-\infty$ of invariant ancient solutions of exact class such that
\begin{equation}\label{formula36}
 (-t)^{-1}(g,H)(t)\longrightarrow(g_E,0)\qquad(t\to-\infty).
\end{equation}
The solutions with $H=0$ form a submanifold of codimension $k_E$. All remaining solutions are not self-similar and develop finite-time singularities.
\end{proposition}
\begin{proof}
Apply the unstable manifold theorem~\cite{HiPuSh1977} to \eqref{formula35} and to its invariant subsystem $H=0$. In the graph description, projection to the positive eigenspace of the full system restricts to the corresponding projection for the subsystem, by backward uniqueness. The parameter $s$ runs to $-\infty$ precisely when $t\to-\infty$. For every germ there is an integer $j$ such that at time $s=-j$ its normalized value belongs to the local unstable manifold and its whole earlier orbit stays in the coordinate neighborhood. Evaluation at $-j$ gives a chart, and the overlap maps are the finite time solution maps by uniqueness. No quotient by translation of $t$ is taken. If $H$ vanishes once, uniqueness implies that it vanishes identically. On a self-similar solution the ratio $h/S$ is constant wherever $S>0$. In \eqref{formula36} the ratio tends to zero, and $S$ is positive for sufficiently negative $t$. Finally every three-form period vanishes. Proposition~\ref{prop53} with $s_*=0$ gives the finite singular time.
\end{proof}

Even without hyperbolicity, if $\nu(g_E)>1$, every solution of exact class satisfying \eqref{formula36} has zero torsion. Indeed $\dot g\to0$ in the normalized equation and $\dot h\le-\epsilon h$ for $s$ sufficiently negative. Integrating from $-\infty$ proves the assertion.

\section{The nilradical and the soliton equation}\label{sec7}

In this section, we prove the harmonicity of the torsion of a homogeneous expanding generalized Ricci soliton. We also show that the symmetric endomorphism determined by the soliton equation extends to a derivation of the Lie algebra of the full group of symmetries. These solitons arise in Theorem~\ref{thm12}\textup{(ii)}, where the curvature and torsion tend to zero and we study the geometry at the scale $\sqrt t$.

Let $(M,g,H)$ be a connected homogeneous solution of \eqref{formula2}, where $a>0$. Set $I=\Isom(M,g,H)^0$ and fix $o\in M$. The group $I$ acts transitively, since its orbits have the same dimension as the orbits of the full group. In the first lemma we take $G=I$ and $K=I_o$. We write $\g=\k\oplus\m$, where $\m=\k^{\perp_{B_\g}}$, and identify $\m$ with $T_oM$. Put $\eta=H_o$ and $R=P^\sharp_o$.

\begin{lemma}\label{lem111}
There is a derivation $D$ of $\g$ vanishing on $\k$ and preserving $\m$ such that
\begin{equation}\label{formula37}
 R=-a\Id+\Sym D,\qquad d_c(\delta_g H)_o=-2a\eta-\theta(D)\eta .
\end{equation}
Here and below, the restriction of a derivation to $\m$ is denoted by the same letter. The one-parameter group with differential $e^{tD}$ is defined on $I$ and fixes $K$ pointwise.
\end{lemma}

\begin{proof}
Apply Theorem~\ref{thm33} with $\lambda=-a$.
\end{proof}

In what follows, we work with any effective transitive presentation for which \eqref{formula37} holds. Only compact embeddedness of $\k$ in $\g$ is needed in the Lie algebra computations. A derivation preserving $\k$ can be taken to vanish on $\k$ in \eqref{formula37}. In fact, its restriction to $[\k,\k]$ is inner. On the center of $\k$, the induced one-parameter group permutes the finite set of weights of the complexified isotropy representation and thus fixes every weight. These weights separate the points of the center by faithfulness. It suffices to subtract $\ad Z$ for some $Z\in\k$, since its tangent action is skew-symmetric and preserves $\eta$.

We first remove the terms in \eqref{formula37} involving the mean curvature vector. Set
\begin{equation*}
 \xi=\beta_\eta=d_c^\dagger\eta,\qquad
 \bar D=D+\ad U,\qquad
 A_s=\Sym(\bar D|_{\m}).
\end{equation*}
Recall from Section~\ref{sec2} that $[U,\k]=0$, $(\delta_g H)_o=\xi+\iota_U\eta$ and $d_c\iota_U\eta=\theta(V)\eta$, where $V=\ad U|_\m$. Thus $\bar D$ vanishes on $\k$ and preserves $\m$. With $A=B_\g|_{\m}^{\sharp}$, we obtain
\begin{equation}\label{formula38}
 M_c-\tfrac12 A-\tfrac14(\eta^2)^\sharp=-a\Id+A_s,\qquad
 d_c\xi+\theta(\bar D)\eta=-2a\eta .
\end{equation}
We will show separately that $A_s$ and $\Sym V$ extend by zero on $\k$ to derivations of $\g$. The first part follows from an identity on the double of $\m$. To prove the second part we need the action of the center of a reductive complement of the nilradical.

As in Section~\ref{sec2}, let $E=\m\oplus\m^*$, let $J$ interchange the two summands and write $q(x,y)=\ip{Jx}{y}$. We use the relative tensor $b$ of Proposition~\ref{prop23}, and write $4\ip{M_b}{T}=\ip{\Theta(T)b}{b}$, with the full contraction inner product. Put
\begin{equation*}
 L=\begin{pmatrix}\bar D&0\\-K_\xi&2a\Id-\bar D^t\end{pmatrix},\qquad
 F=\Sym L,\qquad \mathcal B=\diag(A,0).
\end{equation*}

\begin{lemma}\label{lem112}
We have $\Theta(L)b=0$, $F+JFJ=2a\Id$ and
\begin{equation}\label{formula39}
 F=a\Id+\pr_q\big(\tfrac23 M_b-\mathcal B\big),\qquad
 \pr_q(T)=\tfrac12(T-JTJ)\quad (T=T^t).
\end{equation}
\end{lemma}

\begin{proof}
Since $\bar D$ is a derivation of $c$, the remaining condition for $\Theta(L)b=0$ is the vanishing of the covector component on two vectors. Evaluating the contribution of the lower left block at $x,y,z\in\m$, we obtain
\begin{equation*}
 -\xi(c(x,y),z)+\xi(x,c(y,z))-\xi(y,c(x,z))=d_c\xi(x,y,z).
\end{equation*}
The diagonal blocks contribute $2a\eta+\theta(\bar D)\eta$. Thus the assertion follows from \eqref{formula38}. The formula for $F+JFJ$ follows by transposition. Finally, by \eqref{formula38}, $F-a\Id$ is the operator $\mathcal R$ of Proposition~\ref{prop23}. Thus \eqref{formula39} follows from \eqref{formula6} by orthogonal projection.
\end{proof}

\subsection*{A nilpotent quotient of the double}
The tensor $b$ need not satisfy the Jacobi identity. We now pass to a Lie algebra quotient in order to apply the weight estimate for nilpotent quadratic Lie algebras. Let $\n$ be the nilradical of $\g$. All adjoint operators preserve the lower central series of $\n$, and $\ad(\n)$ acts trivially on the successive quotients and on $\g/\n$. Hence $B_\g(\n,\g)=0$, $\n\subseteq\m$ and $\kappa(\n,\m)=0$. Set
\begin{equation*}
 \mathfrak h=\m\ominus\n,\qquad W=\n\oplus\n^*,\qquad
 E=\mathfrak h\oplus W\oplus\mathfrak h^*.
\end{equation*}
Extend $\eta$ by zero on $\k$ to $\widehat\eta$ on $\g$. By $d_c\eta=0$ and $\k$-invariance, $d_\g\widehat\eta=0$. In the $\widehat\eta$-twisted cotangent Lie algebra of $\g$, the quotient of ideals
\begin{equation*}
 (\n\oplus\g^*)/\operatorname{ann}(\n)\simeq W
\end{equation*}
has the cotangent bracket of $\n$ twisted by $\eta|_{\n}$. Denote this quotient bracket by $w$. It is nilpotent by Engel's theorem, since each adjoint operator is block triangular with nilpotent diagonal blocks. The restriction $q_W$ of $q$ is invariant under this bracket.

Fix an orthonormal basis $b_1,\ldots,b_r$ of $\mathfrak h$. For $y\in\g$, put $V_y=\ad y|_{\n}$. Write $V_i=V_{b_i}$ and $\alpha_i=(\iota_{b_i}\eta)|_{\n}$. The operators induced by the adjoint actions of $b_i$ on the quotient are
\begin{equation}\label{formula40}
 T_i=\begin{pmatrix}V_i&0\\K_{\alpha_i}&-V_i^t\end{pmatrix}
 \in\Der(w)\cap\mathfrak{so}(q_W).
\end{equation}
The quotient $(\n\oplus\m^*)/\mathfrak h^*$ for the tensor $b$ has the same bracket $w$. Since $\bar D$ preserves $\n$, $L$ preserves both spaces defining this quotient. By Lemma~\ref{lem112}, it induces $L_0\in\Der(w)$ with $L_0-a\Id\in\mathfrak{so}(q_W)$. This proves the derivation property of $T_i$ and $L_0$ without using a Jacobi identity for $b$.

For a self-adjoint operator $T$, denote by $E_{\ge 0}(T)$ the sum of its eigenspaces corresponding to nonnegative eigenvalues.

For the action of the general linear group on nilpotent brackets, the positivity of the endomorphism associated with a weight was proved by Lauret~\cite[Lemma~2.17]{La2010}. Here the group is the orthogonal group of the indefinite form $q_W$. We give the argument since we also need the behavior of the lowest weight component under a change of frame.

Write $J_W=J|_W$, $G_W=\OO(q_W)=\OO(J_W)$ and $K_W=G_W\cap\OO(W)$. For $0\ne v\in\Lambda^2 W^*\otimes W$ normalize the moment map by
\begin{equation*}
 \ip{m_q(v)}Z=\frac{\ip{\Theta(Z)v}v}{\|v\|^2},
 \qquad Z=Z^t\in\mathfrak{so}(q_W).
\end{equation*}
For a symmetric $\beta\in\mathfrak{so}(q_W)$ let $H_\beta$ be generated by the centralizer of $\beta$ in $K_W$ and the exponentials of symmetric elements of $\mathfrak{so}(q_W)$ commuting with $\beta$ and perpendicular to it. Put
\begin{equation*}
 Q_\beta=\{p\in G_W:\lim_{s\to\infty}e^{-s\beta}p\,e^{s\beta}\text{ exists}\}.
\end{equation*}

\begin{lemma}\label{lem113}
Let $w\ne0$ be a nilpotent Lie bracket on $W$ for which $q_W$ is invariant. There is a symmetric $\beta\in\mathfrak{so}(q_W)$ such that, for $\sigma=\|\beta\|^2$ and $C=\beta+\sigma\Id$,
\begin{equation*}
 \sigma>0,\qquad C>0,\qquad w\in E_{\ge0}(\Theta(\beta)-\sigma\Id).
\end{equation*}
If $w_0$ denotes the component of $w$ of weight $\sigma$, then $\inf_{h\in H_\beta}\|h\cdot w_0\|>0$. Moreover, if $A\in\mathfrak{so}(q_W)$ and $\Theta(A)w=d\,w$ for some $d\in\R$, then
\begin{equation*}
 A\in E_{\ge0}(\ad\beta),\qquad \tr(\beta A)=d .
\end{equation*}
\end{lemma}

\begin{proof}
Apply the real stratification theorem of B\"ohm and Lafuente~\cite[Theorem~1.3, Definition~7.8 and Lemma~7.13]{BoLa2020} to the action of $G_W$ on $W\oplus(\Lambda^2W^*\otimes W)$ at $(0,w)$. The first summand makes the representation faithful with closed image. The group is stable under transposition, and $\Theta(Z^t)=\Theta(Z)^t$ for the full contraction inner product. We use the Hilbert--Schmidt inner product on the Lie algebra computed on $W$. By conjugating the weight by an element of $K_W$, we may keep the original splitting of $W$. We obtain $\beta$ such that all weights of $w$ are at least $\sigma$ and $0\notin\overline{H_\beta\cdot w_0}$.

Choose a vector $v$ of least norm in this closure. By~\cite[Lemmas~7.10 and~7.12]{BoLa2020}, $m_q(v)=\beta$ and $\Theta(\beta)v=\sigma v$. Since
\begin{equation*}
 w_0=\lim_{s\to\infty}e^{s\sigma}\exp(-s\beta)\cdot w ,
\end{equation*}
$v$ is again a nilpotent Lie bracket with $q_W$ invariant. Indeed, the Jacobi identity, invariance of $q_W$ and vanishing of all iterated brackets of length $\dim W+1$ are closed conditions. As $\Theta(\Id)v=-v$, we have $C\in\Der(v)$.

Let $x$ be a unit eigenvector of $C$ with eigenvalue $\lambda$, and put $D=\ad_v x$. Then $D,D^t\in\mathfrak{so}(q_W)$ and $[\beta,D]=[C,D]=\lambda D$. Since $\Theta(D)v=0$, we obtain
\begin{equation*}
 \lambda\|D\|^2
 =\ip{\beta}{[D,D^t]}
 =\frac{\ip{[\Theta(D),\Theta(D)^t]v}v}{\|v\|^2}
 =\frac{\|\Theta(D^t)v\|^2}{\|v\|^2}.
\end{equation*}
If the last term vanishes, $D^t$ is a derivation and preserves the lower central series. Since $D$ maps each term into the next one, $\|D\|^2=\tr(DD^t)=0$. Thus $\lambda>0$ whenever $x$ is not central. As $v\ne0$, some eigenvector is not central, and consequently $\beta\ne0$.

Suppose now that $x$ is central. By invariance of $q_W$, $J_Wx$ is orthogonal to $v(W,W)$. Write $P_x$ for the orthogonal projection onto $\R x$. Applying the moment map identity to $P_x-P_{J_Wx}\in\mathfrak{so}(q_W)$ and using $\beta J_W=-J_W\beta$, we have
\begin{equation*}
 2\|v\|^2\ip{\beta x}x
 =\sum_{i,j}\ip{v(e_i,e_j)}x^2+2\sum_i\|v(J_Wx,e_i)\|^2\ge0
\end{equation*}
in an orthonormal basis of $W$. It follows that $\lambda\ge\sigma>0$. This proves the positivity of $C$.

Finally, $\exp(tA)\cdot w=e^{td}w$ belongs to the same set of vectors with weights at least $\sigma$ and nonzero semistable component of weight $\sigma$. By~\cite[Corollary~8.4]{BoLa2020}, $\exp(tA)\in Q_\beta$. Hence $A$ has only nonnegative $\ad\beta$-weights. Denote its zero weight component by $A_0$. Comparing the components of weight $\sigma$ in $\Theta(A)w=d\,w$, we get $\Theta(A_0)w_0=d\,w_0$. Now
\begin{equation*}
 A_0-\frac{\ip A\beta}{\sigma}\beta\in\operatorname{Lie}H_\beta,\qquad
 \Theta\left(A_0-\frac{\ip A\beta}{\sigma}\beta\right)w_0
        =(d-\ip A\beta)w_0 .
\end{equation*}
If the scalar on the right were nonzero, the corresponding one-parameter group would take $w_0$ to zero in one time direction. Thus $d=\ip A\beta=\tr(\beta A)$.
\end{proof}

For $w\ne0$ apply Lemma~\ref{lem113} to $T_i$ and $L_0-a\Id$. The corresponding values of $d$ are $0$ and $a$, since $L_0$ is a derivation of $w$. As $\tr\beta=0$, we have $T_i\in E_{\ge0}(\ad\beta)$ and $\tr(\beta L_0)=a$. If $w=0$, put $\beta=0$, $\sigma=1$ and $C=\Id$. This includes $W=0$. In both cases $\tr(\beta L_0)=(a/\sigma)\|\beta\|^2$.

\begin{proposition}\label{prop114}
The sum $\mathfrak u=\k\oplus\mathfrak h$ is a reductive subalgebra and $\g=\mathfrak u\ltimes\n$. We have $\xi=0$ and
\begin{equation*}
 \eta(\mathfrak h,\mathfrak h,\m)=0,\qquad A_s\mathfrak h=0,\qquad
 \theta(A_s)\eta=-2a\eta.
\end{equation*}
Moreover, $A_s$ extends by zero on $\k$ to a derivation of $\g$.
\end{proposition}

\begin{proof}
First we compute the trace of the horizontal block of $\bar D$. Every derivation of $\g$ maps its radical $\mathfrak r$ into $\n$. Indeed, the derivation preserves $\mathfrak r$. In the solvable extension of $\mathfrak r$ by this derivation, the derived algebra is a nilpotent ideal by Lie's theorem. It lies in the nilradical of $\mathfrak r$, which is a nilpotent ideal of $\g$ since it is characteristic in $\mathfrak r$. Applying the same argument to inner derivations, we obtain $[\g,\mathfrak r]\subseteq\n$. Hence $\g/\n$ is reductive. The induced derivation vanishes on the center and is inner on the semisimple part. Its trace is zero. Since $\bar D\k=0$, the trace of its $\mathfrak h$-block is also zero.

Put $m=\dim\n$ and
\begin{equation*}
 \mathcal E=\diag(0,C,2\sigma\Id_{\mathfrak h^*}),\qquad
 Z=F-(a/\sigma)\mathcal E.
\end{equation*}
Since $\mathcal E+J\mathcal E J=2\sigma\Id$, $Z$ is symmetric and $JZJ=-Z$. The $\mathfrak h^*$-block of $F$ has trace $2ar$. Using the trace relation for $L_0$ and $\tr\beta=0$, we have
\begin{equation*}
 \ip{F}{\mathcal E}=\tr(\beta L_0)+2am\sigma+4ar\sigma
 =\frac a\sigma\big(\|\beta\|^2+2m\sigma^2+4r\sigma^2\big)
 =\frac a\sigma\|\mathcal E\|^2 .
\end{equation*}
Thus $\ip{F}{Z}=\|Z\|^2$. Since $A\n=0$ and $\bar D^t A+A\bar D=0$ on $\m$, $\ip{\mathcal B}{Z}=0$. Moreover, $\ip{M_b}{F}=\ip{M_b}{L}=0$ by Lemma~\ref{lem112}. Pairing \eqref{formula39} with $Z$, we obtain
\begin{equation}\label{formula41}
 0=\|Z\|^2+\frac{a}{6\sigma}\ip{\Theta(\mathcal E)b}{b}.
\end{equation}

To determine the sign of the second term, set
$u_{ij}=\pr_{\n}[b_i,b_j]+\eta(b_i,b_j,\cdot)|_{\n}\in W$.
The tensor $q(b(\cdot,\cdot),\cdot)$ is alternating. Under this identification the action of $\Theta(\mathcal E)$ is $2\sigma\Id+\theta(\mathcal E)$. The possible types of slots are $W^3$, $\mathfrak hW^2$, $\mathfrak h^2W$, $\mathfrak h^3$ and $\mathfrak h^2\mathfrak h^*$. In the last case the weight is zero, even if the projection of $[\mathfrak h,\mathfrak h]$ onto $\mathfrak h$ is nonzero. For the two mixed terms we use
\begin{equation*}
 2\sigma JT_i-CJT_i-JT_i C=J[\beta,T_i],\qquad
 (2\sigma\Id-C)J=JC
\end{equation*}
on $W$. Counting the three positions of the distinguished slot in each mixed term, we obtain
\begin{equation}\label{formula42}
\begin{aligned}
 \ip{\Theta(\mathcal E)b}{b}
 &=\ip{(\Theta(\beta)-\sigma\Id)w}{w}
 +3\sum_i\ip{[\beta,T_i]}{T_i}\\
 &\quad+3\sum_{i,j}\ip{Cu_{ij}}{u_{ij}}
 +2\sigma\|\eta|_{\mathfrak h}\|_{\mathrm{tens}}^2 .
\end{aligned}
\end{equation}
Here the sum runs over ordered pairs and the last norm is the full contraction norm. Indeed each $T_i$ belongs to the nonnegative spectral subspace of $\ad\beta$, and the same holds for $w$ with respect to $\Theta(\beta)-\sigma\Id$. Thus every term is nonnegative, including the case $w=0$ under our convention. Since $a>0$, by \eqref{formula41} and \eqref{formula42} we have $Z=0$, $(\Theta(\beta)-\sigma\Id)w=0$, $[\beta,T_i]=0$, $u_{ij}=0$ and $\eta|_{\mathfrak h}=0$. Therefore $F=(a/\sigma)\mathcal E$ and $\Theta(F)b=0$. Also $[\mathfrak h,\mathfrak h]\subseteq\k+\mathfrak h$. By $\k$-invariance, $\mathfrak u$ is a subalgebra isomorphic to $\g/\n$.

It remains to remove $\xi$. Since $\Theta(L-F)b=0$, taking the covector component on two vectors, we obtain
\begin{equation*}
 \theta(\skw\bar D)\eta+\tfrac12d_c\xi=0 .
\end{equation*}
In fact, the upper right block contributes only to the vector component on these inputs. Taking the inner product with $\eta$ in the exterior norm, we have $\|\xi\|_\wedge^2=0$. Hence $F=\diag(A_s,2a\Id-A_s)$ in $\m\oplus\m^*$. Since $F|_W=(a/\sigma)C>0$ and $F\mathfrak h=0$, we have
\begin{equation}\label{formula43}
 0<A_s|_{\n}<2a\Id,\qquad A_s\mathfrak h=0 .
\end{equation}
By $\Theta(F)b=0$ we get $\theta(A_s)\eta=-2a\eta$ and $A_s$ is a derivation of $c$. Since it commutes with the isotropy representation, has image in $\n$ and $\kappa(\n,\m)=0$, its extension by zero is a derivation of $\g$.
\end{proof}

\subsection*{Harmonicity of the torsion}
To prove that $H$ is harmonic, it remains to treat the components of $\eta$ with exactly one argument in $\mathfrak h$. We use the transpose of the derivations in \eqref{formula40}.

\begin{proposition}\label{prop115}
We have $\eta\in\Lambda^3\n^*$ and $\delta_g H=0$. Moreover,
\begin{equation*}
 \sum_i[V_i,V_i^t]=0
\end{equation*}
and both $V_y$ and $V_y^t$ are derivations of $\n$ preserving $\eta|_{\n}$ for every $y\in\mathfrak u$.
\end{proposition}

\begin{proof}
Set $Z_0=\sum_i[T_i,T_i^t]$ on $W$ and extend it by zero on $\mathfrak h+\mathfrak h^*$. It is symmetric and belongs to $\mathfrak{so}(q)$. Since $\Theta(F)b=0$ and $F\mathfrak h=0$, the induced operator $F|_W$ commutes with every $T_i$. Hence $\ip{F}{Z_0}=0$. Also $\mathcal BZ_0=0$. Applying \eqref{formula39} and using the decomposition in the proof of Proposition~\ref{prop114}, we obtain
\begin{equation}\label{formula44}
\begin{aligned}
 0=4\ip{M_b}{Z_0}
 &=\ip{\Theta(Z_0)w}{w}+3\sum_i\ip{[Z_0,T_i]}{T_i}\\
 &=\sum_i\|\Theta(T_i^t)w\|^2+3\|Z_0\|^2.
\end{aligned}
\end{equation}
Indeed, the components with two horizontal arguments and one argument in $W$ vanish. In the first term we used $\Theta([T_i,T_i^t])=[\Theta(T_i),\Theta(T_i)^t]$ and $\Theta(T_i)w=0$. In the second term we used $\ip{[Z_0,T_i]}{T_i}=\ip{Z_0}{[T_i,T_i^t]}$.

Taking the trace of the upper left block of $Z_0=0$ in \eqref{formula44}, we have
\begin{equation*}
 0=\sum_i\tr\big([V_i,V_i^t]-K_{\alpha_i}^t K_{\alpha_i}\big)
 =-\sum_i\|K_{\alpha_i}\|^2 .
\end{equation*}
Hence $\alpha_i=0$ for all $i$, $\eta\in\Lambda^3\n^*$ and $\sum_i[V_i,V_i^t]=0$. As $U\perp\n$, we have $(\delta_g H)_o=\xi+\iota_U\eta=0$. Both $T_i$ and $T_i^t$ are now block diagonal derivations of $w$. Taking their vector and covector components on $\n\times\n$ gives the assertions for $y=b_i$. For $y\in\k$ the assertions follow from invariance and skew-symmetry.
\end{proof}

\subsection*{The mean curvature vector}
We next consider the mean curvature vector. Let $\mathfrak s=[\mathfrak u,\mathfrak u]$ and let $\mathfrak z$ be the center of $\mathfrak u$. Write $x_{\mathfrak h}$ for the projection of $x\in\mathfrak u$ along $\k$ onto $\mathfrak h$. We show that these projections of $\mathfrak s$ and $\mathfrak z$ are orthogonal.

\begin{lemma}\label{lem116}
For $z\in\mathfrak z$, $V_z$ is normal and $V_z^t$ commutes with $V(\mathfrak u)$. Moreover,
\begin{align*}
 \k&=(\k\cap\mathfrak s)\oplus(\k\cap\mathfrak z),\\
 \mathfrak h&=(\mathfrak h\cap\mathfrak s)\oplus^\perp(\mathfrak h\cap\mathfrak z),
 \qquad U\in\mathfrak h\cap\mathfrak z .
\end{align*}
\end{lemma}

\begin{proof}
By Proposition~\ref{prop115} and $[V_z,V_i]=0$ we have
\begin{equation*}
 0=\sum_i\ip{[V_z,V_z^t]}{[V_i,V_i^t]}
 =\sum_i\ip{[[V_z,V_z^t],V_i]}{V_i}
 =\sum_i\|[V_z^t,V_i]\|^2.
\end{equation*}
The operators $V_y$, $y\in\k$, are skew-symmetric. Hence $V_z^t$ commutes with all $V_y$, $y\in\mathfrak u$. In particular, $\tr((\Sym V_z)(\Sym V_x))=0$ for $x\in\mathfrak s$, since $V_x$ is a sum of commutators.

Let $\Ric_{\mathfrak u/\k}$ be the Ricci tensor of the local homogeneous metric determined by $\mathfrak u,\k$ and the restriction of the inner product to $\mathfrak h$. For $x,y\in\mathfrak h$, separating the two diagonal blocks in \eqref{formula38}, we obtain
\begin{align}
 -a\ip{x}{y}
 &=\Ric_{\mathfrak u/\k}(x,y)-\tr((\Sym V_x)(\Sym V_y)),\label{formula45}\\
 \Ric_{\n}^\sharp-\tfrac14((\eta|_{\n})^2)^\sharp
 &=-a\Id+A_s|_{\n}.\label{formula46}
\end{align}
In fact, in the horizontal block the additional terms in $M_c$ and $-A/2$ are $-\tr(V_x^t V_y)/2$ and $-\tr(V_x V_y)/2$, respectively. The algebra $\mathfrak u$ is unimodular. In the vertical block, the additional term in $M_c$ is $\tfrac12\sum_i[V_i,V_i^t]=0$. To see that $d_{\n}^\dagger(\eta|_{\n})=0$, extend a two-form on $\n$ by zero. Its pairing with $d_c^\dagger\eta$ can be computed after averaging over the compact closure of the isotropy representation, since $c$ and $\eta$ are invariant. As $\eta$ is supported on $\n$, the pairing after moving $d_c$ to the two-form is precisely the pairing on $\n$. Thus the assertion follows from $\xi=0$.

For $z\in\mathfrak z$, we have $[z_{\mathfrak h},\k]=0$ by equivariance of the projection. On $\mathfrak h$, the action of $z_{\mathfrak h}$ agrees with that of $z_{\mathfrak h}-z\in\k$ and is skew-symmetric. Consequently
\begin{equation*}
 B_{\mathfrak u}(z_{\mathfrak h},y)
 =\tr\big(\ad z_{\mathfrak h}|_{\mathfrak h}\,\pr_{\mathfrak h}\ad y|_{\mathfrak h}\big)
 \qquad(y\in\mathfrak h).
\end{equation*}
In the Ricci formula the Killing form term therefore cancels the term $-\tfrac12\sum_i\ip{[z_{\mathfrak h},b_i]_{\mathfrak h}}{[y,b_i]_{\mathfrak h}}$. Denote by $B_+$ the nonnegative operator on $\mathfrak h$ given by
\begin{equation*}
 B_+y=\tfrac14\sum_{i,j}\ip{[b_i,b_j]_{\mathfrak h}}{y}[b_i,b_j]_{\mathfrak h}.
\end{equation*}
The symmetric parts of $V_z$ and $V_x$ are unchanged by projection of $z,x$ onto $\mathfrak h$. Thus, for $x\in\mathfrak s$, by \eqref{formula45} we have
\begin{equation*}
 -a\ip{z_{\mathfrak h}}{x_{\mathfrak h}}
 =\ip{B_+z_{\mathfrak h}}{x_{\mathfrak h}}.
\end{equation*}
Since $\im B_+\subseteq\pr_{\mathfrak h}(\mathfrak s)$, we can choose $x_{\mathfrak h}=B_+z_{\mathfrak h}$. The left hand side is nonpositive and the right hand side is $\|B_+z_{\mathfrak h}\|^2$. Hence $B_+z_{\mathfrak h}=0$ and the two projected subspaces are orthogonal.

If $x+z\in\k$, where $x\in\mathfrak s$ and $z\in\mathfrak z$, it follows that $x_{\mathfrak h}=z_{\mathfrak h}=0$. This proves the decomposition of $\k$. By invariance of $B_\g$ we have $B_\g(\mathfrak z,\mathfrak s)=0$. Taking the $B_\g$-orthogonal complement of $\k$ in $\mathfrak u$, we obtain the asserted splitting of $\mathfrak h$. The trace character vanishes on $\mathfrak s+\n$. Hence $U\in\mathfrak z\cap\mathfrak h$.
\end{proof}

\begin{proposition}\label{prop117}
Under \eqref{formula37}, the endomorphism $D_s$ of $\g$ given by
\begin{equation}\label{formula47}
 D_s|_\k=0,\qquad D_s|_{\m}=R+a\Id
\end{equation}
is a derivation vanishing on $\mathfrak u$, and $\theta(D_s)\eta=-2a\eta$.
\end{proposition}

\begin{proof}
By Lemma~\ref{lem116}, $\ad U$ vanishes on $\mathfrak u$ and $\Sym V_U$ commutes with $V(\mathfrak u)$. By Proposition~\ref{prop115}, $\Sym V_U$ is a derivation of $\n$ preserving $\eta|_{\n}$. Hence its extension by zero on $\mathfrak u$ is a derivation of $\g$ preserving $\eta$. Subtracting it from $A_s$ in Proposition~\ref{prop114} proves the assertions.
\end{proof}

Note that the strict inequalities in \eqref{formula43} concern the corrected derivation $A_s$. The restriction of $D_s$ to $\n$ may have a kernel. We will use this distinction twice in the proof of Theorem~\ref{thm14}.

\section{Homogeneous expanding generalized Ricci solitons}\label{sec8}

In this section, we prove Theorem~\ref{thm14}. We first show that the derivation in Proposition~\ref{prop117} induces automorphisms on the given group. We then reduce the topological question to the ordinary expanding Ricci soliton equation.

Throughout this section let $I=\Isom(M,g,H)^0$, $K=I_o$ and $\mathfrak i=\mathfrak u\ltimes\n$ be the decomposition obtained in Proposition~\ref{prop114} for $G=I$. Write $D$ for the derivation of Lemma~\ref{lem111} and $D_s$ for the derivation in \eqref{formula47}.

\begin{lemma}\label{lem121}
There is a decomposition $I=N\rtimes U_0$, where $N$ is simply connected with Lie algebra $\n$, $U_0$ has Lie algebra $\mathfrak u$ and $K\subseteq U_0$. The derivation $D_s$ induces a one-parameter group of automorphisms of $I$ fixing $U_0$ pointwise.
\end{lemma}

\begin{proof}
Write the universal covering group of $I$ as $\widetilde I=N\rtimes\widetilde U$, with both factors simply connected. Let $\Gamma$ be the covering kernel and let $\widetilde K$ be the full inverse image of $K$. The lifted automorphisms with differential $e^{tD}$ fix every element of $\widetilde K$, since each of its orbits lies in a discrete fiber. Also $D$ preserves $\n$. Since $\Sym D=D_s$ on $\m$ and $D_s\mathfrak h=0$, the off-diagonal blocks of $D|_{\m}$ vanish. Hence $D$ preserves $\mathfrak u$.

Take $k=\exp_N(x)u\in\widetilde K$, $u\in\widetilde U$. By uniqueness of the decomposition and injectivity of $\exp_N$, $Dx=0$. The adjoint action of $k$ preserves $\k$, $\m$, $\n$ and the tangent inner product. Hence it preserves $\mathfrak u$. The same holds for $\exp(\ad x)$, since $u$ normalizes $\mathfrak u$. Taking the finite logarithm of this unipotent operator, we obtain $[x,\mathfrak u]\subseteq\mathfrak u\cap\n=0$. In particular $[U,x]=0$, so
\begin{equation*}
 0=\ip{(D+\ad U)x}x=\ip{A_sx}{x} .
\end{equation*}
By \eqref{formula43}, $x=0$. Thus $\Gamma\subseteq\widetilde K\subseteq\widetilde U$. Taking $U_0=\widetilde U/\Gamma$ gives the asserted decomposition. Since $D_s$ vanishes on $\mathfrak u$, the corresponding automorphisms of $\widetilde I$ fix $\widetilde U$ pointwise and descend through $\Gamma$.
\end{proof}

By Proposition~\ref{prop117}, the induced field on $M$ satisfies \eqref{formula2} and vanishes at $o$. We will use the following formula for the associated flow. Denote by $\Phi_t$ the map of $M$ induced by the automorphism of $I$ with differential $\exp(-u(t)D_s)$, where $u(t)=\log(1+2at)/(2a)$. Then
\begin{equation}\label{formula48}
 g(t)=(1+2at)\Phi_t^*g,\qquad H(t)=(1+2at)\Phi_t^*H=H.
\end{equation}
Indeed, $\theta(D_s)\eta=-2a\eta$ implies $\Phi_t^*H=e^{-2au(t)}H$. Since $u'(t)=(1+2at)^{-1}$, differentiating the metric in \eqref{formula48} and using \eqref{formula2} gives \eqref{formula1}. The three-form equation follows from $\delta_gH=0$ and naturality.

\begin{proposition}\label{prop122}
The manifold $M$ is diffeomorphic to $\R^n$, $I$ is linear and $K$ is a maximal compact subgroup of $I$.
\end{proposition}

\begin{proof}
Replace $N$ by the additive group of $\n$ and keep the action of $U_0$ on $\n$. Let $I_b=\n\rtimes U_0$ and give $M_b=I_b/K$ the invariant metric defined by the original inner product on $\mathfrak h\oplus\n$. This metric is well defined since $K\subseteq U_0$ and its tangent representation is unchanged. The action is effective, as its kernel is contained in $K$ and the tangent representation of $K$ is faithful.

We compute the ordinary Ricci endomorphism of $M_b$. The horizontal component is $-a\Id$ by \eqref{formula45}. In the vertical component the nilpotent bracket is now zero and the mean curvature vector is unchanged. Hence this component is $\tfrac12\sum_i[V_i,V_i^t]-\Sym V_U=-\Sym V_U$. The mixed component vanishes. In fact, the brackets of horizontal vectors are in $\mathfrak u$, and the bracket of a vertical vector with any vector is vertical and vanishes on vertical inputs. Thus both contractions in the mixed part of the moment operator vanish. The mixed Killing form term is zero and $\ad U$ preserves both summands. We have obtained
\begin{equation*}
 \Ric_{M_b}^\sharp=-a\Id+D_b|_{\m},\qquad
 D_b|_{\mathfrak u}=0,\qquad D_b|_{\n}=a\Id-\Sym V_U .
\end{equation*}
By Lemma~\ref{lem116}, $D_b|_{\n}$ commutes with the representation of the connected group $U_0$. Thus $\exp(tD_b)$ defines automorphisms of $I_b$ fixing $K$ pointwise. It follows that $M_b$ is an ordinary homogeneous expanding Ricci soliton.

By B\"ohm and Lafuente~\cite[Corollary~B]{BoLa2023}, $M_b$ is isometric to a simply connected solvsoliton. In particular it is diffeomorphic to $\R^n$. By Lemma~\ref{lem121}, $(x,uK)\mapsto\exp_N(x)uK$ is a diffeomorphism from $\n\times U_0/K$ onto $M$. The same product describes $M_b$, so $M$ is diffeomorphic to $\R^n$.

By Jablonski~\cite[Theorem~1.3]{Ja2015}, $\Isom(M_b)$ is linear. Thus $U_0\subset I_b$ is linear. To see that $I$ is linear, let it act on $N$ by left translations and automorphisms. Choose exponential coordinates adapted to the lower central series and assign weight $j$ to a coordinate in layer $j$. By the Baker--Campbell--Hausdorff formula the pullback of each coordinate under a translation has weighted degree at most its weight. The same holds for automorphisms since they preserve the lower central series. The polynomials of weighted degree at most the nilpotency step therefore give a finite-dimensional representation by inverse pullback. It is faithful on $N$, since the space contains all coordinate functions. Taking its direct sum with a faithful representation of $U_0$ composed with $I\to U_0$ proves linearity.

Choose a maximal compact subgroup $C_0$ of $I$ containing $K$. By the maximal compact subgroup theorem for connected Lie groups, $I/C_0$ is contractible. The fibration $I/K\to I/C_0$ has contractible total space, so $C_0/K$ is contractible. A compact homogeneous manifold without boundary of positive dimension has nonzero top homology with coefficients in $\Z/2\Z$. Thus $C_0=K$. Also $K$ is connected by the homotopy sequence of $I\to I/K$.
\end{proof}

\subsection*{The horizontal action}
We now determine the horizontal action in the full group. Write $\mathfrak z_h=\mathfrak z\cap\mathfrak h$, $\mathfrak z_k=\mathfrak z\cap\k$ and decompose $\mathfrak s=\mathfrak s_c\oplus\mathfrak s_{nc}$ into its compact and noncompact parts. Since $U_0$ is linear, the Cartan compact subalgebra of $\mathfrak s$ integrates to a compact subgroup. Indeed, the restriction of a faithful representation to the semisimple algebra extends to its complexification. The compact real form integrates to a compact group in this representation. The Cartan compact algebra is the fixed algebra of an involution of that compact form and its analytic subgroup is compact. By maximal compactness of $K$ in $U_0$ and compact embeddedness of $\k\cap\mathfrak s$, we can take this Cartan compact algebra to be $\k\cap\mathfrak s$. For the Cartan decomposition $\mathfrak s_{nc}=\k_{nc}+\mathfrak p_{nc}$, we have
\begin{equation}\label{formula49}
 \k=\mathfrak s_c+\k_{nc}+\mathfrak z_k,\qquad
 \mathfrak h=\mathfrak p_{nc}\oplus^\perp\mathfrak z_h .
\end{equation}
In fact, on $\mathfrak s$ the form $B_{\mathfrak i}$ is the sum of $B_{\mathfrak s}$ and the trace form of $V$. The compact and noncompact summands of a Cartan decomposition are orthogonal for both forms, as is seen by making the compact real form act by skew-Hermitian operators. Now use Lemma~\ref{lem116} and $B_{\mathfrak i}|_{\k}<0$.

\begin{lemma}\label{lem123}
In the full group $I$, the operator $V_x$ is symmetric for every $x\in\mathfrak h$. Moreover, for $x,y\in\mathfrak h$,
\begin{equation}\label{formula50}
 a\ip{x}{y}=\tfrac12 B_{\mathfrak s}(x_{\mathfrak s},y_{\mathfrak s})+\tr(V_xV_y),
\end{equation}
where $x_{\mathfrak s},y_{\mathfrak s}$ denote the semisimple components. In particular $B_{\mathfrak i}|_{\m}$ is nonnegative with kernel $\n$.
\end{lemma}

\begin{proof}
For $z\in\mathfrak z_h$, let $T=\skw V_z$. By Proposition~\ref{prop115} and Lemma~\ref{lem116}, $T$ is a derivation of $\n$ preserving $\eta|_\n$ and commuting with $V(\mathfrak u)$. Extend it by zero on $\mathfrak u$. As in Lemma~\ref{lem121}, its automorphisms descend to $I$ and induce isometries preserving $H$ and fixing $o$. Since $I$ is the full identity component, there is $Z\in\k$ with $V_Z=T$. By the definition of $\m$, we have
\begin{equation*}
 0=B_{\mathfrak i}(z,Z)=\tr(V_zT)=-\|T\|^2 .
\end{equation*}

The operators in $V(\mathfrak z_h)$ are now commuting symmetric operators. On each common eigenspace choose an inner product making $V(\mathfrak p_{nc})$ symmetric. This is possible by taking a Hermitian inner product invariant under the compact real form $\k_{nc}+\sqrt{-1}\,\mathfrak p_{nc}$ and restricting its real part to the real subspace. The direct sum of these inner products still makes $V(\mathfrak z_h)$ symmetric. Write it as $\ip{e^B\cdot}{e^B\cdot}$, where $B=B^t$. Setting $W_i(t)=e^{tB}V_i e^{-tB}$ and $f(t)=\sum_i\|W_i(t)\|^2$, we have
\begin{equation*}
 f'(t)=2\ip{B}{\sum_i[W_i(t),W_i(t)^t]},\qquad
 f''(t)=4\sum_i\|[B,W_i(t)]\|^2 .
\end{equation*}
By Proposition~\ref{prop115}, $f'(0)=0$. Since $W_i(1)$ is symmetric, $f'(1)=0$. Hence $[B,V_i]=0$ for every $i$ and $V_i=W_i(1)$ is symmetric in the original metric.

By \eqref{formula49}, $[\mathfrak h,\mathfrak h]\subseteq\k$, so the horizontal Ricci tensor of $\mathfrak u/\k$ is $-B_{\mathfrak s}/2$ on the semisimple summand and vanishes on the center. Applying \eqref{formula45} proves \eqref{formula50}. Since $B_{\mathfrak i}(x,x)=B_{\mathfrak s}(x_{\mathfrak s},x_{\mathfrak s})+\|V_x\|^2$ for $x\in\mathfrak h$, we obtain $a\|x\|^2\le B_{\mathfrak i}(x,x)\le 2a\|x\|^2$.
\end{proof}

\begin{proposition}\label{prop124}
There is a simply transitive completely solvable subgroup of $I$ with respect to which $(g,H)$ is algebraic.
\end{proposition}

\begin{proof}
Choose an Iwasawa decomposition $\mathfrak s_{nc}=\k_{nc}+\mathfrak a_1+\n_1$. By \eqref{formula49},
\begin{equation*}
 \mathfrak c=(\mathfrak a_1+\n_1+\mathfrak z_h)\ltimes\n
\end{equation*}
is a solvable subalgebra complementary to $\k$. It is completely solvable. Indeed, in the adjoint action on $\mathfrak c/\n$, the diagonal entries are real by the restricted root decomposition. On $\n$, the operators from $\mathfrak a_1+\mathfrak z_h$ are symmetric by Lemma~\ref{lem123}, the positive root spaces in $\n_1$ raise the restricted weights, and $\ad(\n)$ acts trivially on each quotient of the lower central series. Ordering the weights in each quotient gives real diagonal entries there as well.

Let $C$ be the simply connected group with Lie algebra $\mathfrak c$. Give $C$ the left-invariant metric obtained from the differential of the orbit map $C\to M$ at the identity. This map is everywhere a local isometry. By completeness it is a covering and by Proposition~\ref{prop122} a diffeomorphism. Thus $C$ is identified with a simply transitive subgroup of $I$. As $D_s$ vanishes on $\mathfrak u$ and preserves $\n$, it preserves $\mathfrak c$. Its tangent action under the orbit map is the symmetric operator in \eqref{formula47}.
\end{proof}

\subsection*{Transitive subgroups}
In what follows, we determine which transitive subgroups $L\subseteq I$ realize the soliton algebraically. We regard $L$ as a connected immersed Lie subgroup, with stabilizer $J=L_o$. Even if $J$ is noncompact, $\Ad(J)$ on $\mathfrak l$ is relatively compact, since it is obtained by restriction from the compact isotropy $K$. In particular we may use Section~\ref{sec7} for $(\mathfrak l,\mathfrak j)$ whenever there is a derivation satisfying \eqref{formula37}.

\begin{lemma}\label{lem125}
The soliton is semi-algebraic relative to $L$ if and only if $D_s\mathfrak l\subseteq\mathfrak l$. This condition is equivalent to $\n\subseteq\mathfrak l$.
\end{lemma}

\begin{proof}
Suppose first that the soliton is semi-algebraic relative to $L$. The induced derivation preserves $\mathfrak j$. As explained after Lemma~\ref{lem111}, one may subtract an inner derivation defined by an element of $\mathfrak j$ to obtain \eqref{formula37} for this presentation. Applying Proposition~\ref{prop117} to $(\mathfrak l,\mathfrak j)$, we obtain a derivation vanishing on $\mathfrak j$ with tangent action $R+a\Id$.

To compare this derivation with $D_s$, integrate it on the simply connected covering group $\widetilde L$. The full stabilizer of $o$ in $\widetilde L$ is connected since $M$ is simply connected. Thus it is fixed pointwise. The resulting field on $M$ satisfies \eqref{formula2}, since the infinitesimal pullbacks are invariant tensors and have the prescribed values at $o$. It vanishes at $o$ with covariant derivative $R+a\Id$. Its difference from the field induced by $D_s$ is a Killing field with zero value and covariant derivative at $o$. By uniqueness for Jacobi fields along geodesics, the difference vanishes. Hence the flow induced by $D_s$ normalizes $L$, proving $D_s\mathfrak l\subseteq\mathfrak l$. Conversely, if this inclusion holds, the automorphisms of Lemma~\ref{lem121} preserve the connected analytic subgroup $L$ and fix $J$ pointwise. Their restriction realizes the soliton algebraically relative to $L$.

Since $D_s\mathfrak i\subseteq\n$, the inclusion $\n\subseteq\mathfrak l$ implies $D_s\mathfrak l\subseteq\mathfrak l$. Assume now that $D_s\mathfrak l\subseteq\mathfrak l$. By transitivity, $\mathfrak i=\mathfrak l+\k$, so $D_s\mathfrak i\subseteq\mathfrak l$. Set
\begin{equation*}
 \n_0=\ker(D_s|_{\n}),\qquad W_0=\mathfrak l\cap(\k+\n_0).
\end{equation*}
We have $\n=D_s\n\oplus^\perp\n_0$, and $W_0$ projects onto $\n_0$. Choose $Z\in\k$ such that $U+Z\in\mathfrak l$. By Lemma~\ref{lem116}, $U$ is central in $\mathfrak u$. Also $D_s$ commutes with $\ad\mathfrak u$, since it vanishes on $\mathfrak u$. Hence $\ad(U+Z)$ preserves $\k$, $\n_0$ and $W_0$. On $\k$ its spectrum is purely imaginary. On $\n_0$ its symmetric part is $A_s|_{\n_0}$, which is positive definite by \eqref{formula43}. The two minimal polynomials are relatively prime whenever both spaces are nonzero. Thus the projection of $\k+\n_0$ onto $\n_0$ is a real polynomial in $\ad(U+Z)$ on this sum, also in the trivial cases. Applying the projection to $W_0$ gives $\n_0\subseteq\mathfrak l$, as desired.
\end{proof}

For the last equivalence we first consider simply transitive groups. The proof also identifies the possible obstruction to algebraicity of a solvable presentation.

\begin{lemma}\label{lem126}
If $B\subseteq I$ is a connected simply transitive solvable subgroup, then $\mathfrak b$ is of real type if and only if $\n\subseteq\mathfrak b$.
\end{lemma}

\begin{proof}
Suppose $\n\subseteq\mathfrak b$. By Lemma~\ref{lem125}, the soliton is algebraic relative to $B$. Apply Section~\ref{sec7} to $\mathfrak b$ with zero isotropy. Its reductive complement to the nilradical $\n_B$ is abelian, say $\mathfrak a_B$. For $z\in\mathfrak a_B$ let $V'_z=\ad z|_{\n_B}$. By Lemma~\ref{lem116} and \eqref{formula45}, $V'_z$ is normal and
\begin{equation*}
 a\|z\|^2=\|\Sym V'_z\|^2 .
\end{equation*}
For $v\in\n_B$, the spectrum of $\ad(z+v)$ on $\mathfrak b$ consists of the spectrum of $V'_z$ and zeros, by the lower central series of $\n_B$. If this spectrum is purely imaginary, normality implies $\Sym V'_z=0$. Hence $z=0$ and $\ad(z+v)$ is nilpotent.

Conversely, suppose $\mathfrak b$ is of real type. Given $v\in\n$, choose $Z\in\k$ such that $Z+v\in\mathfrak b$. In the adjoint representation on $\mathfrak i$, the eigenvalues of $\ad(Z+v)$ are purely imaginary. Indeed, its action on each quotient of the filtration by $\n$ and its lower central series agrees with that of $\ad Z$. Hence $\ad(Z+v)|_{\mathfrak b}$ is nilpotent.

To show $Z=0$, we conjugate $Z+v$ by an element of $N$ to $Z+v_0$ with $[Z,v_0]=0$. Write $\n^1=\n$, $\n^{j+1}=[\n,\n^j]$, and choose $\ad Z$-invariant complements of $\n^{j+1}$ in $\n^j$. At step $j$, conjugation by $\exp(x_j)$ with $x_j\in\n^j$ adds $-[Z,x_j]$ modulo $\n^{j+1}$ and does not change previous layers. The operator $\ad Z$ is skew-symmetric on $\n$. Hence we may remove its image component in this layer, leaving only a vector commuting with $Z$. After finitely many steps we obtain $Z+v_0$ as asserted.

The conjugate algebra $\mathfrak b'$ is transitive and $\ad(Z+v_0)|_{\mathfrak b'}$ is nilpotent. On $\mathfrak i$ the commuting summands $\ad Z$ and $\ad v_0$ are semisimple and nilpotent, respectively. The generalized zero eigenspace of their sum is therefore $\ker\ad Z$. Thus $Z$ centralizes $\mathfrak b'$. Since $Z\in\k$, its fundamental field vanishes at $o$ and, by transitivity, everywhere. By effectiveness, $Z=0$. This proves $\n\subseteq\mathfrak b$.
\end{proof}

\begin{proof}[\textbf{Proof of Theorem~\ref{thm14}}]
By Proposition~\ref{prop115}, Lemma~\ref{lem121} and Propositions~\ref{prop122} and~\ref{prop124}, the assertions about $H$, $M$, $I$ and the completely solvable presentation hold. By Lemmas~\ref{lem125} and~\ref{lem126}, it remains to prove that if $\mathfrak l$ contains $\n$, then $L$ contains a simply transitive solvable subgroup whose Lie algebra contains $\n$.

Let $\mathfrak r_L$ be the radical of $\mathfrak l$, and choose a Levi subalgebra $\mathfrak s_L$ with Cartan compact subalgebra $\k_L$. As $I$ is linear, the analytic subgroup of $I$ with Lie algebra $\k_L$ is compact, by the argument preceding \eqref{formula49}. It is contained in a conjugate of $K$ and hence fixes a point of $M$. By transitivity of $L$, after conjugating in $L$ we may assume $\k_L\subseteq\mathfrak j$. The image of $\mathfrak j$ in $\mathfrak l/\mathfrak r_L$ is compactly embedded and contains the image of $\k_L$. Thus the two images coincide.

Take an Iwasawa decomposition $\mathfrak s_L=\k_L+\mathfrak a_L+\n_L^+$. Put
\begin{equation*}
 \mathfrak b_1=(\mathfrak a_L+\n_L^+)\ltimes\mathfrak r_L,\qquad
 \mathfrak t=\mathfrak b_1\cap\mathfrak j=\mathfrak r_L\cap\mathfrak j .
\end{equation*}
Then $\mathfrak l=\mathfrak b_1+\mathfrak j$, and $\n\subseteq\mathfrak r_L$ since $\n$ is a nilpotent ideal in $\mathfrak l$. Triangularize the adjoint action of the solvable algebra $\mathfrak b_1$ on $\mathfrak l_{\C}$. The elements of $\n+[\mathfrak b_1,\mathfrak b_1]$ act by strictly upper triangular matrices. Elements of $\mathfrak t$ act semisimply, and no nonzero element of $\mathfrak j$ acts trivially on $\mathfrak l$ by faithfulness of the isotropy representation. Hence
$(\n+[\mathfrak b_1,\mathfrak b_1])\cap\mathfrak t=0$.

Choose a vector space complement $\mathfrak b$ of $\mathfrak t$ in $\mathfrak b_1$ containing $\n+[\mathfrak b_1,\mathfrak b_1]$. It is a subalgebra complementary to $\mathfrak j$ in $\mathfrak l$. As in Proposition~\ref{prop124}, its simply connected group acts simply transitively. Lemma~\ref{lem126} proves that it is of real type.
\end{proof}

\begin{example}\label{ex127}
On Euclidean $\R^3$ take $H=e^1\wedge e^2\wedge e^3$ in orthonormal coordinates. We have $R=-\Id/2$ and $\delta_g H=0$. For $a=3/2$, the derivation $\Id$ of the translation algebra satisfies \eqref{formula37}. Let $J_0e_1=e_2$, $J_0e_2=-e_1$ and $J_0e_3=0$. For $t\ne0$, replace the third translation by the infinitesimal screw motion $e_3+tJ_0$, keeping $e_1,e_2$. The resulting group acts simply transitively and preserves $H$. The adjoint of $e_3+tJ_0$ has eigenvalues $0,\pm\sqrt{-1}\,t$, and its algebra does not contain all translations. By Theorem~\ref{thm14} the same geometric soliton is not semi-algebraic for this presentation.
\end{example}

\section{Relative brackets of Type III solutions}\label{sec9}

In this section, we characterize the presentations for which the normalized relative brackets of a Type III solution are bounded. We first express the existence of a solvable complement of real type in terms of the quotient by the nilradical.

Let $\n$ be the nilradical of $\g$. We assume for the moment only that $\k$ is compactly embedded and that its isotropy representation is faithful. Denote by $p$ the quotient map
\begin{equation*}
 p:\g\longrightarrow \fr q=\g/\n=\fr s\oplus\fr a,\qquad \fr l=p\k,\qquad\fr p=p\m ,
\end{equation*}
where $\fr s$ is semisimple and $\fr a$ is the center. Indeed, $[\g,\operatorname{rad}\g]\subset\n$ by Lie's theorem applied to the radical on the composition factors of the adjoint representation. Since $\ad_\n$ lowers the filtration given by $\g$, $\n$ and its lower central series, $\n\subset\ker B_\g\subset\m$. Thus $p|_\k$ is injective. Denote the form induced by $B_\g$ on $\fr q$ by $F$.

Take a complex composition series refining the lower central series of $\n_\C$. On a composition factor $V_i$ of dimension $d_i$, $\n$ acts trivially and the action of $(Y,a)\in\fr s\oplus\fr a$ is of the form $\rho_i(Y)+\chi_i(a)\Id$. Taking the traces on the successive quotients, we have
\begin{align*}
 F(\fr s,\fr a)&=0,\qquad
 F(Y,Y)=B_{\fr s}(Y,Y)+\sum_i\tr\big(\rho_i(Y)^2\big),\\
 F(a,a')&=\sum_i d_i\chi_i(a)\chi_i(a').
\end{align*}
There is no complex conjugation in the last formula. The map $\Xi=(\chi_i)_i$ is injective on $\fr a$. Otherwise the inverse image of a line in its kernel would be a nilpotent ideal strictly containing $\n$, by Engel's theorem.

Choose a Cartan decomposition $\fr s=\fr k_s\oplus\fr p_s$ with $\pr_{\fr s}\fr l\subset\fr k_s$. On each $V_i$ take a Hermitian inner product invariant under the compact real form. Then $\rho_i(\fr k_s)$ is skew-Hermitian and $\rho_i(\fr p_s)$ is Hermitian. In particular these two summands of $\fr s$ are $F$-orthogonal, with $F$ negative definite on the first and positive definite on the second. Set
\begin{equation*}
 \fr a_0=\bigcap_i\ker\operatorname{Re}\chi_i,\qquad
 \fr a_1=\fr a_0^{\perp_F}\cap\fr a .
\end{equation*}
The form $F$ is negative definite on $\fr a_0$ by injectivity of $\Xi$. Thus $\fr a=\fr a_0\oplus\fr a_1$. The isotropy has purely imaginary spectrum on each $V_i$, so $\fr l\subset\fr k_s\oplus\fr a_0$. We consider the equality
\begin{equation}\tag{T}\label{formula51}
                   \fr l=\fr k_s\oplus\fr a_0 .
\end{equation}
It implies
\begin{equation}\label{formula52}
 \fr p=\fr p_s\oplus\fr a_1,\qquad c(\m,\m)\subset\n,\qquad \kappa(\n,\m)=0 .
\end{equation}
Indeed, $\fr p=\fr l^{\perp_F}$ and $[\fr p,\fr p]\subset\fr l$. In particular, $B_\g|_\m\ge0$ implies \eqref{formula51} by counting negative directions. The converse requires $F|_{\fr a_1}\ge0$.

\begin{proposition}\label{prop131}
Condition \eqref{formula51} holds if and only if there is a solvable subalgebra $\fr b$ of real type such that $\g=\fr b\oplus\k$ as vector spaces. In this case its simply connected group acts simply transitively on the simply connected homogeneous space.
\end{proposition}

\begin{proof}
For any subalgebra complementary to $\k$, the multiplication map $B_{\rm sc}\times K_{\rm sc}\to G_{\rm sc}$ of the simply connected groups is a diffeomorphism. In left trivializations its differential is $(X,Z)\mapsto\Ad(k^{-1})X+Z$. Its inverse is uniformly bounded, since the compact closure of the adjoint image of $K_{\rm sc}$ preserves $\k$. The pullback of a left-invariant metric dominates a constant multiple of the product metric and is complete. Hence this local isometry is a covering and the assertion follows. In particular the analytic subgroups are closed, and any conjugate of $\fr b$ remains complementary to $\k$.

Suppose \eqref{formula51} holds. Choose an Iwasawa decomposition $\fr s=\fr k_s\oplus\fr a_s\oplus\fr n_s$. Set $\fr b=p^{-1}((\fr a_s+\fr n_s)\oplus\fr a_1)$. It is solvable and complementary to $\k$. If $X\in\fr b$ has purely imaginary adjoint spectrum on $\fr b$, the restricted roots on $\fr n_s$ imply that the $\fr a_s$-component of $pX$ vanishes. The $\fr n_s$-component acts nilpotently on every $V_i$. Therefore all $\operatorname{Re}\chi_i$ vanish on the $\fr a_1$-component of $pX$, which must also be zero. Thus $\ad_X|_{\fr b}$ is nilpotent.

Conversely let $\fr b$ be a solvable complement of real type. We first prove $\n\subset\fr b$. For $v\in\n$ take $Z\in\k$ with $v+Z\in\fr b$. On each layer of the lower central series of $\n$ choose a splitting invariant under $\ad_Z$. On the $j$th layer, write the current component of $v$ as a sum of elements in the kernel and image of $\ad_Z$. Conjugating by $\exp(\ad_u)$, $u\in\n^j$, changes this component by $-[Z,u]$ modulo $\n^{j+1}$. Hence we obtain $v_0+Z$ in a conjugate $\fr b'$ with $[Z,v_0]=0$. Since $\ad_{v_0}$ is nilpotent and $\ad_Z$ is semisimple with purely imaginary spectrum, their sum has generalized zero space $\ker\ad_Z$. By real type its restriction to $\fr b'$ is nilpotent. Hence $[Z,\fr b']=0$. As $\g=\fr b'+\k$, the isotropy action of $Z$ vanishes and $Z=0$.

Put $\fr v=p\fr b$, $\fr c=\fr k_s\oplus\fr a_0$ and $\fr t=\fr v\cap\fr c$. We have $\fr q=\fr v\oplus\fr l$ and $\fr c=\fr t\oplus\fr l$. For $Y+a\in\fr t$ each lift in $\fr b$ has purely imaginary adjoint spectrum on $\g$. Its action on $\fr b$ is nilpotent. Taking the trace on each $V_i$, we have $\chi_i(a)=0$, so $a=0$. The semisimple operator $\ad_Y$ is nilpotent on $\fr v$, whence $[Y,\fr v]=0$. Projecting on $\fr p_s$ we get $[Y,\fr p_s]=0$. Thus $Y$ belongs to the sum of the compact simple ideals of $\fr s$. In particular $\fr t$ is abelian and $\fr t\subset[\fr c,\fr c]$.

On the local quotient of $\fr c$ by $\fr l$ a normal homogeneous metric is flat since $\fr t$ acts locally simply transitively. Let $\fr w$ be the orthogonal complement of $\fr l$ for an invariant inner product on $\fr c$. For $X,Y\in\fr w$ the curvature numerator is $|[X,Y]_{\fr l}|^2+|[X,Y]_{\fr w}|^2/4$. Thus $[\fr w,\fr w]=0$ and, by invariance, $[\fr l,\fr w]=0$. Now $[\fr c,\fr c]\subset\fr l$, which implies $\fr t=0$. This proves \eqref{formula51}.
\end{proof}

\subsection*{The normalized brackets and a volume density}
We next study the effect of condition \eqref{formula51} on the relative brackets. Throughout the rest of this section we take a simply connected homogeneous space with connected effective transitive group and compact isotropy. We use the quotient metric on $\fr p\simeq\m/\n$ and denote its volume density in a fixed basis by $v$. For a metric $g$ set
\begin{equation*}
 \lambda(g)=(|c|^4+|\kappa|^2)^{1/4}.
\end{equation*}
We keep the inner product on $\k$ fixed. Thus $\lambda(ag)=a^{-1/2}\lambda(g)$ for $a>0$. In the estimates below a fixed norm is denoted by $|\cdot|_0$. We will need estimates for families of solutions defined on different intervals.

\begin{proposition}\label{prop132}
Suppose that \eqref{formula51} fails. Fix the presentation, a class in $H^3(\g,\k)$ and $K_0>0$. Suppose that a solution in this class is defined on $[s,T_1]$, $s\ge 2$, and satisfies
\begin{equation}\label{formula53}
 t Q(t)\le K_0,\qquad
 |g(s)|_0+|g(s)^{-1}|_0+|H(s)|_0\le s^{K_0}.
\end{equation}
Then there are constants $C,\eps>0$, independent of the solution and the interval, such that
\begin{equation}\label{formula54}
 \log v(g(t)/t)\le C\log s-\eps\log(t/(2s)),\qquad 2s\le t\le T_1 .
\end{equation}
\end{proposition}

The proof uses the quotient by the nilradical twice. We first work with a nilpotent quotient of the twisted cotangent Lie algebra to control the variation of the density. We then use the representations of $\fr q$ to determine when the resulting nonnegative terms can tend to zero. For the relation between the stratum of a Lie bracket and that of its nilradical see B\"ohm and Lafuente~\cite[Theorem~C.1]{BoLa2018}. Here its bracket must be considered together with the restriction of the three-form. We begin with the estimate needed when the normalized brackets are unbounded.

\begin{lemma}\label{lem133}
Suppose that $uQ_j(u)\le K_0$ on $[t_j/2,t_j]$ for solutions on a fixed presentation and that
$M_j=t_j\lambda(g_j(t_j))^2\to\infty$. Multiply both tensors at $t_j$ by $\lambda(g_j(t_j))^2$. After passing to a subsequence, there are equivariant orthonormal frames in which the corresponding full brackets $\mu_j$ and three-forms $\eta_j$ tend to $(\mu_*,0)$. There are $X\in\m^K$ and real derivations $L_j,D_j$ of $\mu_j$ with the following properties.
\begin{enumerate}
\item Both derivations are polynomials without constant term in $\ad_{\mu_j}X$. They vanish on $\k$, preserve $\m$ and act trivially on relative cohomology.
\item $A_*=\ad_{\mu_*}X$ and a second limit $D_*$ are skew-symmetric and lie outside $\ad\k$. For some $c,C>0$ we have
\begin{equation}\label{formula55}
 |L_j-A_*|+|D_j-D_*|+|\theta(L_j)\eta_j|+|\theta(D_j)\eta_j|
 \le C e^{-cM_j}.
\end{equation}
\item $L_j$ takes the value $i\omega$ on the spectral subspace of $\ad_{\mu_j}X$ near each eigenvalue $i\omega$ of $A_*$. The eigenvalues of $D_j$ lie in a fixed finite subset of $i\Z$ and $\exp(2\pi D_j)=I$.
\end{enumerate}
\end{lemma}

\begin{proof}
Write $\lambda_j=\lambda(g_j(t_j))$. In time $v_1=\lambda_j^2(u-t_j)$ the rescaled solutions satisfy $Q\le 2K_0/M_j$ for $-\delta M_j\le v_1\le0$, where $0<\delta\le 1/2$ will be fixed below. In the frame with symmetric velocity $R=P^\sharp$, the change of frame and its inverse relative to the final frame are $I+O(\delta)$. The final brackets have $|c|^4+|\kappa|^2=1$. Passing to a subsequence, we obtain a flat limit $\mu_*$ with the same normalization, and the brackets throughout this interval are within $O(\delta)+o(1)$ of $\mu_*$. The three-forms are $O(M_j^{-1/2})$.

By Lemma~\ref{lem42}, at this limit $\kappa_*=0$ and $\m=\fr d\ltimes W_1$ is a flat Lie algebra, where $\fr d$ and $W_1$ are abelian and orthogonal. The space $\fr d$ is fixed by $K$. The operators $\mathsf A_Z=\ad_{\mu_*} Z|_{\m}$, $Z\in\fr d$, are skew-symmetric and are the connection operators in these directions. The connection operators in $W_1$ vanish. Choose $X\in\fr d$ with $\mathsf A_X\ne0$. By Killing orthogonality, $A_*=\ad_{\mu_*}X$ does not belong to $\ad\k$. Let $\Pi$ denote averaging over the torus $\overline{\exp(\R A_*)}$.

We give the evolution argument for the estimate in \eqref{formula55}. Work in the affine space of equivariant brackets with fixed isotropy inputs, together with the invariant three-forms. Take the orthogonal slice at $(\mu_*,0)$ to the action of $\OO(\m)^K$. Denote the normal projection on the bracket component by $p_N$. Before taking the slice the vector field is
\begin{equation*}
 F_0(\mu,\eta)=\big(-\pi(R)\mu,-\theta(R)\eta-d_c\delta_g\eta\big),
\end{equation*}
where $\pi$ denotes the infinitesimal change of basis on the full bracket, extending $R$ by zero on $\k$. Use the connection formulas to extend $F_0$ smoothly to the ambient space. To keep the solution in the slice, subtract $(\pi(B)\mu,\theta(B)\eta)$, where $B$ is skew-symmetric, equivariant and perpendicular to the stabilizer algebra at $\mu_*$. The equation
$(I-p_N)(F_{0,\mu}-\pi(B)\mu)=0$
is invertible in $B$ at the limit and defines $B$ smoothly and equivariantly under the torus. We have $B(\mu_*,0)=0$. Start with a rotation into the slice. By the tubular neighborhood theorem, the distance to the center of the slice then equals the distance to its compact orbit as long as the point stays in this neighborhood. Thus for $\delta$ small the slice equation holds throughout the above interval. Its differential at the limit is the normal projection of $DF_0$ and preserves the two tensor summands, since the metric correction is quadratic in $\eta$.

Let $\Phi$ consist of the Jacobi identity, the mixed Killing form on $\m\times\k$ and $d_c\eta$. On the slice intersect $\ker D\Phi_*$ with $\ker\Pi$ and denote the intersection by $\mathcal K$. On its bracket component every vector is of the form
\begin{equation*}
 p(T)=p_N\pi(T)\mu_*,\qquad
 T=T^t\in\End(\m)^K,\quad\Pi T=0 .
\end{equation*}
Indeed, a relative adjoint cocycle $z$ in $\ker\Pi$ satisfies
$z=d\iota_X\mathcal L_X^{-1}z$, since $\mathcal L_X$ is the infinitesimal action of $A_*$ and is invertible there. Thus $z$ is induced by a change of basis vanishing on $\k$. By differentiating the mixed Killing form and using its nondegeneracy on $\k$, this change of basis preserves $\m$. Its skew-symmetric part is removed by $p_N$. The converse follows by equivariance.

Denote the vector field in the slice by $F$. On the flat Lie group the variation of $-2\Ric$ in the metric direction $k_1=2T$ is
\begin{equation*}
 \Delta k_1+\mathcal L_{\mathscr B(k_1)}g,\qquad
 \mathscr B(k_1)=\big(\tfrac12 d\tr_g k_1-\operatorname{div}_g k_1\big)^\sharp ,
 \qquad \Delta=\tr_g\nabla^2.
\end{equation*}
This follows by differentiating the Christoffel symbols in flat coordinates. For a fixed invariant vector $Y$ the variation $\mathcal L_Yg$ is represented by $-2\Sym(\ad Y|_\m)$. Here $Y$ centralizes $\k$, so $\ad Y$ preserves $\m$. Its symmetric part maps to zero under $p$, since $\ad Y$ is a derivation and its skew part is tangent to the compact orbit. The input projection has no effect either, since $F_0$ vanishes on the orbit of $(\mu_*,0)$. Hence, for an orthonormal basis $Z_\alpha$ of $\fr d$,
\begin{equation*}
 DF_*p(T)=p\left(\sum_\alpha [\mathsf A_{Z_\alpha},[\mathsf A_{Z_\alpha},T]]\right).
\end{equation*}
The operator inside $p$ preserves $\ker p$ and is symmetric. Its negative quadratic form is $\sum_\alpha|[\mathsf A_{Z_\alpha},T]|^2$, strictly positive on nonzero elements in $\ker\Pi$. It follows that the induced operator is negative definite in the quotient inner product. For the other summand of $\mathcal K$, a three-form $z$ is closed, so the flat Weitzenb\"ock formula gives
\begin{equation*}
 DF_*z=-d\delta_g z=\sum_\alpha\theta(\mathsf A_{Z_\alpha})^2 z .
\end{equation*}
The operators $\mathsf A_{Z_\alpha}$ are derivations, so this formula preserves closedness. It also gives strict negativity on $\ker\Pi$.

Write $x=(\mu,\eta)$ for the curve in the slice and $y=(I-\Pi)x$. Since $\Phi(x)=0$ and $\Phi(\Pi x)$ is fixed, Taylor expansion along the segment from $\Pi x$ to $x$ gives
\begin{equation*}
 \dist(y,\mathcal K)\le C|x-x_*||y|,\qquad
 y'=DF_*y+O(|x-x_*||y|).
\end{equation*}
For the first estimate, use injectivity of $D\Phi_*$ on the orthogonal complement of $\mathcal K$ in the moving part of the slice. Extend the inner product on $\mathcal K$ to this slice. In a sufficiently small neighborhood we obtain $(|y|^2)'\le -c|y|^2$ for some $c>0$. If $\mathcal K=0$, the first estimate already implies $y=0$. Fixing $\delta$ and integrating to the final time, we have $|(I-\Pi)(\mu_j,\eta_j)|\le Ce^{-c'M_j}$.

For each eigenvalue $i\omega_a$ of $A_*$ let $P_{ja}$ be the spectral projection for $\ad_{\mu_j}X$ on a small disk about $i\omega_a$. Take pairwise disjoint disks. For labels $\lambda_a$ consider $\sum_a i\lambda_a P_{ja}$. First take $\lambda_a=\omega_a$ to obtain $L_j$. Next choose integer labels preserving the zero label, opposite signs and all zero sum relations of length at most $\max(3,\dim\m)$. Indeed these are rational homogeneous equations. Approximate $(\omega_a)$ in their solution space by rational vectors and clear denominators, choosing the approximation close enough that $D_*=\sum_a i\lambda_a P_{*a}\notin\ad\k$. This choice defines $D_j$. For $j$ large, every additive relation among eigenvalues needed for a bracket implies the corresponding relation among the limiting eigenvalues. Since the bracket of two generalized eigenspaces lies in the generalized eigenspace for the sum, both operators are derivations. Spectral interpolation gives real polynomials with zero constant term. The operators kill $\k$ and preserve $\m$ by $K$-invariance of $X$ and Killing orthogonality. The map $(\Pi\mu_j)(X,\cdot)$ preserves each eigenspace of $A_*$ and is close to $A_*$. Its spectral projections for the chosen disks are exactly $P_{*a}$. By smooth dependence of these projections, $P_{ja}-P_{*a}=O(e^{-c'M_j})$. The triple relations imply $\theta(D_*)\Pi\eta_j=0$. This proves \eqref{formula55}.

Finally $\theta(\ad_{\mu_j}X)=d\iota_X+\iota_Xd$ on relative cochains. It commutes with $\theta(D_j)$ and is invertible on each nonzero weight space of $\theta(D_j)$, by the zero sum relations in the corresponding degree. Thus every closed cochain in such a space is exact. The same proof works for $L_j$.
\end{proof}

\subsection*{The lowest weight component and its variation}
To prove Proposition~\ref{prop132}, put $(q,\zeta)=t^{-1}(g,H)$ and $\tau=\log t$. In the rest of this section the tensors $c,\kappa,\eta,A,P_0,\mathcal R$ and the trace vector $U$ are computed in an orthonormal frame for $(q,\zeta)$. A prime denotes $d/d\tau$. Let $b=b(c,\eta)$, $E=\m\oplus\m^*$ and $\mathcal B=\diag(A,0)$. By the relative bracket equations of Section~\ref{sec2}, we have
\begin{equation}\label{formula56}
 \begin{aligned}
 b'&=b/2-\Theta(L)b,\qquad \Sym L=\mathcal R,\\
 r&=|b|^2/12+\tr A/2=-S(q,\zeta)-|U|^2,\qquad r'=r-|\mathcal R|^2,\\
 6\ip{\mathcal R}{Z}&=\ip{\Theta(Z)b}{b}-6\ip{\mathcal B}{Z},\qquad Z\in\mathfrak{so}(J).
 \end{aligned}
\end{equation}
Here the factors $1/2$ in the first equation and $1$ in the equation for $r$ follow from the changes of scale $\sqrt t$ and $t$, respectively. Norms of bracket tensors are full contractions.

Choose the orthogonal part of the frame velocity so that $\n$ stays fixed. More precisely, set $\fr h=\m\ominus\n$ and let $P_{\rm up}$ be block upper triangular on $\n\oplus\fr h$, with symmetric diagonal blocks and symmetric part $P_0$. Then
\begin{equation*}
 L=\begin{pmatrix}P_{\rm up}&0\\-K_{\beta_\eta}&-P_{\rm up}^t\end{pmatrix},
 \qquad \beta_\eta=d_c^\dagger\eta,\qquad
 (\log v)'=-\tfrac12\dim\fr h-\tr (P_0)_{\fr h\fr h}.
\end{equation*}
Indeed, the extra term $-\ad U$ in the geometric frame equation preserves $\n$, vanishes on $\k$ and induces an inner derivation of the reductive quotient $\fr q$. Its trace on $\fr q/\fr l$ vanishes. The same equations hold if we further triangularize the velocity on $\n$ along an invariant flag.

We use the decomposition $E=\fr h\oplus W\oplus\fr h^*$ from Section~\ref{sec7}. To distinguish the two brackets, write $\nu$ for the restriction of the Lie bracket to $\n$ and $w=b(\nu,\eta|_\n)$ for the bracket on $W=\n\oplus\n^*$. For an orthonormal basis $X_i$ of $\fr h$ put
\begin{align*}
 A_i&=\ad_{X_i}|_\n,\qquad \alpha_i=(\iota_{X_i}\eta)|_\n,\qquad
 T_i=\begin{pmatrix}A_i&0\\ K_{\alpha_i}&-A_i^t\end{pmatrix},\\
 \Omega_{ij}&=\pr_\n[X_i,X_j],\qquad u_{ij}=\Omega_{ij}+\eta(X_i,X_j,\cdot)|_\n,\qquad
 \gamma=\eta|_{\fr h}.
\end{align*}
As in \eqref{formula40}, $T_i$ is a derivation of $w$ skew with respect to $J_W=J|_W$. Since $L$ preserves $\fr h^*$ and $W\oplus\fr h^*$, the induced operator $L_W$ satisfies $w'=w/2-\Theta(L_W)w$.

If $w\ne0$, choose $\beta$ as in Lemma~\ref{lem113}, and put $\sigma=|\beta|^2$, $C_\beta=\beta+\sigma I_W$. For the component $w_0$ of weight $\sigma$ set
\begin{equation*}
 \fr c(w)=\inf_{h\in H_\beta}|h\cdot w_0|>0 .
\end{equation*}
We record how this number changes along the parabolic subgroup. For $p\in Q_\beta$ the limit $p_0=\lim_{s\to\infty}e^{-s\beta}p\,e^{s\beta}$ is the block diagonal part of $p$ in the eigenspaces of $\beta$. Applying the same limit to the action on $w$, we obtain $(p\cdot w)_0=p_0\cdot w_0$. Write $p_0=k\exp D$, where $k\in K_W$, $D=D^t\in\mathfrak{so}(q_W)$ and both commute with $\beta$. For $\lambda>0$ this gives
\begin{equation}\label{formula57}
 \fr c(\lambda p\cdot w)=\lambda\exp(\ip D\beta)\,\fr c(w).
\end{equation}
Indeed, $k\exp(D-\ip D\beta\,\beta/\sigma)$ belongs to $H_\beta$ and $\Theta(\beta)w_0=\sigma w_0$. Thus the same weight can be used on the positive multiples of $Q_\beta\cdot w$. The last assertion of Lemma~\ref{lem113} applies there as well. For $w=0$ put $\beta=0$, $\sigma=1$, $C_\beta=I_W$ and $\fr c(w)=1$.

For $w\ne0$ we make a time-dependent change of basis in $K_W$ to use \eqref{formula57} throughout the interval. Extend it by the identity on $\fr h\oplus\fr h^*$, transforming all tensors simultaneously. This leaves $\mathcal B$ fixed since $B_\g(\n,\g)=0$. If $L_-$ denotes the negative $\ad\beta$-weight part of the transformed $L_W$, subtract the compact frame velocity $L_--L_-^t$. Since transposition interchanges opposite $\ad\beta$-weights, the new generator has only nonnegative weights on $W$. The equation for the change of frame is a smooth time-dependent equation on the compact group $K_W$, so the frame exists on each finite subinterval. In this frame the equation on $W$ integrates to $w(\tau)=e^{(\tau-\tau_0)/2}p(\tau)\cdot w(\tau_0)$, where $p'=-L_Wp$ and $p(\tau_0)=\Id$. Thus $p(\tau)\in Q_\beta$ and the same $\beta$ can be used throughout. The symmetric part of the velocity still satisfies \eqref{formula56}. In particular the computation is valid even when this frame moves $\m^*$.

Set
\begin{equation*}
 B_0=\diag(-I_{\fr h},\beta/\sigma,I_{\fr h^*}),\qquad
 \Delta_0=\ip{\mathcal R}{B_0}-2r .
\end{equation*}
We claim that
\begin{equation}\label{formula58}
 \begin{aligned}
 6\sigma\Delta_0
 &=\ip{\Theta(\sigma(I+B_0))b}{b}\\
 &=\ip{(\Theta(\beta)-\sigma I)w}{w}
   +3\sum_i\ip{[\beta,T_i]}{T_i}\\
 &\quad+3\sum_{i,j}\ip{C_\beta u_{ij}}{u_{ij}}+2\sigma|\gamma|^2\ge 0 .
 \end{aligned}
\end{equation}
The first equality follows from \eqref{formula56}, $\Theta(I)b=-b$ and $\ip{\mathcal B}{B_0}=-\tr A$. For the second, lower the output index by $J$ to obtain the alternating tensor $\ip{Jb(\cdot,\cdot)}{\cdot}$. For $D=\sigma(I+B_0)$ we have $D^tJ+JD=2\sigma J$, so the resulting action is $2\sigma I+\theta(D)$. On the three slots in $W$ we obtain the first term. The two mixed components occur in three positions each. The component with two slots in $\fr h$ and one in $\fr h^*$ has weight zero, since $D$ acts by $0$ and $2\sigma I$ on these two spaces. This last component can be nonzero for a homogeneous space.

Define
\begin{equation}\label{formula59}
 \mathcal E=r+\log v-\frac{\log\fr c(w)}{2\sigma},\qquad
 \mathcal L=|\mathcal R-B_0/2|^2+\Delta_0/2,
 \qquad \mathcal E'=-\mathcal L .
\end{equation}
To verify the last identity for $w\ne0$, the equation on $w_0$ involves only the zero $\ad\beta$-weight component of $L_W$. Its part perpendicular to $\beta$ acts through $H_\beta$, while its projection onto $\R\beta$ acts on $w_0$ by the scalar $\ip{L_W}{\beta}$. Thus $(\log\fr c(w))'=1/2-\ip{L_W}{\beta}$. No differentiability of the infimum transverse to the orbit is needed. For $w=0$ this term is absent. In either case, $|B_0|^2=2\dim\fr h+|\beta|^2/\sigma^2$ and
\begin{equation*}
 \mathcal E'=r-|\mathcal R|^2-|B_0|^2/4+\ip{\mathcal R}{B_0}/2=-\mathcal L.
\end{equation*}

\begin{lemma}\label{lem134}
Under \eqref{formula53}, for a fixed presentation and a fixed relative class we have
\begin{equation}\label{formula60}
 \mathcal E(t)\ge\log v(q(t))-C,\qquad
 \int_{\log s}^{\log t}\mathcal L\,d\tau\le C\log s-\log v(q(t)),\quad s\le t\le T_1 ,
\end{equation}
where the argument $t$ on $\mathcal E$ denotes evaluation at $\tau=\log t$. These estimates do not require \eqref{formula51}.
\end{lemma}

\begin{proof}
For the normalized data, $r$ and $\mathcal R$ are bounded. Indeed,
$|U|^4/n\le|\Sym C_U|^2=-\Ric(U,U)$ by the Bochner formula for the trace character, and $\beta_\eta=\delta_q\zeta-\iota_U\zeta$ in an orthonormal frame. By \eqref{formula58} and $C_\beta>0$, the $u_{ij}$ are bounded. In the original frame, take the trace on $\n$ in the formula for $P_0$. The mixed actions contribute commutators of trace zero, so
\begin{equation*}
 4\tr(P_0)_{\n\n}=-|\nu|^2+\sum_{ij}|\Omega_{ij}|^2
                 -\sum_{e_a\in\n}|\iota_{e_a}\eta|_{\rm tens}^2 ,
\end{equation*}
where $e_a$ runs through an orthonormal basis of $\n$ and the last norm is a full contraction. Hence $\nu$ and $w$ are bounded. Since $\fr c(w)\le|w|$ for $w\ne0$, this proves the first estimate once the weight is fixed.

Choose a representative $H_*$ of the common relative class and a fixed orthonormal model on $\n$. The corresponding bracket on $W$ is denoted by $w_*$. In the fixed frame write $H(s)=H_*+d\omega_s$. By a fixed linear right inverse on the image of the relative differential we may take $|\omega_s|_0\le Cs^C$. Restriction to $\n$, change of splitting by the two-form and orthonormalization for $g(s)$ give
\begin{equation*}
 w(s)=\sqrt s\,a_s\cdot w_*,\qquad a_s\in\OO(J_W),\qquad
 |a_s|+|a_s^{-1}|\le Cs^C.
\end{equation*}
The power $\sqrt s$ comes from using the normalized pair at time $s$. Here the change of splitting is triangular with off-diagonal block given up to sign by $\omega_s|_\n$. Thus the bound on the inverse holds as well. If $w_*=0$ there is no logarithm to estimate. Otherwise fix $\beta$ for $w_*$. Factor $a_s=k_sp_s$, with $k_s$ compact and $p_s$ preserving the weight filtration, by the compact-parabolic decomposition of $\OO(J_W)$, see \cite[Lemma~B.2]{BoLa2020}. Remove $k_s$ in the initial frame. The diagonal blocks of $p_s$ and $p_s^{-1}$ are polynomially bounded, and their common block diagonal factor has polar decomposition $k\exp D_s$, where $D_s$ commutes with $\beta$ and $|D_s|\le C\log s$. Applying \eqref{formula57}, we obtain
$\fr c(w(s))=\sqrt s\,e^{\ip{D_s}{\beta}}\fr c(w_*)\ge s^{-C}$.
This also justifies using one weight for the family. Since $\log v(q(s))\le C\log s$, integration of \eqref{formula59} proves \eqref{formula60}.
\end{proof}

\subsection*{Consequences of small dissipation}
We describe the consequences of small $\mathcal L$. In particular we shall need an estimate which is uniform when the norms of the $A_i$ are unbounded.

\begin{lemma}\label{lem135}
For a sequence of normalized data of fixed weight with $\mathcal L\to0$, in the original frames adapted to $\n$ we have
\begin{equation}\label{formula61}
 \begin{gathered}
 \Omega_{ij}=o(1),\qquad \eta-\eta|_\n=o(1),\qquad
 \sum_i[A_i,A_i^t]=o(1),\qquad
 (P_0)_{\fr h\fr h}=-I_{\fr h}/2+o(1).
 \end{gathered}
\end{equation}
Here $\eta|_\n$ is extended by zero on $\fr h$. For any bounded subsequence with limit $b_\infty,\mathcal R_\infty$, put $D_E=I_E/2+\mathcal R_\infty$. Then
\begin{equation}\label{formula62}
 D_E\ge0,\qquad\ker D_E=\fr h,\qquad \Theta(D_E)b_\infty=0 .
\end{equation}
Also the limiting operators $T_i^t$ are derivations of the limiting bracket on $W$.
\end{lemma}

\begin{proof}
In the compact frame chosen for $\beta$ we have $\mathcal R=B_0/2+o(1)$. By \eqref{formula58}, $u_{ij},\gamma=o(1)$ and $\sum_i\ip{[\beta,T_i]}{T_i}=o(1)$. To estimate $\alpha_i$ we use the symmetric endomorphism
$Z=\sum_i[T_i,T_i^t]\in\fr{so}(J_W)$, extended by zero on $\fr h\oplus\fr h^*$. Since $\Theta(T_i)w=0$, we have
\begin{align*}
 \ip{\Theta(Z)w}{w}
   &=\sum_i\ip{[\Theta(T_i),\Theta(T_i)^t]w}{w}
     =\sum_i|\Theta(T_i^t)w|^2,\\
 \sum_i\ip{[Z,T_i]}{T_i}&=|Z|^2.
\end{align*}
Applying \eqref{formula56} and then using the approximation to $\mathcal R$, we obtain
\begin{equation*}
 \begin{aligned}
 6\ip{\mathcal R}{Z}
 &=\sum_i|\Theta(T_i^t)w|^2+3|Z|^2+3\sum_{ij}\ip{Zu_{ij}}{u_{ij}}\\
 &=\frac3\sigma\sum_i\ip{[\beta,T_i]}{T_i}+o(1)|Z|.
 \end{aligned}
\end{equation*}
It follows that $3|Z|^2\le o(1)(1+|Z|)$, and hence $Z=o(1)$ and $\Theta(T_i^t)w=o(1)$. Return to the original frame and take the upper left block of $Z$. This yields
$\sum_i[A_i,A_i^t]-\sum_i K_{\alpha_i}^tK_{\alpha_i}=o(1)$.
Taking the trace first, we get $\alpha_i=o(1)$ and then \eqref{formula61}. In particular, no product of a small error with an unbounded $A_i$ occurs in this argument.

For a bounded convergent subsequence we can also take the compact frames to converge. In this frame $2D_E=I+B_0$. Since $J_W\beta J_W=-\beta$ and $C_\beta>0$, all eigenvalues of $\beta/\sigma$ have absolute value less than one. Each component in \eqref{formula58} has only nonnegative weights for $\Theta(I+B_0)$. Their contributions vanish at the limit, which proves \eqref{formula62}. The compact frame fixes $\fr h$ and its dual. Thus the assertions hold in the original limiting frame.
\end{proof}

Suppose now that $\mathcal L_j\to0$ at times $2s_j\le t_j\le T_{1,j}$ for solutions satisfying the hypotheses of Proposition~\ref{prop132}. Use the quotient norms at $q_j=g_j(t_j)/t_j$. Write $F_p$ for the fixed composition series in $\n_\C$ and $\Pi_p$ for orthogonal projection onto $F_p$. Each $A_i$ preserves this subspace. Taking the trace of its commutator on $F_p$, we obtain
\begin{equation*}
 \sum_i|\Pi_p A_i(I-\Pi_p)|^2
  =\tr\left(\Pi_p\sum_i[A_i,A_i^*]\right)=o(1).
\end{equation*}
Here $*$ denotes the Hermitian adjoint. Hence for any unit vector $x\in\fr p$ with horizontal lift $\widehat x\in\fr h$,
\begin{equation*}
 |\Sym(\ad_{\widehat x}|_\n)|^2=\sum_p|\Sym\rho_p(x)|^2+o(1)
\end{equation*}
uniformly in $x$, using the quotient Hermitian metrics and including the central character in $\rho_p(x)$. Indeed, all strictly triangular blocks have squared norm $o(1)$, and they are orthogonal to the diagonal blocks.

Since $\fr q$ is unimodular, the horizontal block of the formula for $P_0$ gives
\begin{align*}
 \ip{P_0\widehat x}{\widehat x}
 &=\Ric_{\fr q/\fr l}(x,x)-|\Sym(\ad_{\widehat x}|_\n)|^2\\
 &\quad-\tfrac12\sum_i|\Omega(\widehat x,X_i)|^2
        -\tfrac14|\iota_{\widehat x}\eta|_{\rm tens}^2 .
\end{align*}
In fact the two additional terms in the input contraction come from $\ad_{\widehat x}|_\n$ and $\Omega$. The additional Killing term is $-\tr((\ad_{\widehat x}|_\n)^2)/2$, and the output contraction agrees with that on the quotient. If $[x,\fr l]=0$, then $\ad_{\fr q}x$ preserves $\fr p$ and kills $\fr l$. Dropping the nonnegative output contraction, by \eqref{formula61} we get
\begin{equation}\label{formula63}
 -\tfrac12+o(1)\ge
 -|\Sym(\ad_{\fr q}x|_{\fr p})|^2-\sum_p|\Sym\rho_p(x)|^2-o(1).
\end{equation}

\begin{lemma}\label{lem136}
Under the above assumptions, $\lambda(q_j)$ is bounded.
\end{lemma}

\begin{proof}
Otherwise, after taking a subsequence, $\lambda(q_j)=b_j\to\infty$. Apply Lemma~\ref{lem133} on $[t_j/2,t_j]$ in the metric $\bar q_j=b_j^2 q_j$. Here $M_j=b_j^2$. Bring the operators back to the original Lie algebra. We have $|\Sym L_j|\le\delta_j$, $b_j\delta_j\to0$ and $\dist(L_j,\ad\k)\ge c>0$ in the norm given by $\bar q_j$ and the fixed inner product on $\k$.

We show that $L_j$ acts on $\fr q$ and all $V_p$ as the adjoint action of a single element of $\fr q$. It preserves the composition series, since it is a polynomial in $\ad X_j$ with zero constant term. Here $X_j$ denotes $X$ in the original Lie algebra. Thus the action induced on $\fr q$ vanishes on $\fr a$ and equals $\ad y_j$ for some $y_j\in\fr s$. By the identity $[L_j,\ad Y]=\ad(L_jY)$, the difference of its action on $V_p$ and $\rho_p(y_j)$ commutes with the whole representation. By Schur's lemma it is a scalar. Let $a_j$ be the central projection of $X_j+\n$. Then $\chi_p(a_j)$ is the normalized trace of $\ad X_j$ on $V_p$ and is bounded by boundedness of the full bracket in the $\bar q_j$-frame. By injectivity of $\Xi$, after taking a subsequence $a_j\to a$. Fix also the multiplicities in each spectral disk on each $V_p$. By the choice of labels for $L_j$, its normalized trace on $V_p$ is constant along this subsequence and equals $\lim_j\chi_p(a_j)=\chi_p(a)$. Thus $y_j+a$ induces all the required actions. This is why we use $L_j$ before replacing the labels by integers.

Write $y_j+a=u_j+v_j$ in $\fr l\oplus\fr p$. Both summands centralize $\fr l$ since $L_j$ kills $\k$ and this decomposition is $\fr l$-invariant. Let $U_j\in\k$ lift $u_j$. The operator $E_j=L_j-\ad U_j$ has the same diagonal blocks as $\ad\widehat v_j$ on the composition series completed by $\g_\C$. Thus $\tr(E_j^2)=\tr((\ad\widehat v_j)^2)$. Since $\ad U_j$ is skew-symmetric, we have
\begin{equation*}
 c^2\le |E_j|^2=2|\Sym E_j|^2-\tr(E_j^2)
       \le 2\delta_j^2+C|v_j|_{\bar q_j}^2.
\end{equation*}
The symmetric part of the action on each quotient is an orthogonal compression of $\Sym E_j$. Constant scaling of a quotient metric does not change adjoints. For the $q_j$-unit vector $x_j=b_jv_j/|v_j|_{\bar q_j}$, the norms on the right hand side of \eqref{formula63} are therefore $O(b_j\delta_j)=o(1)$. This is a contradiction.
\end{proof}

\begin{proof}[\textbf{Proof of Proposition~\ref{prop132}}]
By \eqref{formula60}, it suffices to prove a uniform positive lower bound for $\mathcal L$ on $[2s,T_1]$. Otherwise we have the sequence just considered. By Lemma~\ref{lem136}, in equivariant orthonormal frames adapted to $\n$ the full brackets subconverge. Indeed, one can use positive square roots on $\n$ and on the quotient followed by orthogonal horizontal lifting. We use a subscript $*$ for the limit and denote the fixed vertical space by $N$. By \eqref{formula61}, the limiting algebra is $\fr q_*\ltimes N$ where $\fr q_*=\k\oplus\fr h$. The action of $\k$ is unchanged. Denote the representation of $\fr q_*$ on $N$ by $V$.

We replace the bracket of $N$ by zero and set the three-form equal to zero, keeping the action $V$. This gives a Lie algebra $\g^a=\fr q_*\ltimes N_{\rm ab}$. The Killing form is unchanged, since it vanishes on $N$ and its remaining terms are the Killing form of the quotient and the trace form of $V$. Thus the canonical complement is unchanged. For this auxiliary algebra, by \eqref{formula61} we have
\begin{equation}\label{formula64}
 P_0^a=-I_{\fr h}/2\oplus 0_N.
\end{equation}
In fact the horizontal block does not involve the bracket of $N$, the mixed block vanishes, and the vertical block is $\sum_i[A_i,A_i^t]/2=0$.

We first show that the nilradical of $\g^a$ is exactly $N$. Write $\fr b$ for this nilradical, so $N\subseteq\fr b\subseteq\m$. Apply the algebraic inequality \eqref{formula58} to $\g^a$ with vertical ideal $\fr b$ and denote the resulting operator by $B_0'$. By \eqref{formula64} and $\tr P_0^a=-r^a$,
\begin{equation*}
 \dim\fr h=2r^a
 \le\ip{\diag(P_0^a,-P_0^a)}{B_0'}\le\dim\fr h .
\end{equation*}
The last inequality follows from the operator norm bound $|B_0'|_{\rm op}\le1$. On $\fr b\oplus\fr b^*$ this bound is strict by $C_\beta>0$ and $J_W\beta J_W=-\beta$ for the new weight. If $\fr b$ were larger than $N$, a unit vector in $\fr b\cap\fr h$ and its dual would give strict inequality in the last estimate. This proves the assertion.

We next identify the quotient, keeping track of $\fr l$ and the characters. In the orthonormal frames the characters $\Xi_j$ are bounded since they are normalized traces of bounded adjoint operators on subquotients. Pass to $\Xi_j\to\Xi_*$. For $x\in\fr q$ and any lift $\widehat x$, the spectral radii satisfy
\begin{equation}\label{formula65}
 \operatorname{spr}(\ad_{\widehat x}|_{\n_\C})
 \le C\big(\operatorname{spr}(\ad_{\fr q}x)+|\Xi(x)|\big).
\end{equation}
To see this, take the Jordan decomposition of the semisimple projection of $x$ in $\fr s_\C$ and conjugate its semisimple part into a fixed Cartan subalgebra. Each eigenvalue on $V_p$ is a weight evaluated there plus the character $\chi_p(x)$. The roots span the dual of the Cartan subalgebra. This proves \eqref{formula65} with a constant depending only on the fixed representations. By continuity it holds also at the limit.

Let $I$ be the intersection of the nilradical of $\fr q_*$ with $\ker\Xi_*$. For $x\in I$, both $\ad_{\fr q_*} x$ and $V_x$ are nilpotent by \eqref{formula65}. Hence $I\ltimes N_{\rm ab}$ is a nilpotent ideal of $\g^a$, so $I=0$. Writing $d_a=\dim\fr a$, we have
\begin{equation*}
 d_a\le\dim\fr z(\fr q_*)\le\dim\operatorname{nilrad}(\fr q_*)
 \le\operatorname{rank}_{\R}\Xi_*\le d_a.
\end{equation*}
For the first inequality, take the limit of the old central planes. Since $\Xi_*$ kills commutators and the bracket of the radical with $\fr q_*$ lies in its nilradical, the radical is central. Thus the quotient is reductive. Its center and its derived algebra are the limits of the corresponding subspaces.

We need an isomorphism identifying the images of the isotropy. Align the semisimple subspaces by $\k$-equivariant orthogonal transformations tending to the identity, using the polar factors of the projections. In the space of equivariant brackets on the common semisimple subspace, the linearized Jacobi kernel at the limit is exactly the tangent space of equivariant changes of basis. This follows from the second Whitehead lemma by averaging. The inverse function theorem moves a nearby bracket into the affine slice perpendicular to this tangent space. The linearized Jacobi operator is injective on the slice, so the Jacobi equation and Taylor's formula force the displacement to be zero. The resulting isomorphism identifies the semisimple projections of every isotropy element because the two adjoint actions agree and the semisimple center is zero. On the two centers use the isomorphisms $\Xi_j,\Xi_*$ onto the fixed real subspace $\Xi(\fr a)$. They agree on the corresponding central projections of the isotropy by constancy of the characters on $\k$. We have therefore identified the triples $(\fr q_*,\fr l_*,\Xi_*)$ and $(\fr q,\fr l,\Xi)$.

Finally, let $Q_{\rm sc}$ be the simply connected group with algebra $\fr q_*$ and $L$ its connected analytic subgroup with algebra $\fr l_*$. This subgroup is closed. Indeed the original connected nilradical is closed, since its closure is a connected nilpotent normal subgroup. The image of the compact group $K$ in the quotient by the nilradical is closed. Pulling it back to the simply connected cover and taking the identity component proves the assertion by the identification of triples. Integrate $V$ to $Q_{\rm sc}$ and form
\begin{equation*}
 X^a=(Q_{\rm sc}\ltimes N_{\rm ab})/L .
\end{equation*}
The isotropy acts orthogonally, and the metric is complete. The isotropy representation is faithful at the Lie algebra level, so the action kernel is discrete. For the trace vector $U^a$, by \eqref{formula64} we have
\begin{equation*}
 (\Ric^a)^\sharp=-I/2+\Sym\big((\tfrac12\pr_N-\ad U^a)|_\m\big).
\end{equation*}
Both terms inside the symmetric part extend to derivations vanishing on $\k$. They integrate on the simply connected transitive group and preserve $L$ pointwise. Hence the action kernel is preserved as well. We obtain a semi-algebraic expanding soliton for the effective group with Lie algebra $\g^a$ and zero three-form. By Theorem~\ref{thm14} this group contains a simply transitive solvable subgroup of real type. Proposition~\ref{prop131} implies \eqref{formula51} for $\g^a$. The nilradical of $\g^a$ is $N$ and the quotient characters are precisely the limiting characters, since the composition flags can also be taken to converge and their successive actions have these central characters. More explicitly, on each limit subquotient a central element is the limit of central elements acting by scalars with limits prescribed by $\Xi_*$. Further decomposition can only repeat these scalars. By the isomorphism of triples, \eqref{formula51} holds for the original presentation, a contradiction.
\end{proof}

\subsection*{Growth of the normalized brackets}
\begin{proposition}\label{prop137}
If \eqref{formula51} holds, then every invariant metric satisfies
\begin{equation}\label{formula66}
 |c|^2+|\kappa|\le C(-\scal_g)
\end{equation}
for a constant depending only on the presentation and the inner product on $\k$. If \eqref{formula51} fails, every Type III solution satisfies $\lambda(g(t)/t)\ge c_1t^{\delta_1}$ for all sufficiently large $t$, where $c_1,\delta_1>0$.
\end{proposition}

\begin{proof}
First, on a fixed solvable Lie algebra $\fr u$ of real type with nilradical $\fr n_u$, let $\mu_u$ be the bracket in an orthonormal frame, write $\nu_u$ for its restriction to $\fr n_u$ and let $Y_i$ be an orthonormal basis of $\fr n_u^\perp$. Put $B_i=\ad_{Y_i}|_{\fr n_u}$, and denote the trace vector by $U_u$. Since $[\fr u,\fr u]\subset\fr n_u$, taking traces in the Ricci formula yields
\begin{equation*}
 -\scal_g=\tfrac14|\nu_u|^2
 +\tfrac14\sum_{i,j}|[Y_i,Y_j]|^2+\sum_i|\Sym B_i|^2+|U_u|^2 .
\end{equation*}
In a fixed complex triangularization, the imaginary parts of the diagonal characters are linear combinations of their real parts. Indeed all the former vanish on the common kernel of the latter by real type. The real part of each eigenvalue of $B_i$ has absolute value at most $|\Sym B_i|$. Consequently $|B_i|^2=2|\Sym B_i|^2-\tr(B_i^2)\le C|\Sym B_i|^2$. We obtain $|\mu_u|^2\le C(-\scal_g)$.

Under \eqref{formula51}, use the Iwasawa complement of Proposition~\ref{prop131} and write it as a graph $jX=X+\alpha(X)$, $X\in\m$. Give this subalgebra the metric for which $j$ is an isometry and put $m_1=|\mu_u|$. Its scalar curvature agrees with $\scal_g$. The map $\alpha$ factors through the projection $P_s:\m\to\fr p_s$ induced by $p$ and vanishes on the lifts of $\fr a_s\oplus\fr a_1$. Use a fixed Cartan norm on $\fr p_s$. For $|X|_g=1$, choose $k\in K$ such that $Y=\Ad(k)X$ satisfies $P_sY=D\in\fr a_s$. This is possible since $p\k$ contains $\fr k_s$. Then $jY=Y$. Each positive restricted root evaluated on $D$ is an eigenvalue of $\ad_{\fr u}Y$, as seen on the Iwasawa quotient. These roots span $\fr a_s^*$, so $|P_s X|=|D|\le C m_1$ and $|\alpha|_{g\to\k}\le C m_1$. For $\fr p_s=0$ the map $\alpha$ vanishes.

Set $\mu'(X,Y)=j^{-1}[jX,jY]$. Comparing the two components, we get
\begin{align*}
 c(X,Y)&=\mu'(X,Y)-[\alpha(X),Y]+[\alpha(Y),X],\\
 \kappa(X,Y)&=\alpha(\mu'(X,Y))-[\alpha(X),\alpha(Y)] .
\end{align*}
Since the norm of $\rho(Z)$ satisfies $|\rho(Z)|^2=-\tr(\rho(Z)^2)$ for $Z\in\k$, it is independent of the invariant metric. Thus $|c|\le C m_1$ and $|\kappa|\le C m_1^2$, proving \eqref{formula66}.

For the other assertion we record a determinant estimate. On $\fr q$ the form $B_{\fr q}+\operatorname{Re}\ip{\Xi}{\Xi}_\C$ is nondegenerate, where we use the pullback by the central characters of the standard Hermitian form. In the basis formed by a fixed basis of $\fr l$ and an orthonormal basis of $\fr p$ for the quotient metric of $q$, its determinant has absolute value $c_2 v(q)^{-2}$, $c_2>0$. Its coefficients are bounded by $C(1+\lambda(q)^2)^2$ since the quotient brackets are projections of the original brackets and the characters are normalized traces on subquotients. Therefore
\begin{equation}\label{formula67}
 v(q)^{-2}\le C(1+\lambda(q)^2)^{2\dim\fr q}.
\end{equation}
If \eqref{formula51} fails, fix a sufficiently large $s$ for a given solution and apply \eqref{formula54} with $T_1$ arbitrary. Then $v(g(t)/t)\le C t^{-\eps}$, and the assertion follows from \eqref{formula67}.
\end{proof}

\section{A comparison solution on a fixed transitive group}\label{sec10}

In this section, we approximate a Type III solution by an exact solution on a fixed solvable Lie group of real type. The main point is to choose one group for all sufficiently large times. At a given time the averaging in Lemma~\ref{lem133} produces a new symmetry, but the circle obtained there can depend on time. To pass from a family of such circles to fixed symmetries, we compare the flows up to prescribed final times and then estimate the variation of a spectral projection.

\begin{theorem}\label{thm141}
Let $M=G/K$ be simply connected with $G$ connected and effective and $K$ compact. Suppose that $(g,H)$ is an invariant Type III solution. There exist a compact connected abelian subgroup $C\subset\Aut(G)$ fixing $K$ pointwise and a $G\rtimes C$-invariant solution $(g^\natural,H^\natural)$ on $[t_0,\infty)$ such that, in a fixed frame,
\begin{equation}\label{formula68}
 |g(t)-g^\natural(t)|_0+|H(t)-H^\natural(t)|_0
       =O\big(\exp(-c t^\gamma)\big)
\end{equation}
for some $c,\gamma>0$. These solutions have the same relative three-form class. The enlarged group contains a simply transitive solvable subgroup of real type, and $M$ is diffeomorphic to $\R^n$. For each fixed order the estimate holds also for logarithmic time derivatives and covariant derivatives measured in $g^\natural(t)/t$, after decreasing $c$.
\end{theorem}

If \eqref{formula51} holds, we may take $C$ to be trivial and use Proposition~\ref{prop131}. Otherwise Proposition~\ref{prop137} gives a lower bound for the growth of the normalized brackets. We use this bound in Proposition~\ref{prop144} to approximate the pair at each large time by one with additional symmetries. Lemma~\ref{lem145} gives the spectral gap needed to choose the symmetries independently of time. We finally solve the equation backwards from a sequence of these times to obtain a single solution with the required symmetries.

\subsection*{Comparison of invariant pairs}
We first need the following comparison estimate. The constants in it may depend on the fixed presentation.

\begin{lemma}\label{lem142}
Suppose a reference solution on $[T,T_1]$, $2\le T\le T_1$, satisfies \eqref{formula53} with $s=T$. There exist $C_1,N$ independent of $T,T_1$ such that if another invariant closed initial pair differs from the reference pair by at most $\epsilon$ in the fixed norm and $C_1T_1^N\epsilon\le1$, its solution exists up to $T_1$. On the whole interval the difference is bounded by $C_1T_1^N\epsilon$ in the same norm and the new solution satisfies $uQ(u)\le2K_0+2$.
\end{lemma}

\begin{proof}
Join the two initial pairs by an affine segment with parameter $\sigma\in[0,1]$ and use $u$ for time. Work first on the common interval on which $uQ(u)\le2K_0+2$ for the whole family. Integrating $|\partial_u g|_g\le C/u$ and using $|H|_{g,\wedge}^2\le C/u$, we have
$|g|_0+|g^{-1}|_0+|H|_0\le C u^m$
for some $m$. This also uses $T^{K_0}\epsilon$ small at the initial time. In particular all changes of tensor norms and all invariant differential operators of fixed order arising from the connection are bounded by powers of $u$. Applying this observation directly to the derivative of the flow vector field would yield an exponential loss.

Let $\xi=\partial_\sigma g$ and $\psi=\partial_\sigma H$. For each $\sigma$, solve the linear equation for an invariant vector field $Y$,
\begin{equation*}
 \partial_uY=-\mathscr B_g(k),\qquad Y(T)=0,\qquad
 k=\xi+\mathcal L_Yg,\qquad z=\psi+\mathcal L_YH ,
\end{equation*}
where $\mathscr B_g(k)=(\tfrac12d\tr_g k-\operatorname{div}_g k)^\sharp$. By naturality, linearization of \eqref{formula1} and the Ricci variation formula, we have
\begin{equation}\label{formula69}
 \begin{aligned}
 \partial_u k&=\Delta_L k+\tfrac12D(H_g^2)[k,z],\\
 \partial_u z&=-d\big(\delta_gz+(D\delta)_g[k]H\big)+d\iota_{\partial_uY}H .
 \end{aligned}
\end{equation}
Here $\Delta_L$ is the Lichnerowicz Laplacian with leading term $\tr_g\nabla^2$. The Lie derivative arising from the Ricci variation cancels $\mathcal L_{\partial_u Y}g$, and $dH=0$ gives the last term in the second equation.

We reduce the order of the mixed terms by solving for a two-form. Let $e=\psi(T)$ be independent of $u$ and solve
\begin{equation*}
 \partial_u a=-\delta_g z-(D\delta)_g[k]H+\iota_{\partial_uY}H-d\delta_g a,\qquad a(T)=0 .
\end{equation*}
Taking $d$ and comparing with \eqref{formula69}, we have $z=e+da$. Hence the principal operator on $a$ is $-(d\delta_g+\delta_gd)$ and the inhomogeneous term is $-\delta_g e$. This argument allows arbitrary closed variations $e$.

Differentiating the two inverse metrics in $H_g^2$ and the connection in $\delta_g$, we get
\begin{align*}
 |D(H_g^2)[k,z]|&\le C_n\big(|H|^2|k|+|H|(|\nabla a|+|e|)\big),\\
 |(D\delta)_g[k]H|+|\iota_{\partial_uY}H|
 &\le C_n\big(|k||\nabla H|+|\nabla k||H|\big).
\end{align*}
In the evolution of $Y_1=|k|^2+|a|^2$, the spatial Laplacian vanishes by homogeneity. By the two Bochner formulas, the curvature terms and the time derivatives of the inverse metrics contribute at most $CY_1/u$. Since $|H|\le C u^{-1/2}$, the mixed first derivatives can be absorbed into $2|\nabla k|^2+2|\nabla a|^2$ at the cost of another $CY_1/u$. In the current norm, $|e|+|\delta_g e|\le Cu^m\epsilon$ after increasing $m$. Using $2|a||\delta_g e|\le |a|^2/u+u|\delta_g e|^2$, we obtain
\begin{equation*}
 \partial_uY_1\le CY_1/u+Cu^{m_1}\epsilon^2,\qquad
 Y_1(T)\le CT^{m_1}\epsilon^2 .
\end{equation*}
Thus $|k|+|a|\le Cu^{m_2}\epsilon$. We can now use the polynomial bounds for invariant differential operators, first to estimate $\partial_uY$ and integrate in a fixed basis, and then to estimate $da$, $\mathcal L_Yg$ and $\mathcal L_YH$. It follows that $|\xi|_0+|\psi|_0\le Cu^{m_3}\epsilon$.

Integration in $\sigma$ proves the comparison estimate. In the same way each of $u^2|\Rm|^2$, $u^2|\nabla H|^2$ and $u^2|H|^4$ differs from its reference value by at most $Cu^{m_4}\epsilon$, since all their derivatives with respect to the data are polynomially bounded on this family. By increasing $C_1,N$, the change in $uQ$ is less than one. The same strict bound holds initially by the initial norm estimates. Therefore there is no first exit. On any fixed interval the pairs remain in a compact subset of the positive definite domain, and the assertion follows by continuation.
\end{proof}

We next fix a common presentation for a sequence of circle extensions. Denote by $\mathcal A$ the identity component of the group of automorphisms of $\g$ fixing $\k$ pointwise and acting trivially on $H^3(\g,\k)$. This group is semialgebraic. In fact the induced action on the fixed spaces of cocycles and coboundaries is given by rational functions. Write $\fr c_0$ for its Lie algebra. For a finite set $I=-I\subset\Z$ containing $0$ put
\begin{equation*}
 \mathcal P_I=\{D\in\fr c_0:\ \prod_{m\in I}(D-im\Id)=0\}.
\end{equation*}

\begin{lemma}\label{lem143}
There are only finitely many $\mathcal A$-orbits in $\mathcal P_I$. Fix a representative $D_0$ of one orbit. Every $D$ in this orbit has the form $FD_0F^{-1}$, where $F\in\mathcal A$ and $|F|_0+|F^{-1}|_0\le C(1+|D|_0)^N$.
\end{lemma}

\begin{proof}
Since $\ad D_0$ is semisimple, its image and kernel give a direct sum $\fr c_0=W_0\oplus V_0$. The differential at $(0,0)$ of $(B,A)\mapsto e^B(D_0+A)e^{-B}$ on $W_0\oplus V_0$ is invertible. If $A\in V_0$ is small and $D_0+A\in\mathcal P_I$, the restriction of $D_0+A$ to each eigenspace of $D_0$ is semisimple with only the original eigenvalue. Thus $A=0$. This gives local continuous conjugacies. All orbits are relatively open and closed, and the algebraic set $\mathcal P_I$ has finitely many connected components.

On a fixed orbit minimize $|F|_0+|F^{-1}|_0$ over the conjugacies. The minimum is attained by compactness of sublevel sets. It is semialgebraic by quantifier elimination and locally bounded by the local conjugacies. Its supremum for $|D|_0\le R$ on the closed orbit is a finite semialgebraic function of $R$ for $R$ sufficiently large. The polynomial growth property in one variable gives the desired estimate, see \cite{BoCoRo1998}.
\end{proof}

An automorphism preserving $\k$ integrates to an automorphism of the simply connected covering group preserving the full preimage of $K$, since this preimage is connected by simple connectivity of $M$. Its largest normal subgroup is the covering kernel by effectiveness. Thus the automorphism descends to $G$ and induces a map of $M$ fixing the base point.

In particular the circles in Lemma~\ref{lem133} act on $M$. When we average an initial pair over such a circle, the three-form stays closed and its relative class is unchanged. Conjugating to the fixed generator $D_0$ by Lemma~\ref{lem143} preserves this class as well. On
$(G\rtimes_{\exp(\theta D_0)}S^1)/(K\times S^1)$
the relative complex identifies with the circle-invariant subcomplex of the previous one. Restriction induces an injection on cohomology by averaging primitives. In degree three it is surjective since the circle acts trivially on cohomology. Thus the relative class is fixed in the enlarged presentation whenever it was fixed in the previous one.

\subsection*{Approximation by pairs with additional symmetries}
Put $Z=(q,\zeta)=t^{-1}(g,H)$ for the given Type III solution. Let $\mathcal B_1$ be the set of invariant pairs on $M$ with positive definite metric and closed three-form which admit a finite sequence of the following extensions, ending in a presentation satisfying \eqref{formula51}. At each step add a circle of automorphisms preserving the pair, fixing the current isotropy pointwise and acting trivially on relative cohomology in degree three. Require that its generator be a polynomial without constant term in an inner derivation of the current Lie algebra, independent of the adjoint action of the isotropy. At each step divide out the action kernel. We allow zero steps.

\begin{proposition}\label{prop144}
For some $\gamma>0$ and all sufficiently large $t$, we have
\begin{equation}\label{formula70}
 \dist_0(Z(t),\mathcal B_1)\le e^{-t^\gamma}.
\end{equation}
\end{proposition}

\begin{proof}
We first describe one step for a sequence of solutions on $[s_j,U_j]$ with $s_j\to\infty$ and $\log s_j/\log U_j\to0$. Suppose the presentation, relative class and bound in \eqref{formula53} are fixed. If \eqref{formula51} fails, choose
\begin{equation*}
 \log t_j=(\log s_j\log U_j)^{1/2},\qquad M_j=t_j\lambda(g_j(t_j))^2 .
\end{equation*}
Then $t_j/2\ge s_j$ for large $j$, and $v(g_j(t_j)/t_j)\le t_j^{-\eps/2}$ by \eqref{formula54}. Hence $M_j\ge t_j^{\gamma_1}$ for some fixed $\gamma_1>0$ by \eqref{formula67}.

Apply Lemma~\ref{lem133} at $t_j$ and average the two tensors there over the circle generated by $D_j$. In the frames of the lemma, $D_j$ is exponentially close to a skew-symmetric operator and $|\theta(D_j)\eta_j|\le Ce^{-cM_j}$. Integrating the infinitesimal action for $0\le\theta\le2\pi$, the change of the pair is bounded by $Ce^{-cM_j}$. Returning to the original frame and scale costs at most powers of $t_j$, by \eqref{formula53} and the metric comparison used in Lemma~\ref{lem142}. Decrease $c$ to absorb these powers. Since $\log U_j\le(\log t_j)^2$ for large $j$, Lemma~\ref{lem142} implies that the solution from the averaged pair exists to $U_j$ and differs from the given one by at most $C U_j^N e^{-c M_j}$ throughout $[t_j,U_j]$. By uniqueness it preserves the new symmetry.

Also $|D_j|_0\le Ct_j^N$. After passing to a subsequence, Lemma~\ref{lem143} provides a common generator $D_0$ and conjugacies $F_j$ with polynomial bounds for both $F_j$ and $F_j^{-1}$. Pulling the averaged solutions back by $F_j$, we have invariant solutions on a fixed enlarged presentation. The action kernel is finite. Indeed an infinitesimal element of the kernel has the form $(Z_0,a)$ with $Z_0\in\k$, and its bracket with $\g$ must vanish by effectiveness of the old action. Thus $\ad Z_0+aD_0=0$, which implies $Z_0=0$ and $a=0$. The kernel lies in the compact isotropy. The new solutions satisfy the same assumptions with $s_j$ replaced by $t_j$ and new fixed constants. Their relative class is fixed by the preceding cohomology argument. Each step increases the dimension of the effective group by one. Since this dimension is at most $n(n+1)/2$, the process must reach \eqref{formula51} after a bounded number of steps.

Suppose now that \eqref{formula70} fails. Choose $U_j\ge e^j$ with distance greater than $\exp(-U_j^{1/j})$ and start with $s_j=U_j^{1/\sqrt j}$. For a single Type III solution \eqref{formula53} holds for all these intervals with a uniform $K_0$, by integration from time one. At step $r\ge1$ we have $\log t_j/\log U_j=j^{-1/2^{r+1}}$. Hence for every fixed $\gamma_1>0$,
\begin{equation*}
 t_j^{\gamma_1}/(U_j^{1/j}+\log U_j)\longrightarrow\infty .
\end{equation*}
Consequently all the errors above remain $o(\exp(-U_j^{1/j}))$ even after multiplication by any fixed power of $U_j$. Undo the conjugacies in reverse order, transporting each subsequent extension by the same conjugacy. An automorphism $F$ intertwines a polynomial in $\ad X$ with the same polynomial in $\ad(FX)$. Thus the pulled back extensions still satisfy the defining conditions of $\mathcal B_1$. At each step only the current presentation is needed for this transport. The errors incurred by the finitely many inverse changes of basis are polynomial factors. Finally divide the tensors by $U_j$. The resulting distance to $\mathcal B_1$ contradicts the choice of $U_j$.
\end{proof}

For each large $t$ take $Z^b(t)\in\mathcal B_1$ within twice the bound in \eqref{formula70}. We do not require the choice to be continuous. The new circle generators used to obtain $Z^b(t)$ may carry additional imaginary characters, since we have replaced real frequencies by integer labels. We shall keep only those infinitesimal symmetries which correspond to the characters of the original algebra.

Let $\mathcal J$ consist of the real derivations $B$ of $\g$ preserving $\k$ and the fixed composition series $F_p$ of $\n_\C$, acting trivially on $H^3(\g,\k)$, and inducing on $\fr q$ and $V_p$ the operators
\begin{equation}\label{formula71}
 \ad_{\fr q} y,\qquad \rho_p(y)+\chi_p(z)I
 \qquad\text{for some }(y,z)\in\fr s\oplus\fr a_0 .
\end{equation}
The pair is unique by injectivity of $\Xi$ on $\fr a$. By taking commutators, $\mathcal J$ is a Lie algebra and $p_0:\mathcal J\to\fr s\oplus\fr a_0$, $B\mapsto(y,z)$, is a homomorphism. Its kernel acts by strictly lowering the flag completed by $\g_\C$. We have $\ad\k\subset\mathcal J$ since $\ad\k$ acts trivially on relative cochains. Every $B\in\mathcal J$ preserves $\m$ by invariance of $B_\g$.

For $Z=(q,\zeta)$ let $q^+=(-B_\g|_\k)\oplus q$ and extend $\zeta$ by zero on $\k$ to $\widehat\zeta$. In fixed inner products set
\begin{equation*}
 \mathscr L_Z B=\big(q^+(B\cdot,\cdot)+q^+(\cdot,B\cdot),\theta(B)\widehat\zeta\big),
 \qquad P_Z=\mathscr L_Z^t\mathscr L_Z .
\end{equation*}
Set $d=\dim\fr k_s+\dim\fr a_0$.

\begin{lemma}\label{lem145}
We have $\dim\ker\mathscr L_Z\le d$. If $\dim\mathcal J>d$ and $|q|_0+|q^{-1}|_0\le t^{C_0}$, the $(d+1)$-st eigenvalue of $P_Z$ in increasing order is at least $c t^{-C_1}$. For $Z^b\in\mathcal B_1$, the kernel has dimension $d$ and is the direct sum of $\ad\k$ and an abelian algebra of derivations vanishing on $\k$.
\end{lemma}

\begin{proof}
The subspace $p_0^{-1}(\fr p_s\oplus0)$ has codimension at most $d$. On it $\tr(B^2)\ge0$, since on each successive quotient the action of $\fr p_s$ is self-adjoint for a suitable inner product. Consequently
\begin{equation*}
 |B|_{q^+}^2=2|\Sym_{q^+}B|_{q^+}^2-\tr(B^2)
 \le \tfrac12|(\mathscr L_ZB)_1|_{q^+}^2 .
\end{equation*}
The first two assertions follow by the min-max principle and comparison with fixed norms.

Consider now the final extension for $Z^b$, with Lie algebras $\g'=\g\rtimes\fr w$ and $\k'=\k\oplus\fr w$. Indeed, every new circle generator annihilates the previous isotropy, in particular all the earlier generators. It preserves the original $\g$ and all $F_p$, since it is a polynomial in the adjoint action at the preceding step and these spaces are preserved inductively. Thus $\fr w$ is abelian, centralizes $\k$ and acts on $\g$ by derivations. These act trivially on the original relative cohomology in degree three, by the equivariance of restriction and the cohomology isomorphisms at each step.

On the original quotient $\fr q$, each added operator kills the center. This follows inductively from the polynomial description with zero constant term, since all preceding adjoint actions on this quotient kill the center. On $\fr s$ its action is inner. For $A\in\g'$ write $\ad y$ for its action on $\fr q$. As in Lemma~\ref{lem136}, subtracting the action of a lift of $y$ leaves scalar operators $\lambda_p(A)$ on the factors $V_p$. This defines a homomorphism
\begin{equation*}
 p':\g'\longrightarrow\fr s\oplus\C^m,\qquad
 A\longmapsto(y,(\lambda_p(A))_{p=1}^m),
\end{equation*}
where $m$ is the number of composition factors and the second component consists of normalized traces. Its image is $\fr s\oplus A'$ for a real subspace $A'\supseteq\Xi(\fr a)$.

The kernel of $p'$ is the nilradical $\n'$ of $\g'$. In fact the kernel acts trivially on all successive quotients of the flag completed by $\g_\C$ and $\g'_\C$, so is a nilpotent ideal. Conversely, any nilpotent ideal projects trivially onto the semisimple factor and acts nilpotently on $V_p$, so all the scalars vanish. We have $\n'\cap\g=\n$ and $[\g',\n']\subseteq\n$, since $\g'/\g$ is abelian. The composition factors of $\n'_\C$ are thus the original factors with their extended actions, together with trivial factors. In particular, by \eqref{formula51} for the enlarged presentation,
\begin{align*}
 p'(\k')&=\fr k_s'\oplus(A'\cap i\R^m),\\
 p'(\k')\cap p'(\g)&=\fr k_s'\oplus\Xi(\fr a_0)
\end{align*}
for a maximal compactly embedded subalgebra $\fr k_s'$ of $\fr s$. Since $p'$ is injective on $\k'$, the preimage of this intersection in $\k'$ is a $d$-dimensional subalgebra $\k_0$ containing $\k$. It is the direct sum of $\k$ and $\k_0\cap\fr w$. Its action on $\g$ is faithful, since this action determines $p'$. By construction its image belongs to $\mathcal J$ and annihilates $Z^b$. The upper bound already proved implies that this image equals $\ker\mathscr L_{Z^b}$.
\end{proof}

\subsection*{An exact solution with the additional symmetries}
\begin{proof}[\textbf{Proof of Theorem~\ref{thm141}}]
We first obtain a fixed algebra of derivations. Write $\Pi(Z)$ for the orthogonal projection onto the sum of the first $d$ eigenspaces of $P_Z$, counting multiplicities and cutting at a spectral gap. If $d=0$ or $d=\dim\mathcal J$, take the zero or identity projection, respectively. Along the segment between $Z(t)$ and $Z^b(t)$ the lowest $d$ eigenvalues are bounded by $C\exp(-ct^\gamma)$ by the min-max principle applied to $\ker\mathscr L_{Z^b(t)}$. The remaining eigenvalues are bounded below by $c_1t^{-C_1}$ by Lemma~\ref{lem145}. Thus the projection is well defined. The resolvent formula with a circle of radius $c_1t^{-C_1}/2$ centered at zero gives polynomial bounds for its first and second derivatives on this segment. For each $t$ keep this contour fixed when differentiating with respect to $Z$.

Write the normalized equation as $\partial_\tau Z=\mathcal F(Z)$, $\tau=\log t$. In the original invariant tensor space $\mathcal F$ is rational with denominator a power of $\det q$, so its derivatives of every fixed order are polynomially bounded on the segment. At each $Z^b$ we have
\begin{equation*}
 d\Pi_{Z^b}\mathcal F(Z^b)=0 .
\end{equation*}
Indeed each element of $\ker\mathscr L_{Z^b}$ generates automorphisms preserving $Z^b$ and hence preserving the short time solution from $Z^b$. By the dimension bound, the kernel remains the same. Comparing the derivatives at the two ends of the segment, we obtain
\begin{equation*}
 |\partial_\tau\Pi(Z(t))|_0\le C e^{-ct^\gamma}.
\end{equation*}
Integrating in $d\tau=dt/t$, we obtain a fixed orthogonal projection $\Pi_\infty$ of rank $d$ with
\begin{equation}\label{formula72}
 |\Pi(Z(t))-\Pi_\infty|_0+|\Pi(Z^b(t))-\Pi_\infty|_0
 \le C e^{-c't^\gamma}.
\end{equation}
This argument only uses the pointwise approximation by $Z^b(t)$.

Set $\fr t=\operatorname{im}\Pi_\infty$. As a limit of the kernels of $\mathscr L_{Z^b(t)}$, it is a Lie algebra containing $\ad\k$ as an ideal and $[\fr t,\fr t]\subseteq\ad\k$. By \eqref{formula72} and the polynomial bounds, for every fixed $B\in\fr t$,
\begin{equation}\label{formula73}
 |\mathscr L_{Z(t)}B|_0\le C_B e^{-c't^\gamma}.
\end{equation}
Project $q(t)^+$ in the fixed norm onto the subspace of symmetric forms for which a fixed basis of $\fr t$ is skew. The distance to this subspace is bounded by a constant times the norm of the residuals of the defining linear equations. Since the least eigenvalue of $q(t)^+$ is bounded below by a negative power of $t$, by \eqref{formula73} its projection is still positive definite for large $t$. Thus $\fr t$ preserves a common positive definite inner product.

Take the orthogonal complement $\fr c$ of $\ad\k$ in $\fr t$ with respect to $-\tr(AB)$. It is a central ideal by invariance of this inner product and $[\fr t,\fr t]\subseteq\ad\k$. For $B\in\fr c$ and $Y\in\k$ we have $\ad(BY)=[B,\ad Y]=0$, so $BY=0$ by effectiveness. Hence $C=\overline{\exp\fr c}$ is a compact connected abelian group of automorphisms fixing $K$ pointwise. Its action on $H^3(\g,\k)$ is trivial. Its dimension may be greater than $\dim\fr c$.

Let $Z^0=(q^0,\zeta^0)$ be the average of $Z$ over $C$. In a fixed invariant tensor space the subspace fixed by $C$ is the common kernel of the infinitesimal actions of $\fr c$. Applying again the fixed linear estimate and then using equivariance of $\mathcal F$, we have
\begin{equation}\label{formula74}
 |Z^0-Z|_0+|\partial_\tau Z^0-\mathcal F(Z^0)|_0
 \le C_2 e^{-c_2 t^\gamma}.
\end{equation}
Indeed, if $\mathcal P$ denotes the fixed averaging projection, then $\partial_\tau Z^0-\mathcal F(Z^0)=\mathcal P(\mathcal F(Z)-\mathcal F(Z^0))$. Also $t\zeta^0$ and $H(t)$ have the same relative class.

We next construct the transitive subgroup. Since $\ker p_0$ strictly lowers the flag, it intersects the skew-symmetric algebra $\fr t$ trivially. The projection of $p_0(\fr t)$ to $\fr s$ is compactly embedded by its adjoint action on $\fr q$. Comparing dimensions yields
\begin{equation*}
 p_0(\fr t)=\fr k_s'\oplus\fr a_0
\end{equation*}
for some maximal compactly embedded subalgebra $\fr k_s'$. Use the algebra $\fr c$ itself, before taking the closure, to form $\g^+=\g\rtimes\fr c$, $\k^+=\k\oplus\fr c$. Then
\begin{equation*}
 \Phi:\g^+\longrightarrow\fr q,\qquad \Phi(x,B)=p(x)+p_0(B)
\end{equation*}
is an epimorphism by \eqref{formula71}. It maps $\k^+$ isomorphically onto $\fr k_s'\oplus\fr a_0$. Indeed $p_0(\ad Y)=p(Y)$ for $Y\in\k$. Its kernel acts trivially on the successive quotients $V_p,\fr q,\g^+/\g$ of the extended flag, hence is nilpotent. Conversely a nilpotent ideal maps into the center of $\fr q$ and acts nilpotently on the $V_p$. Injectivity of $\Xi$ implies that this ideal lies in $\ker\Phi$. Thus $\ker\Phi$ is the nilradical. As in Lemma~\ref{lem145}, the additional composition factors are trivial. Hence the enlarged infinitesimal presentation satisfies \eqref{formula51}.

By Proposition~\ref{prop131}, there is a complementary solvable subalgebra $\fr u$ of real type in $\g^+$. Its simply connected group acts simply transitively on $M$. Indeed its orbit map is a local isometry for the left-invariant metric defined by pulling back $q^0$ at the identity. Completeness makes the orbit map a covering, and $M$ is simply connected. Denote this group by $U_1$. It is diffeomorphic to $\R^n$, as one sees inductively by taking the kernel of a surjective homomorphism to $\R$ and using the exponential of a lift of $1$ as a global section.

It remains to replace the averaged family by an exact solution. Use the fixed orbit map to view $Z^0$ as a curve of left-invariant pairs on $U_1$. Its curvature and three-form are bounded in the normalized metric by \eqref{formula74} and the polynomial bounds in the original basis. By the first part of the proof of Proposition~\ref{prop137}, the Lie brackets of $U_1$ in $q^0$-orthonormal frames are uniformly bounded. In the space of left-invariant pairs the additional $G\rtimes C$ symmetries and closedness define a fixed linear subspace intersected with the positive cone. By naturality the normalized vector field $\mathcal F_{U_1}$ restricts to $\mathcal F$ on it. Hence both forward and backward solutions of the ordinary differential equation preserve this subspace as long as they exist.

For large $R_1$ solve backwards in $\tau$ with $Z_{R_1}(R_1)=Z^0(R_1)$, where here the arguments are logarithmic times. Freeze a $q^0(\tau)$-orthonormal frame at each time. The bounded brackets and bounded three-forms imply a common Lipschitz constant for $\mathcal F_{U_1}$ on balls of a fixed small radius about $Z^0(\tau)$ in these frames. In fact the coordinate formulas are rational in the metric entries, with determinants bounded away from zero on these balls. By \eqref{formula74} we have $|\partial_\tau q^0|_{q^0}\le C_3$, so the changing norm adds only a bounded coefficient to the differential inequality for the difference. Passing from the fixed norm to this norm in \eqref{formula74} costs at most a polynomial factor. The backward Gronwall inequality now gives
\begin{equation}\label{formula75}
 \begin{aligned}
 |Z_{R_1}(\tau)-Z^0(\tau)|_{q^0(\tau)}
 &\le \int_\tau^{R_1} e^{C_4(s-\tau)}C_5\exp(-c_3 e^{\gamma s})\,ds\\
 &\le C_6\exp(-c_4 e^{\gamma\tau})
 \end{aligned}
\end{equation}
as long as the solutions stay in the balls. For $\tau\ge\tau_0$ sufficiently large the right hand side is less than half the radius uniformly in $R_1$, so the interval extends to $\tau_0$. For $R_2>R_1$ another comparison of the two exact solutions yields
\begin{equation*}
 |Z_{R_2}(\tau)-Z_{R_1}(\tau)|_{q^0(\tau)}
 \le C_6 e^{C_4(R_1-\tau)}\exp(-c_4 e^{\gamma R_1}),\qquad \tau_0\le\tau\le R_1.
\end{equation*}
The solutions converge uniformly on compact intervals to an exact solution $Z^\natural$ with all the prescribed symmetries. By \eqref{formula75} and \eqref{formula74}, returning to the original scale proves \eqref{formula68}.

The difference $H-H^\natural$ has a constant relative class which tends to zero, since the difference tends to zero in the fixed tensor space. A fixed linear right inverse of the relative differential therefore gives a primitive with the same estimate. The time derivatives follow by differentiating the two exact equations in the original presentation. Spatial covariant derivatives are obtained by the invariant connection formulas. All coefficients at each fixed order and the changes of norm grow at most polynomially in $t$. This proves the last assertion.
\end{proof}

\begin{remark}\label{rem146}
In particular, estimates \eqref{formula68} apply on $a\le s\le b$, $0<a<b<\infty$, after replacing $t$ by $Ts$ and multiplying the two pairs by $T^{-1}$. All factors from differentiation in $s$ are bounded by powers of $T$. If the blow-downs of the exact solution converge smoothly in comparison maps independent of $s$, the same maps give convergence of the original solution to the same limit. This follows by converting covariant derivatives with respect to the converging metrics to coordinate derivatives on compact subsets.
\end{remark}

\section{Convergence of the normalized brackets}\label{sec11}

In this section, we prove convergence under \eqref{formula51}. We retain the original isotropy representation. The form $F|_{\fr a_1}$ may be indefinite. We show how to remove the imaginary parts of the central characters in the equation and recover them after proving convergence. We use the notation of Sections~\ref{sec2} and~\ref{sec9}.

\begin{theorem}\label{thm151}
Let $G/K$ be simply connected, with $G$ connected and effective and $K$ compact. Suppose \eqref{formula51} holds. Then every invariant solution is immortal and of Type III. In the frame of \eqref{formula5} the curve
\begin{equation*}
             (t\kappa(t),\sqrt t\,c(t),\sqrt t\,\eta(t))
\end{equation*}
has finite length on $[1,\infty)$ and converges. The limiting bracket has the same isotropy representation and the same dimension of the nilradical. Its pair satisfies
\begin{equation}\label{formula76}
 \delta_{g_\infty}H_\infty=0,\qquad R_\infty=-\Id/2+D,\qquad
 D=D^t,\quad 0\oplus D\in\Der(\g_\infty),\quad\theta(D)\eta_\infty=-\eta_\infty .
\end{equation}
\end{theorem}

There are two changes of frame in the proof. We first preserve a flag in the nilradical in order to separate the rotations from the expanding directions. Lemmas~\ref{lem153} and~\ref{lem154} then allow us to make the tensor invariant under a fixed torus. After removing the rotations in Lemma~\ref{lem155}, we can use a positive definite inner product for the moment map. The last part of the proof controls the return to the initial frame.

By Proposition~\ref{prop137}, $S\le0$ and $|c|^2+|\kappa|\le C(-S)$ for the unscaled solution. By \eqref{formula3}, $S'\ge 2S^2/n$ whenever $S\le0$. Hence $-S\le n/(2t)$ and $h\le -2S$. The equations extend across any finite positive endpoint by Proposition~\ref{prop22}. By Proposition~\ref{prop41} the solution is of Type III. Below we write $\tau=\log t$ and use $\kappa,c,\eta$ for the normalized components. They are bounded, and a prime means differentiation in $\tau$.

Set $\fr h=\m\ominus\n$. Refine the lower central series of $\n$ by a fixed flag as follows. On each layer the commuting actions of $\k$ and $\fr a_1$ are well defined, since $\n$ acts trivially. Take a real composition series for these two actions together. Order the orthogonal differences of the flag starting with the deepest subspace and end with $\fr h$. For a symmetric operator $P_0$ denote by $\mathcal U(P_0)$ the block upper triangular operator with the same diagonal blocks and with symmetric part $P_0$. We keep this flag fixed in our frame. Indeed, the correction $-\ad_U$ in the geometric frame equation preserves it, since $pU$ belongs to $\fr a_1$ by isotropy invariance and the trace character vanishes on $\n$. By \eqref{formula56}, the equation in the resulting frame is
\begin{equation}\label{formula77}
 b'=b/2-\Theta(L)b,\qquad L=\mathcal T(\mathcal R)
 =\begin{pmatrix}\mathcal U(P_0)&0\\-K_\xi&-\mathcal U(P_0)^t\end{pmatrix},
 \qquad \xi=d_c^\dagger\eta .
\end{equation}
Here $\mathcal T$ is the fixed linear choice of a generator with prescribed symmetric part. It preserves the kernel $\m^*$ of the anchor.

Let $T:\fr h\to\fr p$ be the projection of the normalized frame onto the original quotient, extended by zero on $\n$. By \eqref{formula52} the term $-\ad_U$ has zero image on this quotient. Therefore
\begin{equation}\label{formula78}
 T'=T(\Id/2+\mathcal U(P_0)),\qquad A=T^tFT,\qquad
 \kappa(X,Y)=(p|_\k)^{-1}[TX,TY]_{\fr q}.
\end{equation}
The pairing $F$ in this formula is fixed. In particular, no choice of a square root of a changing indefinite form is required.

\begin{lemma}\label{lem152}
Both $T|_{\fr h}$ and its inverse are bounded. At every accumulation point $(b_0,T_0)$, $\fr k\oplus\fr h$ is a subalgebra isomorphic to $\fr q$, the three-form is supported on $\n$, and
\begin{equation}\label{formula79}
 \sum_i[A_i,A_i^t]=0,\quad D_E=\Id_E/2+\mathcal R_0\ge0,\quad
 \ker D_E=\fr h,\quad \Theta(D_E)b_0=0 ,
\end{equation}
where $A_i=c_0(X_i,\cdot)|_\n$ for an orthonormal basis $X_i$ of $\fr h$.
\end{lemma}
\begin{proof}
By equivariance $T$ maps $\fr h^K$ to $\fr a_1$ and its orthogonal complement to $\fr p_s$. The latter component is bounded by positivity of $F|_{\fr p_s}$ and boundedness of $A$. For $Y\in\fr h^K$, the numbers $\chi_i(TY)$ occur in the spectrum of $c(Y,\cdot)|_\n$. Their real parts separate the points of $\fr a_1$. This proves the first bound.

The quotient density $v$ in \eqref{formula59} equals a fixed positive number divided by $|\det(T|_{\fr h})|$. Thus $v$ is bounded below. Since $\fr c(w)\le |w|$ for $w\ne0$ and $r$ is bounded, $\mathcal E\ge\log v-C$. By \eqref{formula59}, $v$ is bounded above and $\int^\infty\mathcal L\,d\tau<\infty$. This bounds the inverse of $T|_{\fr h}$. The velocities in the auxiliary compact frame used to compute $\mathcal L$ are bounded, being projections of bounded matrices. Consequently $\mathcal L$ is uniformly continuous and tends to zero. Applying Lemma~\ref{lem135} and \eqref{formula78} proves the assertions.
\end{proof}

At such a limit the action on $\n$ is a representation of $\fr q$. For any invariant complex subspace, take the trace of the first equality in \eqref{formula79} on that subspace. In upper triangular blocks the trace is the sum of the squares of the off-diagonal blocks. Hence the orthogonal complement is invariant, since the isotropy acts by skew-symmetric operators. For $Y\in\fr h^K$, the operator $A_Y=c_0(Y,\cdot)|_\n$ commutes with this representation. Applying the observation successively to its eigenspaces, we see that $A_Y$ is normal. All these central operators are simultaneously unitarily diagonalizable.

We now choose a fixed compact group acting on the tensors. On each real composition factor $L_j$ used in the flag, the action of $a\in\fr a_1$ is
\begin{equation}\label{formula80}
           \rho_j^0(a)\Id+\lambda_j(a)\mathcal J_j,\qquad
                  \mathcal J_j^2=-\Id\quad\text{if }\lambda_j\ne0 .
\end{equation}
In the real case the second term is zero. In fact, in the complexification a common eigenspace and its conjugate span the whole factor by irreducibility. We fix one of each pair of conjugate characters. The real and imaginary parts are independent of time, while $\mathcal J_j$ can change with the metric.

Suppose $\lambda_j\ne0$. Choose an irreducible real $K$-submodule $V_1$ of $L_j$. Either $L_j=V_1$ or $L_j=V_1\oplus\mathcal J_j V_1$. In the first case every symmetric equivariant operator is scalar. Thus $\mathcal J_j$ is skew-symmetric by its zero trace and is fixed in our frame since the diagonal speed is scalar. Write $J_j=\mathcal J_j$. In the second case $\End_K V_1=\R$. Otherwise choose an equivariant complex structure $I_1$ on $V_1$. The subspace $\{v+\mathcal J_j I_1v:v\in V_1\}$ contradicts joint irreducibility. Hence in an orthogonal realization $L_j=V_1\otimes\R^2$ the endomorphism $\mathcal J_j$ acts on the multiplicity space. Choose the orientation such that its skew part is $c_j J_j$ for the fixed standard orthogonal complex structure $J_j$ and $c_j>0$. By $\mathcal J_j^2=-\Id$ we have
$c_j^2=1+|\Sym\mathcal J_j|_{\R^2}^2/2$,
so the orientation cannot change. In particular the complement of the commuting matrices in this two-dimensional multiplicity space consists of symmetric matrices.

Set $D_a|_{L_j}=\lambda_j(a)J_j$, taking zero on real factors and on $\fr h\oplus\k$. Extend $D_a$ by the dual action to the double. Let $\mathbb T$ be the compact closure of the group generated by $\exp D_a$ and $\mathsf P$ the orthogonal projection given by averaging over $\mathbb T$ in each tensor space. We call the orthogonal complement of the fixed space the sum of the nonzero weight spaces, using complexification when necessary. The group commutes with $K$ and preserves the flag, so \eqref{formula77} is equivariant under it.

At every accumulation point the normal operator $A_Y$ preserves the flag and is block diagonal. Each complex structure in \eqref{formula80} is then orthogonal and $\skw A_Y=D_{T_0Y}|_\n$. On the full double, $\ad_Y$ vanishes on $\k\oplus\k^*$ and is normal on $E$ by Lemma~\ref{lem152} and $\kappa(Y,\cdot)=0$. Its skew part is a derivation. Indeed, taking imaginary parts preserves the addition of eigenvalues on brackets of eigenvectors. Since $T_0(\fr h^K)=\fr a_1$, we have $\mathsf P b_0=b_0$. Thus $(1-\mathsf P)b\to0$. We next obtain the rate needed to change the equation.

\begin{lemma}\label{lem153}
For some $\epsilon>0$,
\begin{equation}\label{formula81}
 |(1-\mathsf P)b|+|(1-\mathsf P)b'|+|(1-\mathsf P)L|=O(e^{-\epsilon\tau}).
\end{equation}
\end{lemma}

\begin{proof}
There is nothing to prove if the torus is trivial. We divide the proof into three steps.

\smallskip
\noindent\textit{Step 1.} We first prove a positivity estimate at a limit point. Temporarily regard $b$ and $\mathcal B$ as independent variables in \eqref{formula6}. For a change of basis $g$ on $E$ preserving $J$, transform them by $g\cdot b$ and $g^{-t}\mathcal B g^{-1}$. Denote the derivative of $\mathcal R$ in this action by $\partial_Z\mathcal R$ for $Z\in\mathfrak{so}(J)$. At a limit point $w=b_0$, for $Z=Z^t$ with $\mathsf P Z=0$, we claim
\begin{equation}\label{formula82}
 \mathcal Q(Z)=\ip{\partial_Z\mathcal R}Z
 =\tfrac13|\Theta(Z)w|^2+2\tr(\mathcal B Z^2)\ge c|Z|^2 .
\end{equation}
The equality follows by differentiating \eqref{formula6}. The second term can be negative.

Decompose $Z$ by the absolute values of the eigenvalues of $\ad D_E$. Since $\Theta(D_E)w=0$ and $D_E\mathcal B=\mathcal B D_E=0$, the summands are orthogonal for $\mathcal Q$. The summand of absolute weight $d>0$ is $Z_d=(A_1+A_1^t)/2$, with $[D_E,A_1]=dA_1$. We have $\mathcal B A_1=0$. Applying \eqref{formula6} to $[A_1,A_1^t]$, we get
\begin{align*}
 |\Theta(A_1^t)w|^2-|\Theta(A_1)w|^2
 &=6\ip{\mathcal R+\mathcal B}{[A_1,A_1^t]}\\
 &=6d|A_1|^2-6\tr(\mathcal B A_1^tA_1).
\end{align*}
Substituting in \eqref{formula82}, the term containing $\mathcal B$ cancels and
$\mathcal Q(Z_d)=|\Theta(A_1)w|^2/6+d|A_1|^2/2$.
The zero weight component $Z_0$ preserves $\ker D_E=\fr h$ and vanishes there by $\mathsf P Z_0=0$. If $\mathcal Q(Z_0)=0$, then $\Theta(Z_0)w=0$. Inserting $Y\in\fr h^K$ we obtain $[Z_0,w(Y,\cdot)]=0$. By transposition $Z_0$ also commutes with its skew part, so it is fixed by the torus and vanishes. Compactness of the limit set gives a uniform $c>0$.

\smallskip
\noindent\textit{Step 2.} Consider a limit $w(u),T_0(u)$ of translates of the normalized equations on bounded intervals. It satisfies \eqref{formula79} at all times and $T_0$ is constant by \eqref{formula78} and \eqref{formula61}. The linearization on the nonzero weights has zero variation of $T$ and $\mathcal B$ because the horizontal block is fixed by the torus. Let $e_0(u)$ solve this linearization. We impose the linearized Jacobi identity on the full double at $u=0$, with the isotropy, its representation and $\kappa$ fixed. The vector variation takes values in $\n$. For $Y\in\fr h^K$ its restriction with first argument $Y$ preserves the flag and has zero diagonal block on each single irreducible $K$-module in \eqref{formula80}. These conditions will follow from the actual sequence in Step 3.

We show that $e_0(0)=\Theta(A(0))w(0)$ with $|A(0)|\le C|e_0(0)|$. Extend $e_0(0)$ by zero on the extra isotropy slots, denoting the extension by $\widetilde e$, and write $\widetilde w$ for the full bracket. This extension is the full variation, since the omitted terms depend only on the fixed isotropy data and $\kappa$. Choose $a\in\fr a_1$ outside the kernels of all nonzero weights in the required cochain spaces, and take $Y=T_0^{-1}a$. On their nonzero weight spaces $\mathcal L_Y=\Theta(\widetilde w(Y,\cdot))$ is invertible, with uniformly bounded inverse, by normality and the gap in the imaginary parts. Use the adjoint cochain differential $d$ of $\widetilde w$. By the linearized Jacobi identity $d\widetilde e=0$. Since $d$ commutes with $\mathcal L_Y$ and preserves weights, $f=\mathcal L_Y^{-1}\widetilde e$ is closed. Cartan's formula gives
\begin{equation*}
 \widetilde e=d\iota_Y f,\qquad A(0)=-\iota_Y f,\qquad
 \widetilde e=\Theta(A(0))\widetilde w .
\end{equation*}
In the last equality we used $dA=-\Theta(A)\widetilde w$. In particular we have used the Jacobi identity only on the full double. The inverse preserves the alternating Cartan tensor condition, equivariance and the kernel of the anchor, since the adjoint action of $Y$ does. Contraction by $Y$ commutes with $\mathcal L_Y$. Thus $A(0)|_E$ is in $\mathfrak{so}(J)$, preserves $\m^*$, and its vector block is upper triangular with image in $\n$ and vanishing single irreducible diagonal blocks as above. The bound follows from boundedness of $T_0^{-1}$.

Along the limiting trajectory solve
\begin{equation*}
             A'=[A,L]-\mathcal T(\partial_A\mathcal R).
\end{equation*}
The equation preserves the conditions just listed and the nonzero weight spaces. In fact the vector blocks of the commutator remain upper triangular and the single irreducible diagonal blocks of the symmetric variation are scalar, hence vanish in nonzero weights. Thus $A^t\mathcal B+\mathcal B A=0$. Differentiating $\Theta(A)w$, we obtain the equation for $e_0$, so $e_0=\Theta(A)w$. Set $Z=\Sym A$ and $K_1=L-\mathcal R$. By orthogonal equivariance, $\partial_{A-Z}\mathcal R=[A-Z,\mathcal R]$. Taking symmetric parts gives
\begin{equation*}
 Z'=[Z,K_1]-\partial_Z\mathcal R,\qquad
 \tfrac12(|Z|^2)'=-\mathcal Q(Z).
\end{equation*}
In this decomposition the variations of $\mathcal B$ in both summands must be retained, although their sum vanishes. The possibly nonzero diagonal blocks of the vector part of $A$ are symmetric by the multiplicity space calculation above. Each strict upper block and the lower left two-form block are determined by the symmetric part. Hence $|A|\le\sqrt2|Z|$ and
\begin{equation}\label{formula83}
                  |e_0(u)|\le C e^{-cu}|e_0(0)|,\qquad u\ge0 .
\end{equation}

\smallskip
\noindent\textit{Step 3.} Set $e=(1-\mathsf P)b$. By equivariance and boundedness of the coefficients we have $|e'|\le C|e|$. Choose $l>0$ so that $Ce^{-cl}<1/4$ in \eqref{formula83}. If $|e(\tau+l)|>|e(\tau)|/2$ for arbitrarily large $\tau$, divide $e(\tau+u)$ by $|e(\tau)|$ on these intervals. After taking a subsequence we get a solution of the linearized equation with initial norm one and final norm at least $1/2$. Indeed, Taylor expansion at $\mathsf P b$ followed by projection onto the nonzero weights has zero constant term and remainder $O(|e|^2)$. The same expansion for the full Jacobi identity gives the constraint in Step 2, since $\kappa$ and the isotropy data are invariant under $\mathbb T$. The flag conditions follow from \eqref{formula80} at each time. This contradicts \eqref{formula83}. Iteration gives the bound on $e$, and the estimates on $e'$ and $(1-\mathsf P)L$ follow from the equations.
\end{proof}

\subsection*{Removing the rotations}
The average of a bracket need not satisfy the Jacobi identity. We first realize the removal of the nonzero weights by an actual change of basis.

\begin{lemma}\label{lem154}
On a tail there is a change of basis $G_*$ preserving the neutral pairing and the kernel of the anchor such that $b_*=G_*\cdot b$ is $\mathbb T$-invariant and
\begin{equation*}
 |G_*-\Id|+|G_*'|=O(e^{-\epsilon\tau}),\qquad
 b_*'=b_*/2-\Theta(L_*)b_*,\qquad L_*=L+O(e^{-\epsilon\tau}).
\end{equation*}
The operator $L_*$ commutes with $\mathbb T$, its vector block $L_*^v$ preserves the flag and $T L_*^v=T\mathcal U(P_0)$.
\end{lemma}
\begin{proof}
Choose $a\in\fr a_1$ separating the distinct rotation weights and avoiding the kernels of all nonzero signed sums of at most four of them. Set $Y=T^{-1}a$. Both $Y$ and $Y'$ are bounded. Let $P_\lambda$ be the weight projection on $\m_\C$, and $Q_\lambda$ the spectral projection of $c(Y,\cdot)$ for eigenvalues with imaginary part $\lambda(a)$. These eigenvalues are constant by the flag construction. Indeed, changing a lift of $a$ by an element of $\n$ acts trivially on the layers. The matrix $(\mathsf P c)(Y,\cdot)$ preserves each weight space. At accumulation points the eigenvalues on that space belong to the corresponding spectral cluster. Therefore for sufficiently large $\tau$ its cluster projections are precisely the $P_\lambda$. By \eqref{formula81} and the contour formula for the resolvent,
\begin{equation*}
 W=\sum_\lambda P_\lambda Q_\lambda,\qquad
 |W-\Id|+|W'|=O(e^{-\epsilon\tau}).
\end{equation*}
For the derivative, differentiate $(z\Id-A)^{-1}$ on fixed disjoint contours and use the uniform bounds for the two resolvents and the first derivatives of the matrices. Here $W$ is real, commutes with $K$, preserves the flag, fixes $Y$ and induces the identity modulo $\n$.

Extend $W$ by the identity on $\k$. Since $\ad_Y$ annihilates $\k$ and preserves $\m$, these clusters, with $\k$ in the zero cluster, give the decomposition of the full algebra. Brackets of generalized eigenvectors lie in the generalized eigenspace of the sum of the eigenvalues. By the choice of $a$ the transformed full bracket is invariant under $\mathbb T$. Its isotropy component is unchanged by \eqref{formula78}. Put $\widetilde c=W\cdot c$, $\widetilde\eta=W\cdot\eta$ and $\eta_-=(1-\mathsf P)\widetilde\eta$. Then $d_{\widetilde c}\eta_-=0$. On the nonzero weights of relative cochains of degrees three and four, $\mathcal L_Y=\theta(\ad_Y)$ for the transformed bracket has uniformly bounded inverse by the same spectral separation. By the Cartan formula,
\begin{equation*}
 \omega=\iota_Y\mathcal L_Y^{-1}\eta_-,\qquad
 d_{\widetilde c}\omega=\eta_-,\qquad |\omega|+|\omega'|=O(e^{-\epsilon\tau}).
\end{equation*}
The derivative estimate follows by differentiating the inverse on the fixed sum of nonzero weight spaces. Take
\begin{equation*}
 G_*=n_\omega\diag(W,W^{-t}),\qquad
 b_*=b(\widetilde c,\mathsf P\widetilde\eta),\qquad
 L_*=\mathsf P\big(G_*LG_*^{-1}-G_*'G_*^{-1}\big).
\end{equation*}
The equation follows by differentiating the change of basis and averaging, since $b_*$ is invariant. By $TW=T$, $TW'=0$ and preservation of the flag, the assertion on the vector block follows. If the torus is trivial we take $G_*=\Id$.
\end{proof}

We shall replace the indefinite horizontal form by a positive definite one. Write $b_*=b(c_*,\eta_*)$. For $X\in\m$ set
\begin{equation*}
 d_X=D_{\pr_{\fr a_1}TX},\qquad r_D(X,Y)=d_XY-d_YX,\qquad
 c_2=c_*-r_D,\qquad b_2=b(c_2,\eta_*).
\end{equation*}
Let $F_+=F$ on $\fr p_s$ and make $\fr p_s$ and $\fr a_1$ orthogonal. On $\fr a_1$ put
\begin{equation*}
 F_+(a,a')=F(a,a')+\ip{D_a|_\n}{D_{a'}|_\n}
       =\sum_j\dim_\R L_j\,\rho_j^0(a)\rho_j^0(a').
\end{equation*}
The last equality follows by taking traces in \eqref{formula80}. By the definition of $\fr a_1$, $F_+$ is positive definite. Put $\mathcal B_+=\diag(T^t F_+T,0)$.

\begin{lemma}\label{lem155}
Using \eqref{formula6} to define $\mathcal R$ for a tensor and a horizontal form, we have
\begin{equation}\label{formula84}
 \mathcal R(b_2,\mathcal B_+)=\mathcal R(b_*,\mathcal B),\qquad
 b_2'=b_2/2-\Theta(L_*)b_2 .
\end{equation}
\end{lemma}
\begin{proof}
For horizontal $X$ put $V_X=c_*(X,\cdot)|_\n$. Since $c_*$ is invariant and the rotations vanish on $\fr h$, every $V_X$ commutes with all $d_Y$. When $TX\in\fr a_1$, the diagonal blocks of $V_X-d_X$ are the real scalars $\rho_j^0(TX)$. Indeed, on each layer the same complex structure in \eqref{formula80} occurs for every central input and $W$ aligns its two eigenspaces with the fixed weight spaces. Hence for $X,Y\in\fr h^K$,
\begin{equation*}
 \ip{V_X}{V_Y}-\ip{V_X-d_X}{V_Y-d_Y}=\ip{d_X|_\n}{d_Y|_\n}.
\end{equation*}
The cross terms with $\fr p_s$ vanish by isotropy invariance. Since the output of $c_*$ lies in $\n$, the horizontal block of $M_{c_*}-M_{c_2}$ is $-\ip{d_\cdot|_\n}{d_\cdot|_\n}/2$. In the mixed block take $X\in\fr h$, $v\in\n$. The vertical contraction pairs $d_X$ with $c_*(v,\cdot)|_\n$, which strictly lowers the flag. The horizontal contraction contains $\ip{c_*(X,Y)}{d_Yv}$, which is zero because $c_*(X,Y)$ is fixed by the rotations. The only affected part of the vertical block is $\tfrac12\sum_i[V_{X_i},V_{X_i}^t]$, unchanged by skew-symmetry and commutation. The change of the horizontal form thus cancels the change of $M_c$.

For an orthonormal basis $\{X_i\}$ of $\fr h^K$ we have
$d_{c_*}-d_{c_2}=\sum_i X_i^\flat\wedge\theta(d_{X_i})$.
Its adjoint annihilates $\eta_*$ since each rotation fixes $\eta_*$ and $X_i$. This proves the first identity in \eqref{formula84}. For the second, $T'=T(\Id/2+L_*^v)$ and $L_*^v$ commutes with the rotations, so
$r_D'=r_D/2-\pi(L_*^v)r_D$.
The lower left block of $L_*$ corresponds to an invariant two-form $\omega_1$, and the differential difference just computed gives $d_{r_D}\omega_1=0$. Subtract the resulting equation for $b(r_D,0)$ from the one for $b_*$.
\end{proof}

\subsection*{Finite length in the original frame}
\begin{proof}[\textbf{Proof of Theorem~\ref{thm151}}]
Choose an isomorphism $C_0:\fr p\to\R^{\dim\fr p}$ with $C_0^tC_0=6F_+$. Set $C=C_0T$, extended by zero on the anchor kernel. On the positive definite direct sum containing $v=(b_2,C)$ let $\Pi(Z)v=(\Theta(Z)b_2,-CZ)$ for $Z\in\mathfrak{so}(J)$. Define $M(v)$ by $6\ip{M(v)}Z=\ip{\Pi(Z)v}v$. By \eqref{formula78}, Lemmas~\ref{lem154} and~\ref{lem155},
\begin{equation}\label{formula85}
 v'=v/2-\Pi(L_*)v,\qquad M(v)=\mathcal R(b_2,\mathcal B_+),\qquad
 L_*=\mathcal T(M(v))+O(e^{-\epsilon\tau}).
\end{equation}
The vector $v$ is bounded. Let $k'=k\,\skw L_*$, $k(\tau_0)=\Id$, and let $y=k\cdot v$. Its equation is
\begin{equation*}
 y'=y/2+\Pi(L_1)y,\qquad
 L_1=-\Ad(k)\Sym L_*=-M(y)+O(e^{-\epsilon\tau}).
\end{equation*}
We apply Proposition~\ref{propA1} to the identity component of the group preserving $J$ with $c=1/6$. The two representations on tensors and maps are compatible with transposition. Thus $y$ has finite length. For the fundamental matrix $F_1'=L_1F_1$, $F_1(\tau_0)=\Id$, the orthogonal projection onto each transported subspace has finite length as well.

To recover the original frame, let $F_j^0$ be the members of the flag in $\n$, including $0$ and $\n$, and put $W_j=F_j^0\oplus\m^*$. Since $(k^{-1}F_1)'=-L_*(k^{-1}F_1)$ and $L_*$ preserves every $W_j$, we have $F_1 W_j=k W_j$. Denote the orthogonal projection onto $W_j$ by $p_j$. Therefore the derivative of the projection onto $F_1 W_j$ has norm $|[\skw L_*,p_j]|$. The first subspace $\m^*$ detects the two-form block. The successive subspaces detect all off-diagonal vector blocks. The skew parts of the diagonal vector blocks are $O(e^{-\epsilon\tau})$ by \eqref{formula85}. Hence
\begin{equation*}
 |k'|\le C\sum_j|[\skw L_*,p_j]|+Ce^{-\epsilon\tau},\qquad
                         \int_{\tau_0}^\infty|k'|\,d\tau<\infty .
\end{equation*}
It follows that $v=k^{-1}\cdot y$ has finite length. The same holds for $T=C_0^{-1}C$, $\kappa$, $r_D$ and $b=G_*^{-1}\cdot(b_2+b(r_D,0))$. Finally the skew speed of the orthogonal change back to \eqref{formula5} has norm $|\mathcal U(P_0)-P_0|$. Both geometric frame equations have the same inner correction $-V$. The speed is integrable by Lemma~\ref{lem154} and the estimate for $k'$. This proves convergence and finite length in the stated frame.

In the triangular frame $\skw L$ is uniformly continuous and integrable, hence tends to zero. Thus $\xi_\infty=0$. From \eqref{formula79} the vector block $P_{0,\infty}+\Id/2$ is a derivation of $c_\infty$, vanishes on $\fr h$ and acts on $\eta_\infty$ by $\theta(P_{0,\infty}+\Id/2)\eta_\infty=-\eta_\infty$. It commutes with the isotropy and extends by zero to a derivation of the full bracket by \eqref{formula52}. Since $U_\infty\in\fr h^K$, $\iota_{U_\infty}\eta_\infty=0$. This proves the geometric coclosedness. The inner derivation $\ad_{U_\infty}$ preserves the three-form by closedness. It vanishes on $\k\oplus\fr h$, and its skew part on $\n$ is the rotation already proved to be a derivation preserving the three-form. Subtracting its symmetric part from $P_{0,\infty}+\Id/2$ proves \eqref{formula76}.

By Lemma~\ref{lem152} the limit $T_\infty|_{\fr h}$ is invertible, so the quotient and the isotropy embedding are preserved. The subspace $\n$ remains a nilpotent ideal. For $a\in\fr a$ take the fixed isotropy lift of its $\fr a_0$-part and lift its $\fr a_1$-part by $T^{-1}$. The characteristic polynomial of its action on $\n$ is the product of the factors $(z-\chi_i(a))^{d_i}$ at every time and hence also at the limit. A larger nilradical would project to a nonzero subspace of $\fr a$ annihilated by every $\chi_i$, contrary to injectivity of $\Xi$. Thus the nilradical is unchanged and \eqref{formula51} holds at the limit.
\end{proof}

\begin{corollary}\label{cor156}
Let $L$ be a closed connected transitive subgroup of $I$ in Theorem~\ref{thm14}. The soliton is algebraic relative to $L$ if and only if its self-similar solution has bounded normalized relative brackets in that presentation. In this case they converge with finite length in the frame of \eqref{formula5}.
\end{corollary}
\begin{proof}
By Theorem~\ref{thm14}, $M$ is simply connected. The self-similar solution is of Type III by \eqref{formula48}. Apply Theorem~\ref{thm14}, Propositions~\ref{prop131} and~\ref{prop137}, and Theorem~\ref{thm151}.
\end{proof}

We can see the failure of boundedness directly in Example~\ref{ex127}. Denote the nonzero screw parameter by $u$ and the initial Euclidean metric by $g_0$. The three-form is constant along the flow. Writing $g(t)=x(t)g_0$, we have $x'=x^{-2}$ and $x(0)=1$. The two nonzero brackets, up to skew-symmetry, are $[e_3+uJ_0,e_1]=ue_2$ and $[e_3+uJ_0,e_2]=-ue_1$. Thus $|c(0)|^2=4u^2$ in the full contraction norm. The screw group is unimodular, so in \eqref{formula5} the frame is obtained by multiplying the initial frame by $x^{-1/2}$. It follows that
\begin{equation*}
 \sqrt t\,|c(t)|=\frac{2\sqrt t\,|u|}{(1+3t)^{1/6}}\longrightarrow\infty,\qquad
 t|\eta(t)|_\wedge^2=\frac{t}{1+3t}\longrightarrow\frac13 .
\end{equation*}
For the translation group the bracket vanishes identically and the normalized three-form has the same limit.

\section{Blow-down limits}\label{sec12}

In this section, we complete the proof of Theorem~\ref{thm12} and identify all possible time-one limits. We first explain why convergence of the brackets gives global comparison maps in the present setting.

\begin{lemma}\label{lem161}
Assume \eqref{formula51} and put $\fr h=\m\ominus\n$. In the simply connected group with Lie algebra $\g$, the connected analytic subgroup with Lie algebra $\k$ is closed. On the simply connected quotient the map
\begin{equation}\label{formula86}
          (x,y)\longmapsto \exp x\exp y\cdot o,\qquad
                x\in\fr h,\quad y\in\n ,
\end{equation}
is a global diffeomorphism. If the brackets converge with the fixed decomposition and the limit satisfies \eqref{formula51} with the same nilradical, then converging invariant inner products and forms converge smoothly in these coordinates on compact sets.
\end{lemma}
\begin{proof}
By Proposition~\ref{prop131}, the subgroup with Lie algebra $\k$ is closed in the simply connected group. In the simply connected group $Q_1$ with algebra $\fr q=\fr s\oplus\fr a$, the map $(z,k)\mapsto\exp z\,i(k)$ from $\fr p\times K_{\rm sc}$ is a diffeomorphism by the global Cartan decomposition on the semisimple factor and the direct sum $\fr a=\fr a_0\oplus\fr a_1$. Here $i$ is induced by $p|_\k$. For the semisimple factor this statement follows also by lifting the Cartan decomposition from the adjoint group, since the vector space factor is contractible.

Let $\Pi:G_{\rm sc}\to Q_1$ integrate $p$. For each $g\in G_{\rm sc}$ the above decomposition of $\Pi(g)$ gives unique $x\in\fr h$ and $k\in K_{\rm sc}$ with $(\exp(-x))g\,i_G(k)^{-1}\in\ker\Pi$, where $i_G$ integrates inclusion of $\k$. This gives a product diffeomorphism $\fr h\times\ker\Pi\times K_{\rm sc}\to G_{\rm sc}$. Thus $\ker\Pi$ is connected and simply connected. Its algebra $\n$ is nilpotent, so the exponential map is a diffeomorphism there. This proves \eqref{formula86}.

For the smooth dependence put $s(x,y)=\exp x\exp y$, $A_x=\ad x$ and $A_y=\ad y$. In left trivialization
\begin{equation}\label{formula87}
 s^{-1}ds=e^{-A_y}\left(\int_0^1e^{-v A_x}\,dv\right)dx+
                 \left(\int_0^1e^{-v A_y}\,dv\right)dy .
\end{equation}
Projecting onto $\m$ gives the coframe in which the given tensors have their values at $o$. The matrix exponential and all its derivatives depend smoothly on the entries. Hence the convergence is smooth on compact sets. The same formula applies to a converging family of complements after a linear identification tending to the identity.
\end{proof}

\begin{proof}[\textbf{Completion of the proof of Theorem~\ref{thm12}}]
By Proposition~\ref{prop53} and Section~\ref{sec6}, it remains to prove the topological assertion and convergence in (ii). If $\widetilde M$ is diffeomorphic to $\R^n$, then every homogeneous metric on $M$ has nonpositive scalar curvature by B\'erard-Bergery~\cite[Theorem~2]{Be1978}. Consequently $S\le0$ along the flow, and Proposition~\ref{prop53} gives immortality and the Type III estimate.

Conversely, lift a Type III solution to the universal cover. The lifted infinitesimal symmetries are complete and transitive. We may take the connected group of isometries preserving the lifted initial pair. Indeed the invariant ODE for this larger group has the same solution by uniqueness for the original lifted action, and invariance persists by continuation. This choice gives compact isotropy, whereas the inverse image of the original stabilizer in a covering group need not be compact. By Theorem~\ref{thm141}, the covering space admits a simply transitive solvable group of real type. In particular it is diffeomorphic to $\R^n$.

We first prove convergence when the presentation satisfies \eqref{formula51}. For every $r$ take the triangular frame of Section~\ref{sec11} at time $r$ for the rescaled flow
\begin{equation*}
 (g_r(s),H_r(s))=r^{-1}(\widetilde g(rs),\widetilde H(rs)).
\end{equation*}
Use this frame to identify the tangent space and the full bracket at $s=1$. Its isotropy is unchanged. By Theorem~\ref{thm151} these brackets and the three-forms converge as $r\to\infty$, with fixed nilradical and limiting data satisfying \eqref{formula76}. In Lemma~\ref{lem161} the decompositions can be fixed since we kept the nilradical fixed in the triangular frames. The global parametrization for $r$ composed with the inverse parametrization for the limit gives a pointed diffeomorphism $\Psi_r$ from the limiting space to the universal cover. We obtain smooth convergence on compact sets at $s=1$.

Keep these frames and maps fixed as $s$ varies. In a fixed frame the invariant equations for $g_r(s),H_r(s)$ have right hand sides smooth in the structure constants, the metric, its inverse and the three-form. At the limit the derivation in \eqref{formula76} integrates on the simply connected group and fixes the connected isotropy. The self-similar solution through the limiting pair $(g_\infty,H_\infty)$ at $s=1$ is
\begin{equation*}
               \big(s\phi_s^*g_\infty,s\phi_s^*H_\infty\big),
       \qquad d\phi_s|_o=\exp(-(\log s)D),\qquad s\phi_s^*H_\infty=H_\infty .
\end{equation*}
It exists for every $s>0$. On any closed interval in $(0,\infty)$ containing $1$ the limiting matrices lie in a compact subset of the positive definite domain. Continuous dependence for the ODE in both time directions therefore gives uniform convergence, with all time derivatives. By \eqref{formula87} this is smooth space-time convergence in the same maps $\Psi_r$.

For a general Type III solution apply Theorem~\ref{thm141} and restrict the comparison solution to its simply transitive group of real type. This presentation satisfies \eqref{formula51} by Proposition~\ref{prop131}. The preceding argument applies on the tail, since the estimates and the length argument of Section~\ref{sec11} use only a sufficiently late initial time. By Remark~\ref{rem146}, \eqref{formula68} tends to zero with every fixed number of derivatives in the comparison maps on $a\le s\le b$, $0<a<b<\infty$. Thus the entire original family has the same limit.

For the interpretation on the exact Courant algebroid use the global coordinates \eqref{formula86}. Applying the radial homotopy operator to $\Psi_r^*H_r(1)-H_\infty$ gives primitives tending to zero smoothly on compact sets. In the splitting with background $H_\infty$ take these primitives at $s=1$ and integrate $\partial_s b_{\rm geo}=-\delta_{g_r}H_r$ after pullback. Since the limiting torsion is coclosed, the two-forms converge to zero on each compact time interval. This also proves convergence of the generalized metrics after the corresponding identifications.
\end{proof}

\begin{corollary}\label{cor162}
If $\int_{S^3} f^*H(0)=0$ for every smooth map $f:S^3\to M$, the solution is immortal if and only if $\widetilde M$ is diffeomorphic to $\R^n$. In particular this holds if the lift of $H(0)$ to the universal cover is exact.
\end{corollary}
\begin{proof}
The period set $\mathcal P$ of Section~\ref{sec4} is empty. By Proposition~\ref{prop53} an immortal solution is then of Type III. Apply Theorem~\ref{thm12}. Every map from $S^3$ lifts to $\widetilde M$, proving the last assertion.
\end{proof}

\begin{proof}[\textbf{Proof of Corollary~\ref{cor15}}]
By \eqref{formula76}, every time-one limit has $a=1/2$. Conversely, let $(g,H)$ be a homogeneous expanding soliton with this constant. By Theorem~\ref{thm14} it is simply connected. The solution \eqref{formula48} is of Type III, and
\begin{equation*}
 (\Phi_r^{-1})^*\big(r^{-1}g(r),r^{-1}H(r)\big)
         =(1+r^{-1})(g,H).
\end{equation*}
The maps fix $o$. Taking $r\to\infty$ proves that the given pair occurs.
\end{proof}

\subsection*{The limiting scalar quantities}
By Corollary~\ref{cor15}, to compare the limiting torsion energy and the limiting generalized scalar curvature it suffices to consider expanding solitons with $a=1/2$. We allow the homogeneous space to vary and fix only its dimension.

\begin{theorem}\label{thm163}
For every homogeneous solution of Type III the limits
\begin{equation}\label{formula88}
 e=\lim_{t\to\infty}t|H(t)|_{g(t),\wedge}^2,\qquad
 b=-\lim_{t\to\infty}tS(t)
\end{equation}
exist. In each fixed dimension, $e$ ranges over a finite subset of $\mathbb Q$. For each possible value of $e$, the values of $b$ form a finite union of closed intervals with rational endpoints, allowing one-point intervals.
\end{theorem}

\begin{proof}
Both $h$ and $S$ are multiplied by $c^{-1}$ when $(g,H)$ is replaced by $(cg,cH)$. By Theorem~\ref{thm12}\textup{(ii)}, $e$ and $b$ are the values of $h$ and $-S$ on the limit at time one. By Corollary~\ref{cor15} all homogeneous expanding solitons with $a=1/2$ occur. Equivalently, we may take an arbitrary $a>0$ and compute
\begin{equation}\label{formula89}
 (e,b)=\left(\frac h{2a},-\frac S{2a}\right)
\end{equation}
on the corresponding soliton, by \eqref{formula48}.

Take a completely solvable algebraic presentation as in Proposition~\ref{prop124}. Let $\mathfrak v$ be its nilradical, of dimension $m$, and let $\mathfrak a$ be its orthogonal complement, of dimension $k=n-m$. Here $\mathfrak v$ may be larger than the nilradical of the full group. We apply Section~\ref{sec7} to this simply transitive group. Then $\mathfrak a$ is abelian and acts on $\mathfrak v$ by commuting normal derivations preserving $\eta$. The actions are symmetric since they have real eigenvalues. By \eqref{formula45} we may identify $\mathfrak a$ with the subspace of these derivations, endowed with the inner product $a^{-1}\tr(AB)$. By Proposition~\ref{prop115} and \eqref{formula46}, $\eta$ is supported on $\mathfrak v$ and the bracket $\mu$ of $\mathfrak v$ satisfies
\begin{equation}\label{formula90}
\begin{aligned}
 d_\mu\eta=d_\mu^\dagger\eta&=0,\qquad
 D_N=a\Id+\Ric_\mu^\sharp-\tfrac14(\eta^2)^\sharp\in\Der(\mu),\\
 \theta(D_N)\eta&=-2a\eta.
\end{aligned}
\end{equation}
We now prove the converse. For ordinary Ricci solitons this construction is due to Lauret~\cite[Proposition~4.3]{La2011}. Let $(\mathfrak v,\mu,\eta)$ satisfy \eqref{formula90}, and let $\mathfrak a$ be any abelian subalgebra of symmetric derivations $A$ of $\mu$ such that $\theta(A)\eta=0$. Form the orthogonal semidirect sum $\mathfrak a\ltimes\mathfrak v$ with $[A,X]=AX$ and $\ip AB=a^{-1}\tr(AB)$ on $\mathfrak a$. Extend $\eta$ by zero on $\mathfrak a$. Its exterior derivative on $\mathfrak v$ is zero, its component with one argument $A\in\mathfrak a$ is $\theta(A)\eta$, and the other components vanish. Thus $d\eta=0$. The trace vector $U$ belongs to $\mathfrak a$ and satisfies $\ip UA=\tr A$. For every invariant two-form $\omega$,
\begin{equation*}
 \ip{d\omega}\eta_\wedge=\ip{d_\mu(\omega|_{\mathfrak v})}\eta_\wedge=0 .
\end{equation*}
Since $\iota_U\eta=0$, we have $\delta_g\eta=d^\dagger\eta+\iota_U\eta=0$ by Section~\ref{sec2}.

For $A,B\in\mathfrak a$ and $X\in\mathfrak v$, put $N_X=\ad_\mu X$. The operator $A$ preserves the lower central series of $\mathfrak v$ and $N_X$ maps each term into the next one. In particular $\tr(AN_X)=0$. For an orthonormal basis $\{B_i\}$ of $\mathfrak a$, the Ricci formula of Section~\ref{sec2} gives
\begin{align*}
 \Ric_g(A,B)&=-\tfrac12\tr(A^tB)-\tfrac12\tr(AB)=-a\ip AB,\\
 \Ric_g(A,X)&=-\tfrac12\tr(A^t N_X)=0,\\
 \Ric_g^\sharp|_{\mathfrak v}
 &=\Ric_\mu^\sharp+\tfrac12\sum_i[B_i,B_i^t]-U=\Ric_\mu^\sharp-U .
\end{align*}
In the last line we identify $U$ with its action on $\mathfrak v$. The two terms in the commutator come from the output and input contractions in $M_c$, respectively.

We claim that $D_N$ commutes with each $A\in\mathfrak a$. In an orthonormal eigenbasis $Ae_i=r_i e_i$ we have
\begin{equation*}
 \mu_{ij}^l\ne0\ \Longrightarrow\ r_i+r_j=r_l,\qquad
 \eta_{ijl}\ne0\ \Longrightarrow\ r_i+r_j+r_l=0 .
\end{equation*}
Consequently each nonzero product $\mu_{ip}^q\mu_{jp}^q$, $\mu_{pq}^i\mu_{pq}^j$ or $\eta_{ipq}\eta_{jpq}$ implies $r_i=r_j$. By \eqref{formula90}, $D_N$ preserves the eigenspaces of $A$. It follows that
\begin{equation*}
 R=-a\Id+D,\qquad D|_{\mathfrak a}=0,\qquad
 D|_{\mathfrak v}=D_N-U,\qquad \theta(D)\eta=-2a\eta ,
\end{equation*}
where $D$ is a symmetric derivation. Integrating $D$ on the simply connected group gives \eqref{formula2}. The group is completely solvable, since on each successive quotient of the lower central series of $\mathfrak v$ the action of $A+X$ is induced by $A$. If $A+X$ belongs to the nilradical, all eigenvalues of $A$ vanish. By symmetry $A=0$, so the nilradical is exactly $\mathfrak v$. This also covers $\mathfrak a=0$.

Choose an orthonormal basis of $\mathfrak v$ diagonalizing $\mathfrak a$ and $D_N$ simultaneously and adapted to the lower central series. This is possible by the commutation just proved, since the symmetric derivations preserve each term of the series. Identify diagonal endomorphisms with vectors in $\R^m$ and denote the coordinate vectors by $e_i$. Write $p$ for the diagonal of $\Id-D_N/a$, and put
\begin{align*}
 \mathcal W_\mu&=\{e_i+e_j-e_l:\ i<j,\ \mu_{ij}^l\ne0\},\\
 \mathcal W_\eta&=\{e_i+e_j+e_l:\ i<j<l,\ \eta_{ijl}\ne0\},\qquad
 \mathcal W=\mathcal W_\mu\cup\mathcal W_\eta .
\end{align*}
For $1\le r\le m$ the $r$-th diagonal entry in \eqref{formula90} gives
\begin{equation*}
 2ap_r=\sum_{j,l}(\mu_{rj}^l)^2-\sum_{i<j}(\mu_{ij}^r)^2+\sum_{i<j}\eta_{rij}^2 .
\end{equation*}
In the last two sums we have counted the two orders of $i,j$ in the full contractions. Collecting the coefficients, we obtain
\begin{equation}\label{formula91}
\begin{aligned}
 2ap&=\sum_{i<j,\,l}(\mu_{ij}^l)^2(e_i+e_j-e_l)
       +\sum_{i<j<l}\eta_{ijl}^2(e_i+e_j+e_l),\\
 \ip{w}{p}&=1\qquad(w\in\mathcal W).
\end{aligned}
\end{equation}
Indeed, for each nonzero bracket coefficient the eigenvalues of $D_N$ satisfy $d_i+d_j=d_l$. For each nonzero three-form coefficient they satisfy $d_i+d_j+d_l=2a$. This proves the second line. The first line places $p$ in $\Span\mathcal W$. Choose a basis of this span from $\mathcal W$. By the second line the coordinates of $p$ in this basis solve a linear system with the Gram matrix of the basis and right hand side consisting of ones. The matrix is nonsingular with integral entries. Thus $p$ is uniquely determined by $\mathcal W$ and is rational. For the empty set we have $p=0$.

Write $\mathbf 1=(1,\ldots,1)$ and $B_\mu=\sum_{i<j,l}(\mu_{ij}^l)^2$. Pairing \eqref{formula91} with $\mathbf 1$ and $p$ yields
\begin{equation}\label{formula92}
 \ip{\mathbf 1}{p}=\frac{B_\mu+3h}{2a},\qquad
 \|p\|^2=\frac{B_\mu+h}{2a},\qquad
 \frac{h}{a}=\frac m4-\left\|p-\tfrac12\mathbf 1\right\|^2 .
\end{equation}
As there are only finitely many choices of $\mathcal W$ for fixed $n$, the first assertion about the range follows.

To compute $S$, let $\mathfrak t=(\Span\mathcal W)^\perp\subseteq\R^m$. This is precisely the space of diagonal derivations of $\mu$ preserving $\eta$, by the homogeneous linear equations for their diagonal entries. Put
\begin{equation*}
 w_0=\pr_{\mathfrak t}\mathbf 1,\qquad z=\pr_{\mathfrak a}\mathbf 1=\pr_{\mathfrak a}w_0 .
\end{equation*}
Since $\mathfrak a$ has inner product $a^{-1}\tr(AB)$, the action of its mean curvature vector is $a\diag(z)$. Thus $R$ equals $-a\Id$ on $\mathfrak a$ and $-a\diag(p+z)$ on $\mathfrak v$. Using $S=\tr R+h$, $\ip{\mathbf 1}{z}=\|z\|^2$ and \eqref{formula92}, we obtain
\begin{equation}\label{formula93}
 -S/a=k+\|p\|^2+\|z\|^2.
\end{equation}

Fix the nilpotent data in this basis and let the $k$-plane $\mathfrak a$ vary in $\mathfrak t$. Each choice gives a soliton by the converse above. If $k=0$ or $k=\dim\mathfrak t$, the projection $z$ is respectively $0$ or $w_0$. Otherwise the set of projections is exactly
\begin{equation*}
 \{z\in\mathfrak t:\ \|z-w_0/2\|=\|w_0\|/2\}.
\end{equation*}
In fact, the equation is equivalent to $\ip{z}{w_0-z}=0$. One may choose any $k$-plane in $(w_0-z)^\perp\cap\mathfrak t$ containing $z$. This also applies when $z=0$ or $z=w_0$. Thus $\|z\|^2$ ranges over $[0,\|w_0\|^2]$, since $\dim\mathfrak t\ge2$ in this case. By the same Gram matrix calculation, the projection $w_0$ of $\mathbf 1$ onto $(\Span\mathcal W)^\perp$ is rational and depends only on $\mathcal W$. By \eqref{formula89} and \eqref{formula93}, each realized set of weights contributes a closed interval or a single point with rational endpoints. Taking the union over the finitely many realized choices proves the theorem.
\end{proof}

\begin{example}\label{ex164}
Take $\mathfrak v=\R^4$ abelian, $\eta=e^1\wedge e^2\wedge e^3$ and $a=3/2$. Then $D_N=\diag(1,1,1,3/2)$ satisfies \eqref{formula90}. For $0\le\tau\le\pi/2$ take the line spanned by
\begin{equation*}
 B_\tau=\frac{\cos\tau}{\sqrt2}\diag(1,-1,0,0)+\sin\tau\,\diag(0,0,0,1).
\end{equation*}
The unit vector in the one-dimensional extension acts by $\sqrt a\, B_\tau$. In the above notation, $p=(1,1,1,0)/3$, $w_0=e_4$ and $z=\sin\tau\, B_\tau$ under the diagonal identification. Hence
\begin{equation*}
 e=\tfrac13,\qquad b=\tfrac23+\tfrac12\sin^2\tau .
\end{equation*}
We obtain every value of $b$ in $[2/3,7/6]$ at a fixed positive value of $e$. This is the smallest dimension in which an interval of positive length can occur for $e>0$. Indeed, if $n\le4$ and $h>0$, a nonzero extension requires $m=3$ and $k=1$. Every $B$ satisfying $\theta(B)\eta=0$ for a nonzero three-form in dimension three has trace zero. Hence $z=0$ and \eqref{formula93} has only finitely many possible values.
\end{example}

\subsection*{Uniform coordinates on the solvable models}
For use in comparing different limits, we show that the completely solvable models admit a common choice of global coordinates with uniform local bounds. We do not fix the nilpotent data.

\begin{proposition}\label{prop165}
Fix $n$ and $a=1/2$. Every sequence of $n$-dimensional homogeneous expanding solitons with this constant admits global pointed parametrizations by $\R^n$ in which a subsequence converges smoothly on compact sets to a soliton of the same dimension and constant. At the origin the injectivity radius and the volume of the unit ball have positive lower bounds depending only on $n$.
\end{proposition}

\begin{proof}
Fix $k+m=n$ as in the proof of Theorem~\ref{thm163}, passing to a subsequence if necessary. Use standard inner products on $\R^k$ and $\R^m$. Record a nilpotent bracket $\mu$ on $\R^m$, a three-form $\eta$ satisfying \eqref{formula90} and the actions $B_1,\ldots,B_k$ of an orthonormal basis of $\R^k$. The latter are commuting symmetric derivations satisfying $\theta(B_i)\eta=0$ and $\tr(B_iB_j)=a\delta_{ij}$. All of these are closed conditions, since nilpotency follows here from the vanishing of all iterated brackets of length $m+1$. By \eqref{formula92}, $\|p\|\le\sqrt m$, $B_\mu\le 2am$ and $h\le am/4$. The matrices $B_i$ have squared norm $a$. Thus the parameter set is compact. The trace relations persist in the limit, so the $B_i$ remain linearly independent and the construction in the proof of Theorem~\ref{thm163} applies to the limit.

Write $x*_\mu y$ for the Baker--Campbell--Hausdorff polynomial of the nilpotent bracket, and put $B(t)=\sum_i t_iB_i$. The multiplication in $\R^k\times\R^m$ and its left Maurer--Cartan form are given by
\begin{align*}
 (t,x)(s,y)&=(t+s,x*_\mu e^{B(t)}y),\\
 \omega_{(t,x)}(u,v)&=(u,e^{-B(t)}L_{\mu,x}^{-1}v),\qquad
 L_{\mu,x}=\left.d_y(x*_\mu y)\right|_{y=0}.
\end{align*}
The operator $L_{\mu,x}-\Id$ is a polynomial in $\ad_\mu x$ without constant term. Thus $L_{\mu,x}^{-1}$ is a finite sum of powers of $\Id-L_{\mu,x}$. Pulling back the tensors at the identity by $\omega$, we see that convergence of parameters implies smooth convergence on compact sets. All limit metrics are complete by homogeneity.

On the coordinate unit ball these metrics are uniformly equivalent to the Euclidean metric and have uniform bounds for every derivative. A fixed small coordinate ball therefore lies inside the metric unit ball and has a uniform positive volume lower bound. By smooth dependence in the geodesic equation and compactness of the parameter set, there exists $r_n>0$ such that for each model the exponential map at the origin sends the Euclidean velocity ball of radius $r_n$ into the coordinate unit ball and its differential differs from the identity by less than $1/2$ there. Integrating along segments in the velocity ball proves injectivity. This proves the two bounds.
\end{proof}

\begin{corollary}\label{cor166}
For every $n$ there are $i_n,v_n>0$ such that each homogeneous solution of Type III satisfies
\begin{align*}
 \liminf_{t\to\infty}\frac{\operatorname{inj}_{\widetilde g(t)}(\widetilde o)}{\sqrt t}&\ge i_n,\\
 \liminf_{t\to\infty}t^{-n/2}\operatorname{Vol}_{\widetilde g(t)}
 B_{\widetilde g(t)}(\widetilde o,\sqrt t)&\ge v_n .
\end{align*}
\end{corollary}
\begin{proof}
Use the comparison maps from Theorem~\ref{thm12}\textup{(ii)} and the coordinates in Proposition~\ref{prop165} for the time-one model. By smooth dependence of the geodesic equation, on a common smaller velocity ball the differential of the exponential map of the rescaled metric differs from the identity by less than $3/4$ for all sufficiently large $t$. Integrating along segments gives injectivity there. Uniform equivalence to the Euclidean metric gives a common small coordinate ball inside the unit metric ball, with a uniform lower bound on its volume. Scaling back proves both inequalities. The time after which the estimates apply can depend on the solution.
\end{proof}

For comparison, the volume density in the original marking has a simple asymptotic formula. For an invariant solution put $v(t)=dV_{g(t)}/dV_{g(0)}$. This is independent of the point, even if $M$ has infinite volume. By \eqref{formula1},
\begin{equation*}
                   (\log v)'=-\tr_g P=h-S .
\end{equation*}
Thus for a Type III solution and each $\lambda>0$, using \eqref{formula88}, we obtain
\begin{equation*}
 \lim_{t\to\infty}\log\frac{v(\lambda t)}{v(t)}
 =\lim_{t\to\infty}\int_1^\lambda tu\big(h(tu)-S(tu)\big)\frac{du}{u}
 =(e+b)\log\lambda .
\end{equation*}
In Example~\ref{ex164} the volume exponent $e+b$ takes every value in $[1,3/2]$ for the fixed torsion energy $e=1/3$.

\section{Collapse and the three-form}\label{seccollapse}

In this section, we determine the metric limit of a Type III solution on the original homogeneous space. We also describe the equation satisfied by the limit when the components of the three-form in the collapsing directions are retained.

Let $n=\dim M\ge1$ and put $m=2\lfloor(n-1)/2\rfloor$. We use the comparison solution of Theorem~\ref{thm141} on the universal cover $X$, for the identity component of the normalizer of the deck group in the isometry group of the lifted initial pair. When this action satisfies \eqref{formula51}, we take the lifted solution itself.

\begin{theorem}\label{thm171}
Let $(g(t),H(t))$ be a homogeneous solution of Type III on $M$. There is an identification of its universal cover with a simply connected solvable Lie group $L$ of real type such that the comparison solution is left-invariant and the deck group is $\exp_L\Lambda$, where $\Lambda$ is a lattice in a central subspace $Z$ of $\fr l$. In particular, for $d=\dim Z$,
\begin{equation*}
                M\simeq\R^{n-d}\times\mathbb T^d
\end{equation*}
as smooth manifolds. Let $(L_\infty,g_\infty(s),H_\infty(s))$ be the blow-down of the comparison solution in the triangular frame of Section~\ref{sec11}. There is a $d$-dimensional central subspace $Z_\infty$ of $\fr l_\infty$, invariant under the derivation $D$ in \eqref{formula76}, such that
\begin{equation}\label{formula94}
 (M,r^{-1}g(rs),o)\longrightarrow
 (L_\infty/\exp Z_\infty,\check g_\infty(s),\check o)
\end{equation}
in the pointed Gromov--Hausdorff topology, uniformly on compact subintervals of $s>0$. Here $\check g_\infty(s)$ is the Riemannian quotient metric. In the rescaled comparison solution the projection of $L/\exp\Lambda$ onto $L/\exp Z$ has distortion $O(r^{-2/(m+4)})$. This exponent is optimal.
\end{theorem}

There are two points to be checked before taking the quotient. The additional symmetries used in Theorem~\ref{thm141} must commute with the deck transformations. Also convergence of the brackets alone does not specify the limit of the subspaces corresponding to the lattice.

\begin{lemma}\label{lem172}
The group $L$ in Theorem~\ref{thm171} can be chosen so that every deck transformation is a translation by an element of $\exp_L\fr z(\fr l)$.
\end{lemma}
\begin{proof}
Write $X$ for the universal cover and $\Gamma$ for the deck group. Take $G$ to be the identity component of the normalizer of $\Gamma$ in the isometry group of the lifted initial pair. The lifts of the original connected transitive action are transitive on $X$, so $G$ is transitive. It has compact isotropy $K$ and centralizes the discrete group $\Gamma$. By uniqueness of the invariant equation for the lifted action, $G$ preserves the whole solution.

Apply Theorem~\ref{thm141} to $G/K$ and take $L$ to be the simply transitive group constructed there. We prove that the torus $C$ in that proof centralizes $\Gamma$. If $C$ is trivial we can omit this step. We use $\mathcal J,p_0,\fr t,\fr c$ and $\mathscr L_{Z(t)}$ as in the proof of Theorem~\ref{thm141}, with $Z(t)$ denoting the normalized pair in that proof. By \eqref{formula72}, \eqref{formula73} and the spectral gap in Lemma~\ref{lem145},
\begin{equation}\label{formula95}
 \fr t=\{B\in\mathcal J:|\mathscr L_{Z(t)}B|_0=O(t^{-N})
                       \text{ for every }N>0\}.
\end{equation}
Indeed, the component of such a $B$ orthogonal to the image of $\Pi(Z(t))$ tends to zero, since the smallest singular value on this complement is bounded below by a negative power of $t$.

First, $\fr c$ annihilates $\fr z(\g)$. Intersect the composition series of $\n_\C$ with the complexified center. Each nonzero successive quotient embeds as a trivial submodule of the corresponding irreducible $V_p$, which must then be trivial. By \eqref{formula71} every element of $\fr c$ acts nilpotently on the center. It also acts by a skew-symmetric operator for some inner product and hence vanishes there. Consequently $C$ fixes $Z(G)^0$ pointwise. This connected center commutes with $G$ and $C$, hence with $L$. Any diffeomorphism of $L$ commuting with the left translations is a right translation. A simply connected solvable group has no nontrivial compact subgroup, as follows by induction using a homomorphism onto $\R$ with connected simply connected kernel. Thus $Z(G)^0$ has no nontrivial compact subgroup.

For $\gamma\in\Gamma$ choose $a\in G$ with $ao=\gamma o$. The map $f=a^{-1}\gamma$ fixes $o$ and induces $F=\Ad(a^{-1})$ on $\g$. It preserves the isotropy, the Killing complement and the lifted solution. Conjugation by $F$ preserves $\mathcal J$. In fact $F$ preserves the composition series and acts by the given representation on its quotients. Thus, if $p_0(B)=(y,z)$, equation~\eqref{formula71} gives
\begin{equation*}
             p_0(FBF^{-1})=(\alpha y,z),\qquad
                         \alpha\in\operatorname{Int}(\fr s),
\end{equation*}
where $\alpha$ is induced by $F$ on the semisimple factor. The condition on cohomology is preserved by conjugation. Equation~\eqref{formula95} now implies that conjugation preserves $\fr t$ and hence its trace-orthogonal complement $\fr c$ to $\ad\k$ in $\fr t$.

Since $p_0(\fr t)=\fr k_s'\oplus\fr a_0$, $\alpha$ normalizes $\fr k_s'$. It fixes its center pointwise. Indeed, in the Cartan decomposition of $\alpha$ the compact factor belongs to the connected maximal compact subgroup. The positive factor $\exp(\ad x)$ preserves $\fr k_s'$, so its logarithm preserves it. As $x\in\fr p_s'$, this gives $[x,\fr k_s']=0$. Since $\fr c$ is central in $\fr t$ and $p_0$ is injective there, $FBF^{-1}=B$ for $B\in\fr c$. The maps $f$ and the elements of $C$ fix $o$ and induce commuting automorphisms of $G$, so they commute on $X$. Moreover, $c(a)a^{-1}\in Z(G)^0$ for $c\in C$, since $c$ commutes with conjugation by $a$. As $C$ fixes this center pointwise, $c\mapsto c(a)a^{-1}$ is a homomorphism with compact image and is trivial. Thus $C$ commutes with $\gamma$.

It follows that $\Gamma$ commutes with $L$ and acts by right translations. We verify that these translations preserve the comparison solution. They preserve the original pair at every time and commute with $C$, so they preserve each averaged pair $Z^0$ in the proof of Theorem~\ref{thm141}. As right translations on $L$, they act by pullback on the space of left-invariant pairs. For every $R_1$ the pullback of the backward solution $Z_{R_1}$ solves the same ordinary differential equation with the same terminal value $Z^0(R_1)$. Uniqueness and passage to the limit in \eqref{formula75} prove the assertion. If $u\in L$ is such a translating element, $\Ad u$ is orthogonal. Let $N$ be the connected nilradical. In a complex triangular basis the moduli of the eigenvalues of $\Ad u$ are $\exp(\operatorname{Re}\chi_i(\bar u))$, where $\bar u\in L/N\simeq\fr l/\n$. By real type, vanishing of all $\operatorname{Re}\chi_i(\bar u)$ implies $\bar u=0$. Write $u=\exp z$, $z\in\n$. Now $\Ad u$ is both unipotent and orthogonal, so $\ad z=0$. This proves the lemma.
\end{proof}

\subsection*{The central subspace and the rate of collapse}
We next follow the central subspace in the normalized equation. For a left-invariant solution on $L$ let $e(\tau)$ be the triangular frame orthonormal for $g(t)/t$, where $\tau=\log t$. All quantities in the next two lemmas refer to this solution.

\begin{lemma}\label{lem173}
For each subspace $Z\subseteq\fr z(\fr l)$ the curve $Z_\tau=e(\tau)^{-1}Z$ has finite length in the Grassmannian and converges to a central subspace $Z_\infty$ preserved by $D$.
\end{lemma}
\begin{proof}
For $z_0\in Z$ put $z=e^{-1}z_0$. By the frame equation in \eqref{formula77},
\begin{equation*}
           z'=-(\Id/2+\mathcal U(P_0))z,
\end{equation*}
since the inner correction annihilates $z$. Let $W$ be the vector block of $G_*$ in the proof of Lemma~\ref{lem154}. In that construction $c(Y,z)=0$, so $w=Wz$ belongs to the fixed zero weight space of $\mathbb T$. Consequently both $w$ and $w'$ are fixed by the torus. Differentiating and averaging the operator acting on $w$ gives
\begin{equation}\label{formula96}
 w'=-(\Id/2+G)w,\qquad G=L_*^v .
\end{equation}
Also $w$ is central for $c_*$ and belongs to $\n$. The rotations in Lemma~\ref{lem155} annihilate $w$ and $Tw=0$. Hence $w$ is central for $c_2$ as well.

Use $k,F_1$ from the proof of Theorem~\ref{thm151}. Since $(k^{-1}F_1)'=-L_*k^{-1}F_1$ and $L_*$ preserves $\fr l^*$, \eqref{formula96} gives
\begin{equation*}
 (k^{-1}F_1)(W(\tau_0)Z_{\tau_0}\oplus\fr l^*)
                             =W(\tau)Z_\tau\oplus\fr l^* .
\end{equation*}
The scalar factor in \eqref{formula96} has no effect on subspaces. By Proposition~\ref{propA1} the image by $F_1$ of the fixed subspace on the left has finite length. The same holds for $k$ and $W$ by Theorem~\ref{thm151} and Lemma~\ref{lem154}. This proves the length assertion. In particular we need not include $Z$ in the flag used for the bracket equation.

Centrality passes to the limit. If $p$ is the orthogonal projection onto $Z_\tau$, then
\begin{equation*}
              p'=-(\Id-p)\mathcal U(P_0)p-p\mathcal U(P_0)^t(\Id-p).
\end{equation*}
Its right hand side has a limit since $\mathcal U(P_0)\to P_{0,\infty}$ by the proof of Theorem~\ref{thm151}. As $p$ converges, this limit is zero. Thus $P_{0,\infty}$ preserves $Z_\infty$. The normal operator $\ad_{U_\infty}|_\n$ annihilates $Z_\infty$, as does its transpose. By the formula for $D$ in the proof of Theorem~\ref{thm151} this proves the last assertion.
\end{proof}

The next estimate gives a uniform exponent in terms of the dimension. The three-form enters through the contraction $\iota_z\eta$. We have to allow this two-form to change by a coboundary.

\begin{lemma}\label{lem174}
For each fixed sufficiently large $t_0$ there is $C>0$ such that
\begin{equation}\label{formula97}
      |z_0|_{g(t)/t}\le C t^{-2/(m+4)}|z_0|_{g(t_0)},
      \qquad z_0\in\fr z(\fr l),\quad t\ge t_0 .
\end{equation}
\end{lemma}
\begin{proof}
If $m=0$, then $H=0$ and $\Ric(z_0,z_0)\ge0$ by the homogeneous Ricci formula. Suppose $m>0$ and $z_0\ne0$. Use \eqref{formula85} and write
\begin{equation*}
 b_2=b(\mu,\eta),\qquad L_*=\begin{pmatrix}G&0\\-K_\zeta&-G^t\end{pmatrix},
 \qquad P=\mathcal R(b_2,\mathcal B_+)^{vv},
\end{equation*}
where the superscript denotes the vector block. Put $d=d_\mu$, $\varepsilon=e^{-\epsilon\tau}$. Then
$|\Sym G-P|+|\zeta-d^\dagger\eta|\le C\varepsilon$.
Here $\mu$ is a Lie bracket. Indeed, the commuting rotations are derivations of $c_*$, have image in $\n$ and vanish on $\fr h$. The graph of $X\mapsto-d_X$ in the semidirect product by these rotations is a subalgebra with bracket $\mu$, since $c_*$ has image in $\n$. Moreover $d\eta=0$ by rotation invariance. Its Killing form is $T^tF_+T$, by taking the trace on the flag in Lemma~\ref{lem155}.

For $w$ in \eqref{formula96} introduce a one-form $\xi$ with initial value zero at $\tau_0=\log t_0$. Set
\begin{align*}
 J_1&=\iota_w\eta-d\xi,\qquad A=|J_1|^2,\qquad B=|w|^2+|\xi|^2,\\
 \xi'&=(G^t-\Id/2)\xi+\iota_w\zeta-\sigma\xi,\qquad
                      \sigma=2A/(mB).
\end{align*}
In this proof we use the full contraction norm on two-forms and identify them with their skew-symmetric matrices. Since $A\le C B$ and $w\ne0$, the equation for $\xi$ exists on the whole tail. By centrality, $dJ_1=0$ and $\iota_w J_1=0$, so $\operatorname{rank}J_1\le m$. The equation of $b_2$ gives
\begin{equation*}
 (d\xi)'=d\xi/2-\theta(G)d\xi+d(\xi'-G^t\xi),\qquad
          J_1'=-\theta(G)J_1+\sigma d\xi .
\end{equation*}
Indeed, $\eta'=\eta/2-\theta(G)\eta-d\zeta$ and
$\iota_w d\zeta=-d\iota_w\zeta$. Writing $a=\ip{J_1}{d\xi}$ and $v_1=\xi^\sharp$, we obtain
\begin{align}
 A'&=4\tr(PJ_1^tJ_1)+2\sigma a+O(\varepsilon B),\label{formula98}\\
 B'&=-B+A/2-\tfrac12|dw^\flat-\iota_{v_1}\eta|^2
       -2|\Sym\ad^\mu_{v_1}|^2-2\sigma|\xi|^2+O(\varepsilon B).\label{formula99}
\end{align}
For the second equality the formula for $P$ gives
\begin{align*}
 -2\ip{Pw}w&=(|\iota_w\eta|^2-|dw^\flat|^2)/2,\\
 2\ip{Pv_1}{v_1}&=-2|\Sym\ad^\mu_{v_1}|^2+(|d\xi|^2-|\iota_{v_1}\eta|^2)/2 .
\end{align*}
The cross term is
$2(d^\dagger\eta)(w,v_1)=\ip{dw^\flat}{\iota_{v_1}\eta}-\ip{d\xi}{\iota_w\eta}$,
by taking the exterior inner product of $\eta$ with $d(w^\flat\wedge\xi)$.

To estimate the trace in \eqref{formula98}, let $N_1$ have lower left block $J_1$ and all other blocks zero. Since $dJ_1=0$, $\Pi(N_1)v=0$ for the augmented vector $v$ in \eqref{formula85}. Transposition and the moment map formula give
\begin{equation*}
 -12\tr(PJ_1^tJ_1)=6\ip{M(v)}{[N_1,N_1^t]}
       =|\Pi(N_1^t)v|^2\ge|\Theta(N_1^t)b_2|^2 .
\end{equation*}
Lowering the output by the neutral pairing gives an alternating three-tensor. Its norm squared is at least three times the squared norm of its contraction with $w/|w|$. Since $N_1^t w=0$, the contraction before division by $|w|$ is represented by $[N_1^t,b_2(w,\cdot)]$. The only nonzero block possible in $b_2(w,\cdot)$ is the lower left block $J_w=K_{\iota_w\eta}$. Thus
\begin{equation*}
 |\Theta(N_1^t)b_2|^2\ge\frac6{|w|^2}|J_1^tJ_w|^2
               \ge\frac6{mB}(A+a)^2 .
\end{equation*}
The last inequality follows by taking the trace against the orthogonal projection onto $\im J_1^t$. Our choice of $\sigma$ now yields
\begin{equation*}
 A'\le-\frac{2(A^2+a^2)}{mB}+C\varepsilon B,\qquad
 B'\le-B+A/2+C\varepsilon B .
\end{equation*}
Put $\alpha=m/(m+4)$ and $\beta=1-\alpha$. The upper right derivative of
$e^{\beta\tau}\max\{B,A/(2\alpha)\}$ is at most $C\varepsilon$ times this function. Indeed, for $A\le2\alpha B$ use the second inequality to estimate $B'$, and for $A\ge2\alpha B$ use $2A/(mB)\ge4\alpha/m=\beta$ in the first to estimate $A'$. Integration gives \eqref{formula97}, since $W,W^{-1}$ are bounded and $\varepsilon$ is integrable.
\end{proof}

\begin{remark}\label{rem175}
If the Killing form of $\fr l$ is positive semidefinite, the estimate can be made explicit from time zero. Choose any one-form $\xi_0$ on $\fr l$ and put
\begin{equation*}
 A_0=|\iota_{z_0}H(0)-d\xi_0|_{g(0)}^2,\qquad
 B_0=|z_0|_{g(0)}^2+|\xi_0|_{g(0)}^2 .
\end{equation*}
For $m>0$ and $z_0\ne0$ we have
\begin{equation}\label{formula100}
 |z_0|_{g(t)}^2\le B_0\left(1+\frac{m+4}{2m}\frac{A_0}{B_0}t\right)^{m/(m+4)} .
\end{equation}
Indeed, use the unscaled frame of \eqref{formula5}, $w=e^{-1}z_0$, $G=P_0$, $\zeta=d^\dagger\eta$ and $\xi'=G^t\xi+\iota_w\zeta-\sigma\xi$ with $\xi(0)=\xi_0$. The calculation of \eqref{formula98}--\eqref{formula99} is unchanged except that the errors and the term $-B$ disappear. For the moment map take $C^tC=6\mathcal B$ at the time under consideration, with $C$ zero on covectors. Thus $A'\le-2A^2/(mB)$ and $B'\le A/2$. It follows that $AB^{4/m}$ is nonincreasing. Integrating the resulting upper bound for $(B^{1+4/m})'$ gives \eqref{formula100}. If $A_0=0$, even without the sign assumption, the equation for $J_1$ gives $J_1=0$ by uniqueness. Then $B'\le0$ directly by the unscaled identity for $B'$.
\end{remark}

\begin{proof}[\textbf{Proof of Theorem~\ref{thm171}}]
By Lemma~\ref{lem172}, $\Gamma=\exp\Lambda$ for a discrete subgroup $\Lambda$ of $\fr z(\fr l)$. It is a lattice in its real span $Z$. The coordinates in \eqref{formula86} identify translation by $\exp z$, $z\in Z$, with addition of $z$ in the second factor. This gives the asserted diffeomorphism.

First take the comparison solution. In its rescaling at time $rs$, the diameter of a fiber of $L/\exp\Lambda\to L/\exp Z$ is bounded by half the sum of the lengths of a fixed lattice basis. By Lemma~\ref{lem174} this is $O(r^{-2/(m+4)})$ uniformly for $s$ in a compact subinterval of $(0,\infty)$. The projection is a Riemannian submersion. Lifting a minimizing geodesic horizontally and then joining the endpoints in the fiber gives the distortion estimate.

By Lemma~\ref{lem173} we may use frames $e(\log r)O_r$ with $O_r$ orthogonal, $O_rZ_\infty=Z_{\log r}$, $O_r\n=\n$ and $O_r\to\Id$. Keep the resulting frame fixed as $s$ varies. The brackets and the pairs converge as in Section~\ref{sec12}. In these frames the quotient brackets are their projections onto $Z_\infty^\perp$ and the quotient metrics are the Schur complements of the vertical blocks. In the quotient the coordinates \eqref{formula86} are obtained by restricting $y$ to $\n\ominus Z_\infty$. Thus \eqref{formula87} gives smooth convergence of the quotient metrics on compact sets, with the same maps for all $s$. This implies pointed Gromov--Hausdorff convergence uniformly on each compact time interval. Indeed, large compact balls of a fixed complete limiting metric contain the requisite balls for all these times, by uniform equivalence of the limiting left-invariant metrics and then comparison up to the boundary. Finally \eqref{formula68} and Remark~\ref{rem146} give metric comparison factors tending uniformly to one on the whole cover by $G$-invariance, hence on its discrete quotient. This proves \eqref{formula94}.

For sharpness take $\R^n$ with Euclidean initial metric. For $m>0$ put
\begin{equation*}
        H=q\,dz\wedge\sum_{i=1}^{m/2}dx^{2i-1}\wedge dx^{2i},
                          \qquad q\ne0 .
\end{equation*}
The metric coefficients $u$ in the $z$ direction and $y$ in the $m$ displayed $x$ directions satisfy
\begin{equation*}
 u'=\frac{mq^2}{2y^2},\qquad y'=\frac{q^2}{uy},\qquad
            u=y^{m/2}=(1+(m+4)q^2t/2)^{m/(m+4)} .
\end{equation*}
The form and any remaining metric coefficient are constant. Quotient by the unit period in $z$. The distortion is exactly half the rescaled circumference, of order $r^{-2/(m+4)}$ at $s=1$. For $m=0$ use a static flat cylinder or circle.
\end{proof}

\subsection*{The reduced Courant algebroid}
We next consider the three-form. For a simply connected Lie group $L$ with central vector subgroup $\exp Z$ put $B=L/\exp Z$ and
\begin{equation}\label{formula101}
 \mathbb E_Z=(TL\oplus T^*L)/\exp Z\longrightarrow B .
\end{equation}
Here the quotient is by translations. Sections are invariant sections over $L$ for this action. With a left-invariant closed three-form $H$, the pairing and the twisted Dorfman bracket restrict to these sections, and the anchor is the vector projection followed by the differential of $L\to B$. The Courant identities follow by restriction to invariant sections and functions. We obtain a transitive Courant algebroid of rank $2\dim L$. We allow the anchor on a maximal positive subbundle to have kernel. In what follows the marking consists of the subspace $Z$ in the Lie algebra of the cover. It does not include a choice of basis for $\Lambda$.

\begin{theorem}\label{thm176}
In Theorem~\ref{thm171}, reduce the rescaled comparison solutions by $\exp Z$ as in \eqref{formula101}. In the marked frames the resulting brackets, anchors, generalized metrics and volume divergences converge smoothly on compact sets for $s>0$ to a self-similar solution on $\mathbb E_{Z_\infty}$ over $L_\infty/\exp Z_\infty$. Its base metric is $\check g_\infty(s)$, and in the splitting given by the cover its bracket retains all components of $H_\infty$, including those with two or three vertical arguments.
\end{theorem}
\begin{proof}
In left trivializations write $\mu$ for the bracket and $\eta$ for the three-form at time one. The anchor sends $X+\xi$ to $[X]\in\fr l/Z$. The bracket of constant sections paired with a third section is
\begin{equation}\label{formula102}
 \ip{Jb(X+\xi,Y+\zeta)}{V+\lambda}
 =\eta(X,Y,V)+\lambda(\mu(X,Y))+\xi(\mu(Y,V))+\zeta(\mu(V,X)).
\end{equation}
This is precisely the tensor in Section~\ref{sec2} for trivial isotropy. In particular $X,Y,V$ need not be horizontal. In the fixed splitting with twist $H(1)$ use the graph of $g(s)+b_{\rm geo}(s)$ with
\begin{equation*}
       b_{\rm geo}(1)=0,\qquad \partial_s b_{\rm geo}=-\delta_{g(s)}H(s),
            \qquad H(s)=H(1)+db_{\rm geo}(s).
\end{equation*}
The base metric is the quotient metric since the minimum of $g(s)(X,X)$ over lifts of a base vector is its squared quotient norm. The divergence of an invariant section is the volume divergence of its projected vector field. Indeed, in local product coordinates the total density is the product of the base density and a spatially constant vertical density, and the coefficients are independent of the fiber coordinates.

For completeness, the generalized Ricci tensor on a positive subbundle $V_+$ with orthogonal complement $V_-$ is computed by
\begin{equation*}
 \operatorname{div}[b_-,a_+]_+
 -\rho(b_-)\operatorname{div} a_+
 -\tr_{V_+}\big[[\,\cdot\,,b_-]_-,a_+\big]_+
\end{equation*}
for $a_+\in V_+$, $b_-\in V_-$ and anchor $\rho$, see \v Severa and Valach~\cite[Definition~3.1]{SeVa2020}. Each operation commutes with passage to invariant sections, including the trace since invariant local frames span the entire fiber. Thus the generalized metric equation descends with the same normalization as \eqref{formula1}. This is also the pullback identity of~\cite[Theorem~5.6]{SeVa2020} in the present situation.

Use the identifications in the proof of Theorem~\ref{thm171}. Equations~\eqref{formula102} and \eqref{formula87} give smooth convergence of the structure functions and anchor. Smooth dependence for the invariant equation, including the equation for $b_{\rm geo}$, gives convergence of the graphs and divergences. At the limit $b_{\rm geo}=0$ by \eqref{formula76}. The automorphism $\phi_s$ with differential $\exp(-(\log s)D)$ preserves $\exp Z_\infty$. Since
\begin{equation*}
             g_\infty(s)=s\phi_s^*g_\infty(1),\qquad
             H_\infty(s)=s\phi_s^*H_\infty(1)=H_\infty(1),
\end{equation*}
the map $X+\xi\mapsto (\phi_s)_*X+s^{-1}(\phi_s^{-1})^*\xi$ intertwines the brackets and carries the positive graph at $s$ onto the graph at $1$, multiplying the pairing by $s^{-1}$. It descends to the reduced bundles, proving self-similarity.
\end{proof}

Only the comparison solution is reduced at finite times in Theorem~\ref{thm176}. The original solution has the same marked limit on the cover by \eqref{formula68}. The construction does not require invariance of the original solution under the continuous group $\exp Z$ at each time.

\subsection*{The equation for the quotient metric}
We give the reduced equations explicitly. For the equations on general principal bundles see Gindi and Streets~\cite[Section~3]{GiSt2021}. Fix a linear splitting of $\fr l\to\fr b=\fr l/Z$ and write $\theta$ for the associated $Z$-valued connection form. With a basis $\{z_a\}$ of $Z$ write
\begin{equation*}
 \vartheta=\theta+A,\qquad g=g_B+Y_{ab}\vartheta^a\otimes\vartheta^b,\qquad
                       \Omega_A=d\theta+d_{\fr b} A .
\end{equation*}
Here $A\in\fr b^*\otimes Z$ and $Y$ is the fiber metric. In the coframe given by $\vartheta$ put $\mathsf H=\sum_{j=0}^3 H_{3-j,j}$, where $j$ counts the vertical slots. On the exterior algebra of $\fr b\oplus Z$ set
\begin{equation*}
 d_A=d_{\fr b}+\sum_a\Omega_A^a\wedge\iota_{z_a},\qquad
 \delta_A=d_A^\dagger+\iota_{U_B},\qquad
 g_B(U_B,X)=\tr\ad_X^{\fr b}.
\end{equation*}
Contractions act on the full exterior algebra. These formulas follow from $d\vartheta^a=\Omega_A^a$ and the codifferential formula of Section~\ref{sec2}, since the trace character factors through $\fr b$. Closedness is $d_A\mathsf H=0$. Use the bracket $[X,Y]_{\fr b}-\Omega_A(X,Y)$ on horizontal lifts, with central $Z$, to compute $\mathsf S=-2\Ric+\mathsf H^2/2$. Then
\begin{equation}\label{formula103}
 \begin{aligned}
 \dot g_B&=\mathsf S_{hh},\qquad
 \dot Y=\mathsf S_{vv},\qquad Y\dot A=\mathsf S_{vh},\\
 \dot{\mathsf H}&=-d_A\delta_A\mathsf H
                 -\sum_a\dot A^a\wedge\iota_{z_a}\mathsf H .
 \end{aligned}
\end{equation}
Indeed, evaluate the derivative of $g$ on the current horizontal and vertical lifts. Differentiating each occurrence of $\vartheta^a$ in $H$ contributes $\dot A^a\wedge\iota_{z_a}\mathsf H$ to its derivative in the fixed coframe. This gives the last term of \eqref{formula103}. In particular $H_{0,3}$ is constant in the fixed central basis.

\begin{proposition}\label{prop177}
For $X\in\fr b$ and a $g_B$-orthonormal basis $\{E_i\}$ of $\fr b$,
\begin{equation}\label{formula104}
 \begin{aligned}
 \big(\dot g_B+2\Ric_{g_B}-\tfrac12 H_{3,0}^2\big)(X,X)
 &=\sum_i|\Omega_A(X,E_i)|_Y^2\\
 &\quad+|\iota_X(H_{2,1}+H_{1,2})|_\wedge^2 .
 \end{aligned}
\end{equation}
Consequently $(g_B,H_{3,0})$ satisfies \eqref{formula1} in the given time parameter if and only if, at one time,
\begin{equation*}
                   \Omega_A=0,\qquad H_{2,1}=H_{1,2}=0 .
\end{equation*}
The full form $H$ descends at a given time if and only if $\iota_z H=0$ for every $z\in Z$.
\end{proposition}
\begin{proof}
Suppress the horizontal lifts and define $J_z$ by $g_B(J_zX,Y)=\ip{\Omega_A(X,Y)}z_Y$, where the subscript denotes the fiber metric. The Koszul formula gives
\begin{equation*}
 \nabla_XY=\nabla^B_XY-\Omega_A(X,Y)/2,\quad
 \nabla_X z=\nabla_zX=J_zX/2,\quad \nabla_z z'=0.
\end{equation*}
For the convention $R(X,Y)=[\nabla_X,\nabla_Y]-\nabla_{[X,Y]}$, substitution gives
\begin{align*}
 g(R(X,E_i)E_i,X)&=g_B(R^B(X,E_i)E_i,X)-\tfrac34|\Omega_A(X,E_i)|_Y^2,\\
 g(R(X,z)z,X)&=\tfrac14|J_zX|^2.
\end{align*}
Taking the trace over both bases, the second line restores one quarter of the curvature sum in the first. This proves \eqref{formula104} by orthogonality of the vertical degrees and the identity $H^2(X,X)/2=|\iota_X H|_\wedge^2$.

If the left hand side vanishes identically at a time, the two terms on the right vanish for every $X$. Hence the horizontal subspace is a Lie subalgebra and both the metric and the three-form split over a direct sum of Lie algebras. The two factors evolve independently by \eqref{formula1}, by uniqueness in both time directions in the invariant equation. Conversely such a product gives a solution on the base. The last assertion follows from invariance and horizontality. In particular a pure vertical form can persist even when the base solves \eqref{formula1}.
\end{proof}

\begin{example}\label{ex178}
Consider the orthogonal sum of four oriented Euclidean three-spaces $V_j$, $0\le j\le3$. Take the standard lattice in the first $j$ coordinate directions of $V_j$ and take their direct sum as $\Lambda$. With $g_0$ the Euclidean metric and $\omega_j$ the corresponding volume forms on $V_j$, put
\begin{equation*}
            H(0)=q\sum_{j=0}^3\omega_j,\qquad q\ne0.
\end{equation*}
This gives a solution on $\R^6\times\mathbb T^6$. Indeed $H$ is constant and $g(t)=x(t)g_0$, where $x'=q^2/x^2$ and $x(0)=1$. Thus $x(t)=(1+3q^2t)^{1/3}$. At scale $r$ the frame is multiplication by $(r/x(r))^{1/2}$, and the coefficients of the rescaled form tend to
\begin{equation*}
           \lim_{r\to\infty}\frac{q\sqrt r}{x(r)^{3/2}}
                         =\frac{\operatorname{sgn}q}{\sqrt3}.
\end{equation*}
The metric limit is $(\R^6,s^{1/3}g_{\rm eucl})$. All four vertical degrees occur in \eqref{formula102}. The terms on $V_1$ and $V_2$ supply the entire metric variation on their three remaining horizontal directions. The term on $V_3$ contributes nothing to \eqref{formula104}.

If instead we take the lattice in two whole summands, the metric limit is the same. Now \eqref{formula104} vanishes, and $H_{3,0}$ is supported on both remaining summands. The metric limit alone therefore does not determine whether the projected pair solves \eqref{formula1}. Even the reduced Courant bracket up to isomorphism need not be determined by the metric limit. For example, quotient all of $\R^6=V_0\oplus V_1$ by the standard lattice and compare $q\omega_0$ with $q(\omega_0+\omega_1)$. Both metric limits are a point. In the first case use multiplication by $\sqrt r$ in the unforced summand. In \eqref{formula102} the derived algebras of the two limiting quadratic Lie algebras have dimensions three and six, respectively.
\end{example}

\section{Convergence in the presence of a reference expander}\label{secreference}

In Theorem~\ref{thm12}\textup{(ii)} the comparison maps for the blow-down may depend on the solution. Suppose we are given an algebraic expander in the same invariant class as the initial three-form. When can we normalize every solution by the automorphisms of this one expander? We give a sufficient condition by applying the moment map formula to the space of generalized metrics. We first give the argument for a nilpotent group and then retain the horizontal Killing form.

Let $N$ be a simply connected nilpotent Lie group and let $K$ be a compact group of automorphisms of $N$. We consider the presentation $(N\rtimes K)/K$ with $\m=\n$. Since $\ad_{\n}$ maps $\k$ into $\n$ and lowers the descending central series of $\n$, we have $B_{\g}(\n,\g)=0$ and $U=0$. In particular, $\mathcal B=0$ in \eqref{formula6}. We use $d$ for the differential of $\n$. The cohomology class in this section is taken in the invariant complex. In fact, $N$ is diffeomorphic to a Euclidean space.

Fix a $K$-invariant pair $(g_*,H_*)$ with $dH_*=0$. Identify $\n^*$ with $\n$ by $g_*$ and write $b$ for the corresponding relative tensor on $E=\n\oplus\n^*$. Put
\begin{equation}\label{formula105}
 F=\Ric_{g_*}^\sharp-\tfrac14(H_*^2)^\sharp=\lambda\Id+D,\qquad
 D\in\Der(\n),\qquad \delta_{g_*}H_*=0,\qquad \theta(D)H_*=2\lambda H_* ,
\end{equation}
where $\lambda<0$. Then $D=D^t$ and $D$ commutes with $K$. Write $\varphi_s$ for the automorphism of $N$ induced by $\exp(sD)$ and set
\begin{equation}\label{formula106}
 t(s)=\frac{e^{-2\lambda s}-1}{-2\lambda},\qquad
 (\widetilde g,\widetilde H)(s)=e^{2\lambda s}\varphi_s^*(g,H)(t(s)).
\end{equation}
For a metric $g$ and a two-form $B$ on $\n$, put
\begin{equation}\label{formula107}
 G(g,B)=n_B^t\diag(g,g^{-1})n_B,\qquad H=H_*-dB .
\end{equation}
Here and below we use the matrix of $g$ in a $g_*$-orthonormal basis.

\begin{lemma}\label{lem181}
Suppose that \eqref{formula105} holds. For any $K$-invariant initial metric and two-form, the solution with $H(0)=H_*-dB(0)$ is immortal. Here $B$ has the sign opposite to the change of splitting $b_{\rm geo}$ of Section~\ref{sec2}. Take $B'=\delta_gH$ and normalize $B$ as in \eqref{formula106}. Then $G(\widetilde g,\widetilde B)$ converges exponentially in $s$ to a single point of
\begin{equation}\label{formula108}
 \{e^{2A}: A=A^t\in\mathfrak{so}(J),\ \Theta(A)b=0,\ A\text{ commutes with }K\}.
\end{equation}
Every point of \eqref{formula108} is stationary for this normalized equation and gives an algebraic expanding generalized Ricci soliton with harmonic torsion. The map taking the initial matrix to its limit is distance nonincreasing for the metric
\begin{equation*}
 |\dot G|_G^2=\tfrac14\tr(G^{-1}\dot G G^{-1}\dot G).
\end{equation*}
\end{lemma}

\begin{proof}
We first omit the invariance under $K$. Consider
\begin{equation*}
 \mathcal X=\{G=G^t>0:GJG=J\}.
\end{equation*}
Every $G\in\mathcal X$ is of the form \eqref{formula107}. Indeed, its lower right block determines $g^{-1}$ and its lower left block is $g^{-1}K_B$. The relation $GJG=J$ gives $K_B^t=-K_B$ and determines the remaining blocks. By congruence under $n_B$ and $\diag(a,a^{-t})$, it suffices to differentiate \eqref{formula107} at $(\Id,0)$ to obtain
\begin{equation}\label{formula109}
 |\dot G|_G^2=\tfrac12\tr(g^{-1}\dot g g^{-1}\dot g)+|\dot B|_{g,\wedge}^2 .
\end{equation}

Write $G=h^th$ with $h\in\OO(J)$. The function
\begin{equation*}
 \Phi(G)=\tfrac1{12}|h\cdot b|^2
 =\tfrac14|c|_g^2+\tfrac12|H_*-dB|_{g,\wedge}^2
\end{equation*}
is well defined, since two choices of $h$ differ by left multiplication by an orthogonal transformation. The second equality follows by taking $h=\diag(a,a^{-t})n_B$ with $a^ta=g$. By \eqref{formula6}, using the diagonal variation $\tfrac12a^{-t}\dot g a^{-1}$ for the metric and the lower triangular variation for the two-form, we have
\begin{equation*}
 d\Phi(\dot g,\dot B)=\tr\big((\Ric_g^\sharp-\tfrac14(H^2)^\sharp)g^{-1}\dot g\big)
 -\ip{\delta_g H}{\dot B}_{g,\wedge} .
\end{equation*}
Thus the negative gradient equation is precisely the metric equation of the generalized Ricci flow together with $B'=\delta_gH$. In particular, $H'= -d\delta_g H$. Put $\mathcal F=\diag(F,-F^t)$. Since $e^{2\lambda s}\varphi_s^*H_*=H_*$, the normalized equation for $G=G(\widetilde g,\widetilde B)$ is
\begin{equation}\label{formula110}
 G'=-\operatorname{grad}\Phi(G)+\mathcal F^tG+G\mathcal F .
\end{equation}
Indeed, the extra term is induced by the simultaneous pullback of $g$ and $B$ by $e^{sF}$ on $\n$. It is a Killing field on $\mathcal X$. By \eqref{formula105}, $\Id$ is stationary.

For clarity, we relate \eqref{formula110} to the normalized relative Dorfman bracket flow. With $h$ lower block triangular as above, put $b_s=h\cdot b$ and evaluate $L,\mathcal R$ of Proposition~\ref{prop23} at $b_s$. In the direction $2h^tAh$, $A=A^t\in\mathfrak{so}(J)$, \eqref{formula6} gives
\begin{equation*}
 d\Phi(2h^tAh)=\tfrac16\ip{\Theta(A)b_s}{b_s}=\ip{\mathcal R}A .
\end{equation*}
Hence $\operatorname{grad}\Phi=2h^t\mathcal R h$. Since $\Sym L=\mathcal R$, we can lift \eqref{formula110} by taking
\begin{equation*}
 h'=-Lh+h\mathcal F,\qquad b_s'=-\Theta(L)b_s-\lambda b_s .
\end{equation*}
In fact, the first equation preserves the lower block triangular form and the second follows from $\Theta(\mathcal F)b=-\lambda b$, by \eqref{formula105}. Thus the extra right action on the frame gives exactly the scalar term in the bracket equation.

We give the distance argument. The geodesic starting at $h^th$ in the direction $2h^tAh$, $A=A^t\in\mathfrak{so}(J)$, is
\begin{equation*}
 \gamma(v)=h^t e^{2vA}h,\qquad |\gamma'|=|A|.
\end{equation*}
Indeed, it satisfies $G''=G'G^{-1}G'$, the geodesic equation on the space of positive definite matrices, and stays in $\mathcal X$. The symmetric logarithm of any point of $\mathcal X$ anticommutes with $J$. Hence the exponential map at each point is a diffeomorphism and the above geodesics are minimizing. In particular, closed balls are compact. Since $\Theta(A)$ is symmetric, we have
\begin{equation}\label{formula111}
 (\Phi\circ\gamma)''(v)=\tfrac13|\Theta(A)e^{v\Theta(A)}(h\cdot b)|^2 .
\end{equation}
For two solutions $G_1,G_2$, join their values at time $s$ by such a geodesic on $[0,1]$. The Killing field makes no contribution to the first variation of their distance. Consequently,
\begin{equation*}
 \frac12\frac{d}{ds}\dist(G_1,G_2)^2
 =(\Phi\circ\gamma)'(0)-(\Phi\circ\gamma)'(1)\le 0 .
\end{equation*}
Taking $G_1=\Id$ proves existence for all $s\ge0$ and hence immortality.

For $G_1=\Id$ and $G_2=e^{2A}$, equality holds precisely when $\Theta(A)b=0$. We claim that then $[\mathcal F,A]=0$. For any skew-symmetric $W\in\mathfrak{so}(J)$, it follows from \eqref{formula6} at $b$ that
\begin{equation*}
 6\ip{\mathcal F}{[A,W]}=\ip{[\Theta(A),\Theta(W)]b}b=0 .
\end{equation*}
Taking $W=[\mathcal F,A]$ gives $\tr(W^2)=0$. This proves the claim. Congruence by $e^A$ now preserves both $\Phi$ and the Killing field in \eqref{formula110}. It takes $\Id$ to $e^{2A}$, which is therefore stationary. Conversely, every stationary point gives equality. For $G(g,B)=e^{2A}$, the commutation with $\mathcal F$ on the two lower blocks in \eqref{formula107} gives
\begin{equation*}
 Fg=gF,\qquad FK_B+K_BF=0 .
\end{equation*}
Thus $D$ is symmetric for $g$ and the drift of $B$ vanishes. By stationarity, $\delta_gH=0$ and $\Ric_g^\sharp-\tfrac14(H^2)^\sharp=F$. Moreover, $e^{2\lambda s}\varphi_s^*B=B$. Since the same holds for $H_*$, it holds for $H=H_*-dB$, as desired.

By compactness of the ball, the solution has a limit point. The distance to $\Id$ is constant along the forward solution starting at any such point, by continuous dependence and monotonicity. Thus the limit point is stationary. The distance to it is nonincreasing and tends to zero along a sequence. This proves convergence and the asserted distance estimate for the limits.

To obtain the rate, denote the stationary set by $\mathcal S$ and put $\rho(s)=\dist(G(s),\mathcal S)$. At time $s$ choose a nearest point $e^{2A}$ in $\mathcal S$. Congruence by $e^{-A}$ preserves the equation and $\mathcal S$. After this congruence, write $G(s)=e^{2C}$, so that $\Id$ is a nearest point and $|C|=\rho(s)$. By the first variation, $C$ is orthogonal to the kernel of $\mathcal T(C)=\Theta(C)b$ on the symmetric part of $\mathfrak{so}(J)$. If $\mathcal T=0$, every point is stationary. Otherwise, $|\mathcal T(C)|\ge c|C|$ for some $c>0$ independent of $s$. Since $\rho(s)\le\dist(G(0),\Id)$ in the original coordinates, $e^{v\Theta(C)}$ has uniformly bounded inverse for $0\le v\le1$. Comparing with the chosen stationary point held fixed, \eqref{formula111} implies
\begin{equation*}
 \tfrac12 D^+\rho^2(s)\le -\tfrac13\int_0^1|e^{v\Theta(C)}\mathcal T(C)|^2\,dv
 \le -c_1\rho^2(s)
\end{equation*}
for some $c_1>0$, where $D^+$ denotes the upper right derivative. Thus $\rho$ decays exponentially. By the distance estimate with the same stationary point, $\dist(G(s),G(\infty))\le 2\rho(s)$. Finally, $K$ preserves $b$ and commutes with $\mathcal F$. Hence the assertion for $K$-invariant initial data follows by uniqueness.
\end{proof}

\subsection*{The horizontal Killing form}
The nilpotent assumption was used to have $U=0$ and to omit the Killing form term in the moment map. In the following consequence we retain that term.

\begin{corollary}\label{cor182}
Let $G/K$ be an effective homogeneous space with $K$ compact, $G$ unimodular and $B_{\g}|_{\m}\ge0$. Suppose that an invariant pair $(g_*,H_*)$ with $dH_*=0$ satisfies \eqref{formula105} on $\m$, where $D$ is now the restriction to $\m$ of the infinitesimal generator of a one-parameter group of automorphisms of $G$ preserving $K$. Then for every invariant metric and every $H_0\in H_*+d_c(\Lambda^2\m^*)^K$, the flow is immortal and \eqref{formula106} converges exponentially in $s$ to an algebraic expanding generalized Ricci soliton with harmonic torsion and the same $D$.
\end{corollary}

\begin{proof}
Use the automorphisms in the hypothesis to define $\varphi_s$ on $G/K$. They preserve $\m=\k^{\perp_{B_\g}}$ and $D$ commutes with $K$ by the first equality of \eqref{formula105}. If $\Phi_s$ denotes the automorphism of $G$, its action on $K$ satisfies $\rho(\Phi_s(k))=e^{sD}\rho(k)e^{-sD}=\rho(k)$, with $\rho$ now denoting the group representation. Effectiveness implies that $\Phi_s$ fixes $K$ pointwise. In particular, $D$ differentiates $c$. Write $A_*=(B_\g|_{\m})^\sharp$ for the reference metric. Choose $C=(6\diag(A_*,0))^{1/2}$ on $E$. For the lifted metric work in the subspace of $\mathcal X$ commuting with $K$, using $d_c$ in \eqref{formula107}. This subspace is totally geodesic by the geodesic formula in Lemma~\ref{lem181}. Use lower block triangular frames $h$ commuting with $K$ and take
\begin{equation*}
 \Phi(h^th)=\tfrac1{12}\big(|h\cdot b|^2+|Ch^{-1}|^2\big).
\end{equation*}
Here $h^th$ denotes the lifted metric matrix. Since $C$ vanishes on $\m^*$, the added term is $\tfrac12\tr(g^{-1}A_*)$. Its differential $-\tr(g^{-1}A_*g^{-1}\dot g)/2$ adds precisely the Killing form contribution to the Ricci tensor. Since $U=0$, the codifferential is still the adjoint in the invariant complex. Thus \eqref{formula110} holds.

More explicitly, set $w=(b,C)$ and $\Pi(Z)w=(\Theta(Z)b,-CZ)$. Then $\Pi(Z)^t=\Pi(Z^t)$ and \eqref{formula6} reads $6\ip{\mathcal F}Z=\ip{\Pi(Z)w}w$ at the reference pair. Along a geodesic the formula \eqref{formula111} holds with $\Theta$ replaced by $\Pi$ and $h\cdot b$ by $(h\cdot b,Ch^{-1})$. The nonnegative square in that formula is the reason for the sign hypothesis. Thus equality in the distance estimate from the identity holds at $e^{2A}$ precisely when $\Pi(A)w=0$. The commutator argument gives $[\mathcal F,A]=0$ and hence stationarity, with all matrices taken in the commutant of $K$. The compact ball and rate arguments of Lemma~\ref{lem181} apply verbatim. The two lower blocks of a stationary matrix again give $Fg=gF$ and $FK_B+K_BF=0$, proving the assertion.
\end{proof}

If $(g_\infty,H_\infty)$ is the resulting limit in \eqref{formula106}, the ordinary blow-downs satisfy
\begin{equation}\label{formula112}
 r^{-1}\varphi_{s(r)}^*(g,H)(ru)\longrightarrow
 (-2\lambda u)\varphi_{-\log u/(-2\lambda)}^*(g_\infty,H_\infty),\qquad
 s(r)=\frac{\log(1-2\lambda r)}{-2\lambda} .
\end{equation}
Indeed, $s(r)-s(ru)\to-\log u/(-2\lambda)$. The convergence is smooth on compact space-time subsets for $u>0$ by homogeneity and \eqref{formula110}. The comparison maps in \eqref{formula112} depend only on the reference pair. In particular, they are the same for all the initial metrics.

\division{III}{Geometric applications}

\section{Compact groups and Ledger--Obata spaces}\label{seccompactapp}

In Theorem~\ref{thm13} the initial metric varies. We first show why this is necessary even for a fixed three-form and a fixed initial generalized scalar curvature. We then describe the classes in that theorem for Ledger--Obata spaces and give a convergence result for the Cartan class on a compact semisimple group.

\subsection*{The initial scalar curvature and the lifetime}
\begin{example}\label{ex191}
Consider $\mathrm{SU}(2)\times\mathrm{SU}(2)$ with the left translation action. Put $Q_i=-B_i/2$ on the two simple ideals. Take an oriented orthonormal basis on each with $[e_1,e_2]=e_3$ and cyclic permutations. Fix $p>0$ and
\begin{equation*}
 H=p(\operatorname{vol}_{Q_1}-\operatorname{vol}_{Q_2}).
\end{equation*}
The diagonal subgroup satisfies Theorem~\ref{thm13}(iii). We show that each $s<2/p$ is the initial generalized scalar curvature both of an immortal solution and of solutions with arbitrarily short lifetimes, keeping this three-form fixed.

For a product metric $x_1 Q_1+x_2Q_2$, the form is parallel and the two factors satisfy
\begin{equation*}
 x_i'=-1+p^2/x_i^2,\qquad
 S=F(x_1)+F(x_2),\qquad F(x)=\frac3{2x}-\frac{p^2}{2x^3}.
\end{equation*}
Taking $x_2=p$ and $0<x_1<p$ gives immortal solutions with all the indicated initial values.

Identify the two ideals and write $Q=Q_i$ in this identification. At the identity take instead
\begin{equation*}
 g_{v,y}((A,B),(A,B))=v|A-B|_Q^2+y|B|_Q^2,\qquad v,y>0 .
\end{equation*}
This metric is the pullback of $vQ_1+yQ_2$ under $(a,b)\mapsto(ab^{-1},b)$, by bi-invariance. In the variables $A-B,B$, expanding the volume forms cancels the pure $B$ term and leaves three terms of each mixed type. Consequently
\begin{align*}
 |H|_\wedge^2&=p^2(v^{-3}+3v^{-2}y^{-1}+3v^{-1}y^{-2}),\\
 yS&=\tfrac32(1+y^2u)-\tfrac{p^2}2(3u+3y^2u^2+y^4u^3),\qquad v^{-1}=yu .
\end{align*}
At $y=0$, the right hand side of the second equation vanishes at $u=p^{-2}$ and its derivative in $u$ is $-3p^2/2$. Thus for any fixed $s\in\R$ we may impose $S=s$ by taking $u(y)=p^{-2}+O(y)$.

Rescale the solution by $(\widetilde g(t),\widetilde H(t))=y^{-1}(g(yt),H(yt))$. The initial orthonormal basis is
\begin{equation*}
 X_i=\sqrt{y/v}\,(e_i,0),\qquad Y_i=(e_i,e_i).
\end{equation*}
The coefficients of $[X_i,X_j]$ tend to zero, while those of $[Y_i,X_j]$ and $[Y_i,Y_j]$ are fixed. The nonzero coefficients of $\widetilde H$ up to sign have the three magnitudes
\begin{equation*}
 \frac p y(y/v)^{3/2},\qquad \frac p v,\qquad \frac p{\sqrt{yv}},
\end{equation*}
which tend to $0,0,1$, respectively. Thus the initial brackets and forms converge, $\widetilde S(0)=ys\to0$ and $\widetilde h(0)\to3$. By the trace estimate, $\liminf\widetilde{\mathcal D}(0)\ge (2/6)3^2=3$. Smooth dependence of the invariant equations on the bracket and the initial tensors gives fixed $\delta,c>0$ such that these rescaled solutions exist up to $\delta$ and $\widetilde S(\delta)\ge c$ for all small $y$. Hence $S(\delta y)\ge c/y$ exceeds the fixed threshold in Proposition~\ref{prop53}. We obtain
\begin{equation*}
 \delta y\le T\le(\delta+1/(\eps_n c))y .
\end{equation*}
This proves the assertion.
\end{example}

We give two further applications of Theorem~\ref{thm13}. In the first one all intermediate semisimple subalgebras can be described explicitly. In the second one the Cartan form gives a bound for the metric and its inverse along the flow.

\subsection*{The Ledger--Obata spaces}
\begin{corollary}\label{cor192}
Let $F$ be compact and connected with simple Lie algebra $\fr f$, $N\ge2$, and $\pi:F^N\to F^N/\Delta F$ the quotient map. Fix a Cartan form $\rho$ of a bi-invariant metric on $F$ and denote its pullback from the $i$-th factor by $\rho_i$. For every three-form class $u$ on $F^N/\Delta F$ write
\begin{equation*}
 \pi^*u=\sum_{i=1}^N c_i[\rho_i],\qquad \sum_{i=1}^N c_i=0 .
\end{equation*}
There exists an $F^N$-invariant initial pair in the class $u$ with finite forward lifetime if and only if $\sum_{i\in I}c_i=0$ for some nonempty proper subset $I$ of $\{1,\ldots,N\}$.
\end{corollary}

\begin{proof}
For the description of degree three cohomology by invariant bilinear forms see Lauret and Will~\cite[Section~4]{LaWi2023a}. Here we can see the coefficients directly. The map
\begin{equation*}
 (x_1,\ldots,x_N)\Delta F\longmapsto
       (x_1x_N^{-1},\ldots,x_{N-1}x_N^{-1})
\end{equation*}
identifies the quotient with $F^{N-1}$. Since $H^1(F,\R)=H^2(F,\R)=0$ and $H^3(F,\R)=\R[\rho]$, the multiplication map pulls $[\rho]$ back to the sum of the two classes by restriction to the factors. Inversion pulls it back to $-[\rho]$. Thus the pullbacks of the $N-1$ generators are $[\rho_i]-[\rho_N]$, $i<N$. This proves the asserted description. Every class has an invariant representative by averaging, since $F^N$ is connected.

The action kernel $\Delta Z(F)$ is finite, so we may use the same Lie algebras in Theorem~\ref{thm13}\textup{(iv)}. Let $\fr l\subseteq\fr f^N$ be a subalgebra containing $\Delta\fr f$. The adjoint representation of $\fr f$ is absolutely irreducible, since $\fr f_\C$ is simple. By invariance under $\Delta\fr f$ we have $\fr l=\fr f\otimes V$, where $V\subseteq\R^N$ contains $\mathbf 1=(1,\ldots,1)$. Since $[X\otimes v,Y\otimes w]=[X,Y]\otimes(v_iw_i)_i$, the subspace $V$ is closed under coordinatewise multiplication.

Put $i$ and $j$ in the same block if $v_i=v_j$ for every $v\in V$. Choose $v\in V$ outside the finitely many proper hyperplanes given by equality of its entries on different blocks. By polynomial interpolation in $v$, the characteristic function of each block belongs to $V$. Consequently $\fr l$ is the direct sum of the diagonal copies of $\fr f$ on the blocks. On the copy corresponding to a block $I$ the restriction of $\pi^*u$ is $(\sum_{i\in I}c_i)[\rho]$. The strict inclusion in Theorem~\ref{thm13}\textup{(iv)} requires at least two blocks. Conversely, a vanishing proper subsum gives the partition into $I$ and its complement, and both sums vanish.
\end{proof}

\subsection*{Convergence in the Cartan class}
\begin{proposition}\label{prop193}
Let $G$ be a compact connected semisimple Lie group and let $\rho(X,Y,Z)=Q_0([X,Y],Z)$ be the Cartan three-form of a bi-invariant metric $Q_0$. If $(g(0),H(0))$ is left-invariant and $[H(0)]=[\rho]$, the solution exists for all positive time and converges smoothly on $G$ to a left-invariant Bismut--Ricci flat pair. The same assertion holds for $-[\rho]$.
\end{proposition}

\begin{proof}
It suffices to consider $[\rho]$ since \eqref{formula1} is invariant under $H\mapsto-H$. For any nonzero homomorphism $\mathfrak{su}(2)\to\g$, the pullback of $Q_0$ is positive definite. The pullback of $\rho$ is a nonzero multiple of the volume form and represents a nonzero class. Since every nonzero compact semisimple Lie algebra contains a copy of $\mathfrak{su}(2)$, immortality follows from Theorem~\ref{thm13}.

To prove convergence we first bound the pair in the original invariant frame. Write $H=\rho+db$ with $b$ left-invariant. Let $X_1,\ldots,X_n$ be a $Q_0$-orthonormal frame of right-invariant vector fields. They are Killing fields of $g$. For each such field $X$ put
\begin{equation*}
 \xi_X=Q_0(X,\cdot)-\iota_X b .
\end{equation*}
We have $d\xi_X=\iota_XH$. Indeed, the bracket of right-invariant fields has the opposite sign to the Lie algebra bracket, so $d(Q_0(X,\cdot))=\iota_X\rho$. Also $\mathcal L_X b=0$. Thus $\mathcal L_Xg=0$ and $d\xi_X=\iota_XH$, which are the equations for an infinitesimal symmetry in the metric splitting~\cite[(37)]{RuTi2020}.

Write $g=Q_0(A\cdot,\cdot)$ and $b=Q_0(K\cdot,\cdot)$ at the identity. We have $A=A^*>0$ and $K^*=-K$, where $*$ denotes the transpose with respect to $Q_0$. Denote by $d\mu$ the Haar probability measure. For fixed $(g,H)$ choose $b$ minimizing
\begin{equation*}
 E(g,b)=\sum_i\int_G\big(|X_i|_g^2+|\xi_{X_i}|_g^2\big)\,d\mu
       =\tr A+\tr\big(A^{-1}(\Id+K^*K)\big)
\end{equation*}
among the left-invariant primitives of $H-\rho$. The sum in the integrand is constant, since left translations act orthogonally on the space of right-invariant fields with respect to $Q_0$. Evaluating at the identity and using $(\Id-K)(\Id-K)^*=\Id+K^*K$, we obtain the second equality. The quadratic part in $K$ is positive definite. Hence the minimum is unique and depends smoothly on $(g,H)$ by solving a linear system on the fixed space of closed left-invariant two-forms. Write $\mathcal E(g,H)$ for the minimum. If $\mathcal E\le C$, then $C^{-1}\Id\le A\le C\Id$ and $\tr(K^*K)\le C\,\tr(A^{-1}K^*K)\le C^2$. Thus $b$ and $H=\rho+db$ are bounded in a fixed frame.

We claim that $\xi_i=\xi_{X_i}$ is coclosed for this choice of $b$. For a left-invariant one-form $\lambda$, replacing $b$ by $b+s\,d\lambda$ changes $\xi_i$ by $s\,d(\lambda(X_i))$. By the minimality of $b$ and integration by parts,
\begin{equation*}
 0=\sum_i\int_G(\delta_g\xi_i)\lambda(X_i)\,d\mu .
\end{equation*}
The one-form defined by $\lambda(X_i)=\delta_g\xi_i$ is left-invariant, since $X\mapsto\xi_X$ commutes with left translations and so does $\delta_g$. Using this $\lambda$ proves the claim.

We differentiate the minimum. The difference $b'+\delta H$ is closed, and its contribution to the first variation vanishes by minimality. Thus we may use $b'=-\delta H$ and $\xi_i'=\iota_{X_i}\delta H$. The calculation in Lemma~\ref{lem83} used only coclosedness, $d\xi_i=\iota_{X_i}H$ and this variation. Hence
\begin{equation*}
 \mathcal E'=-\sum_i\left(\|d(X_i^\flat)-\iota_{\xi_i^\sharp}H\|_{L^2}^2+
                 2\|\Sym\nabla\xi_i\|_{L^2}^2\right)\le0 .
\end{equation*}
The bounds just obtained give an interior accumulation point. Proposition~\ref{prop84} proves convergence.
\end{proof}

\subsection*{The number of limits in a Cartan class}
We now use the equality case of \eqref{formula27}. We include the description by endomorphisms, since we need its uniqueness in order to count the stationary pairs on the original group. Pullback by an arbitrary diffeomorphism would discard part of the information.

\begin{theorem}\label{thm194}
Let $G,Q_0,\rho$ be as in Proposition~\ref{prop193}. For each nilpotent Lie algebra endomorphism $C:\g\to\g$ put
\begin{equation}\label{formula113}
 Q_C=\sum_{j\ge0}(C^j)^*Q_0,\qquad
 g_C=(\Id-C)^*Q_C,\qquad H_C=(\Id-C)^*\rho_{Q_C}.
\end{equation}
Here $\rho_Q(X,Y,Z)=Q([X,Y],Z)$ and we extend the tensors at the identity by left translations. The limits of the flows in the class $[\rho]$ are precisely these pairs. Up to inner automorphisms of $G$, there are finitely many. If $\g=\fr f^m$ with $\fr f$ compact simple and $d=|\operatorname{Out}(\fr f)|$, their number is
\begin{equation*}
                             (1+md)^{m-1}.
\end{equation*}
In particular for a simple Lie algebra every solution in the class converges to $(Q_0,\rho)$ in the original marking.
\end{theorem}

\begin{proof}
Fix a stationary pair in this class and use the minimizing primitive of Proposition~\ref{prop193}. For $X\in\g$ let $X^R$ be the right-invariant field and write $W_X=\xi_{X^R}^\sharp$. The vanishing of the energy derivative gives
\begin{equation*}
 \mathcal L_{W_X}g=0,\qquad d(X^R)^\flat=\iota_{W_X}H,\qquad
 dW_X^\flat=\iota_{X^R}H .
\end{equation*}
The coclosed primitive in the last identity is unique, since $H^1(G,\R)=0$. Put $Y_X=(X^R+W_X)/2$ and $Z_X=(X^R-W_X)/2$. Both are Killing fields and
\begin{equation*}
 dY_X^\flat=\iota_{Y_X}H,\qquad dZ_X^\flat=-\iota_{Z_X}H,\qquad
 |Y_X|^2-|Z_X|^2=\xi_{X^R}(X^R)=Q_0(X,X).
\end{equation*}
Thus the $Y_X$ give a frame. For a Killing field $V$ we have $2g(\nabla_UV,T)=dV^\flat(U,T)$. Substitution gives $[Y_X,Z_U]=0$ and
$g([Y_X,Y_U],V)=-H(Y_X,Y_U,V)$. Equivariance under left translations and $[X^R,U^R]=-[X,U]^R$ imply
\begin{equation*}
 [Y_X,Y_U]=-Y_{[X,U]},\qquad [Z_X,Z_U]=-Z_{[X,U]} .
\end{equation*}
In particular $g(Y_X,Y_U)$ is constant by the covariant derivative formula. The inner product $Q(X,U)=g(Y_X,Y_U)$ is invariant by the bracket formula.

Define $C$ by $Z_X(e)=-Y_{CX}(e)$. To check the sign, write $Z_X=Y_{v_X}$ for a varying coefficient $v_X:G\to\g$. Commutation gives $Y_U(v_X)=[U,v_X]$. Hence $[Z_X,Z_T]=Y_{[v_X,v_T]}$ and evaluation at $e$ gives $C[X,T]=[CX,CT]$. The norm identity gives $Q-C^*Q=Q_0$, so $\|C\|_Q<1$. Since $\g$ is perfect, fix a linear right inverse of the bracket $\Lambda^2\g\to\g$. Every Lie algebra endomorphism $A$ then satisfies $\|A\|\le c\|A\|^2$ by applying it to this right inverse. Taking $A=C^j$ shows that some power is zero. Iterating the equation for $Q$ gives $Q=Q_C$. Evaluating $X^R=Y_X+Z_X$ and the bracket formula for $H$ at $e$ gives \eqref{formula113}.

Conversely lift to the simply connected compact cover and integrate $C$ to a homomorphism $\Phi$. The map $F(a)=a\Phi(a)^{-1}$ has differential $\Id-C$ at the identity. Since $F(ba)=bF(a)\Phi(b)^{-1}$ it is a local diffeomorphism everywhere. Its inverse on the cover is $y\mapsto y\Phi(y)\cdots\Phi^{k-1}(y)$ if $C^k=0$. The map $F$ pulls the standard pair of $Q_C$ back to \eqref{formula113}. This pair is stationary and descends by left invariance, even if $\Phi$ does not descend. The multiplication map pulls a degree three class on the cover back to the sum of its copies on the two factors, since the first two cohomology groups vanish. Inversion therefore acts by minus one. It follows that
\begin{equation*}
 [F^*\rho_{Q_C}]=[\rho_{Q_C}]-[\rho_{C^*Q_C}]=[\rho].
\end{equation*}
The finite covering induces an injection on real cohomology. Thus the class is the required one on $G$. All these limits occur by taking stationary initial data. Moreover, under $F$ the lifted field $X^R$ is carried to $X^R-(CX)^L$ and $W_X$ to $X^R+(CX)^L$. For the latter assertion the dual of the displayed sum is coclosed and has the required exterior derivative for the standard pair. Uniqueness of the primitive on the cover proves the assertion. Thus the construction recovers $C$ uniquely, and is equivariant under inner automorphisms.

By the rigidity argument of Section~\ref{sec4}, homomorphisms $\g\to\g$ have finitely many classes under postcomposition by inner automorphisms. On the nilpotent locus these classes coincide with the classes under conjugation. In fact if $C^k=0$ and $C'=\Ad_a C$, work on the cover and take $b=a\Phi(a)\cdots\Phi^{k-1}(a)$. Then $b\Phi(b)^{-1}=a$, so $C'=\Ad_b C\Ad_b^{-1}$. This proves finiteness.

Finally suppose $\g=\fr f^m$. Each target component of $C$ is either zero or an automorphism of one source component, since different images commute. Draw an arrow from a target vertex to this source, and direct the zero components to an additional vertex $0$. Nilpotence is equivalent to the absence of directed cycles. Thus we obtain exactly the labeled trees on $\{0,\ldots,m\}$ directed towards $0$. For every edge whose endpoints are both nonzero there are $d$ choices up to postcomposition by inner automorphisms. In the Pr\"ufer code of a tree, obtained by deleting the least leaf and recording its neighbor until two vertices remain, the number of occurrences of $0$ is its degree minus one. Conversely one successively joins the least remaining label absent from the remaining word to its first letter and finally joins the last two labels. Hence a word of length $m-1$ with $j$ nonzero letters carries weight $d^j$. Summation gives $(1+md)^{m-1}$.
\end{proof}

For example, for $\g=\mathfrak{su}(2)^2$ the two nonzero possibilities up to inner automorphisms are the maps $(X,Y)\mapsto(0,X)$ and $(X,Y)\mapsto(Y,0)$. The other possibility is $C=0$. This count keeps the factors labeled. If $Q_0$ has equal restrictions to the two copies, interchanging the factors identifies the two nonzero models on the simply connected cover. It does so on $G$ when the interchange preserves the covering kernel.

\section{Isotropy and the moduli of limits on a nilpotent Lie group}\label{secmoduli}

In this section, we fix the initial three-form and vary the initial metric. We ask whether the blow-down limits are isometric and how the answer depends on the isotropy representation. To this end, we keep track of the change of frame in the relative Dorfman bracket flow.

We use the notation of Section~\ref{secreference}. In particular all nilpotent groups below are simply connected. Let $V=V_+\oplus V_-=\R^p\oplus\R^q$, $p,q\ge1$, $k=p+q$, and put $T=\diag(\Id_p,-\Id_q)$. Let $Z$ be a copy of $V$ and denote the image of $v\in V$ by $z_v$. On $\n=\R e_0\oplus V\oplus Z$ take the bracket given by
\begin{equation*}
 [e_0,v]=z_v,\qquad [V,V]=[\n,Z]=0 .
\end{equation*}
Let $g_*$ be the standard metric for this decomposition. Write $\theta^0,\theta^i,\zeta^i$ for the dual basis of $e_0,v_i,z_{v_i}$, where $\{v_i\}$ is the standard basis of $V$. Set
\begin{equation}\label{formula114}
 H_*=\theta^0\wedge\sum_{i=1}^k T_{ii}\theta^i\wedge\zeta^i .
\end{equation}
Take any closed subgroup $K\subseteq\OO(p)\times\OO(q)$ acting trivially on $e_0$ and in the same way on $V$ and $Z$. Denote by $\mathcal W=\operatorname{Hom}_K(V_-,V_+)$ the space of intertwining maps.

\begin{theorem}\label{thm201}
Fix any three-form $H_0\in H_*+d(\Lambda^2\n^*)^K$. For every $K$-invariant initial metric the solution starting at $(g_0,H_0)$ is immortal and converges under \eqref{formula106} to an algebraic expanding generalized Ricci soliton, where
\begin{equation*}
 \lambda=-(k+1),\qquad D=\diag(1,k\Id_V,(k+1)\Id_Z).
\end{equation*}
Up to isometry of pairs, the limits obtained by varying $g_0$ are parametrized by the unordered lists
\begin{equation}\label{formula115}
 \left(\tanh(t_1/2),\ldots,\tanh(t_m/2)\right),\qquad m=\min\{p,q\},
\end{equation}
where $t_1,\ldots,t_m$ are the singular values, including zeros, of a map $W\in\mathcal W$. Distinct lists give nonhomothetic metrics. In particular, the limit is independent of the initial metric up to isometry if and only if $\mathcal W=0$.
\end{theorem}

\begin{proof}
We first determine the stationary points of the lifted equation. We then distinguish their underlying metrics and prove that all the lists in \eqref{formula115} occur for each fixed $H_0$.

Since $d\zeta^i=-\theta^0\wedge\theta^i$, we have $dH_*=0$. The image of $d$ on two-forms consists of terms in $\theta^0\wedge\Lambda^2V^*$ and terms $\theta^0\wedge\sum L_{ij}\theta^i\wedge\zeta^j$ with $L$ skew-symmetric. Thus $\delta_{g_*}H_*=0$. Direct contraction gives
\begin{align*}
 2\Ric_{g_*}^\sharp&=\diag(-k,-\Id_V,\Id_Z),\\
 \tfrac12(H_*^2)^\sharp&=\diag(k,\Id_V,\Id_Z).
\end{align*}
Hence $F=\diag(-k,-\Id_V,0)$. The identity $1+k=k+1$ gives $D\in\Der(\n)$ and the three indices of each summand of $H_*$ have total $D$-weight $2(k+1)$. This verifies \eqref{formula105}.

Let $e^{2A}$ belong to \eqref{formula108}. By the proof of Lemma~\ref{lem181}, $A$ commutes with $\mathcal F$. Since $k\ge2$, the eigenspaces of $\mathcal F$ are $\R e_0,V,\R\theta^0,V^*$ and $Z\oplus Z^*$. For $(z,\xi)\in Z\oplus Z^*$ introduce orthonormal coordinates
\begin{equation*}
 w_+=\tfrac1{\sqrt2}(Tz+\xi),\qquad w_-=\tfrac1{\sqrt2}(Tz-\xi).
\end{equation*}
In these coordinates $J$ on $Z\oplus Z^*$ has matrix $\diag(T,-T)$. Write $\omega_\pm^i$ for the coordinate covectors of $w_\pm$. Lowering the output of $b$ by $J$ gives the three-form on $E$
\begin{equation}\label{formula116}
 \Psi(x,y,z)=\ip{Jb(x,y)}z,\qquad
 \Psi=\sqrt2\,\theta^0\wedge\sum_{i=1}^k\theta^i\wedge\omega_+^i .
\end{equation}
Indeed, the bracket contributes $\xi_i$ and the torsion contributes $(Tz)_i$ when the first two entries are $e_0,v_i$.

As $A\in\mathfrak{so}(J)$, $\Theta(A)b=0$ is equivalent to $\theta(A)\Psi=0$. The kernel of contraction with $\Psi$ in $Z\oplus Z^*$ is the $w_-$-space. It is preserved by $A$, and so is its orthogonal complement in $Z\oplus Z^*$. Write $\alpha,C,C'$ for the restrictions of $A$ to $\R e_0$ and the $w_+,w_-$-spaces, respectively. Then
\begin{equation*}
 C=C^t,\quad C'=C'^t,\quad CT+TC=C'T+TC'=0,\quad
 A|_V=-\alpha\Id-C .
\end{equation*}
The last equality follows by evaluating $\theta(A)\Psi$ on $\R e_0,V$ and the $w_+$-space. On $\R\theta^0$ and $V^*$ the blocks are the negative transposes of the corresponding primal blocks. Conversely, these conditions together with $K$-equivariance suffice.

Put $X=e^{2C}$, $Y=e^{2C'}$ and $M=(X+Y)/2$. Thus $X,Y$ are arbitrary positive definite symmetric matrices commuting with $K$ and satisfying $XTX=YTY=T$. Returning to $Z\oplus Z^*$, the lower right and lower left blocks of $e^{2A}$ on this summand are $M$ and $(X-Y)T/2$. Comparing with \eqref{formula107} gives
\begin{equation}\label{formula117}
 \begin{aligned}
 g_\infty&=\diag(e^{2\alpha},e^{-2\alpha}X^{-1},M^{-1}),\\
 B_\infty&\in\Lambda^2 Z^*,\qquad K_{B_\infty}|_Z=\tfrac12 M^{-1}(X-Y)T,\\
 H_\infty&=\theta^0\wedge\sum_{i,j}(M^{-1}YT)_{ij}\theta^i\wedge\zeta^j .
 \end{aligned}
\end{equation}
For the last identity, $dB_\infty(e_0,v_i,z_{v_j})=-B_\infty(z_{v_i},z_{v_j})=(K_{B_\infty})_{ij}$ on the central block. By Lemma~\ref{lem181} the limit is algebraic relative to $N\rtimes K$, extending $D$ by zero on $\k$.

We next determine when two of these limits are isometric. Pulling back by the automorphism $\diag(e^{-\alpha},e^\alpha\Id_V,\Id_Z)$ removes $\alpha$. The simultaneous change of basis $Y^{1/2}$ on $V$ and $Z$ is also an automorphism fixing $e_0$. Since $Y^{1/2}TY^{1/2}=T$, its pullback replaces $(X,Y)$ in \eqref{formula117} by $(Y^{-1/2}XY^{-1/2},\Id)$. Thus we may take $\alpha=0$, $Y=\Id$ and
\begin{equation}\label{formula118}
 X=e^R,\qquad R=\begin{pmatrix}0&W\\ W^t&0\end{pmatrix},\qquad W\in\mathcal W .
\end{equation}
Indeed, the logarithm of a positive symmetric matrix $X$ with $XTX=T$ anticommutes with $T$. By a simultaneous orthogonal change of basis on $V$ and $Z$ preserving $T$, we may take the singular value decomposition of $W$. In passing to isometry classes we allow isometries which need not commute with $K$.

To see that there are no further identifications, use the ordinary Ricci operator of $g_\infty$. In the orthonormal bases given by $X^{1/2}$ on $V$ and $M^{1/2}$ on $Z$, the map $[e_0,\cdot]$ from $V$ to $Z$ has matrix $L=M^{-1/2}X^{1/2}$. The Ricci operator equals
\begin{equation*}
 \tfrac12\diag(-\tr L^tL,-L^tL,LL^t),\qquad
 L^tL=2X(X+\Id)^{-1}.
\end{equation*}
The eigenvalues of $R$ are $\pm t_i$, $1\le i\le m$, and $k-2m$ additional zeros. Hence the positive Ricci eigenvalues are
\begin{equation*}
 \tfrac12(1\pm\tanh(t_i/2)),\quad 1\le i\le m,\qquad
 \tfrac12\quad\text{with $k-2m$ additional occurrences}.
\end{equation*}
The scalar curvature is $-k/2$. This proves the assertion concerning homotheties.

It remains to prove that each list is attained. First take $H_0=H_*$ and fix $R$ as in \eqref{formula118}. We claim that for any $a>0$ the data
\begin{equation}\label{formula119}
 g_0(R)=\diag(1,a e^{-3R/2},\Id_Z),\qquad B(0)=0
\end{equation}
give $X=e^R$ and $Y=\Id$ at the limit, before removing $\alpha$. The factor $3/2$ can be seen directly from \eqref{formula116}.

Choose orthonormal coordinates on $V$ in which $R$ is diagonal and $T$ exchanges the two members of each pair of eigenvectors with eigenvalues $t_i,-t_i$. On the remaining directions $T$ acts by a sign. Such coordinates are obtained by taking the normalized sum and difference of the left and right singular vectors. Make the same orthogonal change in the $w_\pm$-spaces and the corresponding change in the dual basis. Formula \eqref{formula116} is unchanged. In these coordinates $J$ is a signed permutation matrix. The diagonal matrices in $\mathcal X$ form a flat with reciprocal entries in the positions interchanged by $J$ and entry one in its fixed positions.

This flat is preserved by \eqref{formula110}. Indeed, at a diagonal $G$ take $h=G^{1/2}$. Lowering $h\cdot b$ by $J$ gives $(h^{-1})^*\Psi$, with the same summands as in \eqref{formula116} up to their coefficients. No two different summands have two common indices. Thus an off-diagonal symmetric variation $A$ gives zero first variation of $|e^{vA}h\cdot b|^2$ at $v=0$, since it changes one index at a time. The diagonal and off-diagonal parts of a symmetric element of $\mathfrak{so}(J)$ belong to $\mathfrak{so}(J)$ separately and are orthogonal. The drift is diagonal as well. Since the $w_-$-entries do not occur in $\Psi$ and the drift vanishes on this space, these entries stay equal to one.

For a pair of indices $i,j$ with eigenvalues $t,-t$, write $a_i,a_j$ for the logarithms of the entries of $G$ on $V$ and $x,-x$ for those on the $w_+$-space. On these three coordinates the metric is
\begin{equation*}
 \tfrac12(da_i^2+da_j^2+dx^2).
\end{equation*}
The two summands in $\Phi$ involving these coordinates are proportional to $e^{-a_i-x}$ and $e^{-a_j+x}$, with the same factor depending on the $e_0$-entry. Hence $\Phi$ is constant in the direction $(-1,1,1)$. The drift on these coordinates is $(-2,-2,0)$, orthogonal to this direction. We obtain
\begin{equation*}
 -a_i+a_j+x=\text{constant}.
\end{equation*}
By \eqref{formula119}, this constant is $3t$. At the limit $a_i=-2\alpha-x$ and $a_j=-2\alpha+x$, so $3x=3t$. On each unpaired direction the $w_+$-entry is one. This proves the claim.

Finally, write $H_0=H_*-dB_0$ with $B_0$ invariant. Let $\mathcal V$ be the vector space of matrices $R$ in \eqref{formula118} with its Hilbert--Schmidt norm. In \eqref{formula119} take $a=e^{3|R|/2}$, so $g_0(R)\ge g_*$. For $0\le v\le1$, take initial data $(g_0(R),vB_0)$ in the lifted equation. Denote the resulting limiting blocks by $X_v,Y_v$, and put
\begin{equation*}
 f_v(R)=\log(Y_v^{-1/2}X_vY_v^{-1/2})\in\mathcal V .
\end{equation*}
By Lemma~\ref{lem181} this is a continuous homotopy and $f_0(R)=R$. By \eqref{formula109}, the curve obtained by varying $v$ at fixed $R$ has length at most $b_0=|B_0|_{g_*,\wedge}$. Thus the distance between the limiting matrices for $v$ and $0$ is at most $b_0$. Write
\begin{equation*}
 d_+(P,Q)=|\log(P^{-1/2}QP^{-1/2})|
\end{equation*}
for the distance on positive definite matrices with the trace metric. The distance formula in the proof of Lemma~\ref{lem181} applied to the $w_+,w_-$ blocks gives
\begin{equation*}
 d_+(X_v,e^R)\le 2b_0,\qquad d_+(Y_v,\Id)\le 2b_0 .
\end{equation*}
In particular,
\begin{equation*}
 |f_v(R)|=d_+(Y_v,X_v)\ge |R|-4b_0 .
\end{equation*}
For any $R_0\in\mathcal V$, choose a ball centered at zero of radius greater than $|R_0|+4b_0$. The Brouwer degree of $f_v$ on this ball at $R_0$ is defined throughout the homotopy and equals one at $v=0$. Hence $f_1$ takes the value $R_0$. If $\mathcal V=0$, surjectivity is immediate. This proves the theorem.
\end{proof}

\begin{corollary}\label{cor202}
Let $m^\pm_\tau$ be the multiplicities of an irreducible real $K$-module $U_\tau$ in $V_\pm$ and put $l_\tau=\min\{m^+_\tau,m^-_\tau\}$. Up to automorphisms of $N$ commuting with $K$, the limits in Theorem~\ref{thm201} are parametrized by one ordered list
\begin{equation*}
 0\le\sigma_{\tau,1}\le\cdots\le\sigma_{\tau,l_\tau}<1
\end{equation*}
for each $\tau$ with $l_\tau>0$. To obtain \eqref{formula115}, take the union of these lists, repeating each entry $\dim_{\R} U_\tau$ times, and complete the list with zeros to length $m$.
\end{corollary}

\begin{proof}
The two automorphisms reducing \eqref{formula117} to \eqref{formula118} commute with $K$. On $\n/Z$, the set of classes of $v$ with $\operatorname{rank}(\ad_v)\le1$ is precisely the image of $V$, since $k\ge2$. Thus an isometric automorphism between two reduced pairs preserves $Z$, $V$ and $\R e_0$ by orthogonality. It has the form $\diag(\varepsilon,Q,\varepsilon Q)$, $\varepsilon=\pm1$, by the bracket relation. If it pulls the pair with $X',M'$ back to that with $X,M$, then
\begin{equation*}
 X'=QXQ^t,\qquad M'=QMQ^t .
\end{equation*}
As $2M=X+\Id$ and $2M'=X'+\Id$, we have $QQ^t=\Id$. The condition on the three-form is now $Q^tTQ=T$. Conversely, any such $Q$ carrying $X$ to $X'$ gives an isometry of pairs. Requiring $K$-equivariance therefore amounts to taking singular value decompositions of $W$ under orthogonal transformations commuting with $K$ on each summand.

Indeed, each positive eigenspace of $W^tW$ is $K$-invariant. For an eigenvalue $t^2>0$, $W/t$ identifies this eigenspace isometrically and equivariantly with the corresponding eigenspace of $WW^t$. Decompose these spaces into orthogonal irreducible summands, pair the isomorphic summands via $W/t$, and complete by decomposing the two kernels. Two equivalent orthogonal irreducible modules admit an orthogonal intertwiner by polar decomposition. Thus the positive singular values labelled by the irreducible type, with each paired copy counted once, are complete invariants. Conversely, arbitrary such values are realized by multiples of orthogonal intertwiners on paired copies and zero on the complement. Apply $t\mapsto\tanh(t/2)$ to obtain the stated lists.
\end{proof}

\begin{remark}\label{rem203}
There is a difference between orthogonal equivalence on the double and isometry of the limits. In fact, if $G(g_\infty,B_\infty)=h^th=e^{2A}$ with $h=\diag(a,a^{-t})n_{B_\infty}$, then $he^{-A}\in\OO(E)\cap\OO(J)$ and $h\cdot b=(he^{-A})\cdot b$. Thus all the limiting relative tensors belong to one compact orbit on the double. A change of orthonormal frame on $\n$ acts by the smaller group $\diag(Q,Q)$, $Q\in\OO(\n)$. The distinct Ricci spectra in the proof of Theorem~\ref{thm201} show why passing to the larger orbit loses geometric information.
\end{remark}

\begin{example}\label{ex204}
Take $p=q=2$ and fix the three-form \eqref{formula114} on the nine-dimensional group $N$. For the simply transitive action, $W$ is an arbitrary real $2\times2$ matrix. Thus the set of limits up to isometry is parametrized by
\begin{equation*}
 0\le \sigma_1\le \sigma_2<1,\qquad \sigma_i=\tanh(t_i/2).
\end{equation*}
For the diagonal circle in $\mathrm{SO}(2)\times\mathrm{SO}(2)$, $W$ commutes with every rotation. Hence $W$ is a linear combination of the identity and the rotation by $\pi/2$, and the two singular values coincide. We obtain exactly $0\le\sigma_1=\sigma_2<1$. For the full torus the rotations on $V_+$ and $V_-$ are independent. Then $W=0$, and we obtain a single limit. Thus increasing the isotropy reduces the number of parameters from two to one and then to zero with the same initial torsion.
\end{example}

\section{Shrinking solitons and breathers on flag manifolds}\label{secflag}

In this section we write $R$ for the scalar curvature. We study the relative Dorfman bracket flow near a shrinking soliton. There are two questions. Can a compact homogeneous shrinking soliton have nonzero torsion? Does the Type~I estimate imply that a parabolic limit is a soliton? We use Theorem~\ref{thm91} with shrinking constant $1/2$. We construct on the same flag manifold a shrinking soliton with nonzero torsion and a shrinking breather which is not self-similar.

In the setting of Theorem~\ref{thm61}, put the singular time at zero and write $\tau=-t$. A shrinking breather has two slices related by a diffeomorphism and a common scaling of the tensors by a factor less than one from the earlier to the later slice. By a tangent flow we mean a complete pointed smooth limit of
\begin{equation}\label{formula120}
 \lambda^{-1}(g,H)(\lambda t),\qquad t<0,\qquad \lambda\longrightarrow0^+ .
\end{equation}
An isometry of flows preserves the time parameter and both tensors. We do not identify two limits by a further parabolic rescaling.

For a tuple $p=(p_0,\ldots,p_m)$ of positive rational numbers, let $N=\sum p_i$ and let $L$ be a positive integer such that all $Lp_i$ are integers. Consider
\begin{equation*}
 F(p,L)=\mathrm{SU}(LN)\bigg/\mathrm S\bigg(\prod_{i=0}^m \mathrm U(Lp_i)\bigg).
\end{equation*}
We may divide the action by the finite center of $\mathrm{SU}(LN)$ to make it effective, without changing the Lie algebra calculations. The isotropy group is connected, as one sees by taking the determinants of the blocks. Thus the flag manifold is simply connected. We denote by $F_{w,L}$ the space corresponding to
\begin{equation}\label{formula121}
 p=(6,1,1,1,1,1,w,1,1,1,1,1,6).
\end{equation}

\begin{theorem}\label{thm211}
There are $31.0130211<w_*<31.0130213$ and $\delta>0$ such that for every rational $w\in(w_*,w_*+\delta)$ and every $L$ as above the following assertions hold on $F_{w,L}$.
\begin{enumerate}[label=\textup{(\roman*)}]
\item There is an invariant shrinking generalized Ricci soliton with constant potential, non-Einstein metric and nonzero exact three-form.
\item There is an invariant ancient solution on $t<0$ with nonzero exact three-form such that $\tau^{-1}(g,H)$ is periodic in $\log\tau$. The metrics at distinct phases are not homothetic, even up to diffeomorphism.
\item The singularity in \textup{(ii)} is of Type~I. Its tangent flows form a circle, and each is a shrinking breather. Each of $\tau\scal_g$, $\tau h$ and $\tau S$ has a nondegenerate closed interval of positive accumulation values as $t\to0$.
\end{enumerate}
In \textup{(i)} one can also take $w=31$ and $L=1$, giving a flag manifold of dimension $1766$.
\end{theorem}

The proof is computer assisted. The assertion for $w=31$ has a separate verification involving only the equilibrium equations. It does not require the bifurcation calculation. We give the equations and the finite inequalities used in the proof. In particular, all signs needed for bifurcation and for distinguishing the metrics are checked by integer arithmetic. There is a small difficulty in applying bifurcation theory here. Only rational block ratios give manifolds. We shall have to show that the ratios along the periodic branch fill an interval.

\subsection{The relative bracket in a block decomposition}

Let $Q_0$ be the negative Killing form, so that $Q_0(X,Y)=-2LN\tr(XY)$. For each edge $e=ij$, $i<j$, let $\m_e$ denote the real subspace corresponding to the $(i,j)$ and $(j,i)$ blocks. Multiplication by $\sqrt{-1}$ on the upper block defines $J_e$. Put $\omega_e=Q_0(J_e\,\cdot,\cdot)$ on $\m_e$, extended by zero. The upper blocks are irreducible complex modules, with distinct central characters up to conjugation. Thus the real modules are inequivalent and of complex type. We can write all invariant metrics and two-forms as
\begin{equation*}
 g_x=\sum_e x_e Q_0|_{\m_e},\qquad x_e>0,\qquad
 \psi_b=\sum_e b_e\omega_e .
\end{equation*}
Every invariant exact three-form has an invariant primitive by averaging.

Use the frame $x_e^{-1/2}\Id$ on each summand, relative to a $Q_0$-orthonormal basis. For $H=d\psi_b$ the two components of the bracket, the Killing endomorphism and the three-form become
\begin{equation*}
 c_{ef}^{\,l}=\sqrt{\frac{x_l}{x_ex_f}}\,(c^0)_{ef}^{\,l},\qquad
 \kappa_{ef}=\frac{\kappa^0_{ef}}{\sqrt{x_ex_f}},\qquad
 A_e=-\frac{\Id}{x_e},\qquad
 \eta_{efl}=\frac{(d_{c^0}\psi_b)_{efl}}{\sqrt{x_ex_fx_l}} .
\end{equation*}
Here the superscript $0$ refers to the fixed basis. We use $b$ for the coefficients of a primitive, reserving $c$ and $\eta$ for the two tensors in the relative Dorfman bracket. The frame has no skew-symmetric speed since every invariant symmetric endomorphism is scalar on each summand. Thus by Proposition~\ref{prop22} the equations below give the evolution of the relative bracket. The term $-A/2$ in the Ricci endomorphism will give the constant term in the metric equation.

For a triangle $T=(i,j,k)$ with $i<j<k$ put
\begin{equation*}
 (s_{T,ij},s_{T,jk},s_{T,ik})=(1,1,-1),\qquad
 B_T=b_{ij}+b_{jk}-b_{ik},\qquad C_T=\frac{p_i p_j p_k}{N}.
\end{equation*}
If $e$ is an edge of $T$, write $f,l$ for the other two edges and $m_T(e)=p_a/N$ for the weight of the opposite vertex $a$ divided by $N$.

We give the computation of the coefficients since the relative factors in the equations are important. In matrix positions $\alpha,\beta$ belonging to different blocks take the two unit vectors
\begin{equation*}
 \frac{E_{\alpha\beta}-E_{\beta\alpha}}{2\sqrt{LN}},\qquad
 \frac{\sqrt{-1}(E_{\alpha\beta}+E_{\beta\alpha})}{2\sqrt{LN}} .
\end{equation*}
Fix one position in each of three blocks. For the first two edges $ij,jk$, the four choices of input give, on $ik$, the first, second, second and negative first vector, respectively, multiplied by $1/(2\sqrt{LN})$. Thus the sum of squares for these ordered input spaces is $L^2 C_T$. In $-\sum_{\rm cyc}\psi_b(c^0(X,Y),Z)$ only the choices with one or three imaginary vectors contribute. Each has absolute value $|B_T|/(2\sqrt{LN})$. It follows that
\begin{equation}\label{formula122}
 L^{-2}|\psi_b|_\wedge^2=\sum_{e=ij} p_i p_j\frac{b_e^2}{x_e^2},\qquad
 h_0:=L^{-2}|d\psi_b|_\wedge^2=\sum_T C_T\frac{B_T^2}{x_ex_fx_l}.
\end{equation}
The adjoint on invariant forms is the pointwise adjoint since the pointwise inner products are constant and the space is compact. Polarizing the last expression and using the first one gives
\begin{equation}\label{formula123}
 (\delta_{g_x}d\psi_b)_e=\sum_{T\ni e}s_{T,e}m_T(e)\frac{x_e B_T}{x_f x_l}.
\end{equation}
Here and below the subscript on a two-form denotes its coefficient relative to $\omega_e$. Each term in $L^2h_0$ contributes once to the sum of $|\iota_E H|_\wedge^2$ over an orthonormal basis of $\m_e$ for each $e$ in the triangle. Divide by $2L^2p_i p_j$ and multiply by $x_e$. The coefficient of $H^2/2$ relative to $Q_0|_{\m_e}$ is therefore $\sum_{T\ni e}m_T(e)B_T^2/(2x_fx_l)$.

For $M_c$ the two negative terms in the trace on $\m_e$ arise from the outputs $f,l$, and the positive term has the two input orders $(f,l),(l,f)$. Thus the contribution of $T$ to $\tr_{\m_e} M_c$ is
\begin{equation*}
 \frac{L^2 C_T}{2}\left(\frac{x_e}{x_fx_l}-\frac{x_f}{x_ex_l}
 -\frac{x_l}{x_ex_f}\right).
\end{equation*}
As the group is compact, the Ricci endomorphism is $M_c-A/2$. Consequently
\begin{equation}\label{formula124}
 2\Ric_{g_x}|_{\m_e}=c_e Q_0|_{\m_e},\qquad
 c_e=1+\sum_{T\ni e}\frac{m_T(e)}2\frac{x_e^2-x_f^2-x_l^2}{x_f x_l}.
\end{equation}

For the rest of this section it is convenient to use the \emph{backward} logarithmic time $u=\log\tau$. Put
\begin{equation*}
 (g,H)(t)=\tau(g_{x(u)},d\psi_{b(u)}),\qquad z=(x,b).
\end{equation*}
Since $\partial_t(\tau g_x)=-g_x-\partial_u g_x$ and $\delta_{\tau g_x}(\tau d\psi_b)=\delta_{g_x}d\psi_b$, we may choose $\partial_u\psi_b=\delta_{g_x}d\psi_b-\psi_b$. By \eqref{formula123} and \eqref{formula124} we obtain $dz/du=F(z,w)$ for the weights \eqref{formula121}, where
\begin{equation}\label{formula125}
 \begin{aligned}
 F^x_e&=1-x_e+\sum_{T\ni e}\frac{m_T(e)}2
             \frac{x_e^2-x_f^2-x_l^2-B_T^2}{x_f x_l},\\
 F^b_e&=-b_e+\sum_{T\ni e}s_{T,e}m_T(e)\frac{x_e B_T}{x_f x_l}.
 \end{aligned}
\end{equation}
These formulas hold for arbitrary block sizes. The common multiplier $L$ has disappeared. For the bifurcation argument alone we allow $w$ to be real.

\subsection{A compact shrinker with thirteen blocks}

Reflect the edges by $e^*=(12-j,12-i)$ for $e=ij$. We restrict \eqref{formula125} to
\begin{equation*}
 x_{e^*}=x_e,\qquad b_{e^*}=-b_e .
\end{equation*}
Indeed $B_T$ changes sign under reflection, whereas the weights and the sign of the long edge are preserved. In lexicographic order take first the $42$ coordinates $x_e$ with $e\le e^*$ and then the $36$ coordinates $b_e$ with $e<e^*$. From now on $F$ denotes this restriction.

We first prove part \textup{(i)} of Theorem~\ref{thm211} for $w=31$ and $L=1$.

\begin{proof}[\textbf{Proof for the integer blocks with $w=31$}]
Let $L=1$. Here $N=53$ and $\dim F_{31,1}=53^2-2\cdot6^2-10-31^2=1766$. We look for a zero of \eqref{formula125} with $B_T\ne0$ for at least one triangle. At such a zero we have
\begin{equation}\label{formula126}
 2\Ric_g-\tfrac12 H^2=g,\qquad \delta_gH=\psi_b,\qquad d\delta_gH=H .
\end{equation}
In particular the eigenvalues of twice the Ricci endomorphism are
\begin{equation*}
 E_e=1+\sum_{T\ni e}\frac{m_T(e) B_T^2}{2x_ex_fx_l}.
\end{equation*}
We need only show that two of these numbers differ.

For reproducibility, take $\widehat z$ to be the following integers, read by rows and multiplied by $10^{-28}$. The first fourteen rows give the metric, and the remaining twelve rows give the primitive. Only the bounds below are needed, irrespective of how the approximation is found.
\begin{center}
\begingroup
\scriptsize
\setlength{\tabcolsep}{4pt}
\begin{tabular}{@{}rrr@{}}
$1313524060150168605535359662$ & $1693854989861079739396176036$ & $2074165350941340691100360127$\\
$2455022508295554115729034418$ & $2836968944833735895124325687$ & $8878246137912885260846091041$\\
$14901721231270432752323458674$ & $15285580189801948768309376778$ & $15668358612070700186649665107$\\
$16050746473247329329581050194$ & $16433359874729010136068809274$ & $17760866624077248426378911628$\\
$374168199175497291424960423$ & $751730055355350165018775071$ & $1130933926407009780418270021$\\
$1511646007282853722943290385$ & $7550880688983260787044930140$ & $13574192802901741063373913529$\\
$13958059141569144100204807332$ & $14340840444670690470800531148$ & $14723228557244208003168893664$\\
$15105840303611844222903969078$ & $373859932073307854396641321$ & $751578175937469976121428974$\\
$1131392661044739046174268419$ & $7168374952130983611909964716$ & $13191585941240721679595737514$\\
$13575452560813094050132180670$ & $13958232811204252131147443097$ & $14340619127620947674865645438$\\
$374065959410265010222034009$ & $752370692923457368935036043$ & $6786076462747077079895085665$\\
$12809200183140086724065370100$ & $13193067856533410815058622024$ & $13575847710976439618567193427$\\
$374794795857364743691814327$ & $6403360202351140032430670382$ & $12426417691317750798850952480$\\
$12810287480059813728132749096$ & $6019512392063189279600225373$ & $12042543994264830228549555656$\\
$5940001837530865179068854$ & $3431496126104594602139984$ & $945002814756518683684174$\\
$-1986579484033750223314832$ & $-5803109702430474594947900$ & $-8945755791804584197801575$\\
$-23012875649918710022977254$ & $-17770968053703077921359378$ & $-13407726792543749416135549$\\
$-9358701181854598860214579$ & $-5117661392958729550255833$ & $2611114712719750884077524$\\
$2407229723280880231326482$ & $841492173672603239985740$ & $-1960039832693904619945092$\\
$-3578707115227105256030956$ & $-17886320904448182383365510$ & $-12642779713968635771475276$\\
$-8281353359291247715081652$ & $-4236028523593548850359998$ & $2861547952599468774372103$\\
$2529893137171266402757380$ & $472248831290085217560524$ & $684916317266247809798655$\\
$-13654344251360181768171187$ & $-8408423982433426514793468$ & $-4045817808980493160362626$\\
$2687648943160648411273078$ & $1880983544600052013182504$ & $4776110135696888241160548$\\
$-9611152406379884899051461$ & $-4363301785108793733470509$ & $2085485537131382337639247$\\
$9209063407082376915381896$ & $-5249114126850974187107540$ & $14569082867829164648917617$\\
\end{tabular}
\endgroup
\end{center}
 The following finite checks use only the standard Python library. Run \texttt{python3 -B fixed31.py} in the directory \texttt{certificates}. Evaluate \eqref{formula125}, its derivative $J$ and $E_e$ by rational arithmetic at $\widehat z$ using the single triangle derivatives given in Subsection~\ref{fgcheck}. For an approximate inverse $U$ with denominator $10^{14}$ truncate the entries of $J$ to multiples of $10^{-20}$ to obtain $J_0$. In the maximum norm and its induced matrix norm the checks give
\begin{align*}
 \|F\|_\infty&<10^{-24},\qquad \|U\|_\infty<10^4,\\
 \|\Id-UJ_0\|_\infty+78\cdot10^{-20}\|U\|_\infty&<10^{-3},\\
 \max_T|B_T|&>0.0017,\qquad \max E_e-\min E_e>4\cdot10^{-5}.
\end{align*}
Here $U$ can be formed by ordinary elimination on a floating point copy of $J$ followed by rounding each entry of the candidate inverse to the prescribed denominator. Only the rational test above is used for acceptance. At the center $0.03<x_e<1.9$ and $|b_e|<0.01$. On the cube of radius $10^{-17}$ we use $1/50<x_e<2$ and $|B_T|<1$. For either triangle numerator in \eqref{formula125} the absolute value and the first and second derivatives in unit directions are bounded by $13,18,24$, respectively. For $1/(x_fx_l)$ the corresponding bounds are $50^2,2\cdot50^3,6\cdot50^4$. As each row has eleven terms besides the affine part, the product rule gives $\|D_z^2 F\|_\infty<10^{10}$. Hence $z\mapsto z-UF(z,31)$ has Lipschitz constant at most $0.002$ on the cube and moves the center by less than $10^{-20}$. It is a contraction into this cube. Since $\|\Id-UJ\|_\infty<1$, the matrix $U$ is invertible. Thus the fixed point solves $F(z,31)=0$. The same product rule gives $\|DE_e\|_\infty<10^9$, using $|DB_T|\le3$ in unit directions and $\|D(1/(x_ex_fx_l))\|\le3\cdot50^4$. Thus both the nonvanishing and the strict difference persist at the zero. This proves the assertion.
\end{proof}

\subsection{The augmented system}

Let $\ell$ be the last metric coordinate, corresponding to $(5,7)$. Set $J=D_z F$ and form the real system
\begin{equation}\label{formula127}
 \mathcal G(y)=\big(F(z,w),(J-i\omega\Id)q,q_\ell-1\big)=0,\qquad
 y=(z,\Re q,\Im q,\omega,w).
\end{equation}
A complex row stands for its real and imaginary parts.

We specify the quantities to be checked at a zero $y_*$ of \eqref{formula127}. In formulas evaluated at this zero we omit the subscript $*$. Put $K=D\mathcal G$, $\mathcal B_2=D_z^2F$ and $\mathcal B_3=D_z^3F$, with complex multilinear extensions. Solve
\begin{equation}\label{formula128}
 Jr_0=-\mathcal B_2(q,\bar q),\qquad
 (J-2i\omega\Id)r_2=-\tfrac12\mathcal B_2(q,q).
\end{equation}
Put
\begin{equation*}
 D_3=\mathcal B_2(q,r_0)+\mathcal B_2(\bar q,r_2)
           +\tfrac12\mathcal B_3(q,q,\bar q)
\end{equation*}
and solve
\begin{equation}\label{formula129}
 K(d_2,q_2,a_2,w_2)=(0,-D_3,0).
\end{equation}
As in \eqref{formula127}, complex unknowns stand for their real and imaginary parts. To distinguish the metrics at different phases put
\begin{equation*}
 \begin{aligned}
 d_0&=\sum_{e=ij} p_i p_j,& V&=\prod_{e=ij}x_e^{p_i p_j},\\
 R_0&=\sum_{e=ij}p_i p_j\frac{c_e}{x_e},&
 Z_0&=\frac12\sum_{e=ij}p_i p_j\left(\frac{c_e}{x_e}\right)^2 .
 \end{aligned}
\end{equation*}
Thus the dimension is $2L^2d_0$, the volume is a constant times $V^{L^2}$, and the scalar curvature and squared Ricci norm are $L^2 R_0$ and $L^2 Z_0$, respectively. Denote the derivative in $z$ along $q$ by $D_q$ and put
\begin{equation*}
 v=D_q\log V,\qquad j_R=D_qR_0+R_0v/d_0,\qquad j_Z=D_q Z_0+2Z_0v/d_0 .
\end{equation*}

\begin{lemma}\label{lem212}
There is a zero of \eqref{formula127} with $\min x_e>0.03$,
\begin{equation*}
 31.0130211<w_*<31.0130213,\qquad 0.001634<\omega_*<0.001635 .
\end{equation*}
At this zero $K$ is invertible and the only imaginary eigenvalues of $J$ are the simple pair $\pm i\omega_*$. Let $\gamma(w)+i\beta(w)$ continue $i\omega_*$ along the equilibria. Then
\begin{equation}\label{formula130}
 -390<1/\gamma'(w_*)<-389,\quad 1525<w_2<1526,\quad -288<a_2<-287.
\end{equation}
Moreover, $0.0017<h_0<0.0018$, $883<R_0<884$, and two of the $c_e/x_e$ differ by more than $10^{-6}$. We have
\begin{equation}\label{formula131}
 10^{-8}<\det\begin{pmatrix}\Re j_R&\Im j_R\\ \Re j_Z&\Im j_Z\end{pmatrix}<2\cdot10^{-8},
 \qquad -0.463<\Im D_qh_0<-0.462.
\end{equation}
Both $\Im D_qR_0$ and $\Im D_q(R_0-h_0/2)$ are nonzero.
\end{lemma}

We give the arithmetic verification in Subsection~\ref{fgcheck}. We first explain how these inequalities are used.

\begin{proof}[\textbf{Proof of Theorem~\ref{thm211}}]
Since $J$ is invertible we have an analytic branch of equilibria $z_0(w)$ near $w_*$. For rational $w$ sufficiently close to $w_*$ we again have \eqref{formula126}. By Lemma~\ref{lem212} the three-form is nonzero and the metric is not Einstein. In fact, this metric is not even a Ricci soliton. On a compact homogeneous Ricci soliton tracing and integrating gives the soliton constant $R/\dim M$ in the convention $\Ric+\mathcal L_Xg/2=\lambda g$. The scalar curvature equation then gives $|\Ric|^2=\lambda R=R^2/\dim M$, forcing the metric to be Einstein.

To construct the periodic solutions write $z=z_0(w)+\eps v(\theta)$, $\theta=a u$, and impose
\begin{equation}\label{formula132}
 \frac{F(z_0(w)+\eps v,w)-F(z_0(w),w)}{\eps}
       -a\,\partial_\theta v=0,\qquad \widehat v_\ell(1)=1 .
\end{equation}
The hat denotes the Fourier coefficient with respect to $e^{ik\theta}$. At $\eps=0$ the quotient has its analytic extension $Jv$. The initial solution is $a=\omega_*$, $w=w_*$,
$v=q e^{i\theta}+\bar q e^{-i\theta}$. We use the real spaces $H^1$ and $L^2$ of $2\pi$-periodic functions, with two additional real coordinates on each side. The map is analytic since $H^1$ embeds into $C^0$ and is an algebra. On the modes $k\ne\pm1$ the derivative in the function variable is $J-ik\omega_*\Id$, whose inverse is bounded by $C/(1+|k|)$. On the first mode the derivative in $(\widehat v(1),a,w)$, including the normalization, is obtained from $K$ by eliminating the first block with $J$. Indeed $z_0'=-J^{-1}F_w$. The derivative is therefore invertible.

The implicit function theorem gives a periodic branch, with convergence in every $C^j$ by the equation. Replacing $(\eps,v(\theta))$ by $(-\eps,-v(\theta+\pi))$ preserves \eqref{formula132}. By uniqueness, $w$ and $a$ are even in $\eps$. The terms of order two in $z-z_0(w)$ have constant and second Fourier coefficients $r_0,r_2$ in \eqref{formula128}. Indeed the constant term of $\mathcal B_2(v,v)/2$ is $\mathcal B_2(q,\bar q)$ and the second coefficient is $\mathcal B_2(q,q)/2$. There is no first harmonic at this order by the same symmetry. At order three the nonlinear contribution in the first mode is precisely $D_3$. The change in the linear term comes from $d_2=z_0'(w_*)w_2$, the parameter $w$ and the frequency. This gives \eqref{formula129} and hence
\begin{equation}\label{formula133}
 w=w_*+w_2\eps^2+O(\eps^4),\qquad
 a=\omega_*+a_2\eps^2+O(\eps^4).
\end{equation}
Since $w_2>0$, every $w$ in a sufficiently small right neighborhood occurs. We now restrict to rational $w$ and take the actual integer blocks.

It remains to see what changes along the periodic solution. The two components of
\begin{equation*}
 \Phi(x)=(V^{1/d_0}R_0,V^{2/d_0}Z_0)
\end{equation*}
are, up to constants depending only on the flag manifold, the scalar curvature and squared Ricci norm of the metric rescaled to volume one. Subtract $\Phi$ at the corresponding equilibrium and divide by $\eps$. As $\eps\to0$, the resulting map converges in $C^1$ to
\begin{equation*}
 2\diag(V^{1/d_0},V^{2/d_0})
 \begin{pmatrix}\Re j_R&-\Im j_R\\ \Re j_Z&-\Im j_Z\end{pmatrix}
 \binom{\cos\theta}{\sin\theta}.
\end{equation*}
This is a nonsingular ellipse by \eqref{formula131}. The nearby maps are embeddings. Indeed, after sending the ellipse to the unit circle by a linear change, the chord joining two points at arc distance $l\le\pi$ has length at least $2l/\pi$. The error is at most $l$ times the uniform error in the derivative. Thus different phases have nonhomothetic metrics. Likewise, the nonzero first variations in Lemma~\ref{lem212} show that each of $\tau R,\tau h,\tau S$ is nonconstant. All three are positive near the equilibrium.

Write $\mathcal P(\theta)=(g_x,d\psi_b)$ for the resulting periodic pair. With $P=2\pi/a$ we have
\begin{equation*}
 (g,H)(e^{-P}t)=e^{-P}(g,H)(t),\qquad
 \lambda^{-1}(g,H)(\lambda t)=(-t)\mathcal P(a\log\lambda+a\log(-t)).
\end{equation*}
The normalized metrics stay in a compact subset of the positive cone. The normalized relative bracket is periodic as well, by the frame formulas above. Compactness gives a positive lower bound for their injectivity radii and an upper bound for $\tau Q$. The lower bound for $\tau R$ gives a singularity. Every sequence in \eqref{formula120} has a subsequence on which the phases converge, and every phase occurs. The embedding by $\Phi$ at $t=-1$ distinguishes the limits. This proves the assertion about the circle and completes the proof.
\end{proof}

\begin{remark}\label{rem213}
Part \textup{(i)} differs from the conclusion of Li and Ye~\cite{LiYe2026}. We explain the normalization in the proof of Theorem~3.3 of the \href{https://arxiv.org/pdf/2404.06141\#page=7}{arXiv version}. We take $2\Ric-H^2/2+2\nabla^2 f=g$ and $\tr_g H^2=|H|_{\rm tens}^2$. This is the contraction in the volume variation $\partial_t dV_g=(-\scal_g+|H|_{\rm tens}^2/4)dV_g$. If the contraction of the two-forms defining $H^2$ is instead taken with the exterior inner product, replacing $H$ by $\sqrt2 H$ gives the same metric and the same example in that convention. For a compact gradient shrinker in this normalization put $\alpha=\delta_gH+\iota_{\nabla f}H$ and $d\nu=e^{-f}dV_g$. The three-form equation is $d\alpha=H$. With the exterior norms, weighted adjunction gives
\begin{equation*}
 \int|\alpha|_\wedge^2\,d\nu
 =\int\langle d\alpha,H\rangle_\wedge\,d\nu
 =\int|H|_\wedge^2\,d\nu .
\end{equation*}
This is the identity of Proposition~3.2 used in that proof. In the entropy formula the scalar term is $R-|H|_{\rm tens}^2/12$, where the tensor norm sums over all ordered indices. In these norms the same identity reads
\begin{equation*}
 \frac12\int|\alpha|_{\rm tens}^2\,d\nu
 =\frac16\int|H|_{\rm tens}^2\,d\nu .
\end{equation*}
Consequently the integral of $|\alpha|_{\rm tens}^2/2-|H|_{\rm tens}^2/6$ in the entropy derivative is zero. Substituting the equality of the exterior norms directly for the equality of the full contractions would give a positive multiple of the integral of $|H|^2$. The factors $2!$ and $3!$ prevent this conclusion.
\end{remark}

\subsection{An ancient solution joining the soliton to the breather}

\begin{proposition}\label{prop214}
After decreasing $\delta$ in Theorem~\ref{thm211}, each $F_{w,L}$ with rational $w\in(w_*,w_*+\delta)$ admits an invariant ancient solution which is not a breather. The normalized solution tends to the soliton in \textup{(i)} as $t\to-\infty$. Its tangent flows at zero form the circle in \textup{(iii)}.
\end{proposition}
\begin{proof}
Use forward logarithmic time $-u$ so that the vector field is $-F$. Translate the equilibria to zero and adjoin $\mu=w-w_*$ with $\mu'=0$. By the center manifold theorem with parameter, see Carr~\cite{Ca1981}, there is a local center manifold of class $C^4$ containing all trajectories which stay sufficiently close to zero for all time. Its slices at constant $\mu$ are surfaces containing the equilibria and the small periodic orbits. On each surface take linear coordinates in which the linearization is a dilation of rate $-\gamma(w)$ and a rotation of speed $\beta(w)>0$. The angle increases at speed bounded away from zero near the origin.

The first return to a fixed ray has the form $r\mapsto r+r A(r,\mu)$. Indeed, dividing by the angular speed gives a radial equation with a factor $r$, smooth up to $r=0$ to at least order two. Consequently
\begin{equation*}
 A(0,\mu)=\exp\big(-2\pi\gamma(w)/\beta(w)\big)-1,\qquad
 A_\mu(0,0)=-2\pi\gamma'(w_*)/\omega_*>0 .
\end{equation*}
The zero set of $A$ is locally a graph $\mu=\mu(r)$. The first harmonic on the center plane is a nondegenerate circle in the chosen coordinates. Hence the periodic branch crosses the ray at $r=c\eps+O(\eps^2)$ for $\eps>0$ and some $c>0$, after one turn. By \eqref{formula133} we have $\mu(r)=(w_2/c^2)r^2+o(r^2)$. The graph is $C^2$, hence strictly increasing for small positive $r$. For small fixed $\mu>0$ the return map is increasing and strictly above the identity between the origin and the periodic point. Its backward iterates tend to zero and its forward iterates tend to the periodic point. The arcs between returns therefore give a complete trajectory with the asserted limit sets. Continuous dependence on bounded logarithmic time intervals gives the assertion for the entire tangent flows.

If two slices were related by scaling and a diffeomorphism, the corresponding time-translated and rescaled solutions would agree on their common interval. Indeed at a time of equality all their time derivatives agree by \eqref{formula1}, and both are analytic in time by the finite dimensional equations. Their singular times must coincide, since $h$ diverges there. It follows that $\tau h$ would be periodic in $\log\tau$. Its limit at the ancient end would force it to be constant, contrary to Theorem~\ref{thm211}.
\end{proof}

\subsection{A nonzero cohomology class and a torus of tangent flows}\label{secflagmixed}

Taking products of the flag manifolds does not immediately give a higher dimensional example. The allowed block ratios form a countable set, and variation of the frequency with $w$ gives no information on rational relations among the allowed frequencies. We shall vary the three-form on a fixed manifold.

\begin{theorem}\label{thm215}
For each $k\ge1$ there is a compact homogeneous manifold with an invariant ancient solution in a fixed nonzero three-form class whose tangent flows at its Type~I singularity form a $k$-torus. Parabolic rescaling induces a dense linear flow on this torus. None of the tangent flows is a soliton. For $k\ge2$ none is a breather.
\end{theorem}

Take $F_{w,L}$ as in Theorem~\ref{thm211}\textup{(ii)}, the unit round two-sphere $(S^2,g_2)$ with area form $\sigma_2$, and the circle $\R/\Z$ with coordinate $v$. On the flag manifold put
\begin{equation*}
 \xi=(-1,0,\ldots,0,1),\qquad
 \Omega=\frac12\sum_{i<j}(\xi_j-\xi_i)\omega_{ij},\qquad
 D_{ij}=\frac14(\xi_j-\xi_i)^2 .
\end{equation*}
All triangle sums for $\Omega$ vanish. Also $\delta_{g_x}\Omega=0$ since there is no invariant one-form. Thus $\Omega$ is harmonic for every $g_x$. Set
\begin{equation*}
 U=\sum_{i<j}p_i p_j\frac{D_{ij}}{x_{ij}^2},\qquad
 G(z)=((D_e/x_e)_e,0).
\end{equation*}
In particular $|\Omega|_\wedge^2=L^2U$. For $r\ge0$ consider
\begin{equation}\label{formula134}
 \begin{aligned}
 g(t)&=\tau(g_x+a g_2)+\tau^{-1}c\,dv^2,\\
 H(t)&=\tau d\psi_b+(\sqrt r\,\Omega+\sigma_2)\wedge dv .
 \end{aligned}
\end{equation}
Here $a,c$ are positive functions of $u=\log\tau$, and we use $A$ below for the angular frequency. The period of $H$ over the product of the sphere and the circle is $4\pi$. The mixed three-form is harmonic at every time. In $H^2/2$ the only possible cross term between the two summands of $H$ is proportional to $\langle\iota_X d\psi_b,\Omega\rangle_\wedge$, an invariant one-form on the flag manifold, hence zero. For a horizontal input the inverse vertical coefficient $\tau/c$ cancels the factor $\tau^{-1}$ of the remaining inverse metric. The contributions to the flag and spherical coefficients are $rD_e/(cx_e)$ and $1/(ac)$. For the vertical input the contribution is $\tau^{-2}(a^{-2}+rL^2 U)$. Since $\partial_t(c/\tau)=(c-c')/\tau^2$, we obtain
\begin{equation}\label{formula135}
 z'=F(z,w)-\frac r c G(z),\qquad
 a'=2-a-\frac1{ac},\qquad c'=c-a^{-2}-sU,\qquad s=L^2r .
\end{equation}
The perturbation respects the reflection since $D_{e^*}=D_e$. For now regard $r,s$ as independent real parameters.

At $r=s=0$ the last two variables decouple and $(a,c)=(1,1)$ is an equilibrium. The linearization on this factor is
$\left(\begin{smallmatrix}0&1\\2&1\end{smallmatrix}\right)$
with eigenvalues $-1,2$. Thus all its Fourier blocks are invertible. The same argument as in \eqref{formula132}, with $r,s$ as additional parameters and the equilibrium of the enlarged system as origin, gives analytic functions
\begin{equation*}
 w=W(v_0,r,s),\qquad A=A(v_0,r,s),\qquad v_0=\eps^2 .
\end{equation*}
At zero $W_{v_0}=w_2$ and $A_{v_0}=a_2$. When $r=0$ the first equation in \eqref{formula135} is independent of the other two variables. For a given nearby periodic flag solution the last two equations have a unique nearby periodic solution by invertibility on all modes. Hence
\begin{equation}\label{formula136}
 W_s(v_0,0,s)=A_s(v_0,0,s)=0 .
\end{equation}

We need two derivatives. At $s=0$ the variables $a,c$ may be kept equal to one. Differentiating the augmented equations for $F-rG$ at $r=0$ gives
\begin{equation}\label{formula137}
 K(d_r,q_r,A_r,W_r)=(G,D_zG\,q,0).
\end{equation}
On the other hand, at fixed $w$ the derivative of the equilibrium for $F-rG$ is $d_f=J^{-1}G$. The computations in Subsection~\ref{fgcheck} give at $y_*$
\begin{equation}\label{formula138}
 -900<A_r-\frac{a_2 W_r}{w_2}<-899,\qquad
 -340<D_{d_f}h_0<-339 .
\end{equation}

\begin{proof}[\textbf{Proof of Theorem~\ref{thm215}}]
Choose a rational $w$ sufficiently close to $w_*$ from above, and let $W(v_*,0,0)=w$ with $v_*>0$ small. Fix $L$ and solve
\begin{equation*}
 W(v_0(r),r,L^2r)=w,\qquad v_0(0)=v_* .
\end{equation*}
By \eqref{formula136}, the derivative of $A(v_0(r),r,L^2r)$ at $r=0$ is
$A_r-A_{v_0}W_r/W_{v_0}$ evaluated at $(v_*,0,0)$. It is negative by \eqref{formula138} and continuity. Thus on this fixed manifold the positive frequencies contain an open interval. The choice of the neighborhood in $r$ may depend on $L$. This causes no difficulty since the terms multiplied by $L^2$ in the derivative vanish for every $v_*$.

For \eqref{formula134} we have
\begin{equation}\label{formula139}
 \tau h=L^2h_0+\frac{a^{-2}+rL^2U}{c}.
\end{equation}
At $r=0$ the last term is one, and the first Fourier coefficient of $h_0$ is $\eps D_qh_0+O(\eps^2)$. By \eqref{formula131} it is nonzero for small $\eps>0$. After fixing $w,L$, the first coefficient of \eqref{formula139} remains nonzero for sufficiently small $r>0$.

Choose $k$ frequencies $\alpha_1,\ldots,\alpha_k$ in the resulting interval which are linearly independent over $\mathbb Q$. Take the product of the corresponding solutions with the same singular time and add their three-forms. Equation \eqref{formula1} splits on products. This gives one solution in a fixed nonzero class. The class was selected together with the frequencies. The argument gives no freedom to prescribe an arbitrary class in advance.

To take the limit in \eqref{formula120}, pull back each circle by $v=\lambda y\bmod 1$. This is an embedding on each fixed bounded interval in $y$ for all sufficiently small $\lambda$. In the $j$-th factor the rescaled pair is
\begin{equation*}
 \left((-t)(g_x+a g_2)+(-t)^{-1}c\,dy^2,\quad
 (-t)d\psi_b+(\sqrt r\,\Omega+\sigma_2)\wedge dy\right)
\end{equation*}
at phase $\alpha_j\log\lambda+\alpha_j\log(-t)$, with the parameters of that factor. The uniform bounds on these smooth periodic data give a Type~I bound, and \eqref{formula139} gives $\tau h$ bounded away from zero. Every convergent sequence of phases gives pointed smooth convergence on compact subsets in space and time to a complete flow with the circle factors replaced by lines. Every sequence has such a subsequence, so these are all the limits. Every phase vector occurs since the line of slope $\alpha$ is dense in $\R^k/(2\pi\Z)^k$, even on each negative half-line. Indeed, by rational independence, the mean of any nonconstant character along the line over $[-B,0]$ tends to zero as $B\to\infty$. By uniform approximation by trigonometric polynomials the means of continuous functions converge to their integrals for normalized Haar measure. This proves density on every negative half-line.

To see that no two phase vectors are identified, take the scalar function of $u=\log(-t)$ on a limit flow
\begin{equation*}
 (-t)h(t)=\sum_{j=1}^k f_j(\theta_j+\alpha_j u).
\end{equation*}
Each $f_j$ is smooth and $\widehat f_j(1)\ne0$. Multiply by $e^{-i\alpha_j u}$ and take the mean on $[0,B]$ as $B\to\infty$. By absolute convergence of the Fourier series, the result is $\widehat f_j(1)e^{i\theta_j}$. This recovers every phase even if an isometry were to permute the factors. The map from the compact torus to these scalar functions in the compact-open topology is continuous and injective, so its inverse on the image is continuous. Together with the explicit smooth convergence this gives the assertion about the topology. Further rescaling translates the phases by $\alpha\log\lambda$.

The normalized scalar function is nonconstant, so no limit is a shrinking soliton. An expanding or steady soliton cannot have this finite singular time. As in the proof of Proposition~\ref{prop214}, equality of two slices up to scaling and pullback implies periodicity in logarithmic time. The same analyticity argument applies on the complete limit, since the coefficients are still analytic in time. A period $P$ would require $\alpha_jP\in2\pi\Z$ for every $j$ by the mean just computed. This is impossible for $k\ge2$ and $P\ne0$.
\end{proof}

The second inequality of \eqref{formula138} gives another application at the equilibrium itself.

\begin{proposition}\label{prop216}
On a fixed $F_{w,L}\times S^2\times\R$ the values of $h$ of complete homogeneous gradient shrinking generalized Ricci solitons normalized by $2\Ric-H^2/2+2\nabla^2 f=g$ contain an open interval.
\end{proposition}
\begin{proof}
Fix $w,L$ as in the preceding proof, with $w$ sufficiently close to $w_*$. By invertibility of $J$ and of the two by two block, \eqref{formula135} has a branch of equilibria for $s=L^2r$ near $r=0$. On the product with the line take the tensors in \eqref{formula134} at $\tau=1$ with $dv$ replaced by $dy$, and $f=cy^2/2$. The gradient is $y\partial_y$. The horizontal soliton equation is just the first two equilibrium equations for the metric. In the vertical direction the equation is $-(a^{-2}+rL^2U)+2c=c$. Since $\mathcal L_{y\partial_y}dy=dy$, the Lie derivative of $H$ is its mixed term. Thus $d\delta H+\mathcal L_{\nabla f}H=H$. By the last equilibrium equation, \eqref{formula139} reduces at $\tau=1$ to $h=1+L^2h_0$. The derivative of $z$ at zero is $J^{-1}G$ evaluated at $z_0(w)$, because $r/c$ has derivative one there. By \eqref{formula138} and continuity the derivative of $h$ is strictly negative. Positive $r$ near zero give the desired interval.
\end{proof}

\subsection{Verification by integer intervals}\label{fgcheck}

We prove Lemma~\ref{lem212} and \eqref{formula138}. We include the starting data and the error estimates. For this part the accompanying files \texttt{hopf.py}, \texttt{seed.txt} and \texttt{transverse.py} perform all the checks. Run \texttt{python3 -B transverse.py} in the directory \texttt{certificates} with NumPy installed and assertions enabled. Floating point linear algebra is used to suggest vectors and matrices. Once these are chosen, the tests use integers.

\smallskip
\noindent\textbf{Initial approximation.}
Use $w=31.0130212$ and read the following integers by rows, multiplied by $10^{-12}$, for the coordinates of $z$ in the order specified before \eqref{formula127}.
\begin{center}
\begingroup
\scriptsize
\setlength{\tabcolsep}{4pt}
\begin{tabular}{@{}rrrrrr@{}}
$131331215134$ & $169350441986$ & $207367620949$ & $245438619720$ & $283616841585$ & $887836330307$\\
$1490302943599$ & $1528669482656$ & $1566929645773$ & $1605151351614$ & $1643395259233$ & $1776103033708$\\
$37412499548$ & $75159129580$ & $113067395951$ & $151124120865$ & $755142445433$ & $1357593032640$\\
$1395960298530$ & $1434220745806$ & $1472442477026$ & $1510686222354$ & $37382148921$ & $75144180196$\\
$113112559455$ & $716909124120$ & $1319349766504$ & $1357717060399$ & $1395977404472$ & $1434198959319$\\
$37402442994$ & $75222214407$ & $678696202887$ & $1281128265435$ & $1319495663395$ & $1357755968908$\\
$37474213767$ & $640442145109$ & $1242867699645$ & $1281235306111$ & $602076690272$ & $1204499708329$\\
$594986247$ & $343703647$ & $94645181$ & $-198988498$ & $-581256043$ & $-895985388$\\
$-2305265081$ & $-1780174262$ & $-1343100173$ & $-937507964$ & $-512683984$ & $261559456$\\
$241116339$ & $84272278$ & $-196342811$ & $-358336601$ & $-1791692573$ & $-1266437687$\\
$-829544784$ & $-424322638$ & $286647813$ & $253401769$ & $47283443$ & $68748467$\\
$-1367775569$ & $-842282537$ & $-405271510$ & $269219647$ & $188390228$ & $478563595$\\
$-962766911$ & $-437080666$ & $208886074$ & $922619061$ & $-525812696$ & $1459536950$\\
\end{tabular}
\endgroup
\end{center}
Start with the eigenvalue of $J$ of smallest modulus in the upper half-plane, its imaginary part for $\omega$, and its eigenvector normalized by $q_\ell=1$. Iterate $y\mapsto y-B\mathcal G(y)$ with $117$ decimal digits, recomputing the approximate inverse $B$ of $K$ at steps zero and two. Stop when the maximum residual is below $10^{-92}$ or after $17$ steps. Truncate the coordinates to multiples of $10^{-100}$ to obtain the rational center $\widehat y$. For a linear system $M x=b$ one may use nine steps of residual correction $x\mapsto x+B(b-Mx)$ starting at $Bb$ with $B$ an approximate inverse of $M$.

\smallskip
\noindent\textbf{The zero.}
Use intervals with endpoints in $S_0^{-1}\Z$, $S_0=10^{100}$. For products take the least and greatest of the four integer products, dividing by $S_0$ with downward and upward rounding, respectively. The reciprocal of an interval $[a,b]/S_0$ missing zero is enclosed by
\begin{equation*}
 S_0^{-1}[\lfloor S_0^2/b\rfloor,\lceil S_0^2/a\rceil].
\end{equation*}
The candidate inverse matrices and spectral matrices are taken with denominator $10^{16}$. All candidate rational numbers themselves are used, so accuracy of the initial approximations is not assumed.

Here are details for forming the Jacobian. For a term of \eqref{formula125} put $x=x_e$, $y=x_f$, $l_0=x_l$, $m=m_T(e)$, $s=s_{T,e}$ and
\begin{equation*}
 A_0=\frac{x^2-y^2-l_0^2-B_T^2}{2yl_0},\qquad
 D_0=\frac{sx B_T}{yl_0}.
\end{equation*}
Before multiplication by $m$ the derivatives with respect to $x,y,b_j$ are
\begin{equation*}
 \begin{pmatrix}
 x/(yl_0)&-1/l_0-A_0/y&-s_{T,j}B_T/(yl_0)\\
 sB_T/(yl_0)&-D_0/y&s s_{T,j}x/(yl_0)
 \end{pmatrix}
\end{equation*}
for each edge $j$ of $T$. Interchange $y,l_0$ for the remaining derivative and add columns with the signs of the reflection. The $w$ derivative of $m$ is $(\mathbf 1_{\{a=6\}}-m)/N$ for opposite vertex $a$. Evaluate both the field and this derivative table on pairs $(z,q)$, using $(x,u)(y,v)=(xy,xv+yu)$ and division by solving the product identity. The second entries give $Jq$ and its derivatives in $(z,w)$. Adding the derivatives in $(\Re q,\Im q,\omega)$ and the last two rows gives the $236$ by $236$ matrix $K$.

In what follows use the maximum norm and its induced row sum norm. For an interval matrix with lower endpoint $M_-$ and width $\Delta M$ we use
\begin{equation*}
 \|\Id-BM\|_\infty\le\|\Id-BM_-\|_\infty+\|B\|_\infty\|\Delta M\|_\infty .
\end{equation*}
Let $Y$ be the closed cube of radius $10^{-60}$ about $\widehat y$. The tests in \texttt{augmented} and \texttt{boundinv} give
\begin{equation*}
 \|\mathcal G(\widehat y)\|_\infty<10^{-72},\qquad
 \|B\|_\infty<2\cdot10^6,\qquad
 \sup_Y\|\Id-BK\|_\infty<1/100 .
\end{equation*}
As $2\cdot10^{-66}+10^{-62}<10^{-60}$, the iteration is a contraction from $Y$ into itself. This proves existence of the zero there, with $\|K^{-1}\|_\infty\le 2\cdot10^6/0.99$. The bounds for $w_*,\omega_*$ and $x_e$ hold on $Y$.

\smallskip
\noindent\textbf{The imaginary roots.}
Use candidate matrices $V_1,U_1,\Lambda$ for a matrix of eigenvectors of $J$, its inverse and the diagonal matrix of eigenvalues. Compute norms on the real representation
$\mathcal C(M)=\left(\begin{smallmatrix}\Re M&-\Im M\\ \Im M&\Re M\end{smallmatrix}\right)$.
These dominate the complex row sum norms. The block symmetries and diagonality are checked after truncation. In \texttt{spectrum} one obtains, by the same width estimate,
\begin{equation*}
 e=\|U_1V_1-\Id\|<0.01,\qquad
 \frac{\|U_1\|}{1-e}\|JV_1-V_1\Lambda\|<10^{-6}.
\end{equation*}
This bounds $\|V_1^{-1}JV_1-\Lambda\|$ by $10^{-6}$. Two diagonal entries of $\Lambda$ have real parts of absolute value below $10^{-6}$ and imaginary parts respectively above $10^{-3}$ and below $-10^{-3}$. The remaining $76$ have real parts of absolute value above $0.1$. The two isolated Gershgorin disks each contain one root. By \eqref{formula127} the roots are precisely $\pm i\omega_*$. In particular $J$ is invertible. Differentiating the eigenvector equation along $z_0(w)$ gives
\begin{equation*}
 K(z_0',q',\beta',1)=(0,\gamma' q,0).
\end{equation*}
Hence $\gamma'\ne0$ and the last entry of $K^{-1}(0,q,0)$ equals $1/\gamma'$.

\smallskip
\noindent\textbf{Linear systems and geometric quantities.}
For clarity we list upper bounds on the residuals of the rational candidates, followed by the radii used for the exact solutions. The right sides are evaluated on $Y$ and on the previously enclosed vectors.
\begin{center}
\begin{tabular}{lcc}
System&Residual&Radius\\ \hline
$K^{-1}(0,q,0)$ & $10^{-30}$ & $10^{-20}$\\
\eqref{formula128} & $10^{-47}$ & $10^{-41}$\\
\eqref{formula129} & $10^{-28}$ & $10^{-20}$\\
\eqref{formula137} & $10^{-32}$ & $10^{-20}$\\
$Jd_f=G$ & $10^{-32}$ & $10^{-20}$
\end{tabular}
\end{center}
For $J$ and for $\diag(J,\mathcal C(J-2i\omega\Id))$ the same inverse test gives inverse norms at most $10^4/0.99$. Multiplication by the respective inverse bounds justifies every radius in the table.

To compute the right sides of \eqref{formula128} and \eqref{formula129} without storing third derivatives, substitute in \eqref{formula125}
\begin{equation*}
 z+\eps(qE+\bar qE^{-1})+\eps^2(r_0+r_2E^2+\bar r_2E^{-2}),\qquad E=e^{i\theta}.
\end{equation*}
Multiply by convolution and divide by solving the product identity in increasing degree. With $r_0=r_2=0$ the negatives of the coefficients of $\eps^2$ and $\eps^2E^2$ give the two right sides of \eqref{formula128}. With their enclosures inserted, the coefficient of $\eps^3E$ gives $D_3$. No third harmonic is needed. For \eqref{formula137} the nonzero entries on the right are $D_e/x_e$ and $-D_e q_e/x_e^2$ in metric positions. The resulting intervals give \eqref{formula130} and
\begin{equation*}
 -157<A_r<-156,\qquad -3938<W_r<-3937 .
\end{equation*}
Using the unrounded intervals for the four coefficients gives the first bound of \eqref{formula138}.

Finally use the same first derivative rule as for $Jq$ in \eqref{formula122}, \eqref{formula124} and the expressions preceding Lemma~\ref{lem212}. For example a triangle contributes to $D_\zeta h_0$ in a direction $\zeta=(\dot x,\dot b)$ the quantity
\begin{equation*}
 \frac{C_T}{x_ex_fx_l}
 \left(2B_T\dot B_T-B_T^2\sum_{j\in T}\frac{\dot x_j}{x_j}\right)
\end{equation*}
where the sum is over edges. Use $q$ and $d_f$ in turn and compute $v=\sum_{e=ij}p_i p_j q_e/x_e$ in metric positions. These interval evaluations give the remaining inequalities of Lemma~\ref{lem212} and the second bound in \eqref{formula138}. This completes the verification.

\section{Ancient solutions with a K\"ahler--Einstein backward limit}\label{secancflag}

In the preceding examples the contraction of the three-form and the variation of the metric enter the same bifurcation calculation. At a torsion-free Einstein metric they enter two different linear equations. We show that on a flag manifold of type $A$ both equations can be read off from one quadratic form.

Use the notation of Section~\ref{secflag} with $m$ blocks, now numbered $1,\ldots,m$, $L=1$, $p_i$ positive integers and $N=\sum p_i$. Define
\begin{equation*}
 s_i=2\sum_{j<i}p_j+p_i,\qquad l_{ij}=s_j-s_i,\qquad
 x^E_{ij}=l_{ij}/N,\qquad g_E=g_{x^E}.
\end{equation*}
For the invariant complex structure given by the order of the blocks, a metric is K\"ahler exactly when $x_{ik}=x_{ij}+x_{jk}$ for all $i<j<k$. Indeed the upper triangular off-diagonal blocks are closed under brackets, and the fundamental form is $\psi_x$. The criterion follows from \eqref{formula122}. On this cone the quotient in \eqref{formula124} is $2$ on the long edge and $-2$ on each short edge. Thus $2\Ric_{g_x}=g_E$ identically.

On the space of edge variables define
\begin{align*}
 G[u]&=\sum_{i<j}p_i p_j u_{ij}^2,\\
 M[u]&=\sum_{i<j<k}p_i p_j p_k
 \frac{(l_{ij}u_{ij}+l_{jk}u_{jk}-l_{ik}u_{ik})^2}{l_{ij}l_{jk}l_{ik}} .
\end{align*}
We use the same letters for the matrices of the forms. Their sizes are $\binom m2$.

\begin{proposition}\label{prop221}
In forward logarithmic time, the linearization \eqref{formula35} is conjugate to
\begin{equation*}
 (\Id-G^{-1}M)\ \oplus\
 (\Id-G^{-1}M)|_{(\ker M)^{\perp_G}} .
\end{equation*}
In particular if $M-G$ is nonsingular, and $k=n_-(M-G)-(m-1)$, then the dimension of the local unstable manifold is $m-1+2k$. The submanifold with zero three-form has codimension $k$.
\end{proposition}
\begin{proof}
Use $u_e=\dot x_e/x_e^E$ in the metric block. On a triangle of lengths $a,b,c=a+b$ put $w=au_1+bu_2-cu_3$. Differentiation of the three quotients in \eqref{formula124} gives
\begin{equation*}
 \frac{2aw}{bc},\qquad\frac{2bw}{ac},\qquad-\frac{2cw}{ab}.
\end{equation*}
For example the derivative of $(a^2-b^2-c^2)/(bc)$ is
$2(a^2u_1-b^2u_2-c^2u_3)/(bc)+2(u_2+u_3)$, giving the first term. Multiplication by the opposite block weight divided by $2N$ and division by $x_e^E$ give precisely $G^{-1}M$ on summing. For two-forms write $u_e=b_e/x_e^E$. Then \eqref{formula122} gives $|\psi_b|_\wedge^2=G[u]$ and $|d\psi_b|_\wedge^2=M[u]$. The map $d$ intertwines $\delta d$ on the orthogonal complement of its kernel with $d\delta$ on its image. The kernel consists of $l_{ij}u_{ij}=v_j-v_i$ and has dimension $m-1$. The result now follows from Proposition~\ref{prop103}.
\end{proof}

\begin{theorem}\label{thm222}
Consider invariant ancient solutions of exact class satisfying \eqref{formula36}. On the complete flags with $3\le m=N\le15$ all of them have $H=0$ and
\begin{equation*}
 x_{ij}(t)=(-t)x_{ij}^E+v_j-v_i
\end{equation*}
on the interval of positivity. On the complete flag with $N=16$ and on the partial flag with blocks $(2,1^{12},2)$, the dimensions of the manifolds of ancient germs are $17$ and $15$, respectively. In each case those with nonzero torsion form an open dense subset, and no solution in this open subset is self-similar.
\end{theorem}
\begin{proof}
Here are the inertia counts. We give the integer computation to specify in particular how an eigenvalue close to one is distinguished from one.
\begin{equation*}
\begin{array}{c|r|r|r}
 (p_i)&n_-(M-G)&n_0(M-G)&n_+(M-G)\\ \hline
 (1^m),\ 3\le m\le15&m-1&0&(m-1)(m-2)/2\\
 (1^{16})&16&0&104\\
 (2,1^{12},2)&14&0&77
\end{array}
\end{equation*}
Order edges lexicographically. Put $R=\operatorname{lcm}(l_{ij})^3$ and initialize $B=-RG$. For each triple add
\begin{equation*}
 \frac{Rp_i p_j p_k}{abc}(a,b,-c)^t(a,b,-c)
\end{equation*}
to the principal block on $(ij,jk,ik)$. The following is the full elimination, with simultaneous updates in the trailing block.
\begin{quote}\small
Start with $d=1$ and $q=0$. For $i=1,\ldots,\binom m2$, put $v=B_{ii}$ and check $v\ne0$. If $vd<0$, increase $q$ by one. For $j,k>i$ replace $B_{jk}$ by $(vB_{jk}-B_{ji}B_{ik})/d$. Then set $d=v$.
\end{quote}
The successive pivots of ordinary symmetric elimination are $v/d$, by taking the Schur complement at each step. Thus $q=n_-$, and no zero pivot occurs in the displayed cases. The file \texttt{inertia.py} checks the table and the exactness of every division.

When $k=0$ the invariant K\"ahler cone with $H=0$ has the dimension of the unstable manifold and consists locally of solutions tending backwards to $g_E$. It therefore exhausts that manifold near $g_E$. Integration of $\partial_t g=-g_E$ gives the formula, and uniqueness continues it throughout its interval. In the two remaining cases $k=1$, so Proposition~\ref{prop103} gives all the assertions.
\end{proof}

\appendix
\section{Transport of subspaces}\label{secA}

In this section, we give the length estimate used to recover the original frame in Section~\ref{sec11}. We include the argument for exponentially decreasing errors in logarithmic time. The difficulty is that convergence of the tensor does not by itself imply convergence of a subspace transported by the same linear equation. We prove the two length estimates simultaneously. For asymptotic expansions of moment map flows see Lam~\cite{La2026}.

Let $G_1$ be a closed connected matrix group stable under transposition, with Lie algebra $\fr l$. Use the Hilbert--Schmidt inner product on $\fr l$. Let $\pi$ and $\sigma$ be the differentials of two real representations on Euclidean spaces $V$ and $W$, respectively, compatible with transposes, i.e., $\pi(A^t)=\pi(A)^t$ and similarly for $\sigma$. For a constant $c>0$, put
\begin{equation*}
 \ip{M(x)}A=c\ip{\pi(A)x}x \quad (A\in\fr l).
\end{equation*}
In particular $M(x)$ is symmetric. We use the same constant on subgroups.

\begin{proposition}\label{propA1}
Suppose $x$ is bounded on $[s_0,\infty)$ and
\begin{equation*}
 x'=x/2+\pi(L)x,\qquad u'=\sigma(L)u,\qquad
 L=-M(x)+O(e^{-\delta s})\in\fr l
\end{equation*}
for some $\delta>0$, with $L$ continuous and $u(s_0)\ne0$. Then $x$ and $u/|u|$ have finite length. In particular, if $F'=LF$, $F(s_0)=\Id$, the orthogonal projection onto $F(s)W_0$ has finite length for every subspace $W_0$ of the defining representation.
\end{proposition}

\begin{proof}
The last assertion follows from the second by using an exterior power. For a unit decomposable vector $\xi$ spanning the top exterior power of a subspace, the orthogonal projection onto that subspace has entries $\ip{\iota_{e_i}\xi}{\iota_{e_j}\xi}_\wedge$. We prove both length assertions by induction on $\dim G_1$.

The function
$\Phi(x)=|M(x)|^2/(4c)-|x|^2/4$
has gradient $\pi(M(x))x-x/2$. Put $a=e^{-\delta s/2}$ and $\Psi(x,a)=\Phi(x)+a^2$. Since the error in the gradient equation is $O(a^2)$, for all sufficiently large $s$ we have
\begin{equation*}
 -\Psi'\ge c_1|\nabla\Psi|^2,\qquad |(x',a')|\le c_2|\nabla\Psi| .
\end{equation*}
The gradient is square integrable and uniformly continuous, so it tends to zero. The limit set is compact and $\Psi$ has a single value $\Psi_\infty$ on it. The \L{}ojasiewicz gradient inequality~\cite{Lo1965} on a finite cover gives $|\nabla\Psi|\ge c_3(\Psi-\Psi_\infty)^{1-\theta}$ for some $0<\theta\le1/2$. Integrating the derivative of $-(\Psi-\Psi_\infty)^\theta$ bounds the length of $(x,a)$. It follows that $x\to w$ with $\pi(M(w))w=w/2$. If $w=0$, then $x=0$ identically, since otherwise $(|x|^2)'\ge |x|^2/2$ on a tail. In that case $L$ is integrable and the assertion follows immediately. This also treats $\dim G_1=0$.

Suppose $w\ne0$. Put $B=M(w)$ and $D=\pi(B)-\Id/2$. Subscripts $-,0,+$ denote the sums of the negative, zero and positive eigenspaces of $\ad B$ on $\fr l$, or of $D$ on $V$. If $[B,A]=d A$, then $\pi(A)$ raises the $D$-eigenvalue by $d$. We make an orthogonal change $y=k\cdot x$ in order to have
\begin{equation*}
 \widetilde L=k'k^{-1}+\Ad(k)L,\qquad \widetilde L_-=0,\qquad k\to\Id .
\end{equation*}
Indeed write $k=\exp U$ with $U$ in the space of $A-A^t$, $A\in\fr l_-$. The projection of this space onto $\fr l_-$ is an isomorphism. Thus the equation determines $U'$ for small $U$. On the component corresponding to $[B,A]=-dA$, $d>0$, the linear part at $L=-B$ is $d\Id$, as follows from $[U,-B]$. Write $U'=T U+f(s,U)$ with $T>0$. Since $L\to-B$, $f(s,0)\to0$ and its Lipschitz constant in $U$ can be made arbitrarily small by taking a small ball and a sufficiently late initial time. The integral operator
\begin{equation*}
 U\longmapsto-\int_s^\infty e^{-(v-s)T} f(v,U(v))\,dv
\end{equation*}
is a contraction on a small closed ball of continuous functions tending to zero. The fixed point satisfies $U,U'\to0$. The negative component of $y$ now satisfies a homogeneous equation with coefficient tending to $-D|_{V_-}>0$. Boundedness gives $y_-=0$.

Write $\Omega=k'k^{-1}$. Since $\Omega$ is skew-symmetric and $\widetilde L=\Omega-M(y)+O(e^{-\delta s})$, we have $\widetilde L_+=-2M(y)_++O(e^{-\delta s})$. For an orthonormal eigenbasis $\{A_j\}$ of $\fr l_+$,
\begin{equation*}
 M(y)_+=c\sum_j\ip{\pi(A_j)y_0}{y_+}A_j+O(|y_+|^2).
\end{equation*}
Taking the inner product of the equation for $y_+$ with $y_+$, we obtain the terms $-\ip{Dy_+}{y_+}$ and $-2c\sum_j\ip{\pi(A_j)y_0}{y_+}^2$, with error $o(|y_+|^2)+O(e^{-\delta s}|y_+|)$. By comparison $y_+,y_+'=O(e^{-\epsilon s})$ for some $\epsilon>0$. Since $|\Omega|\le C|\Omega_-|$ by the local isomorphism above, $k'$ has the same bound. Changing $\epsilon$ if necessary, we obtain
\begin{equation}\label{formula140}
 \widetilde L=-B+L_0+O(e^{-\epsilon s}),\qquad
 L_0=B-M(y_0)+O(e^{-\epsilon s}),\qquad y_0'=\pi(L_0)y_0 ,
\end{equation}
where $L_0=B+\widetilde L_0\in\fr l_0$ tends to zero. We used $M(y)_0=M(y_0)+O(|y_+|^2)$.

We next reduce the possibly nonintegrable term $L_0$ to a group of smaller dimension. Let $C_1=Z_{G_1}(B)^0$, $H_1=((C_1)_w)^0$, and $\fr h_1=\operatorname{Lie}H_1$. For $A\in\fr h_1$,
\begin{equation*}
 c\big(|\pi(A^t)w|^2-|\pi(A)w|^2\big)=\ip{B}{[A,A^t]}=0 .
\end{equation*}
Hence $\fr h_1$ is stable under transposition. It does not contain $B$ since $\pi(B)w=w/2$. Both $\mathcal V=\pi(\fr l_0)w$ and $\mathcal N=V_0\ominus\mathcal V$ are $H_1$-invariant. Denote by $\fr k_1,\fr p_1$ the skew-symmetric and symmetric parts of $\fr l_0\ominus\fr h_1$. The differential at zero of $(J_1,X,z)\mapsto e^{J_1}e^X\cdot(w+z)$ on $\fr k_1\oplus\fr p_1\oplus\mathcal N$ is the isomorphism $(J_1,X,z)\mapsto\pi(J_1+X)w+z$. Write $y_0=P_1\cdot(w+z)$, $P_1=e^{J_1}e^X$. All three coordinates tend to zero and have finite length. Furthermore
\begin{equation}\label{formula141}
 A=P_1^{-1}L_0 P_1-P_1^{-1}P_1'\in\fr h_1,\qquad z'=\pi(A)z .
\end{equation}
Indeed, $z'=\pi(A)(w+z)\in\mathcal N$ and the map $Y\mapsto\pr_{\mathcal V}\pi(Y)(w+z)$ remains invertible on $\fr l_0\ominus\fr h_1$.

For clarity we give the error estimate needed for the induction. Put $r=|z|$, $\epsilon_s=e^{-\epsilon s}$, $\omega=e^{-J_1}(e^{J_1})'$ and $S_1=e^{-J_1}L_0e^{J_1}$. By \eqref{formula140},
\begin{align*}
 S_1&=-\mathcal L X-M(z)+O(|X|^2+|X|r+\epsilon_s),\\
 A&=S_1-\omega-X'+O\big(|X|(|S_1|+|\omega|+|X'|)\big).
\end{align*}
Here $\mathcal L X=dM_w(\pi(X)w)$ and $dM_w(z)=0$ by orthogonality and the weight decomposition. For symmetric $Y\in\fr l_0$ we have $\ip{\mathcal L X}Y=2c\ip{\pi(X)w}{\pi(Y)w}$. Thus $\mathcal L$ is positive definite on $\fr p_1$ and maps it into itself. Projecting onto $\fr k_1$ and $\fr p_1$ and using $|\omega|\le C|\pr_{\fr k_1}\omega|$ and $S_1-S_1^t=O(\epsilon_s)$, we obtain
\begin{align*}
 |X'|+|\omega|&\le C(|X|+r^2+\epsilon_s),\\
 X'&=-\mathcal L X+O(|X|^2+|X|r+r^2+\epsilon_s),\\
 |\omega|&\le C\big(\epsilon_s+|X|(|X|+r^2)\big).
\end{align*}
If $z$ vanishes once it vanishes identically by \eqref{formula141}, and $X,\omega,A$ decrease exponentially. Otherwise $|(\log r)'|\to0$ since $A\to0$. In particular $r(v)\le r(s)e^{\eta(s-v)}$ for $s\ge v$ sufficiently large and any fixed small $\eta>0$. Integrating the inequality for $|X|$ with the exponentially decreasing kernel of $\mathcal L$, we get $X,X'=O(r^2)$ and $\omega=O(r^4)$. Projecting on $\fr h_1$ gives $A=-M_{H_1}(z)+O(r^3)$, where $M_{H_1}=\pr_{\fr h_1}M$.

We claim that $|M_{H_1}(z)|\asymp r^2$. The orbit of $z$ under $H_1$ contains the tail of $z(s)$ and its closure contains zero. For any such nonzero vector $z$, by the Cartan decomposition there are $D_j$ in a fixed maximal abelian subspace of the symmetric part of $\fr h_1$ and orthogonal $k_j\in H_1$, $k_j\to k$, with $e^{D_j}k_j\cdot z\to0$. Each weight occurring in $k\cdot z$ tends to $-\infty$ on $D_j$. The convex hull of these weights excludes zero. Its distance to zero has a positive lower bound independent of $z$, since there are only finitely many subsets of weights. The projection of $M_{H_1}(k\cdot z)/(cr^2)$ belongs to this convex hull. This proves the lower bound, and the upper bound follows by definition. Now $(r^2)'=-2|M_{H_1}(z)|^2/c+O(r^5)$, so $r\asymp s^{-1/2}$. Consequently, with $v=\log s$ and $z_1=\sqrt s\,z$ we have
\begin{equation*}
 \frac{dz_1}{dv}=z_1/2+\pi(sA)z_1,\qquad
 sA=-M_{H_1}(z_1)+O(e^{-v/2}) .
\end{equation*}

It remains to follow the second representation. By \eqref{formula140}, $p=k\cdot u$ satisfies $p'=(T_1+J_0+E_1)p$, where $T_1=-\sigma(B)$ is symmetric, $J_0=\sigma(L_0)\to0$ commutes with $T_1$ and $E_1=O(e^{-\epsilon s})$. For $\widehat p=p/|p|$, $\lambda=\ip{T_1\widehat p}{\widehat p}$, differentiation gives
$\lambda'=2|(T_1-\lambda\Id)\widehat p|^2+o(1)$.
Each closed interval disjoint from the spectrum has a positive lower bound for $\lambda'$ whenever $\lambda$ lies in it at sufficiently late times. Such an interval cannot be crossed downwards. Hence $\lambda$ converges to an eigenvalue $\lambda_0$. Bounded speed then implies $(T_1-\lambda_0\Id)\widehat p\to0$, since otherwise $\lambda$ would increase by a fixed amount on intervals of fixed length.

Let $F_0$ be the corresponding eigenspace. For another eigenvalue $\gamma$, the component $\widehat p_\gamma$ satisfies
\begin{equation*}
 \widehat p_\gamma'=\big((\gamma-(\log|p|)')\Id+J_0\big)\widehat p_\gamma
                       +\pr_\gamma E_1\widehat p .
\end{equation*}
Since $(\log|p|)'\to\lambda_0$, integrating forward for $\gamma<\lambda_0$ and backward from infinity for $\gamma>\lambda_0$ proves exponential decay of these components and their derivatives. Let $\xi=e^{-\lambda_0s}\pr_{F_0}p$, and let $Z'=J_0 Z$ on $F_0$ with initial value $\Id$. Then $\xi'=J_0\xi+O(e^{-\epsilon s})|\xi|$. Both $Z$ and $Z^{-1}$ are bounded by $C_\eta e^{\eta s}$ for every $\eta>0$. Hence $|(Z^{-1}\xi)'|\le C_\eta e^{-(\epsilon-2\eta)s}|Z^{-1}\xi|$. Taking $4\eta<\epsilon$, we obtain a nonzero limit $b_\infty$ and the relative error between $\xi$ and $Z b_\infty$ tends to zero exponentially. The difference of their unit directions and its derivative have the same property by their equations.

Finally $C_1$ preserves $F_0$. Write $Z b_\infty=P_1\cdot u_1$ there. By \eqref{formula141}, $u_1'=\sigma(A)u_1$. When $z=0$ the coefficient is integrable. Otherwise, in the time $v=\log s$, apply the induction hypothesis to $z_1,u_1$ for $H_1$ acting on $\mathcal N,F_0$. These restrictions are compatible with transposes. The unit direction of $u_1$ has finite length. Restoring $P_1$ and $k$, which converge with finite length, preserves this property since their actions on the unit sphere followed by normalization have uniformly bounded differentials on a tail.
\end{proof}

\section*{Acknowledgements}
The authors are grateful to Elia Fusi, Ramiro Lafuente and James Stanfield for their work on homogeneous generalized Ricci flows and Jorge Lauret for his work on homogeneous Ricci flow. Their treatment of the Dorfman bracket on Lie groups motivated us to study the effect of isotropy on the flow. The work of Christoph B\"ohm and Ramiro Lafuente on immortal homogeneous Ricci flows was a further source of inspiration.

This work was supported by the National Natural Science Foundation of China (12571025 and 12131012) and the Natural Science Research of Jiangsu Education Institutions of China (No.~23KJB110016).

\medskip
\noindent\textbf{AI Assistance.} The authors used AI assistance, including OpenAI Codex, for mathematical exploration, literature searches, computations, drafting and internal review. The authors are responsible for independently checking the mathematical arguments and references and for all final decisions concerning the manuscript.

\end{document}